\documentclass[11pt,letterpaper]{article}
\usepackage[T5,T1]{fontenc}
\usepackage{amsmath,amsthm,amssymb,mathtools}
\usepackage{tikz-cd}
\usetikzlibrary{positioning,arrows.meta,calc,backgrounds,decorations.pathmorphing}
\usepackage{float}
\usepackage{mathptmx}
\DeclareMathAlphabet{\mathcal}{OMS}{cmsy}{m}{n}
\SetMathAlphabet{\mathcal}{bold}{OMS}{cmsy}{b}{n}
\usepackage[margin=1in]{geometry}
\usepackage{microtype,enumitem,needspace,xcolor,graphicx}
\usepackage[titles]{tocloft}
\usepackage[hidelinks]{hyperref}
\hypersetup{pdftitle={Geometric Separation of Variables for Hodge Moduli},pdfauthor={Daebeom Choi and Shengjing Xu},bookmarksnumbered=true}
\setlist[enumerate]{label=\textup{(\roman*)},leftmargin=2em,itemsep=2pt,topsep=3pt}
\numberwithin{equation}{section}
\newtheorem{theorem}{Theorem}[section]
\newtheorem{proposition}[theorem]{Proposition}
\newtheorem{lemma}[theorem]{Lemma}
\newtheorem{corollary}[theorem]{Corollary}
\theoremstyle{definition}
\newtheorem{definition}[theorem]{Definition}

\newtheorem{example}[theorem]{Example}
\theoremstyle{remark}
\newtheorem{remark}[theorem]{Remark}

\newtheoremstyle{redtbd}{6pt}{6pt}{\color{red}}{}{\color{red}\bfseries}{.}{.5em}{}
\theoremstyle{redtbd}

\newcommand{\OO}{\mathcal O}
\newcommand{\DD}{\mathcal D}
\newcommand{\PP}{\mathcal P}
\newcommand{\TT}{\mathcal T}
\newcommand{\HH}{\mathcal H}
\newcommand{\DP}{\mathrm{DP}}
\newcommand{\MM}{\mathcal M}

\newcommand{\CC}{\mathbb C}
\newcommand{\Aone}{\mathbb A^1}
\newcommand{\GL}{\mathrm{GL}}
\newcommand{\SL}{\mathrm{SL}}
\newcommand{\Gm}{\mathbb G_m}
\newcommand{\CM}{\mathrm{CM}}
\newcommand{\Hilb}{\operatorname{Hilb}}
\newcommand{\Sym}{\operatorname{Sym}}
\newcommand{\Pic}{\operatorname{Pic}}
\newcommand{\Bun}{\operatorname{Bun}}
\newcommand{\Hom}{\operatorname{Hom}}
\newcommand{\sHom}{\mathcal Hom}
\newcommand{\End}{\mathcal End}
\newcommand{\sExt}{\mathcal Ext}
\newcommand{\im}{\operatorname{im}}
\newcommand{\coker}{\operatorname{coker}}
\newcommand{\Div}{\operatorname{Div}}
\newcommand{\Fitt}{\operatorname{Fitt}}
\newcommand{\Sp}{\operatorname{Sp}}

\newcommand{\tr}{\operatorname{tr}}
\newcommand{\adj}{\operatorname{adj}}
\newcommand{\rk}{\operatorname{rk}}
\newcommand{\Spec}{\operatorname{Spec}}
\newcommand{\Tot}{\operatorname{Tot}}
\newcommand{\BA}{\mathrm{BA}}
\newcommand{\sat}{\mathrm{sat}}
\newcommand{\TC}{\mathrm{TC}}
\newcommand{\HM}{\mathrm{HM}}
\newcommand{\Hod}{\mathrm{Hod}}
\newcommand{\sm}{\mathrm{sm}}

\newcommand{\RG}{\mathrm R\Gamma}
\newcommand{\dB}{\mathrm d_{\Aone_\lambda}}

\newcommand{\sslash}{\mathbin{/\mkern-6mu/}}
\title{\bfseries Geometric Separation of Variables for Hodge Moduli}
\author{Daebeom Choi \qquad Shengjing Xu}
\date{}
\begin{document}
\thispagestyle{plain}
\begin{center}
{\LARGE\bfseries Geometric Separation of Variables for Hodge Moduli\par}
\vspace{10pt}
{\large Daebeom Choi \qquad Shengjing Xu\par}
\end{center}

\begin{abstract}
We give a geometric realization of the separation of variables pioneered by Sklyanin and developed for Hitchin systems by Gorsky, Nekrasov, and Rubtsov. For a smooth projective complex curve of genus at least two, we construct relative Lagrangian correspondences between Hodge moduli spaces and Calogero--Moser spaces over the Hodge line.

Motivated by work of Dinh, Teschner, Dimakis, and the second author, we construct these correspondences using moduli of $\lambda$-connections equipped with generically cyclic line inclusions. Beyond generic cyclicity, no further restrictions are imposed; in particular, our construction allows arbitrary defect divisors and, on the Higgs side, arbitrary spectral curves. The associated Baker--Akhiezer subschemes and distilled parameters encode the Hecke modifications relating Higgs bundles and connections to points of the Hitchin section and meromorphic opers, respectively.

We identify Calogero--Moser spaces as moduli spaces of distilled parameters. We give five equivalent descriptions, including those via scalar differential equations, Hecke modifications, and truncated connections. In particular, the symplectic identification of the moduli spaces of truncated connections with Calogero--Moser spaces generalizes the separation-of-variables map of Dinh and Teschner to arbitrary rank and nonreduced defect divisors. Our approach to defining these invariants is purely algebraic, treats Higgs bundles and connections uniformly in families over the Hodge line, and applies to arbitrary dominant coweights.

We discuss the quantization of these correspondences and its relation to quantum integrable systems and geometric Langlands, including the Drinfeld--Laumon construction and geometric Whittaker theory. We also explore possible links to Liouville and Toda conformal field theories, gauge theory via the extended Bogomolny equations, and Fukaya categories.
\end{abstract}

\clearpage
{\small\setlength{\parskip}{0pt}\setlength{\baselineskip}{11.1pt}\tableofcontents}
\clearpage

\section{Introduction}\label{sec:introduction}

Separation of variables (SoV) is a method for integrating Hamiltonian
equations of motion. Let \((M,\omega)\) be a \(2m\)-dimensional symplectic
manifold equipped with \(m\) generically independent, pairwise
Poisson-commuting Hamiltonians \(H_1,\ldots,H_m\). In canonical
coordinates \((\theta_i,h_i)_{i=1}^m\) with \(H_i=h_i\), the Hamiltonian
flows are simply translations in the corresponding \(\theta_i\)-directions.
Hamilton--Jacobi theory constructs such coordinates from a complete
solution \(S(x;h)\) of the system
\[
 H_j\!\left(x,\frac{\partial S}{\partial x}\right)=h_j,
 \qquad j=1,\ldots,m,
\]
where \((x_i,p_i)_{i=1}^m\) are Darboux coordinates. The canonical
transformation is given by \(p_i=\frac{\partial S}{\partial x_i}\) and
\(\theta_i=\frac{\partial S}{\partial h_i}\). The idea of SoV is to find
Darboux coordinates and functions \(\Phi_1,\ldots,\Phi_m\) such that
the common level-set equations \(H_j(x,p)=h_j\) are equivalent to the
separated relations
\[
 \Phi_i(x_i,p_i;h)=0,\qquad i=1,\ldots,m.
\]
Since each relation involves only one coordinate pair for fixed \(h\),
the additive ansatz \(S(x;h)=\sum_{i=1}^m S_i(x_i;h)\) reduces the
Hamilton--Jacobi system to independent ordinary differential equations
\[
 \Phi_i\!\left(x_i,\frac{\mathrm dS_i}{\mathrm dx_i};h\right)=0,
 \qquad i=1,\ldots,m.
\]
Where these relations can be solved for the momenta, each \(S_i\) is
obtained by integration. Thus, SoV reduces the integration of Hamiltonian
flows to quadratures in individual variables; see
\cite[Section~2.1]{Sklyanin95}.

Geometrically, the separated relations express the regular Lagrangian
fibers of the Hamiltonian map \(H=(H_1,\ldots,H_m)\) locally as products
of curves. In suitable algebraic integrable systems, this is realized
by a birational symplectomorphism from \(M\) to a product of symplectic
surfaces, or to a symmetric product of a single symplectic surface,
with the Hamiltonian fibers described by configurations of points on
curves determined by \(h\)~\cite[Section~2.2]{GNR01}.

For Hitchin systems, such symplectomorphisms relate moduli spaces of Higgs
bundles to Hilbert schemes of points on the cotangent bundle of the curve; see also \cite[Section~7.3]{Nakajima99}.
The separated variables are given by the coordinates of the points of the
Baker--Akhiezer (BA) divisor, which is classically defined as the pole
divisor of a suitably normalized spectral eigenvector~\cite{GNR01,Hurtubise96}. On the de Rham side,
analogous constructions use the positions of apparent singularities and
their associated residue or accessory parameters, which encode certain Laurent
coefficients of the scalar differential equation obtained from a cyclic
vector. We review these two approaches in
Section~\ref{subsec:intro-context}.

Motivated in part by the Drinfeld--Laumon approach to the geometric
Langlands correspondence, a more general formulation of SoV in terms of
Lagrangian correspondences has emerged from the work of Dinh and
Teschner~\cite{DT}, Dinh~\cite{DinhOpers}, and Dimakis, Dinh, and
the second author~\cite{DDX}. The latter constructed such correspondences in
arbitrary rank between moduli spaces of Higgs bundles (respectively,
holomorphic connections) and Hilbert schemes of points on the cotangent
bundle (respectively, a twisted cotangent bundle) of the curve, assuming
smooth spectral curves in the Higgs case and
reduced divisors of apparent singularities in the de Rham case.
A closely related construction was developed by Li~\cite[Proposition~4.2.6
and Appendix~A.2]{Li21} in his study of the Poincar\'e sheaf on the moduli
stack of general rank-two Higgs bundles.

These constructions raise a natural question: how can one extend
separation of variables without these assumptions, and in particular,
how does one describe the geometry of separated variables when apparent
singularities collide? Each apparent singularity is naturally assigned a
dominant integral coweight of type $A_{n-1}$, recording the vanishing
orders of the second fundamental maps of the associated saturated cyclic
flag (see Definition~\ref{def:colors}). Simple apparent singularities
correspond to the first fundamental coweight $\omega_1^\vee$, whereas
collisions may give rise to more general coweights. For example, in rank
three, a defect of multiplicity two can have either coweight
$2\omega_1^\vee$ or $\omega_2^\vee$. Since the local parameters depend on
the coweight, we seek an intrinsic formulation accommodating varying
defect types.

In this paper, we develop an algebraic theory of separated variables over
the Hodge line $\Aone_\lambda$, interpolating between Higgs bundles and connections. On the Higgs side, we replace
BA divisors by subschemes, allowing singular and even nonreduced spectral
curves. For connections, we develop equivalent sheaf-theoretic descriptions
of \textit{distilled parameters}, which generalize residue parameters
and uniformly accommodate nonreduced defect divisors and arbitrary
dominant integral coweights.

For connections, a central difficulty is that Hilbert schemes of points
on twisted cotangent bundles do not capture distilled parameters for
general coweights. Drawing on the work of Ben-Zvi and
Nevins~\cite[Theorem~5.9]{BN}, we overcome this difficulty by identifying
the moduli spaces of distilled parameters with suitable open subspaces
$\DP_{\CM,\mathsf G}^{d}$ of smooth \emph{Calogero--Moser spaces}.
Dubrovin and Mazzocco~\cite[Remark~4.10]{DubrovinMazzocco2007} observed
that the Calogero--Moser Lax matrix appears in their construction
of separated variables and noted the need for an explanation. Our
construction reveals a geometric origin of this phenomenon.

Before stating our main theorem, we introduce some notation. Throughout
this paper, $C$ denotes a smooth connected projective complex
curve of genus $g\geq2$, and $\mathsf G=\GL_n$ or $\SL_n$, with $n\geq2$.
Let $\MM_{\Hod,\mathsf G}$ denote the Hodge moduli stack of
degree-zero $\lambda$-connections. For $\mathsf G=\GL_n$, we also consider
its $\Gm$-rigidification $\MM_{\Hod,\mathsf G}\sslash\Gm$
(cf. Section~\ref{subsec:classical-hodge}).

Fix an integer $\ell$ such that $d=n(n-1)(g-1)-n\ell\geq0$.
Let $\TT_{\mathsf G,d}$ be the moduli stack of degree-zero
$\lambda$-connections $(E,\nabla_\lambda)$ equipped with a line inclusion
$i:L\to E$, where $L$ is a line bundle of degree $\ell$, subject to the
following two conditions (see Definition~\ref{def:triples}):
(1) the subsheaf of $E$ generated by $i(L)$ and its first $n-1$ iterates
under $\nabla_\lambda$ has torsion cokernel of length $d$, and
(2) for $\mathsf G=\GL_n$, the line bundle $L$ is fixed.
Thus, for $\mathsf G=\SL_n$, we fix only the degree $\ell$, whereas for
$\mathsf G=\GL_n$, we also fix the line bundle $L$ itself.
Let $p_{\SL_n}:\TT_{\SL_n,d}\to
\MM_{\Hod,\SL_n}$ and
$p_{\GL_n}:\TT_{\GL_n,d}\to
\MM_{\Hod,\GL_n}\sslash\Gm$ be the natural forgetful morphisms.

The main ingredient in our construction of separation of variables is an
invariant of generically cyclic triples, which we call
\textit{distilled parameters}. These parameters play the role of separated variables and generalize the residue and accessory parameters appearing in earlier constructions of SoV. Geometrically, they encode the Hecke modifications needed to recover the original \(\lambda\)-connection from the associated meromorphic oper or a point of the Hitchin section. We identify their moduli space with $\DP_{\CM,\mathsf G}^{d}$,
thereby obtaining a morphism
$q_{\mathsf G}:\TT_{\mathsf G,d}\to\DP_{\CM,\mathsf G}^{d}$
(see Section~\ref{subsec:correspondence-object},
Equation~\eqref{eq:global-right-projection}).
We introduce this terminology because the local
data we consider are not limited to residues~\cite{DinhOpers}, while the
term ``accessory parameters'' is not specific to apparent
singularities~\cite[Section~2]{LLNZ14}. The terminology reflects how these parameters are extracted from
solutions of differential equations.

Our main result is the following.

\begin{theorem}\label{thm:intro-main}
The correspondences
\[
 \MM_{\Hod,\SL_n}
 \xleftarrow{\ p_{\SL_n}\ }\TT_{\SL_n,d}
 \xrightarrow{\ q_{\SL_n}\ }\DP_{\CM,\SL_n}^{d},
\]
\[
 \bigl(\MM_{\Hod,\GL_n}\sslash\Gm\bigr)
 \xleftarrow{\ p_{\GL_n}\ }\TT_{\GL_n,d}
 \xrightarrow{\ q_{\GL_n}\ }\DP_{\CM,\GL_n}^{d}
\]
are relative $0$-shifted Lagrangian correspondences over $\Aone_\lambda$.
\end{theorem}

Here, \(\MM_{\Hod,\SL_n}\) and \(\MM_{\Hod,\GL_n}\sslash\Gm\)
are regarded as derived Artin stacks with trivial derived
structures and canonical relative \(0\)-shifted symplectic
structures; see Proposition~\ref{prop:rigidified-hodge-interpretation}
and Corollary~\ref{lem:hodge-endpoint-classical}.

At $\lambda=0$, the map $q_{\mathsf G}$ recovers the
Baker--Akhiezer map to $\Hilb^d(T^\ast C)$, while at $\lambda=1$ our
correspondence recovers that of Dimakis, Dinh, and Xu~\cite{DDX} on the
reduced-defect locus. Thus, the Higgs and de Rham correspondences arise
as specializations of a single relative Lagrangian correspondence. On the simple locus, this correspondence restricts to a relative
Lagrangian correspondence between smooth symplectic moduli spaces
(cf. Theorem~\ref{thm:intro-classical-properties}).

The key to proving Theorem~\ref{thm:intro-main} is to understand the
geometry of the moduli spaces of distilled parameters. We develop five
equivalent descriptions of distilled parameters at varying levels of
abstraction, each with its own advantages, as discussed in
Sections~\ref{subsec:intro-ba-residues} and~\ref{subsec:intro-sov-map}.
Among these, the truncated connection and Calogero--Moser descriptions
are particularly useful for studying the symplectic geometry of these
moduli spaces. A \emph{truncated $\lambda$-connection} on a bundle with
a line inclusion $i:L\hookrightarrow E$ is a differential operator of
order at most one $\delta:E\to(E/i(L))K$ whose symbol is $\lambda$ times
the natural quotient map. The two descriptions realize the moduli
spaces of distilled parameters in terms of twisted cotangent stacks of
$Y_{\mathsf G}^{d}$ (Definition~\ref{def:pairs}) and $\mathrm{PS}_d(C)$,
respectively. Establishing that the equivalence between these two
descriptions preserves their natural symplectic structures is the main
technical result of this paper.

\begin{theorem}\label{thm:intro-sov}
For $\mathsf G=\GL_n$ or $\SL_n$, there is a relative symplectic
isomorphism over $\Aone_\lambda$, called the separation-of-variables map,
\[
 \Phi_{\mathsf G}:\DP_{\TC,\mathsf G}^{d}
 \xrightarrow{\sim}\DP_{\CM,\mathsf G}^{d}.
\]
\end{theorem}

Combined with Theorem~\ref{thm:partial-jet}, this result identifies
$\DP_{\CM,\mathsf G}^{d}$ with the moduli space $\DP_{\HM,\mathsf G}^{d}$ of
Hecke modification data (or Hecke data for short), which encode how
$\lambda$-connections are obtained from points of the Hitchin section
at $\lambda=0$ and from meromorphic opers for $\lambda\ne0$.
This is of independent interest as it provides a finitary description
of the relevant loci in the Calogero--Moser spaces of Ben-Zvi and
Nevins, originally described as moduli spaces of framed $\DD$-bundles
\cite[Theorem~1.4(2)]{BN}.

In rank two, the constructions of Dinh and Teschner~\cite{DT} and
Dinh~\cite{DinhOpers} suggest a factorization of the Lagrangian
correspondence as a composition of a twisted cotangent correspondence
and a symplectic map known as the SoV map. Our construction establishes
such a factorization in arbitrary rank over the Hodge line, with
$\Phi_{\mathsf G}$ playing the role of the SoV map.
Theorem~\ref{thm:intro-sov} thus generalizes the separation-of-variables
constructions in~\cite{DinhOpers,DT} to higher rank and to apparent
singularities of arbitrary defect types.
We explain this interpretation in Section~\ref{subsec:intro-sov-map}.

Intrinsically, the above construction gives a relative $0$-shifted Lagrangian
correspondence of derived Artin stacks. In
Section~\ref{subsec:classical-hodge}, we establish classicality of relevant loci, thereby obtaining Theorem~\ref{thm:intro-main}.
Restricting to the simple loci gives Lagrangian correspondences
between smooth symplectic moduli spaces, with stronger embedding
results under additional hypotheses. The Higgs correspondence for
$\GL_n$ also extends to arbitrary bundle degree. We discuss these
results in Section~\ref{subsec:intro-lagrangian}.

The constructions developed in this paper suggest several directions
for further research. Dinh and Teschner~\cite{DT} observed a close
relationship between separation of variables for rank-two Higgs bundles
and the classical limit of the Drinfeld--Laumon construction of the
geometric Langlands correspondence. Our construction provides a framework
for extending this relationship to higher rank and, in view of the
connection between the Drinfeld--Laumon construction and geometric
Whittaker theory~\cite{FGKV98,FGV01}, for studying the role of apparent
singularities associated with general dominant coweights. On the
Dolbeault side, Theorem~\ref{thm:higgs-reconstruction} suggests that our
Higgs correspondence may provide a geometric realization of a Dolbeault
analogue of the Drinfeld--Laumon construction. Since our construction
applies to generically regular Higgs fields without requiring smoothness
or reducedness of the spectral curves, it may also provide an approach
to singular Hitchin fibers in Dolbeault geometric Langlands.

Another direction is to study the quantization of our Lagrangian
correspondences and its relation to the quantum geometric Langlands
correspondence. The relation between quantum separation of variables
and geometric Langlands goes back to the work of
Frenkel~\cite[Section~6]{Frenkel95} and Gorsky, Nekrasov, and
Rubtsov~\cite[Section~8]{GNR01}. Our Calogero--Moser description provides
a starting point for pursuing this connection, since Calogero--Moser
spaces associated with smooth algebraic curves admit quantizations in
terms of spherical Cherednik algebras~\cite{EG02,FG}.

Quantum separation of variables also provides a link to conformal field
theory, particularly to conformal blocks of $W$-algebras. The work of
Teschner~\cite{Teschner2018} and Coman, Pomoni, and
Teschner~\cite[Section~4]{CPT20} relates conformal blocks with degenerate
field insertions to the geometry and quantization of moduli spaces
of connections. The appearance of opers with apparent singularities
in the semiclassical limit of these conformal blocks suggests that the
conditions for a singularity to be apparent can be recovered from
null-vector equations, such as the BPZ equations in rank two. From this
perspective, the fusion of degenerate fields should have a geometric
counterpart in the collision of apparent singularities. In particular,
it would be interesting to understand how different fusion channels are
reflected in the dominant coweights of the resulting defects. Our moduli
theory of distilled parameters provides a geometric framework for
studying this question.

In Sections~\ref{subsec:intro-context}--\ref{subsec:intro-lagrangian},
we describe our main constructions and results in more detail, and in
Section~\ref{subsec:intro-applications}, we discuss applications and
directions for further research. To treat arbitrary defect coweights
uniformly, we formulate our constructions in intrinsic, moduli-theoretic
terms. For fixed coweights, however, these constructions admit more
explicit descriptions in local coordinates. We refer the reader to
Appendix~\ref{exlocal:section}, where we illustrate our main
constructions and the equivalences between the different descriptions of
distilled parameters through explicit computations.

\subsection{Separation of variables for Higgs bundles and connections}\label{subsec:intro-context}\label{tbd:literature}

We briefly review the geometric constructions of SoV for Higgs bundles
and connections and their development in the literature.

\paragraph{Separation of variables for Higgs bundles.}
Let $(E,\phi)$ be a Higgs bundle with smooth spectral curve
$\pi_a:\Sigma_a\to C$ and spectral line bundle $\mathcal N$.
A generically cyclic line inclusion $i\colon L\to E$ induces, via the
spectral correspondence~\cite{BNR}, an inclusion $\pi_a^*L\hookrightarrow\mathcal N$. The zero divisor of the associated section is the
Baker--Akhiezer (BA) divisor $Z_{\BA}$. Conversely, with the source line $L$ fixed, the
spectral curve and the BA divisor recover the spectral line bundle by
\[
 \mathcal N\simeq\pi_a^*L\otimes\OO_{\Sigma_a}(Z_{\BA}).
\]
On the locus where the BA divisor is reduced, write
\[
 Z_{\BA}=\sum_{j=1}^d (x_j,p_j),\qquad
 (x_j,p_j)\in\Sigma_a\subset T^*C.
\]
Since each point $(x_j,p_j)$ lies on the spectral curve, choosing local
trivializations of $K$ near the points $x_j$ gives the separated equations
\[
 p_j^n+a_1(x_j)p_j^{n-1}+\cdots+a_n(x_j)=0,
 \qquad j=1,\ldots,d,
\]
where the coefficients $a_k$ of the characteristic polynomial encode the
Hitchin Hamiltonians. For fixed values of the Hitchin Hamiltonians, each
equation involves only one pair of separated variables $(x_j,p_j)$.
These equations are linear in the Hitchin base
coordinates. When they determine the spectral curve uniquely, the BA
divisor recovers the Higgs bundle for fixed $L$ via the spectral
correspondence. On loci where this construction gives a birational
symplectomorphism, the pairs $(x_j,p_j)$ form a system of separated
Darboux coordinates.

The geometric approach to SoV for algebraically completely integrable
systems goes back to Hurtubise~\cite{Hurtubise96} and was developed for
Hitchin systems by Gorsky, Nekrasov, and Rubtsov~\cite{GNR01}. Its
quantization was studied by Enriquez and Rubtsov~\cite{EnriquezRubtsov2005},
and its relation to quantum geometric Langlands was explored by
Frenkel~\cite{Frenkel95} and Teschner~\cite{Teschner2018}. In the context
of geometric Langlands, Dinh and Teschner~\cite{DT} developed the rank-two
construction in terms of Lagrangian correspondences, which Dimakis,
Dinh, and Xu~\cite{DDX} extended to arbitrary rank over
the locus of smooth spectral curves.

\paragraph{Separation of variables for connections.}
For a holomorphic connection $(E,\nabla)$, a line inclusion $i:L\to E$
is generically cyclic if a local generator of $L$ and its first $n-1$
covariant derivatives generically span $E$
(Definition~\ref{def:triples}). Such an inclusion gives rise to a scalar
differential equation of order $n$ (see Section~\ref{subsec:solutions}
and~\cite[Section~4.2]{DDX}). For a saturated inclusion, the apparent
singularities of this equation are precisely the zeros of the Wronskian
of the cyclic sections (Definition~\ref{def:wronskian}). At these points,
the coefficients of the equation become singular, although its local
solutions remain holomorphic.

For simplicity, we explain the construction in rank two, referring
to~\cite{DDX} for the case of simple apparent singularities in higher
rank. Consider a simple apparent singularity $x_j$. Choose a local
coordinate $z$ and a holomorphic frame of the quotient line $E/i(L)$.
After eliminating the first-derivative term, the associated $\mathrm{PGL}_2$-oper is
locally represented by
\[
 (\partial_z^2-Q(z))\psi=0,\qquad
 Q(z)=\frac{3}{4(z-x_j)^2}+\frac{p_j}{z-x_j}+p_j^2+O(z-x_j).
\]
The coefficient $p_j$ is the \emph{residue parameter} at $x_j$:
it records local information about the equation that is not captured
by the position $x_j$ alone. The local monodromy is trivial in
$\mathrm{PGL}_2$; see \cite[Sections~3.1--3.2]{DinhOpers}.

These parameters transform affinely under changes of local coordinate. In the \(\mathrm{SL}_2\) case, our normalization places the pairs \((x_j,p_j)\) in the twisted cotangent bundle of class \(-\frac{3}{4}c_1(K)\); see \eqref{sec6:one-point-support-twist}. When the defect divisor is reduced, these pairs define a point in the Hilbert scheme of this twisted cotangent bundle. In our setting, the normalized parameters are described intrinsically by first-jet splittings in Theorem~\ref{sec6:common-open-first-jets}. Where the SoV map is a birational symplectomorphism, these pairs give separated Darboux coordinates.

The construction of separated variables via apparent singularities
goes back to Okamoto~\cite{Okamoto1986} for Garnier systems and was
extended to higher genus by Iwasaki~\cite{Iwasaki1991,Iwasaki1992} and
to higher rank by Dubrovin and Mazzocco~\cite{DubrovinMazzocco2007}.
Oblezin~\cite{Oblezin2005} interpreted separated variables in terms
of Hecke modifications. For rank-two connections, Hilbert-scheme
descriptions accommodating multiplicities on $\mathbb P^1$ were
developed in~\cite{Szabo2013,KomyoSaito2019}, while birational
symplectic coordinates on the reduced-defect locus were studied for
meromorphic connections with irregular singularities~\cite{DiarraLoray2022}
and on curves of arbitrary genus~\cite{KLSS2026}.
Dinh~\cite{DinhOpers} treated rank-two holomorphic $\lambda$-connections
with simple apparent singularities, and collisions in rank two were
studied in relation to Simpson's partial oper
stratification~\cite{DFT2026}. Dimakis, Dinh, and
Xu~\cite[Theorem~4.23]{DDX} constructed Lagrangian correspondences
with Hilbert schemes of twisted cotangent bundles in arbitrary rank
on the reduced-defect locus.

\subsection{Baker--Akhiezer subschemes and distilled parameters}\label{subsec:intro-ba-residues}

Extending the definition of the BA divisor is relatively straightforward.
Let $(E,\phi)$ be a Higgs bundle and $i:L\hookrightarrow E$ a generically
cyclic line inclusion. As explained in Definition~\ref{def:ba}, dualizing
the cyclic inclusion gives a natural morphism
\[
 E^\vee  L  K^{1-n}\longrightarrow(\pi_a)_*\OO_{\Sigma_a},
\]
whose image corresponds to an ideal sheaf on the spectral curve
$\Sigma_a$. This ideal defines a finite subscheme of $T^\ast C$,
which we call the \emph{Baker--Akhiezer (BA) subscheme}. Although the construction makes use of the spectral curve, it does not
rely on the spectral correspondence relating Higgs bundles to rank-one
torsion-free sheaves on their spectral curves. Rather, the
reconstruction of Higgs triples from spectral curves and BA subschemes
established in Theorem~\ref{thm:higgs-reconstruction} can itself be viewed
as a variant of the spectral correspondence.

The BA subscheme admits an explicit description in local coordinates.
Although our constructions do not require the line inclusion
$i:L\hookrightarrow E$ to be saturated, we assume for simplicity that
$i(L)$ is a line subbundle of $E$ in the local descriptions and examples
below. For example, in rank three, consider a Higgs field
$\phi=A\,\mathrm dz$ over $\OO=\CC[[z]]$, where
\begin{equation}\label{eq:intro-rank-three-higgs-matrix}
 A=
 \begin{pmatrix}
 A_{11}&A_{12}&A_{13}\\
 z^{r_2}u_2&A_{22}&A_{23}\\
 0&z^{r_1}u_1&A_{33}
 \end{pmatrix}.
\end{equation}
Here $i(1)=e_1$ in an adapted local frame, $u_1,u_2$ are units, and
$r_j$ is the multiplicity of the $j$th defect divisor at $z=0$.
The corresponding BA subscheme is defined by the ideal in $\OO[\xi]$
\begin{equation}\label{eq:intro-rank-three-ba-ideal}
 I_{\BA}=\bigl(
 z^{r_1+r_2},\,
 z^{r_2}(\xi-A_{33}),\,
 (\xi-A_{22})(\xi-A_{33})-A_{32}A_{23}
 \bigr).
\end{equation}
We refer to Proposition~\ref{prop:adjugate} and
Example~\ref{ex:ba-rank-three} for the general formula and further examples.

\begin{figure}[H]
 \centering
 \begingroup
\definecolor{rpRef}{gray}{0.32}      % references (Def./Thm. numbers)
\definecolor{rpLine}{gray}{0.55}     % box outlines
\definecolor{rpArrow}{gray}{0.30}    % ordinary arrows
\definecolor{rpNavy}{RGB}{44,62,112} % \Phi_{\mathsf G}
\definecolor{rpBand}{RGB}{241,243,250}   % moduli band
\definecolor{rpGrayBand}{gray}{0.965}    % descriptions band
\definecolor{rpInvFill}{gray}{0.915}     % description boxes
\definecolor{rpModFill}{RGB}{226,231,246} % moduli boxes
\definecolor{rpModLine}{RGB}{122,137,184}

\newcommand{\rpTitleFont}{\fontsize{8}{9.6}\selectfont}
\newcommand{\rpRefFont}{\fontsize{7}{8.4}\selectfont}
\newcommand{\rpModFont}{\fontsize{9}{11}\selectfont}

\newcommand{\rpinv}[2]{%
  \begin{tabular}{@{}c@{}}%
    {\rpTitleFont\begin{tabular}{@{}c@{}}#1\end{tabular}}\\[2.5pt]
    {\rpRefFont\color{rpRef}#2}\end{tabular}}
\newcommand{\rpmod}[2]{%
  \begin{tabular}{@{}c@{}}{\rpModFont $#1$}\\[1pt]
    {\rpRefFont\color{rpRef}#2}\end{tabular}}

\setbox0=\hbox\bgroup%
\begin{tikzpicture}[
  box/.style={draw=rpLine, fill=rpInvFill, rounded corners=2pt, line width=0.5pt,
             inner xsep=2.5pt, inner ysep=0pt, minimum width=2.45cm, minimum height=1.4cm},
  modbox/.style={box, draw=rpModLine, fill=rpModFill, minimum width=1.8cm, minimum height=1.0cm},
  num/.style={font=\rpRefFont, text=rpRef, midway, text height=1.5ex, text depth=0.35ex},
  eq/.style={{Stealth[length=3.2pt,width=3.2pt]}-{Stealth[length=3.2pt,width=3.2pt]},
             draw=rpArrow, line width=0.5pt, shorten <=3pt, shorten >=3pt},
  down/.style={-{Stealth[length=3.2pt,width=3.2pt]}, draw=rpArrow, line width=0.5pt,
               shorten >=2.5pt},
  phi/.style={-{Stealth[length=4pt,width=4pt]}, draw=rpNavy, line width=0.8pt,
              shorten <=3pt, shorten >=3pt},
]
  \node[box] (loc) at (0,0)             {\rpinv{Local distilled\\ parameters}{Def.~\ref{def:local-residue}}};
  \node[box, right=0.8cm of loc] (lat) {\rpinv{Differential-\\ operator lattices}{Def.~\ref{def:finite-solution-lattice}}};
  \node[box, right=0.8cm of lat] (hec) {\rpinv{Hecke modification\\ data}{Defs.~\ref{def:jet-datum}, \ref{def:jet-moduli}}};
  \node[box, right=0.8cm of hec] (pc)  {\rpinv{Truncated\\ $\lambda$-connections}{Def.~\ref{def:partial}}};
  \node[box, right=1.05cm of pc]  (cm)  {\rpinv{Calogero--Moser\\ finite operator data}{Def.~\ref{sec6:finite-operator}}};

  \draw[eq] (loc) -- node[num, above=1pt] {\ref{thm:solution-coefficients}}      (lat);
  \draw[eq] (lat) -- node[num, above=1pt] {\ref{thm:solution-coefficients}}      (hec);
  \draw[eq] (hec) -- node[num, above=1pt] {\ref{thm:partial-jet}(i)}  (pc);
  \draw[eq] (pc)  -- node[num, above=1pt] {\S\ref{sec6:forward-construction}--\ref{sec6:inverse}} (cm);

  \node[anchor=south west, inner sep=0pt, font=\rpTitleFont, text=black!75]
    at ($(loc.north west)+(-0.03cm,0.2cm)$) {\textsc{Descriptions of distilled parameters}};

  \node[modbox, below=1.3cm of hec] (Rjet) {\rpmod{\mathrm{DP}_{\mathrm{HM},\mathsf G}^{d}}{Def.~\ref{def:jet-moduli}}};
  \node[modbox, below=1.3cm of pc]  (Rpc)  {\rpmod{\mathrm{DP}_{\mathrm{TC},\mathsf G}^{d}}{Def.~\ref{def:partial}}};
  \node[modbox, below=1.3cm of cm]  (Rcm)  {\rpmod{\mathrm{DP}_{\mathrm{CM},\mathsf G}^{d}}{Def.~\ref{sec6:cm-stability}}};

  \draw[eq] (Rjet) -- node[num, above=1pt, text=black, font=\rpTitleFont] {$\simeq$}
                      node[num, below=1pt] {\ref{thm:partial-jet}(i)} (Rpc);
  \draw[phi] (Rpc) -- node[midway, above=0.5pt, inner sep=0pt, text=rpNavy]
                        {\begin{tabular}{@{}c@{}}{\rpModFont$\Phi_{\mathsf G}$}\\[-4pt]{\rpTitleFont$\simeq$}\end{tabular}}
                      node[midway, below=1pt, text=rpNavy, font=\rpRefFont] {Thm.~\ref{thm:intro-sov}} (Rcm);

  \draw[down] (hec) -- (Rjet);
  \draw[down] (pc)  -- (Rpc);
  \draw[down] (cm)  -- node[num, right=2pt] {\ref{sec6:k-cm}} (Rcm);

  \coordinate (mTL) at ($(Rjet.north west)+(-0.45cm,0.32cm)$);
  \coordinate (mBR) at ($(cm.east |- Rcm.south)+(0.12cm,-0.5cm)$);
  \coordinate (dTL) at ($(loc.north west)+(-0.25cm,0.62cm)$);
  \coordinate (dBR) at ($(cm.south east)+(0.12cm,-0.25cm)$);
  \begin{scope}[on background layer]
    \fill[rpGrayBand, rounded corners=3pt] (dTL) rectangle (dBR);
    \fill[rpBand, rounded corners=3pt] (mTL) rectangle (mBR);
  \end{scope}
  \node[anchor=south west, inner sep=0pt, font=\rpTitleFont, text=rpNavy]
    at ($(mTL |- mBR)+(0.22cm,0.13cm)$) {\textsc{Moduli spaces}};
\end{tikzpicture}%
\egroup
\ifdim\wd0>\linewidth%
  \resizebox{\linewidth}{!}{\box0}%
\else
  \box0%
\fi%
\endgroup
 \caption{The five descriptions of distilled parameters and their associated moduli spaces.}
 \label{fig:rp-descriptions}
\end{figure}
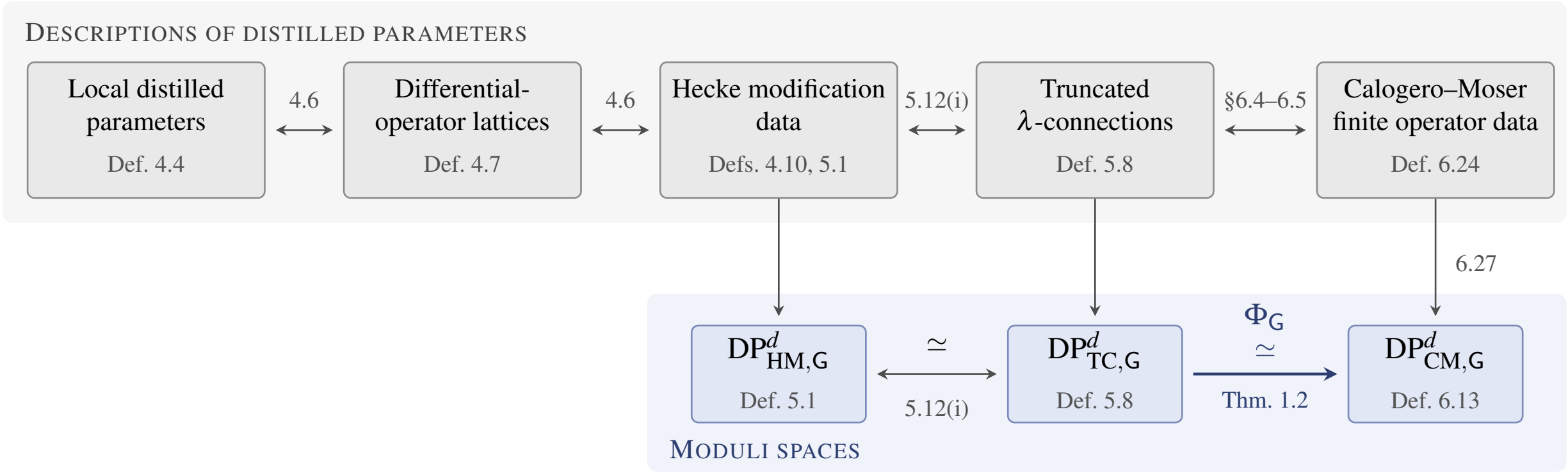

Distilled parameters for flat connections do not admit an equally direct
description, partly because the theory of quantum spectral curves is
more subtle than its classical counterpart. We therefore develop
several descriptions of distilled parameters and establish their
equivalence. Figure~\ref{fig:rp-descriptions} summarizes these
descriptions and their associated moduli spaces.

We begin with the de Rham case $\lambda=1$. Recall that a flat bundle
$(E,\nabla)$ equipped with a generically cyclic line subbundle
$L\hookrightarrow E$ gives rise to an $n$th-order scalar differential
equation with apparent singularities. Although its formal solution
space at an apparent singularity has no canonical basis, it carries a
natural filtration by the order of vanishing. Using this filtration,
and fixing a local coordinate and a frame of the quotient line in
which the scalar equation is written, one can extract certain
coefficients of normalized solutions, which we call distilled parameters
(Definition~\ref{def:local-residue}).
For example, consider a rank-three connection $\nabla=\mathrm d+A\,\mathrm dz$,
where $A$ has the same form as the Higgs matrix~\eqref{eq:intro-rank-three-higgs-matrix}, with $r_1=r_2=1$.
The possible vanishing orders of nonzero formal solutions are $0,2,4$,
and a normalized basis has expansions of the form
\[
 \begin{gathered}
 f_0=1+c_{0,1}z+c_{0,3}z^3+O(z^4),\\
 f_1=z^2+c_{1,3}z^3+O(z^4),\\
 f_2=z^4+O(z^5).
 \end{gathered}
\]
The local distilled parameters in this case are precisely the three
coefficients $c_{0,1},c_{0,3},c_{1,3}$. We refer to
Example~\ref{ex:solution-normalization} for the explicit computation.

It is not immediately clear from this description how distilled parameters
are analogous to BA subschemes. To make this analogy precise, we give
another description of the local distilled parameters in terms of
\emph{lattices of differential operators} (Definition~\ref{def:finite-solution-lattice}).
The equivalence of the two descriptions is implicit in the proof of
Theorem~\ref{thm:solution-coefficients}. Returning to the rank-three
example with arbitrary $r_1,r_2$, consider the $\lambda$-connection
$\nabla_\lambda=\lambda\,\mathrm d+A\,\mathrm dz$ with $\lambda\ne0$
and the same matrix $A$ as in the Higgs example.
Let $D_{\lambda,z}$ denote the local Rees generator, which acts
on functions as $\lambda\partial_z$. The corresponding lattice is
\[
 \Lambda_\lambda=\Bigl\langle
 z^{r_1+r_2},\,
 z^{r_2}(-D_{\lambda,z}-A_{33}),\,
 \Bigl(-D_{\lambda,z}-A_{22}+\lambda\frac{A_{32}'}{A_{32}}\Bigr)
 (-D_{\lambda,z}-A_{33})-A_{32}A_{23}
 \Bigr\rangle_{\OO}.
\]
Here the brackets denote the $\OO$-linear span. Comparing these
generators with those of the BA ideal~\eqref{eq:intro-rank-three-ba-ideal}, we see that the
differential-operator lattice is a noncommutative analogue of the BA
ideal, with $\xi$ replaced by $-D_{\lambda,z}$ and the additional term
$\lambda A_{32}'/A_{32}$ appearing as a quantum correction.
At $\lambda=0$, identifying $D_{0,z}$ with $-\xi$
recovers the three generators of the BA ideal
(Example~\ref{ex:rank-three-operator-deformation}).

\subsection{Moduli of distilled parameters and the separation-of-variables map}\label{subsec:intro-sov-map}

Although the local descriptions of distilled parameters given so far
are explicit, they are not well suited to the construction of moduli
spaces, as they depend heavily on the multiplicities of the defect
divisors, such as $r_1$ and $r_2$ in the rank-three example above.
In Theorem~\ref{thm:solution-coefficients}, we establish an equivalent
description of distilled parameters for $\lambda=1$ in terms of a
locally free subsheaf of maximal rank
\[
 G_Q\hookrightarrow J^{n-1}_1 Q,
\]
where $Q$ is the last graded piece of the saturated cyclic filtration
induced by $L$ and $\nabla$. We call such a subsheaf an
\emph{embedded lattice}. The lattice $G_Q$ is naturally isomorphic to
$E$ as a vector bundle, and the embedding realizes $(E,\nabla)$ as a
\emph{Hecke modification} of the associated meromorphic oper. Thus,
distilled parameters encode the Hecke modification data needed to
recover the original flat bundle from the meromorphic oper.

However, this description is not well suited to families, since the
degree of $Q$ may jump as apparent singularities collide. To overcome
this difficulty, we introduce a line bundle $W$, which we call the
\emph{Wronskian line bundle}, whose construction commutes with arbitrary
base change and which contains $Q$ on each geometric fiber. Replacing $Q$ by $W$, we consider the natural
embeddings over the Hodge line, given on each fiber at $\lambda\in\Aone$ by
\[
 F\hookrightarrow J^{n-2}_\lambda W,\qquad
 G\hookrightarrow J^{n-1}_\lambda W,
\]
where $F\simeq E/L$ and $G\simeq E$ for saturated triples
(Proposition~\ref{prop:cofactor-jets}). These form part of what we
call \emph{saturated Hecke modification data}
(Definition~\ref{def:jet-datum}), which recover the previous
description of distilled parameters for saturated connection triples
at geometric points (Corollary~\ref{cor:quotient-cofactor-jets}).
A key advantage of this formulation is that the Fitting ideals of
the lattice quotients depend only on the Wronskian divisor $D=D_i$,
rather than on the individual coweights at its support. In addition,
the compatibility conditions involving the jet projection and the
Spencer operator~\eqref{eq:jet-compatibility} express necessary
conditions for these lattices to arise from a $\lambda$-connection.
Together, these conditions provide a moduli-theoretic formulation
of distilled parameters for saturated triples that accommodates
collisions of apparent singularities.

The description in terms of Hecke data allows us to
construct moduli spaces of distilled parameters. However, it is less
convenient for studying their geometric properties, particularly their
smoothness and symplectic structure. For this purpose, we return to
the description in terms of truncated $\lambda$-connections introduced
above. In Theorem~\ref{thm:partial-jet}, we establish an equivalence
between generically cyclic truncated connections and Hecke modification
data, which induces an isomorphism of the corresponding moduli spaces.
The advantage is that the moduli of truncated connections can be understood
in terms of a twisted cotangent stack over $Y_{\mathsf G}^{d}$
(Definition~\ref{def:pairs}).
This interpretation provides a natural symplectic structure on the
moduli spaces of distilled parameters and allows us to establish their
smoothness (Theorem~\ref{prop:pc-truncation} and
Proposition~\ref{prop:residue-smoothness}).
Another advantage is that the distilled-parameter map $\rho_{\mathsf G}$
from the moduli stack of triples $\TT_{\mathsf G,d}$ admits a
particularly simple description: it is induced by composing the
$\lambda$-connection with the quotient map $EK\to(E/i(L))K$.
This map takes values in the moduli space $\DP_{\TC,\mathsf G}^{d}$ of
distilled parameters (Section~\ref{subsec:partial-moduli}).
Furthermore, the prolongation construction of
Proposition~\ref{prop:prolongation} allows us to extend the description
in terms of Hecke modification data from line subbundles to arbitrary
generically cyclic line inclusions.

The final ingredient in our description of distilled parameters is the
Calogero--Moser space. As discussed in
Section~\ref{subsec:intro-context}, when the defect divisor is reduced,
the separated variables consist of the positions of the apparent
singularities together with one distilled parameter at each point.
We write $C^{[d]}=\Sym^d C$ for the symmetric power of the curve.
This description leads to twisted cotangent bundles of $C^{[d]}$. Such spaces also suffice for saturated triples whose
apparent singularities have coweights of the form $r_1\omega_1^\vee$.
To accommodate more general coweights, we enlarge this geometric
setting to Calogero--Moser spaces.

Recall the moment-map equation of the ADHM construction
\begin{equation}\label{eq:intro-adhm}
 [X,Y]+\iota j=\lambda\,\mathrm{Id}_{\CC^d},
\end{equation}
where $X,Y\in\operatorname{End}(\CC^d)$, $\iota\in\CC^d$, and
$j\in(\CC^d)^\vee$. At $\lambda=0$, the quotient of the stable locus
by $\GL_d$ gives $\Hilb^d(\mathbb A^2)$, while at $\lambda\ne0$ the
Hamiltonian reduction gives the rational Calogero--Moser space.

Ben-Zvi and Nevins generalized this construction to an arbitrary smooth
curve $C$ by interpreting the corresponding Hamiltonian reductions in
terms of twisted cotangent stacks of the \emph{perverse symmetric power}
$\mathrm{PS}_d(C)$, an Artin stack containing $C^{[d]}$ as an open
substack~\cite[Theorems~1.4 and~5.9]{BN}. In
Section~\ref{sec6:cm-moduli}, we recall this construction and extend it
over the Hodge line with an additional twisting class determined by
our moduli problem. Although the perverse symmetric power has varying
stabilizers, the corresponding Calogero--Moser space on the de Rham
fiber is a smooth algebraic space (Proposition~\ref{sec6:cm-geometry}).

As stated in Theorem~\ref{thm:intro-sov}, we establish a relative
symplectic isomorphism over the Hodge line
\[
 \Phi_{\mathsf G}:\DP_{\TC,\mathsf G}^{d}\xrightarrow{\sim}\DP_{\CM,\mathsf G}^{d},
\]
where the latter is a suitable open subspace of a Calogero--Moser space. The key idea in constructing $\Phi_{\mathsf G}$
is to dualize the cyclic lattice inclusion associated with a truncated
connection and equip the resulting finite quotient with the
first-order operator induced by the truncated connection. The polar and
regular parts of this operator give the Calogero--Moser data
(Section~\ref{sec6:forward-construction}). At $\lambda=0$, the
resulting spectral action on the normalized finite quotient is simply
multiplication by $\xi$, recovering the Baker--Akhiezer subscheme
(Theorem~\ref{sec6:higgs-specialization}).
The forward construction in Section~\ref{sec6:forward-construction}
and the symplectic comparison in
Section~\ref{subsec:relative-symplectic} constitute the technical
heart of the proof of Theorem~\ref{sec6:main-equivalence}.
Composing the \emph{separation-of-variables map} $\Phi_{\mathsf G}$
with the distilled-parameter map $\rho_{\mathsf G}$ gives separation
of variables for Higgs bundles and $\lambda$-connections equipped
with a generically cyclic line inclusion. This completes the comparison
of the five descriptions of distilled parameters developed in this paper.

Calogero--Moser spaces are closely related to integrable hierarchies,
particularly the Calogero--Moser and Kadomtsev--Petviashvili
hierarchies~\cite{BN11}, as well as to supersymmetric gauge theory
and the geometry of $D$-branes~\cite{DHP99,GNR01}. Their rational
counterparts also appear as moduli spaces of noncommutative
instantons~\cite[Sections~1--2]{BradenNekrasov2001}. Our identification
of the moduli spaces of distilled parameters with open subspaces of
Calogero--Moser spaces opens up several directions for further
research, some of which we discuss in Section~\ref{subsec:intro-applications}.

\subsection{The relative Lagrangian correspondence}\label{subsec:intro-lagrangian}

The truncated connection description of distilled parameters allows us
to construct a Lagrangian correspondence using the general theory of
twisted cotangent stacks. Recall that a morphism of derived Artin
stacks $f:Y\to X$ and a closed one-form $\alpha$ of degree one on $X$
give rise to a $0$-shifted Lagrangian correspondence
\[
 T^\ast_\alpha X
 \longleftarrow Y\times_X^{\mathbf R}T^\ast_\alpha X
 \longrightarrow T^\ast_{f^\ast\alpha}Y
\]
under the hypotheses of the twisted cotangent construction recalled in
Section~\ref{sec:correspondence}.

We apply this construction to the forgetful morphism
$f_{\mathsf G}:Y_{\mathsf G}^{d}\to\Bun_{\mathsf G}(C)$, where
$Y_{\mathsf G}^{d}$ is the moduli stack of bundles equipped with line
inclusions (Definition~\ref{def:pairs}). Let $\alpha_{\mathsf G}$ be the
twisting class on $\Bun_{\mathsf G}(C)$ for which the twisted cotangent
stack is the derived de Rham moduli stack. Applying the above
construction relatively over the Hodge line with twisting class
$\lambda\alpha_{\mathsf G}$ and restricting to the generically cyclic
locus, we obtain a relative $0$-shifted Lagrangian correspondence
\[
 \MM_{\Hod,\mathsf G}^{\mathrm{der}}
 \xleftarrow{\ p_{\mathsf G}\ }\TT_{\mathsf G,d}^{\mathrm{der}}
 \xrightarrow{\ \rho_{\mathsf G}^{\mathrm{triv}}\ }
 \mathrm{TC}_{\mathsf G,d}^{\mathrm{triv}},
\]
where $\MM_{\Hod,\mathsf G}^{\mathrm{der}}$ is the derived Hodge moduli stack,
$\TT_{\mathsf G,d}^{\mathrm{der}}$ is the derived stack of generically cyclic triples,
and $\mathrm{TC}_{\mathsf G,d}^{\mathrm{triv}}$ is the stack of
generically cyclic truncated connections with the prescribed source-line
or determinant data (Theorem~\ref{cor:partial-lagrangian}).
Combining this correspondence with the morphism
$\mathrm{TC}_{\mathsf G,d}^{\mathrm{triv}}\to\DP_{\TC,\mathsf G}^{d}$ and
the symplectic isomorphism between the truncated connection and
Calogero--Moser descriptions of distilled parameters, we obtain the
relative $0$-shifted Lagrangian correspondence
\[
 \MM_{\Hod,\mathsf G}^{\mathrm{der}}
 \xleftarrow{\ p_{\mathsf G}\ }\TT_{\mathsf G,d}^{\mathrm{der}}
 \xrightarrow{\ q_{\mathsf G}\ }\DP_{\CM,\mathsf G}^{d},
\]
as established in Corollary~\ref{thm:relative-cm-lagrangian}.

To obtain Theorem~\ref{thm:intro-main}, we further establish the
classicality of the derived Hodge stack and the derived stack of
generically cyclic triples in degree zero, after $\Gm$-rigidification
of the Hodge stack for $\GL_n$. The proof combines dimension
calculations on the Higgs fiber, using in particular the relative
Hilbert-scheme description of Higgs triples in
Theorem~\ref{thm:higgs-reconstruction}, with a Rees degeneration
preserving generic cyclicity (Lemma~\ref{lem:cyclic-rees}).
This gives a Lagrangian correspondence of classical Artin stacks
without imposing any stability or simplicity conditions
(Theorem~\ref{thm:full-classical-correspondence}).

The specializations of our relative correspondence recover the
geometric constructions of SoV discussed in
Section~\ref{subsec:intro-context}. At $\lambda=0$, the space
$\DP_{\CM,\mathsf G}^{d}$ is identified with an open subscheme of
$\Hilb^d(T^\ast C)$, and $q_{\mathsf G}$ coincides with the
Baker--Akhiezer map (Theorems~\ref{sec6:zero-fiber}
and~\ref{sec6:higgs-specialization}). At $\lambda=1$, its
reduced-defect locus is identified with a twisted cotangent bundle
over the reduced-divisor locus of $C^{[d]}$, and the map
$q_{\mathsf G}$ recovers the distilled-parameter map of Dimakis, Dinh,
and Xu~\cite[Definition~4.15, Proposition~4.16, and Definition~4.22]{DDX},
as explained in Theorem~\ref{sec6:common-open-first-jets} and
Remark~\ref{sec6:surjective-framing-chart}.

On the simple locus, we obtain Lagrangian correspondences between
smooth symplectic moduli spaces. The following theorem summarizes
some of the stronger geometric properties established in
Section~\ref{subsec:classical-hodge}.

\begin{theorem}\label{thm:intro-classical-properties}
Let $\mathsf G=\GL_n$ or $\SL_n$.
\begin{enumerate}
\item In degree zero, the moduli spaces of simple $\lambda$-connections
and their generically cyclic triples, with the appropriate rigidifications by the center of $\mathsf G$, are smooth over the Hodge line, and the joint morphism
\[
 (p_{\mathsf G},q_{\mathsf G}):
 \TT_{\mathsf G,d}^{\mathrm{sim}}
 \longrightarrow
 M_{\Hod}(\mathsf G)^{\mathrm{sim}}
 \times_{\Aone_\lambda}\DP_{\CM,\mathsf G}^{d}
\]
is unramified with Lagrangian tangent image.

\item On the Higgs side, for $\GL_n$ in arbitrary degree, the joint
morphism from the moduli space of triples with stable underlying Higgs
bundles is a locally closed Lagrangian embedding. It is a closed
embedding over the locus of integral spectral curves.

\item On the de Rham side, the joint morphism restricted to irreducible
flat connections is finite and unramified with closed Lagrangian image.
For $\GL_n$, it is a closed Lagrangian embedding.
\end{enumerate}
\end{theorem}

These statements are proved in
Theorem~\ref{thm:classical-hodge-correspondence},
Proposition~\ref{prop:degreewise-higgs-correspondence}, and
Corollaries~\ref{thm:stable-higgs} and~\ref{cor:classical-derham-correspondence}.
Besides removing the restrictions on spectral curves and defect
divisors in the work of Dimakis, Dinh, and Xu~\cite{DDX}, our results
strengthen their description of the Lagrangian correspondence on the
common reduced-support de Rham locus. In particular, for $\GL_n$, the
closed embedding on this locus identifies the moduli space of
generically cyclic triples scheme-theoretically with its Lagrangian
image, rather than merely realizing the correspondence as a Lagrangian
subvariety of the product of the two moduli spaces.

\subsection{Applications and further directions}\label{subsec:intro-applications}

\setcounter{secnumdepth}{3}
\setcounter{tocdepth}{3}
\subsubsection{Quantum separation of variables}
\label{subsubsec:two-parameter-sov}
\setcounter{tocdepth}{2}
\setcounter{secnumdepth}{2}

While classical separation of variables seeks canonical coordinates in
which the equations defining the common level sets of the Hamiltonians
separate, quantum separation of variables seeks a transformation under
which the joint eigenvalue equations for the quantum Hamiltonians reduce
to differential equations in individual separated variables. Solutions
of these separated equations can then be used to construct joint
eigenfunctions of the original quantum integrable system via an integral
transform. For instance, in the rank-two Gaudin model, the separated
equations are copies of a single second-order scalar differential
equation on the curve~\cite[Section~6]{Frenkel95},
\cite[Section~8]{GNR01}, \cite{Teschner2018}.

From a geometric perspective, quantum separation of variables suggests
seeking a quantization of the integral transform associated with a
classical Lagrangian correspondence. In \cite[Section~1.4.3]{DDX}, the
authors proposed a two-parameter picture of separation of variables,
which we refine in Figure~\ref{fig:discussion-quantization}.

\providecommand{\QCoh}{\operatorname{QCoh}}
\providecommand{\Dmod}{\mathcal{D}\text{-}\mathrm{mod}}
\providecommand{\Dlhmod}[1]{\mathcal{D}^{#1}_{\lambda,\hbar}\text{-}\mathrm{mod}}
\providecommand{\Bun}{\mathrm{Bun}}
\providecommand{\PS}{\mathrm{PS}}
\providecommand{\DP}{\mathrm{DP}}
\providecommand{\Hod}{\mathrm{Hod}}
\providecommand{\GG}{\mathsf{G}}
\definecolor{figHiggs}{RGB}{44,62,112}
\definecolor{figDR}{RGB}{158,74,42}
\definecolor{figShade}{RGB}{240,241,245}
\definecolor{figGray}{RGB}{135,135,135}
\definecolor{figInk}{RGB}{60,60,60}

\pgfdeclarelayer{background}
\pgfsetlayers{background,main}

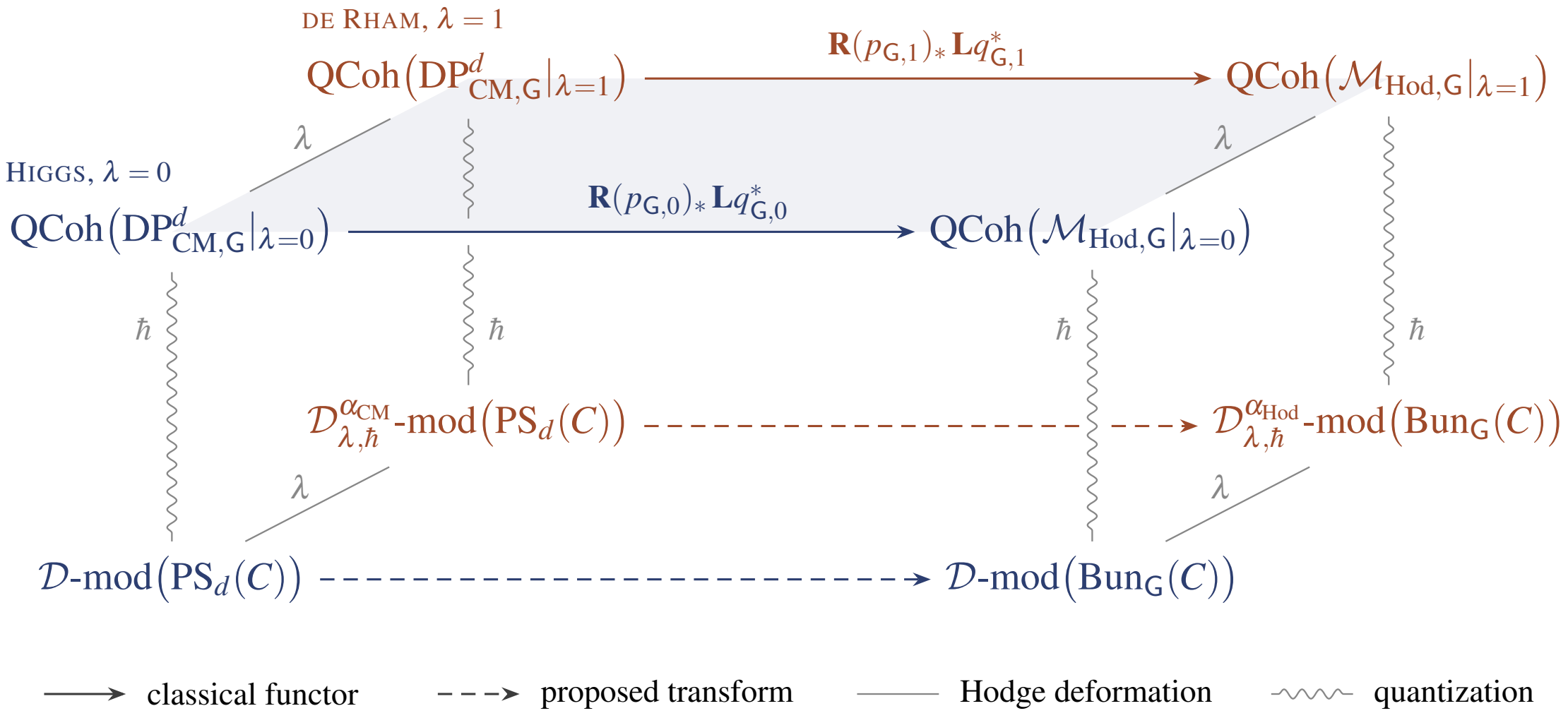
\begin{figure}[H]
\centering
\resizebox{0.9\linewidth}{!}{% 
\begin{tikzpicture}[
    x=1cm, y=1cm,
    obj/.style    = {inner sep=3pt, outer sep=1pt},
    tag/.style    = {font=\scriptsize\scshape, inner sep=1pt},
    lab/.style    = {font=\footnotesize, inner sep=2pt},
    fun/.style    = {-{Stealth[length=5pt]}, line width=0.6pt},
    prop/.style   = {-{Stealth[length=5pt]}, line width=0.6pt,
                     dash pattern=on 4pt off 2.5pt},
    hodge/.style  = {line width=0.45pt, figGray},
    quant/.style  = {line width=0.45pt, figGray,
                     decorate, decoration={snake, amplitude=1.3pt,
                     segment length=5pt, pre length=2pt, post length=2pt}},
    over/.style   = {preaction={draw=white, line width=5pt,
                     decorate=false}},
  ]
  \def\W{9.0}   % length of the transform arrows
  \def\H{3.4}   % length of the hbar edges
  \def\dx{2.9}  % depth (lambda) offset, x
  \def\dy{1.5}  % depth (lambda) offset, y

  \begin{scope}[every node/.append style={text=figHiggs}]
    \node[obj] (C0) at (0,0)
      {$\QCoh\bigl(\DP_{\mathrm{CM},\GG}^{d}|_{\lambda=0}\bigr)$};
    \node[obj] (M0) at (\W,0)
      {$\QCoh\bigl(\MM_{\Hod,\GG}|_{\lambda=0}\bigr)$};
    \node[obj] (P0) at (0,-\H)
      {$\Dmod\bigl(\PS_d(C)\bigr)$};
    \node[obj] (B0) at (\W,-\H)
      {$\Dmod\bigl(\Bun_{\GG}(C)\bigr)$};
    \node[tag, anchor=south west] at ($(C0.north west)+(0.05,0.02)$)
      {Higgs, $\lambda = 0$};
  \end{scope}
  \begin{scope}[every node/.append style={text=figDR}]
    \node[obj] (C1) at (\dx,\dy)
      {$\QCoh\bigl(\DP_{\mathrm{CM},\GG}^{d}|_{\lambda=1}\bigr)$};
    \node[obj] (M1) at (\W+\dx,\dy)
      {$\QCoh\bigl(\MM_{\Hod,\GG}|_{\lambda=1}\bigr)$};
    \node[obj] (P1) at (\dx,\dy-\H)
      {$\Dlhmod{\alpha_{\mathrm{CM}}}\bigl(\PS_d(C)\bigr)$};
    \node[obj] (B1) at (\W+\dx,\dy-\H)
      {$\Dlhmod{\alpha_{\Hod}}\bigl(\Bun_{\GG}(C)\bigr)$};
    \node[tag, anchor=south west] at ($(C1.north west)+(0.05,0.02)$)
      {de Rham, $\lambda = 1$};
  \end{scope}

  \begin{pgfonlayer}{background}
    \fill[figShade] (C0.center) -- (M0.center) -- (M1.center)
                    -- (C1.center) -- cycle;
  \end{pgfonlayer}

  \draw[fun, figDR] (C1) -- node[lab, above]
    {$\mathbf{R}(p_{\GG,1})_*\,\mathbf{L}q_{\GG,1}^*$} (M1);
  \draw[prop, figDR] (P1) -- (B1);
  \draw[quant] (C1) -- (\dx,0.13);
  \draw[quant] (\dx,-0.13) -- (P1);
  \draw[quant] (M1) -- (B1);

  \draw[hodge] (C0) -- node[lab, above left=-1pt, figGray] {$\lambda$} (C1);
  \draw[hodge] (M0) -- node[lab, above left=-1pt, figGray] {$\lambda$} (M1);
  \draw[hodge] (P0) -- node[lab, above left=-1pt, figGray] {$\lambda$} (P1);
  \draw[hodge] (B0) -- node[lab, above left=-1pt, figGray] {$\lambda$} (B1);

  \draw[fun, figHiggs] (C0) -- node[lab, above, pos=0.6]
    {$\mathbf{R}(p_{\GG,0})_*\,\mathbf{L}q_{\GG,0}^*$} (M0);
  \draw[prop, figHiggs] (P0) -- (B0);
  \draw[quant] (C0) -- (P0);
  \draw[quant, over] (M0) -- (B0);

  \def\hy{-0.95}
  \node[lab, figGray, anchor=east] at (-0.12,\hy)        {$\hbar$};
  \node[lab, figGray, anchor=east] at (\W-0.12,\hy)      {$\hbar$};
  \node[lab, figGray, anchor=west] at (\dx+0.12,\hy)     {$\hbar$};
  \node[lab, figGray, anchor=west] at (\W+\dx+0.12,\hy)  {$\hbar$};

  \begin{scope}[shift={($(P0.south west)+(0.2,-0.75)$)},
                every node/.style={font=\footnotesize, anchor=west, text=black}]
    \draw[fun, figInk]   (0,0)    -- ++(0.8,0) node[right=2pt] {classical functor};
    \draw[prop, figInk]  (3.85,0) -- ++(0.8,0) node[right=2pt] {proposed transform};
    \draw[hodge] (7.95,0)  -- ++(0.8,0) node[right=2pt] {Hodge deformation};
    \draw[quant] (12.0,0)  -- ++(0.8,0) node[right=2pt] {quantization};
  \end{scope}
\end{tikzpicture}
}

\caption{A two-parameter picture of separation of variables
(cf.~\cite[Section~1.4.3]{DDX}).}
\label{fig:two-parameter}
\label{fig:discussion-quantization}
\end{figure}

The
parameter $\lambda$ deforms the classical geometry from Higgs bundles
to connections, while $\hbar$ controls its quantization at each fixed
$\lambda$. On the classical side, our correspondence induces the
integral transform
\[
 \mathbf R(p_{\mathsf G,\lambda})_*\mathbf Lq_{\mathsf G,\lambda}^*
\]
from the derived category of quasi-coherent sheaves on the
distilled-parameter space to that on the moduli stack of
$\lambda$-connections. Its proposed quantization should give a functor
from suitably twisted $\mathcal D$-modules on $\mathrm{PS}_d(C)$ to
twisted $\mathcal D$-modules on $\operatorname{Bun}_{\mathsf G}(C)$,
with the twists varying along the Hodge line.

Calogero--Moser spaces associated with smooth algebraic curves admit
quantizations in terms of spherical Cherednik algebras~\cite{EG02},
\cite[Theorem~3.3.3]{FG}. Our identification thus suggests studying
quantum separation of variables and its relation to geometric Langlands
through the representation theory of these algebras.

\setcounter{secnumdepth}{3}
\setcounter{tocdepth}{3}
\subsubsection{Relation to the Langlands program}
\label{subsubsec:sov-langlands}
\setcounter{tocdepth}{2}
\setcounter{secnumdepth}{2}

\paragraph{The Drinfeld--Laumon diagram.}
Drinfeld's first construction of Hecke eigensheaves in rank two relates
symmetric powers of the curve to the moduli stack of rank-two bundles
equipped with a line inclusion~\cite{Drinfeld83}. Laumon generalized
this construction to arbitrary rank~\cite{Laumon87,Laumon95}. In the
formulation of Frenkel, Gaitsgory, and
Vilonen~\cite[Sections~4.1--4.5]{FGV01}, the relevant diagram is
\[
 \operatorname{Bun}_n
 \longleftarrow \operatorname{Bun}'_n
 \xleftarrow{\ \nu\ } \overline{\mathcal Q}^{\,d}
 \xrightarrow{\ \tau\ } C^{[d]},
\]
where $\operatorname{Bun}'_n$ parametrizes rank-$n$ bundles with an
inclusion $K^{n-1}\hookrightarrow E$, $\overline{\mathcal Q}^{\,d}$ is
Drinfeld's compactification parametrizing generalized flags, and
$\tau$ records the zero divisor of the last Pl\"ucker map.

Dinh and Teschner~\cite[Section~1.4]{DT} observed that separation of
variables for rank-two Higgs bundles can be viewed as a classical
counterpart of the Radon transform in Drinfeld's construction. Dimakis,
Dinh, and Xu~\cite[Section~1.4.2]{DDX} proposed extending this
relationship to higher rank and raised the question of how their
Lagrangian correspondences fit into Laumon's construction.

Our construction provides a geometric framework for investigating this
relationship in arbitrary rank and over the Hodge line. After tensoring
by a suitable line bundle, a generically cyclic Higgs triple determines
a point of Drinfeld's compactification, and the map $\tau$ records the
effective divisor associated with the Baker--Akhiezer subscheme,
including multiplicities (Proposition~\ref{thm:ba}). We conjecture that
our Higgs correspondence is the semiclassical canonical relation of
the Drinfeld--Laumon transform. More generally, we expect a
$\lambda$-dependent deformation of the Drinfeld--Laumon transform in
the context of quantum geometric Langlands, whose semiclassical limit
at each fixed $\lambda$ recovers our Lagrangian correspondence for
$\lambda$-connections.

\paragraph{Defect divisors and Whittaker coefficients.}
Whittaker functions play a central role in the arithmetic Langlands
program. Given an automorphic form $f$ over a global field $F$, its
Whittaker function is defined by
\[
 W_f(g)=\int_{N(F)\backslash N(\mathbb A_F)}
 f(ng)\psi(n)^{-1}\,\mathrm dn,
\]
where $\mathbb A_F$ is the ring of adeles, $N$ is a maximal unipotent
subgroup, and $\psi$ is a nondegenerate character. For $\GL_n$,
cuspidal automorphic forms can be reconstructed from their Whittaker
functions, and this reconstruction underlies the Drinfeld--Laumon
construction in geometric Langlands.

Over a function field, the Whittaker integral admits a geometric
interpretation in terms of the stack $\operatorname{Bun}_N^K$ of
$B$-bundles with prescribed underlying $T$-bundle $\rho^\vee(K)$,
where $B=TN$ is a Borel subgroup and $\rho^\vee$ is the half-sum of
positive coroots. The notation $\rho^\vee(K)$ uses a chosen square
root of $K$ when needed. The Whittaker character is geometrized by an
evaluation morphism $\chi:\operatorname{Bun}_N^K\to\mathbb A^1$.
In the construction for $\GL_n$, Frenkel, Gaitsgory, and Vilonen
realized Whittaker functions as trace functions of sheaves on
Drinfeld's compactification and constructed automorphic complexes by
pushing these sheaves forward along the Drinfeld--Laumon
diagram~\cite[Section~4.3 and Proposition~4.14]{FGV01}.

In categorical geometric Langlands, with the usual half-canonical
normalization for $\mathcal D$-modules, the analogue of the first
Fourier coefficient of a modular form is the first Whittaker
coefficient functor on the category of $\mathcal D$-modules on
$\operatorname{Bun}_G$. This functor is corepresented by the vacuum
Poincar\'e sheaf, which corresponds under geometric Langlands to the
structure sheaf of the stack of flat $\check G$-bundles~\cite[Sections~1.3--1.4]{GLCI}. On the classical side, the
shifted conormal associated with the Whittaker character gives the
Hitchin section, providing a microlocal interpretation of the first
Whittaker coefficient on sheaves with nilpotent singular
support~\cite[Proposition~3.3.1 and Theorem~3.3.4]{NadlerTaylor25}.
More generally, higher Whittaker coefficients are indexed by effective
divisors with values in dominant coweights and are corepresented by
Hecke translates of the vacuum Poincar\'e
sheaf~\cite[Sections~5.1--5.4]{FaergemanRaskin25}. This raises the
question of finding analogous Lagrangians for higher Whittaker
coefficients.

For groups of adjoint type, Bogdanova introduced the $\mathbf D$-Kostant slice
$\mathrm{Kos}_{\mathbf D}$, a Lagrangian in the Higgs moduli stack associated with
a dominant coweight-valued divisor $\mathbf D$, and established its microlocal
relation to the corresponding Whittaker coefficient~\cite[Theorem~1.3.3 and
Remark~4.1.4]{Bogdanova25}. For a colored divisor $\mathbf D$, let
$\Lambda_{\mathbf D}\subset\Hilb^d(T^*C)$ be the locus of subschemes $Z$ whose
pushforwards $\pi_*\OO_Z$ to $C$ have the support and local Jordan types
prescribed by $\mathbf D$. The transform of $\Lambda_{\mathbf D}$ under the Higgs fiber of our
Lagrangian correspondence recovers the $\mathbf D$-Kostant slice
$\mathrm{Kos}_{\mathbf D}$ on the adjoint Higgs moduli stack.

This relationship suggests a construction of higher Whittaker
coefficients via quantum separation of variables. We conjecture that
the quantization of $\Lambda_{\mathbf D}$ is sent by the quantum separation of
variables functor proposed in Section~\ref{subsubsec:two-parameter-sov}
to the twisted Poincar\'e sheaf corepresenting the corresponding twisted
Whittaker coefficient. The semiclassical limit should recover
$\mathrm{Kos}_{\mathbf D}$ under our Higgs correspondence.

\setcounter{secnumdepth}{3}
\setcounter{tocdepth}{3}
\subsubsection{A conformal field theory perspective}
\label{subsubsec:cft-perspective}
\setcounter{tocdepth}{2}
\setcounter{secnumdepth}{2}

A further motivation for distilled parameters comes from the relation
between degenerate fields in conformal field theory and apparent
singularities. This relation suggests that our moduli spaces may also
provide a geometric setting for studying fusion and $W$-algebra
representations.

\paragraph{Toda conformal blocks and quantum separation of variables.}
The $\mathfrak{sl}_n$-Toda conformal field theory has the principal
$W$-algebra $\mathcal W(\mathfrak{sl}_n)$ as its chiral symmetry,
recovering Liouville theory for $n=2$. Its primary fields $V_\alpha$
are parametrized by momenta $\alpha\in\mathfrak h^*$. Of particular
interest to us are degenerate fields, whose associated highest-weight
representations satisfy null-vector relations. Completely degenerate
fields have momenta of the form $\alpha=-b\Omega_1-b^{-1}\Omega_2$,
where $b$ is the Toda coupling constant and $\Omega_1,\Omega_2$ are
dominant integral weights. The null-vector relations give rise to
differential equations for conformal blocks with degenerate insertions,
known as the BPZ equations in rank two.

Teschner described two-parameter deformations of the Hitchin system
leading to Liouville and WZW theories in the diamond
diagrams~\cite[Diagrams~(1.1) and~(1.3)]{Teschner2011}, and explained
their relation through separation of
variables~\cite[Section~1.3]{Teschner2011}. This picture provides a
conformal field theoretic counterpart to the two deformation directions
discussed in Section~\ref{subsubsec:two-parameter-sov}. The
WZW--Liouville correspondence relates correlation functions of the two
theories through additional degenerate
insertions~\cite{RibaultTeschner2005,HikidaSchomerus2007,GuillarmouKupiainenRhodes2025}.
At the level of conformal blocks, this relation admits an interpretation
as quantum separation of variables, with the positions of the
degenerate insertions serving as separated
variables~\cite[Section~4.7 and Appendix~E]{FrenkelGukovTeschner2016}.
Gaiotto and Teschner proposed a higher-rank analogue relating WZW and
Toda theories~\cite[Section~10.1]{GaiottoTeschner2025}.

The relation between conformal blocks and the symplectic geometry
of SoV is particularly explicit in rank two, where classical conformal
blocks have been related to the separated variables of isomonodromic
systems~\cite[Section~5.7]{Teschner2011},
\cite[Sections~3--4]{LLNZ14}, \cite[Section~3.6]{Teschner2017}.
In particular, the accessory parameters at apparent singularities arise
as derivatives of classical conformal blocks with respect to the
positions of degenerate insertions. The classical conformal blocks thus
serve as generating functions for local Lagrangians in the
separated-variable phase space.

Motivated by these results, we conjecture that Toda conformal blocks
with degenerate insertions give rise to suitably twisted
$\mathcal D$-modules on the symmetric power $C^{[d]}$, and more
generally on the perverse symmetric power $\mathrm{PS}_d(C)$. Their
semiclassical supports should be locally described by the Lagrangians
in our Calogero--Moser spaces generated by the corresponding
classical conformal blocks. We further expect that the quantum
separation of variables functor proposed in
Section~\ref{subsubsec:two-parameter-sov} sends these $\mathcal D$-modules
to the twisted $\mathcal D$-modules on
$\operatorname{Bun}_{\mathsf G}(C)$ associated with WZW conformal
blocks at the corresponding level, compatibly with our relative
Lagrangian correspondence in the semiclassical limit.

\paragraph{Degenerate fields, apparent singularities, and fusion.}
The relation between degenerate fields and apparent singularities can
be understood through the semiclassical limit of Toda conformal
blocks. Consider a conformal block with insertions
\[
 \left\langle
 V_{-\Omega/b}(z)\,
 V_{-b\omega_1}(w)\,
 \prod_{i=1}^{N}V_{\eta_i/b}(z_i)
 \right\rangle_C,
\]
where $\Omega$ is a dominant integral weight, $\omega_1$ is the first
fundamental weight, and the $\eta_i$ are generic fixed momenta. As
$b\to0$, the insertion at $z$ is heavy, while that at $w$ serves as
a light probe. After normalization by the conformal block without the
light insertion, the null-vector relations for the probe formally
yield an oper equation in $w$~\cite{FateevLitvinov2005,CPT20}. In
Liouville theory, the monodromy of the probe around the heavy
degenerate insertion is projectively trivial, giving rise to an
apparent singularity~\cite[Sections~5.6--5.7]{Teschner2011}. In higher
rank, we expect the insertion of $V_{-\Omega/b}(z)$ to produce an
apparent singularity of type $\Omega^\vee$ on the associated
$\mathrm{PGL}_n$-oper. Our colored defect divisors may thus be viewed
as geometric counterparts of the positions and weights of degenerate
insertions.

The fusion of degenerate fields then suggests studying the geometry
of collisions of apparent singularities. The fusion rules for
completely degenerate fields are governed by representation-theoretic
data~\cite[Equations~(1.43)--(1.45)]{FateevLitvinov2007}. We expect the
moduli spaces of distilled parameters to admit a factorization structure
through which different fusion channels can be understood in terms of
the defect types arising under collision. Such a structure would
provide a geometric approach to the fusion rules of degenerate
representations of principal $W$-algebras.

\paragraph{The origin of distilled parameters.}
Our definition of distilled parameters is motivated in part by classical
Liouville and Toda conformal field theory. In rank two, consider a
$\mathrm{PGL}_2$-oper with simple apparent singularities, as in
Section~\ref{subsec:intro-context}. The accessory parameters $p_j$,
together with the apparent positions $x_j$, serve as separated variables.
The relation between accessory parameters and variations of the
classical Liouville action was established by Zograf and Takhtajan
\cite{ZografTakhtajan1988,TakhtajanZograf2003}.
In the Garnier setting \cite[Section~2]{Teschner2017}, the parameters
$p_j$ arise by differentiating the classical Liouville
action with respect to the apparent positions $x_j$
\cite[Section~3.3]{Teschner2017}.

For opers with higher apparent singularities, the corresponding
accessory parameters include further coefficients of the local equation.
These coefficients can be described by jets of normalized solutions;
related descriptions for rank-two equations with apparent singularities of arbitrary
multiplicity appear in \cite{Szabo2013}.
Indeed, in the collision description, these parameters can be recovered from
variations of the regularized classical Liouville action
in coordinates describing the collision of apparent points.

This picture motivates seeking analogous parameters for opers of arbitrary
rank with higher apparent singularities. Our local distilled parameters
(Definition~\ref{def:local-residue}) provide a natural generalization
of these rank-two accessory parameters: they record finitely many coefficients
of normalized local solutions and determine the associated Hecke
modification (Theorem~\ref{thm:solution-coefficients}).
We expect an analogous variational description in terms of the
classical Toda action, with variations taken both in
the positions of degenerate insertions and in the infinitesimal
coordinates describing their collisions. Our Calogero--Moser description
of the moduli spaces of distilled parameters provides a geometric setting
for investigating this relationship.

Accessory parameters also play an important role in describing monodromy
data. Although the local projective monodromy around an apparent
singularity is trivial, the apparent positions and their accessory
parameters together provide local coordinates on the character variety
in the Garnier setting. Teschner showed that classical Liouville
conformal blocks serve as generating functions for the canonical
transformation between these coordinates and complex Fenchel--Nielsen
coordinates \cite[Sections~2.1 and~3.5--3.6]{Teschner2017}.
It would be interesting to investigate an analogous description of
monodromy data in terms of our distilled parameters and
classical Toda conformal blocks.

\setcounter{secnumdepth}{3}
\setcounter{tocdepth}{3}
\subsubsection{A gauge-theoretic perspective}
\label{subsubsec:sov-gauge}
\setcounter{tocdepth}{2}
\setcounter{secnumdepth}{2}

The extended Bogomolny equations arise from a dimensional reduction of the
Kapustin--Witten equations on $\mathbb R\times C\times\mathbb R_{+,y}$
\cite[Sections~1--2]{HeMazzeo2020II}. Of particular interest is the Nahm
pole boundary condition at $y=0$, which prescribes a first-order pole whose
leading coefficients are determined by a principal $\mathfrak{sl}_2$-embedding
\cite[Definition~3.3]{HeMazzeo2020II}. He and Mazzeo established a
correspondence between solutions satisfying this boundary condition,
together with suitable asymptotic conditions at infinity, and Higgs bundles
in the Hitchin section \cite[Theorem~1.1(i)]{HeMazzeo2020II}.
Geometrically, the parallel sections with the fastest decay as $y\to0$
determine a distinguished holomorphic line subbundle $L\subset E$, which
is everywhere cyclic with respect to the Higgs field by virtue of the
principal $\mathfrak{sl}_2$-structure \cite[Section~4.1]{HeMazzeo2020II}.

The Nahm pole boundary condition can be generalized to accommodate boundary
't~Hooft operators by imposing additional singularities, known as knot
singularities. These allow the cyclicity condition to fail at prescribed
points of $C$, with local defect types indexed by dominant coweights
\cite[Sections~3.3 and~4.2]{HeMazzeo2020II}. Model knot solutions were
constructed by Witten in rank two~\cite[Section~3.6]{Witten2012} and by
Mikhaylov in higher rank~\cite[Section~3]{Mikhaylov2012}. He and Mazzeo
established a Kobayashi--Hitchin correspondence between solutions of the
extended Bogomolny equations with knot singularities and stable
$\SL_n$-Higgs bundles equipped with generically cyclic line subbundles
\cite[Theorem~1.1(ii)--(iii) and Section~4.2]{HeMazzeo2020II}. The twisted
extended Bogomolny equations replace the underlying Higgs bundle data with
holomorphic connection data for nonzero twisting parameters. In this
setting, He and Mazzeo established a correspondence between tilted Nahm
pole solutions without knot singularities and opers
\cite[Theorem~1.1]{HeMazzeo2022}, while Dimakis constructed model knot
solutions in rank two~\cite[Theorem~1.1]{Dimakis2022}.

Dimakis further showed that in rank two the moduli spaces of solutions
with fixed boundary defects are diffeomorphic to certain holomorphic
Lagrangian submanifolds of the Higgs moduli space
\cite[Theorem~1.1 and Section~5.2]{Dimakis2024}. He proposed extending
this theory to higher rank, allowing the defect divisors to vary, and
considering the twisted Bogomolny equations \cite[Section~6]{Dimakis2024}.
An underlying motivation comes from the gauge-theoretic approach to knot
invariants of Gaiotto and Witten, based on counting solutions to the
four-dimensional Kapustin--Witten equations
\cite[Section~1]{GaiottoWitten2012}. In the dimensionally reduced picture,
the boundary defect divisor represents a transverse slice of the knot
\cite[Section~1]{Dimakis2024}. As the slicing parameter varies, the points
of the divisor may move and collide, naturally motivating the study of
\textit{nonreduced} defect divisors. The construction of Dimakis, Dinh,
and the second author addresses these questions at the algebraic level
on the locus of reduced defect divisors
\cite[Section~1.4.1 and Theorems~3.17 and~4.23]{DDX}. Our construction
extends this algebraic moduli theory to nonreduced defect divisors in
arbitrary rank, treating families of generically cyclic triples uniformly
over the Hodge line
(Theorems~\ref{thm:intro-main} and~\ref{thm:intro-sov}).

In particular, the Lagrangians associated with dominant coweight-valued
divisors discussed in Section~\ref{subsubsec:sov-langlands} admit a
gauge-theoretic interpretation. Given such a divisor
$D=\sum_{p\in C}\mu_p p$, consider the Nahm pole boundary
condition with a knot singularity of type $\mu_p$ at each $(p,0)$ in
$C\times\mathbb R_{+,y}$. The corresponding Lagrangian on the
Calogero--Moser side is $\Lambda_D$ from
Section~\ref{subsubsec:sov-langlands}. Its transform under the Higgs
fiber of our Lagrangian correspondence is the $D$-Kostant
slice $\mathrm{Kos}_D$. By the
Kobayashi--Hitchin correspondence of He and
Mazzeo~\cite[Theorem~1.1(ii)]{HeMazzeo2020II}, the corresponding stable Higgs
triples with saturated line inclusions parametrize solutions to the extended
Bogomolny equations satisfying the prescribed singular boundary condition and
suitable asymptotic conditions at infinity. Our construction thus extends the
Lagrangian description of Dimakis~\cite[Theorem~1.1]{Dimakis2024} to arbitrary
rank at the level of Lagrangian correspondences. Although model knot solutions for
the twisted equations are available in rank two
\cite[Theorem~1.1]{Dimakis2022}, the analogous Kobayashi--Hitchin
correspondence in the presence of knot singularities remains to be
established \cite[Section~6]{Dimakis2024}. Subject to this analytic correspondence, our construction provides a unified
algebraic framework for studying moduli spaces of solutions to both the
extended Bogomolny equations and their twisted counterparts, uniformly in
the Hodge parameter and the dominant coweight-valued divisor prescribing the
singular boundary conditions.

\setcounter{secnumdepth}{3}
\setcounter{tocdepth}{3}
\subsubsection{Fukaya categories and nonabelianization}
\label{subsubsec:sov-fukaya}
\setcounter{tocdepth}{2}
\setcounter{secnumdepth}{2}

Another direction is to investigate the functors between Fukaya categories
that one expects our Lagrangian correspondence to induce. A particularly
interesting question in this direction concerns the nonabelianization
construction of Gaiotto, Moore, and Neitzke.

Nonabelianization uses a spectral network to construct a twisted higher-rank
local system on a curve from a twisted rank-one local system on its spectral
cover \cite[Sections~9.4 and~10.1]{GMN13}. Shende proposed interpreting this
construction in terms of the Fukaya category of the cotangent bundle of the
curve \cite[Section~5]{ShendeHitchinFloer}. This perspective was developed by
Nho, who established a comparison between nonabelianization and family Floer
theory for a class of exact spectral double covers \cite[Theorem~1.1]{Nho23},
and subsequently by Casals and Nho, who showed how the corrections to parallel
transport prescribed by spectral networks arise from Floer continuation strips
\cite[Theorem~5.24]{CasalsNho25}. While these results are established under
specific hypotheses on the spectral data, including conditions on the
singularities of the underlying meromorphic differentials and the exactness of
the relevant Lagrangians, we set aside these technical issues in the following
speculative discussion.

Our separation-of-variables correspondence suggests the possibility of
realizing nonabelianization within the Fukaya category of the Hitchin moduli
space itself. Consider the $\mathrm{GL}_n$ Higgs correspondence of
Proposition~\ref{prop:degreewise-higgs-correspondence}, with a fixed source
line $L$ and the bundle degree chosen so that $d=1$. In this case, our
correspondence relates the Higgs moduli space to $T^*C$. Over a smooth Hitchin
fiber $F_a$, it is given by the graph of the translated Abel map $\Sigma_a\to
F_a$ determined by $L$ (Proposition~\ref{prop:ba-smooth} and
Theorem~\ref{thm:higgs-reconstruction}). Pulling back a unitary rank-one local system $\mathcal E$ on $F_a$
along this map, with a suitable twist, gives the spectral local system
used in nonabelianization.

Under our correspondence, the cotangent fibers $T_x^*C$ give rise to a family
of Lagrangians $B_x$ in the Higgs moduli space, studied by Hausel and Hitchin
as very stable upward flows \cite[Proposition~3.4,
Theorem~4.16]{HauselHitchin2022}. We expect that, with suitable brane
structures, the family Floer cohomology of $B_x$ with $(F_a,\mathcal E)$
recovers the nonabelianized local system on $C$.

\subsection{Notation and conventions}\label{subsec:notations}\label{conv:base}
Let $C$ be a smooth connected projective complex curve of genus $g\geq2$,
and let $K=\Omega_C^1$. We write $\mathsf G=\GL_n$ or $\SL_n$, with
$n\geq2$. For $\GL_n$, fix the bundle degree $e\in\mathbb Z$;
for $\SL_n$, put $e=0$. If $\ell$ is the source-line degree, set
\[
 N=\binom n2,\qquad d=e+N(2g-2)-n\ell\geq0,\qquad
 \Aone_\lambda=\Spec\CC[\lambda].
\]
We work on fixed degree components and suppress the bundle degree $e$ from the moduli notation unless otherwise specified. The index $d$ denotes the length of the Wronskian divisor for generically cyclic triples and the corresponding length in the distilled-parameter moduli spaces. The stacks of line inclusions and truncated connections are indexed by the same $d$, determined by the prescribed degrees $e$ and $\ell$. In the $\GL_n$ case, the fixed source line bundle is understood. When $d$ is fixed, we suppress it from the notation for morphisms. We call $\Aone_\lambda$ the \emph{Hodge line} and $\lambda$ the
Hodge parameter.

On geometric fibers, we distinguish the colored divisor $\mathbf D$ from the
Wronskian divisor $D_i=|\mathbf D|+nD_b$
(Definition~\ref{def:colors} and Proposition~\ref{prop:basepoints}).
In the Hecke modification and Calogero--Moser descriptions, $D$ denotes the
effective divisor corresponding to $D_i$.

For a complex scheme $S\to\Aone_\lambda$, write $C_S=C\times S$ and
$\pi_S:C_S\to S$. All bundles and operators are relative to $S$, and
families use sheaves of finite presentation. We suppress pullbacks of
$K$ and fixed line bundles on $C$, and the canonical pullback identifications for tensor products,
duals of vector bundles, and finite pushforwards. Compatibility of kernels
with base change is asserted only when pullback preserves exactness,
usually by flatness of the quotient. For Hodge moduli and triple stacks,
the undecorated symbols $\MM_{\Hod,\mathsf G}$ and $\TT_{\mathsf G,d}$
denote the classical moduli stacks, and the superscript $\mathrm{der}$
denotes their derived versions. The same convention applies to their
rigidified variants.

Write $C^{[d]}=\Sym^d C$ for the space of effective degree-$d$ divisors.
For a line bundle $H$ on $C_S$, $[H]$ denotes its class in
$\Pic(C_S/S)$; a line pulled back from $S$ has trivial relative class.
A condition on $[H]$ does not include a chosen line-bundle isomorphism.

For a finitely presented sheaf $T$, $\Fitt_0(T)$ is its zeroth Fitting
ideal: a local presentation $\OO^u\xrightarrow{M}\OO^v\to T\to0$
defines it by the $v\times v$ minors of $M$ \cite[Tag~07Z6]{Stacks}.
In particular $\Fitt_0(\coker M)=(\det M)$ for a square presentation.
We write $\adj(M)$ for the transpose of the cofactor matrix.

The Hitchin bases are
\[
 \mathcal B_{\GL_n}=\bigoplus_{j=1}^nH^0(C,K^j),\qquad
 \mathcal B_{\SL_n}=\bigoplus_{j=2}^nH^0(C,K^j).
\]
Write $\pi:T^*C_S=T^*C\times S\to C_S$ for the cotangent projection
and $\xi$ for the tautological section of $\pi^*K$. For an $S$-point
$a=(a_1,\ldots,a_n)$ of the relevant Hitchin base, with $a_1=0$ for
$\SL_n$, put
\[
 P_a(\xi)=\xi^n+a_1\xi^{n-1}+\cdots+a_n,\qquad
 \Sigma_a=V(P_a)\subset T^*C_S,\qquad \pi_a=\pi|_{\Sigma_a}.
\]
Here $P_a(\xi)$ is a section of $\pi^*K^n$; polynomial notation
is understood in a local frame of $K$. For a Higgs field $\phi:E\to EK$,
the coefficients $a$ are specified by $\det(\xi I-\pi^*\phi)=P_a(\xi)$.
We write $\Sigma_{\mathsf G}\to\mathcal B_{\mathsf G}$ for the
universal spectral curve.

\paragraph{Acknowledgments.}
We are especially grateful to Tony Pantev for his guidance throughout
this project. We thank David Ben-Zvi for many valuable comments and
discussions, and in particular for suggesting the connection with
Calogero--Moser stacks. We are also grateful to J\"org Teschner for
numerous insightful and fruitful discussions. We thank Yukinobu Toda
for his helpful comments on an earlier version of this paper.
We also thank Panagiotis Dimakis and
{\fontencoding{T5}\fontfamily{ptm}\selectfont Đinh Quý Dương} for their helpful
comments and fruitful discussions.

\paragraph{Disclosure of AI use.}
The authors used GPT-6 Astra in both the mathematical research
and the preparation of this manuscript. In addition to editorial assistance,
ChatGPT was used to explore mathematical ideas, develop proof strategies,
construct portions of proofs, and check and refine mathematical arguments,
primarily in Section~6. All mathematical arguments in the final manuscript
have been carefully reviewed and verified by the authors, who take full
responsibility for the correctness of the results and their presentation.

\section{\texorpdfstring{$\lambda$}{lambda}-connection triples and defect divisors}\label{sec:setup}
We introduce generically cyclic $\lambda$-connection triples and the
divisors recording where their cyclic sections fail to generate the
bundle. We first set up the Rees algebra, Hodge moduli, and jet
constructions, which treat Higgs fields and connections uniformly.
We then describe the triples and their defect divisors, their behavior
in families, and their moduli and automorphisms. Finally, we establish
the duality for finite modifications used in the Baker--Akhiezer and
distilled-parameter constructions.
\subsection{Rees algebra and Hodge moduli}\label{subsec:base}
We recall the Hodge moduli stacks and the Rees algebra that treats
Higgs fields and connections uniformly, then record the associated
jet bundles and Spencer operators.

\begin{definition}\label{def:hodge}
A \textbf{$\lambda$-connection} on $C_S$ is a vector bundle $E$ with a $\pi_S^{-1}\OO_S$-linear map
\[
 \nabla_\lambda:E\longrightarrow EK,\qquad
 \nabla_\lambda(fs)=f\nabla_\lambda s+\lambda s\,\mathrm d_{C_S/S}f.
\]
Let $\MM_{\Hod,\GL_n}$ classify such bundles of rank $n$
and degree $e$. For $\SL_n$, set $e=0$ and retain
$\epsilon:\det E\simeq\OO_{C_S}$, with induced determinant connection
$\lambda\mathrm d$. Isomorphisms preserve the operators and the given
identifications.
\end{definition}

A global $\lambda$-connection forces $\lambda e=0$ in $\OO_S$:
the induced determinant connection makes $\lambda$ times the Atiyah
class of $\det E$ vanish, and this class has Serre trace $e$.
In particular, the degree-$e$ component with $e\ne0$ is supported
on $\lambda=0$.

The order filtration on differential operators, with commutator scaled
by $\lambda$, treats connections and Higgs fields in one family. Its dual
defines the jet bundles used below.
\begin{definition}\label{def:rees}
Let $\DD_\lambda$ be the pullback to $C_S$ of the \textbf{Rees algebra} of
differential operators on $C$. It is generated over $\OO_{C_S}$ by
symbols $D_{\lambda,\xi}$ for relative vector fields, with
\[
 D_{\lambda,f\xi}=fD_{\lambda,\xi},\quad [D_{\lambda,\xi},f]=\lambda\xi(f),\quad
 [D_{\lambda,\xi},D_{\lambda,\eta}]=\lambda D_{\lambda,[\xi,\eta]}.
\]
Write $\DD_\lambda^{\leq a}$ for its order filtration. For a vector bundle $W$, set
\[
 \PP_{\lambda,a}(W)=\DD_\lambda^{\leq a}\otimes_{\OO_{C_S}}W^\vee,
 \qquad J^a_\lambda W=\PP_{\lambda,a}(W)^\vee,
\]
using the right $\OO_{C_S}$-action in the tensor product. Put $\PP_{\lambda,-1}(W)=0$ and $J^{-1}_\lambda W=0$.
\end{definition}

Since $\Omega^2_{C_S/S}=0$, every $\lambda$-connection is integrable;
the action $D_{\lambda,\xi}\cdot s=\nabla_{\lambda,\xi}s$, where
$\nabla_{\lambda,\xi}$ denotes contraction with $\xi$, makes $E$ a
left $\DD_\lambda$-module.

For $a\geq0$, write $\pi_a:J^a_\lambda W\to J^{a-1}_\lambda W$
for the dual of the filtered inclusion, and
$\sigma_a:\PP_{\lambda,a}(W)\to W^\vee K^{-a}$ for the principal symbol.
For $a\geq1$, the Spencer operator
$\Sp_{\lambda,a}:J^a_\lambda W\to J^{a-1}_\lambda W\otimes K$
is defined by
\begin{equation}\label{eq:spencer-dual-pairing}
 \bigl\langle\Sp_{\lambda,a}(s)(\xi),u\bigr\rangle
 =\lambda\xi\langle\pi_a(s),u\rangle-\langle s,D_{\lambda,\xi} u\rangle,
 \qquad u\in\PP_{\lambda,a-1}(W),
\end{equation}
where $\xi$ is a relative vector field and $D_{\lambda,\xi}$ acts by left
multiplication.
For a relative coordinate $z$, write
$D_{\lambda,z}=D_{\lambda,\partial_z}$.
For a local frame $(w_\nu^\vee)$ of $W^\vee$, set
\[
 f_{j,\nu}=\langle s,D_{\lambda,z}^j\otimes w_\nu^\vee\rangle,
 \qquad f_j=(f_{j,\nu})_\nu,\qquad 0\leq j\leq a.
\]
Then \eqref{eq:spencer-dual-pairing} reads
\[
 \Sp_{\lambda,a}(f_0,\ldots,f_a)
 = (\lambda f_0'-f_1,\ldots,\lambda f_{a-1}'-f_a)\,\mathrm dz.
\]

\begin{lemma}\label{lem:jets}
For $a\geq0$ there is an exact sequence
\[
 0\longrightarrow WK^a\longrightarrow J^a_\lambda W
 \xrightarrow{\pi_a}J^{a-1}_\lambda W\longrightarrow0.
\]
For a line bundle $W$,
$\det J^a_\lambda W=W^{a+1}K^{a(a+1)/2}$ and
$J^a_0W=\bigoplus_{b=0}^a WK^b$. The Spencer operator satisfies
\[
 \Sp_{\lambda,a}(fs)=f\Sp_{\lambda,a}(s)+\lambda\pi_a(s)\,\mathrm df.
\]
The sequence and Spencer operator commute with arbitrary base change.
\end{lemma}
\begin{proof}
The symbol filtration has graded algebra $\Sym T_C$
\cite[\S2.1]{BN}; dualizing its locally free Rees symbol sequence
gives the jet sequence.
Its successive quotients give the determinant formula, and the grading
of $\DD_0=\Sym_{\OO_{C_S}}T_{C_S/S}$ gives the splitting at zero.
Formula~\eqref{eq:spencer-dual-pairing} gives the Spencer Leibniz rule.
The symbol sequence and this formula commute with arbitrary pullback,
including at zero and nilpotent values of $\lambda$.
\end{proof}

The family constructions below require fiberwise injectivity to give
a flat quotient compatible with base change, including over nonreduced
bases. We use the following criterion.
\begin{lemma}\label{lem:fiberwise-flatness}
Let $u:\mathcal V_1\to\mathcal V_2$ be a morphism of vector bundles
on $C_S$. If every geometric curve fiber of $u$ is injective, then
$u$ is injective, its cokernel is $S$-flat, and its exact sequence
is preserved by arbitrary base change. A finitely presented
$S$-flat sheaf on $C_S$ whose geometric fibers are vector bundles
is itself a vector bundle.
\end{lemma}
\begin{proof}
The assertions are local on $C_S$ and $S$. At a point $x$ over
$s$, put $A=\OO_{S,s}$ and $R=\OO_{C_S,x}$. Since $C_S\to S$
is smooth, $R$ is flat and essentially of finite presentation
over $A$. The geometric-fiber hypotheses descend to the residue
field of $A$ by faithful flatness. Apply
\cite[Tag~046Y]{Stacks} to $u_x$: its source and target are
finitely presented over $R$, its target is $A$-flat, and its
reduction modulo the maximal ideal of $A$ is injective.
Thus $u$ is injective and its cokernel is $S$-flat. Tensoring
the resulting exact sequence therefore preserves exactness
after arbitrary base change.

For the last assertion, a nonzero stalk $\mathcal F_x$ is $R$-flat
by the fiberwise flatness criterion \cite[Tag~00R7]{Stacks}, applied
to $A\to R\to R$; zero stalks are flat as well.
A finitely presented flat module is locally free
\cite[Tag~00NX]{Stacks}.
\end{proof}

\subsection{Moduli of triples and defect divisors}\label{subsec:triples}\label{subsec:colors}
We define the moduli of generically cyclic triples, following
\cite[\S1.1]{DDX} but allowing nonsaturated line inclusions, and introduce
the divisors measuring their failure to generate the bundle.

\begin{definition}\label{def:triples}
For $S\to\Aone_\lambda$, let $(E,\nabla_\lambda)$ have rank $n$ and
degree $e$, with $e=0$ for $\SL_n$.
\begin{itemize}
\item $\TT_{\GL_n,d}(S)$ consists of \textbf{triples}
      $(L_{\mathrm{fix},S}\xrightarrow{i}E,\nabla_\lambda)$, where $L_{\mathrm{fix}}$ is a
      fixed line bundle on $C$ of degree $\ell$, and $L_{\mathrm{fix},S}$ is its
      pullback to $C_S$.
\item $\TT_{\SL_n,d}(S)$ consists of triples
      $(L\xrightarrow{i}E,\nabla_\lambda)$ with a specified
      $\epsilon:\det E\xrightarrow{\sim}\OO_{C_S}$ identifying the
      determinant connection with $\lambda\mathrm d$. Here $L$ is allowed to vary among line bundles on $C_S$ of
      relative degree $\ell$.
\end{itemize}
In either case, write $L$ for the source line; thus $L=L_{\mathrm{fix},S}$
for $\GL_n$. Require the cyclic morphism
\[
 c_i:\DD_\lambda^{\leq n-1}\otimes_{\OO_{C_S}}L\longrightarrow E,
 \qquad P\otimes s\longmapsto P\,i(s),
\]
to be generically invertible on every geometric curve fiber; the
tensor product uses the right $\OO_{C_S}$-action on $\DD_\lambda$.
A morphism is a bundle isomorphism intertwining the connection and
line inclusion map. For $\GL_n$, it is the identity on $L_{\mathrm{fix},S}$;
for $\SL_n$, it includes an isomorphism of $L$ and preserves
$\epsilon$. Write
$p_{\mathsf G}:\TT_{\mathsf G,d}\to
\MM_{\Hod,\mathsf G}$ for the forgetful morphism.
\end{definition}

Varying $\lambda$ gives the family $\TT_{\mathsf G,d}\to
\Aone_\lambda$. Its fiber at $\lambda=0$, denoted
$\TT_{\mathsf G,d,0}$, classifies generically cyclic Higgs triples.

\begin{definition}[Wronskian divisor]\label{def:wronskian}
For a triple, put
\[
 s_i(\nabla_\lambda)=\det c_i\in\Gamma(C_S,\det E\otimes L^{-n}K^N),
 \qquad D_i=D_i(\nabla_\lambda)=V(s_i(\nabla_\lambda)).
\]
At $\lambda=0$ this is the section $s_i(\phi)$ of \cite[(3.1)]{DDX}; at $\lambda=1$ it is $s_i(\nabla)$ of \cite[\S4.1]{DDX}. We abbreviate the divisor to $D_i$ when the operator is fixed. The triple is \textbf{saturated} if $E/i(L)$ is locally free. 
\end{definition}

We refine the Wronskian divisor by separating the contribution from
nonsaturation of the line inclusion from the failure of successive
cyclic iterates to generate. On a geometric curve fiber, put $E_0=0$
and let $E_k$ be
the saturation of
$\im(\DD_\lambda^{\leq k-1}\otimes L\to E)$ for $1\leq k\leq n$.
Generic cyclicity gives $\rk E_k=k$ and $E_n=E$.
For $k<n$, the composite
$E_k\xrightarrow{\nabla_\lambda}EK\to(E/E_{k+1})K$ is
$\OO_C$-linear and vanishes generically. Its target is torsion-free,
so it vanishes everywhere. Hence
$\nabla_\lambda(E_k)\subset E_{k+1}K$, and we have the second
fundamental maps
\[
 \beta_k:E_k/E_{k-1}\longrightarrow(E_{k+1}/E_k)K,
 \qquad 1\leq k<n,
\]
which are injective by cyclicity.

\begin{definition}\label{def:colors}
The \textbf{base-point divisor} $D_b$ is defined by
$E_1=i(L)^{\sat}\simeq L(D_b)$; write
$i^{\sat}:E_1\hookrightarrow E$ for the saturated inclusion.
The \textbf{$r$th defect divisor} is
$\Delta_r=\Div(\beta_{n-r})$ for $1\leq r<n$.
The \textbf{colored divisor} is
$\mathbf D=\sum_{r=1}^{n-1}\omega_r^\vee\Delta_r$, where
$\omega_r^\vee$ are the fundamental-coweight labels of type $A_{n-1}$.
We write $|\mathbf D|=\sum_{r=1}^{n-1}r\Delta_r$.
\end{definition}

\begin{proposition}\label{prop:basepoints}
On each geometric fiber,
\[
 D_i=D_{i^{\sat}}+nD_b
     =\sum_{r=1}^{n-1}r\Delta_{r}+nD_b.
\]
\end{proposition}
\begin{proof}
We compute the cyclic determinant in a frame adapted to the saturated
flag. Choose an adapted frame $e_1,\ldots,e_n$, a frame $l$ of $L$, and a
coordinate $z$. Write $i(l)=f e_1$, $\delta=\nabla_{\lambda,\partial_z}$,
and represent $\beta_k$ by its local function in these frames.
Induction using these inclusions gives
\[
 \delta^j(f e_1)\equiv f\beta_1\cdots\beta_j e_{j+1}
 \pmod{E_j},\qquad 0\le j<n,
\]
where the empty product is $1$. Thus, in the chosen frame, the
triangular cyclic matrix has determinant
\[
 \det\bigl(fe_1,\delta(fe_1),\ldots,\delta^{n-1}(fe_1)\bigr)
   =f^n\prod_{k=1}^{n-1}\beta_k^{n-k}.
\]
Taking divisors gives the second equality. Replacing $f e_1$ by $e_1$
removes the factor $f^n$ and leaves the saturated flag unchanged,
which gives the first equality.
\end{proof}

We now return to families. The zeroth Fitting ideal of $\operatorname{coker}c_i$ defines the divisor $D_i$.
\begin{proposition}\label{prop:defect-flat}
The map $c_i$ is injective. Its cokernel is finite over $S$, flat of relative length $d$, and has zeroth Fitting ideal $\OO_{C_S}(-D_i)$. The divisor $D_i$ is relative effective Cartier and finite flat of degree $d$. These constructions commute with base change.
\end{proposition}
\begin{proof}
Apply Lemma~\ref{lem:fiberwise-flatness} to $c_i$ and to multiplication
by $\det c_i$: both are injective on every geometric curve fiber.
Their cokernels are therefore $S$-flat and commute with base change;
in particular $D_i$ is relative effective Cartier.
The square presentation gives
$\Fitt_0(\coker c_i)=(\det c_i)$, and the adjugate identity shows
that this ideal annihilates the cokernel.
Since $D_i$ is proper with finite fibers, it is finite over $S$
\cite[Tag~02LS]{Stacks}. Finally,
\[
 \det(\DD_\lambda^{\le n-1}\otimes L)=L^nK^{-N}
\]
shows that $D_i$ and $\coker c_i$ both have fiber length
$e+N(2g-2)-n\ell=d$. Determinants and Fitting ideals commute with
base change \cite[Tag~07Z6]{Stacks}.
\end{proof}

Generic cyclicity determines a horizontal endomorphism from its action
on the source line. We record this before constructing the moduli scheme.
\begin{lemma}\label{lem:cyclic-rigidity}
Let $(L\xrightarrow{i}E,\nabla_\lambda)$ be a triple over $S$, and let
$c\in\Gamma(S,\OO_S)$. If an $\OO_{C_S}$-linear endomorphism $g$ of $E$
satisfies
\[
 (g\otimes1_K)\nabla_\lambda=\nabla_\lambda g,
 \qquad gi=ci,
\]
then $g=c\,1_E$.
\end{lemma}
\begin{proof}
Since $g$ is horizontal, $gi=ci$, and $c$ is pulled back from the base, we have $(g-c\,1_E)c_i=0$. By Proposition~\ref{prop:defect-flat}, $\det c_i$ is a nonzerodivisor, so multiplication by the adjugate of $c_i$ gives $g=c\,1_E$.
\end{proof}

The cyclic map also controls the moduli problem: it presents $E$ as a
finite modification of a fixed bundle. We use this presentation to
construct the moduli scheme.
\begin{proposition}\label{prop:triple-inertia}
The moduli problem $\TT_{\GL_n,d}$ is represented by a scheme
locally of finite presentation over $\Aone_\lambda$. The stack
$\TT_{\SL_n,d}$ is a $\mu_n$-gerbe over a scheme; this scheme is
its rigidification $\TT_{\SL_n,d}\!\sslash\mu_n$.
\end{proposition}
\begin{proof}
We first treat $\GL_n$, with $L=L_{\mathrm{fix},S}$.

\emph{1. Bound the underlying bundle.}
Put $V=\DD_\lambda^{\le n-1}\otimes L$.
Proposition~\ref{prop:defect-flat} and the adjugate identity identify
the cyclic inclusion with
\[
 V\subset E\subset V(D).
\]
We therefore parametrize these intermediate bundles before imposing
the connection.

\emph{2. Parametrize the bundles.}
Over $\Aone_\lambda\times C^{[d]}$, the quotients
$V(D)/V\twoheadrightarrow Q$ of length $(n-1)d$ form the closed
Grassmannian locus whose kernel is stable under $\pi_*\OO_D$
\cite[Tag~089R]{Stacks}. Their inverse images in $V(D)$ give $E$ and
the exact sequences
\[
 0\longrightarrow E\longrightarrow V(D)\longrightarrow Q\longrightarrow0,
 \qquad
 0\longrightarrow E/V\longrightarrow V(D)/V\longrightarrow Q\longrightarrow0.
\]
Thus $E$ and $E/V$ are flat over the parameter scheme. On every
curve fiber, $E$ is torsion-free of rank $n$, and $E/V$ has length
$nd-(n-1)d=d$. Lemma~\ref{lem:fiberwise-flatness} makes $E$ a vector
bundle. Impose $\Fitt_0(E/V)=\OO(-D)$ by the diagonal of $C^{[d]}$.

\emph{3. Impose the connection.}
The relative Hom scheme of maps $J^1_1E\to EK$ is affine of finite
presentation \cite[Tag~08K6]{Stacks}. Restriction to the kernel $EK$
equal to $\lambda1_{EK}$ is the closed condition defining
$\lambda$-connections. For $i:L\hookrightarrow V\hookrightarrow E$,
requiring their cyclic map to equal the supplied inclusion
$V\hookrightarrow E$ is another closed condition. These conditions
represent exactly $\TT_{\GL_n,d}$.

\emph{4. Impose the $\SL_n$ conditions.}
Set $e=0$ and repeat the construction over $\Pic^\ell(C)$ with the Poincar\'e line
$\mathcal L$ normalized at a fixed $p\in C$.
On the closed locus $[\det E]=[\OO]$, put
$N_{\det}=(\det E)|_{p\times S}$. Then
\[
 \det E\simeq\pi_S^*N_{\det},\qquad
 \det\nabla_\lambda=\lambda\mathrm d+\omega_{\det},\qquad
 \omega_{\det}\in H^0(C,K)\otimes\OO_S,
\]
where $\lambda\mathrm d$ is the canonical relative connection on $\pi_S^*N_{\det}$. Let $Z_{\det}=V(\omega_{\det})$. Over $S\to Z_{\det}$,
tensoring the normalized triple by $\pi_S^*M$ identifies the
data for $\SL_n$ with
\[
 (M,\alpha),\qquad \alpha:M^n\xrightarrow{\sim}N_{\det}^{-1}.
\]
Conversely, an $\SL_n$-triple gives $M=L|_{p\times S}$ and the
normalized triple obtained by tensoring $L$ and $E$ by
$\pi_S^*M^{-1}$. Hence $\TT_{\SL_n,d}$ is the
$\mu_n$-root gerbe of $N_{\det}^{-1}$ over $Z_{\det}$
\cite[Tag~03PK]{Stacks}, and $Z_{\det}$ is its rigidification.
Since $(\pi_S)_*\OO_{C_S}=\OO_S$, Lemma~\ref{lem:cyclic-rigidity}
identifies this band with simultaneous scalars on $L$ and $E$.
\end{proof}

We use the triple stacks or their scheme rigidifications according to
the context, keeping the rigidification explicit; see
Section~\ref{subsec:correspondence-object} for their use in the
Lagrangian correspondence.

\subsection{Finite modifications and duality}\label{subsec:background-moduli}
We recall duality for finite modifications in families: it reverses
the inclusion and preserves the determinant divisor. This will be
used in the Baker--Akhiezer and Hecke constructions of
Sections~\ref{sec:ba}--\ref{sec:residues}.
\begin{definition}\label{def:lattice}
A \textbf{relative lattice} in a vector bundle $V$ on $C_S$ is an injection
$F\hookrightarrow V$, with $F$ locally free of the same rank and
$V/F$ finite over $S$ and $S$-flat. Its \textbf{determinant divisor} is
$D_F=V(\Fitt_0(V/F))$.
\end{definition}

Locally, if the inclusion is represented by a square matrix $M$, then
$\Fitt_0(V/F)=(\det M)$. Flatness of $V/F$ preserves the injection
on each geometric curve fiber, so Lemma~\ref{lem:fiberwise-flatness},
applied to multiplication by $\det M$, makes $D_F$ a relative effective
Cartier divisor. The same description applies to an inclusion
$V\hookrightarrow F$ with $F/V$ finite over $S$ and $S$-flat.

\begin{lemma}\label{lem:dual-modification}
For a relative lattice sequence $0\to F\to V\to T\to0$, duality gives
\[
 0\longrightarrow V^\vee\longrightarrow F^\vee
 \longrightarrow\sExt^1_{C_S}(T,\OO_{C_S})\longrightarrow0.
\]
The last term is finite over $S$, flat of the same relative length as $T$, and has the same determinant divisor. Formation of this sequence commutes with base change.
\end{lemma}
\begin{proof}
Locally, let $M$ be the matrix of $F\hookrightarrow V$. Since $\det M$ is a nonzerodivisor annihilating $T$, we have $\sHom(T,\OO_{C_S})=0$, and dualizing gives the displayed exact sequence. The dual inclusion is represented by $M^{\mathsf t}$, so its cokernel is $S$-flat by Lemma~\ref{lem:fiberwise-flatness} and has Fitting ideal
\[
 \Fitt_0\bigl(\sExt^1_{C_S}(T,\OO_{C_S})\bigr)=(\det M^{\mathsf t})=(\det M).
\]
It is therefore finite over $S$ and has the same fiber lengths and determinant divisor as $T$. Compatibility with arbitrary base change follows from the flatness of the cokernels in both locally free resolutions.
\end{proof}

\section{Baker--Akhiezer subschemes and their moduli}\label{sec:ba}
In this section we introduce the Baker--Akhiezer (BA) subscheme
of a generically cyclic Higgs triple, a finite subscheme of $T^*C$
lying over its Wronskian divisor.
The divisor records where the Higgs bundle differs from the
corresponding bundle in the Hitchin section; the BA subscheme
refines it by recording the Hecke modification itself.
Section~\ref{subsec:ba-definition} constructs it in families,
allowing singular and nonreduced spectral curves and nonsaturated
line inclusions.
Section~\ref{subsec:ba-spectral} gives this geometric interpretation,
extending
\cite[Definition~3.9 and Proposition~3.10]{DDX}.
On a smooth spectral curve, it also admits an interpretation
in the classical theory of integrable systems.
Section~\ref{subsec:ba-families} relates the moduli of Higgs triples
to relative Hilbert schemes and studies the Baker--Akhiezer map $q_{\BA}$,
obtained by forgetting the spectral curve.
Finally, Section~\ref{subsec:ba-examples} gives local equations
and explicit examples.

\subsection{BA subscheme: sheaf-theoretic construction}\label{subsec:ba-definition}
We define the BA ideal and subscheme by dualizing the cyclic inclusion.
\begin{definition}\label{def:spectral}
For the spectral curve $\pi_a:\Sigma_a\to C_S$ of
Section~\ref{subsec:notations}, its \textbf{spectral algebra} is
\[
 \mathcal A_a=(\pi_a)_*\OO_{\Sigma_a}=\bigoplus_{j=0}^{n-1}K^{-j}.
\]
The quotient $\Sym_{\OO_{C_S}}K^{-1}\twoheadrightarrow\mathcal A_a$
is locally defined by the monic equation $P_a(\xi)=0$.
\end{definition}

The following pairing lets us define the BA subscheme from the dual
cyclic inclusion.
\begin{lemma}\label{lem:frobenius}
Multiplication followed by projection to $K^{1-n}$ defines a perfect pairing
\[
 \mathcal A_a\otimes\mathcal A_a\longrightarrow K^{1-n}.
\]
Consequently $\mathcal A_a^\vee\simeq\mathcal A_a K^{n-1}$ as $\mathcal A_a$-modules, compatibly with base change. No reducedness or smoothness assumption on $\Sigma_a$ is required.
\end{lemma}
\begin{proof}
Trivialize $K$ and use the basis $1,\xi,\ldots,\xi^{n-1}$.
The pairing matrix has zero entries when the two exponents sum to less than $n-1$, and entries $1$ when they sum to $n-1$. Reversing the columns makes it triangular with diagonal entries $1$, so its determinant is $(-1)^{n(n-1)/2}$ over every test ring. The identity
$\langle ab,c\rangle=\langle b,ac\rangle$ gives compatibility with the algebra action.
\end{proof}

\begin{definition}\label{def:ba}
For a Higgs triple $(L\xrightarrow{i}E,\phi)$ with characteristic
coefficients $a$, let $u_i:\mathcal A_a\otimes L\hookrightarrow E$
be its cyclic inclusion. Using Lemma~\ref{lem:frobenius}, define
$Z_{\BA}\subset\Sigma_a$ by
\[
 (\pi_a)_*\mathcal I_{Z_{\BA}/\Sigma_a}
   =\im\!\left(E^\vee LK^{1-n}
       \xrightarrow{\,u_i^\vee\otimes1\,}\mathcal A_a\right).
\]
We call $Z_{\BA}$ viewed as a closed subscheme of $T^*C_S$ the
\textbf{BA subscheme}, and
$I_{\BA}=\mathcal I_{Z_{\BA}/T^*C_S}$ its \textbf{BA ideal}.
\end{definition}

The cyclic inclusion is $\mathcal A_a$-linear. With the dual action
$(b\cdot f)(v)=f(bv)$, its dual image is therefore an ideal.
On a chart $\operatorname{Spec}R$ trivializing $K$, $I_{\BA}$ is the
inverse image of this ideal under $R[\xi]\twoheadrightarrow R[\xi]/(P_a)$.
Thus the BA subscheme is regarded as a subscheme of $T^*C_S$,
without a specified containing spectral curve.

We now check that the quotient by this ideal records the finite defect
of the cyclic inclusion in families.

\begin{proposition}\label{thm:ba}
The scheme $Z_{\BA}$ is finite flat of degree $d$ over $S$, and
\[
 \Fitt_0\bigl(\pi_*\OO_{Z_{\BA}}\bigr)=\OO_{C_S}(-D_i).
\]
The construction is functorial in Higgs triples and commutes with arbitrary base change.
\end{proposition}
\begin{proof}
Put $T=\coker(u_i)$. Dualizing the cyclic inclusion by Lemma~\ref{lem:dual-modification}, tensoring by $LK^{1-n}$, and applying the spectral pairing of Lemma~\ref{lem:frobenius} give the exact sequence
\[
 0\to E^\vee LK^{1-n}\to\mathcal A_a\to\sExt^1_{C_S}(T,\OO_{C_S})LK^{1-n}\to0.
\]
By Definition~\ref{def:ba}, the last term is $(\pi_a)_*\OO_{Z_{\BA}}$. All assertions now follow from Proposition~\ref{prop:defect-flat} and Lemmas~\ref{lem:dual-modification} and~\ref{lem:frobenius}.
\end{proof}

\subsection{Geometric interpretation of the BA subscheme}\label{subsec:ba-spectral}
With the spectral curve and source line fixed, the BA subscheme records a
Hecke modification of the Hitchin section. On a smooth spectral curve we
identify it with the pole divisor of a normalized spectral eigen-covector.

\begin{definition}\label{def:hitchin-section}
For a fixed line bundle $L$, the \textbf{Hitchin section determined by $L$}
assigns to $a$ the companion Higgs field of $P_a$ on
$\bigoplus_{j=0}^{n-1}LK^{-j}$.
\end{definition}

A Higgs triple $(L\xrightarrow{i}E,\phi)$ determines a point of this
section: take its source $L$ and the characteristic coefficients $a$
of $\phi$, that is,
\[
 E_{\mathrm{Hit}}=\mathcal A_a\otimes L
     =\bigoplus_{j=0}^{n-1}LK^{-j},\qquad
 \phi_{\mathrm{Hit}}(v)=\xi v.
\]
It has determinant $L^nK^{-N}$ and degree $e-d$. For $a_1=0$ this is
\cite[Definition~3.9]{DDX}, with last-column coefficients $-a_j$
in our convention.

The $\mathcal A_a$-linearity of $u_i$ gives
$(u_i\otimes 1_K)\phi_{\mathrm{Hit}}=\phi u_i$. Its cokernel is
supported on $D_i$ by Proposition~\ref{prop:defect-flat}, so
\[
 u_i:(E_{\mathrm{Hit}},\phi_{\mathrm{Hit}})|_{C_S\setminus D_i}
       \xrightarrow{\sim}(E,\phi)|_{C_S\setminus D_i}.
\]
Thus $(E,\phi)$ is an upper Hecke modification of the Hitchin-section
bundle along $D_i$. On the smooth-spectral, saturated locus with BA
divisor disjoint from ramification, this is the Hecke description of
\cite[Proposition~3.10]{DDX}.

We can read the same modification on the spectral curve. Since
$\pi_a$ is finite, quasi-coherent sheaves on $\Sigma_a$ correspond to
$\mathcal A_a$-modules on $C_S$. This gives the spectral correspondence
in our setting (see \cite[Proposition~3.6]{BNR} for integral spectral curves):
\[
 (E,\phi)\ \longleftrightarrow\ (\Sigma_a,\mathcal N),\qquad
 (E,\phi)\simeq\bigl((\pi_a)_*\mathcal N,(\pi_a)_*(\xi\cdot{-})\bigr).
\]
The inclusion $u_i$ corresponds to
$\sigma:\pi_a^*L\hookrightarrow\mathcal N$. The spectral sheaf
$\mathcal N$ is $S$-flat since $E$ is. On each geometric fiber it is
torsion-free of rank one: $\sigma$ is an isomorphism off
$\pi_a^{-1}(D_i)$, and any subsheaf of finite support would push
forward to torsion in $E$. For this $\Sigma_a$ and $L$, the ideal of $Z_{\BA}$ in the
spectral curve recovers $\mathcal N$ by duality.

\begin{proposition}\label{prop:ba-smooth}
There are canonical isomorphisms
\[
 \mathcal I_{Z_{\BA}/\Sigma_a}\simeq\sHom_{\Sigma_a}(\mathcal N,\pi_a^*L),
 \qquad
 \mathcal N\simeq\sHom_{\Sigma_a}(\mathcal I_{Z_{\BA}/\Sigma_a},\pi_a^*L).
\]
\end{proposition}
\begin{proof}
Since $\pi_a$ is finite, adjunction and the perfect spectral pairing
$\mathcal A_a^\vee\simeq\mathcal A_a\otimes K^{n-1}$ of
Lemma~\ref{lem:frobenius} give a canonical identification
\[
 (\pi_a)_*\sHom_{\Sigma_a}(\mathcal N,\pi_a^*L)\simeq E^\vee LK^{1-n}.
\]
Under this identification, precomposition with
$\sigma:\pi_a^*L\to\mathcal N$ is precisely the dual cyclic map of
Definition~\ref{def:ba}. This map is injective, with image
$(\pi_a)_*\mathcal I_{Z_{\BA}/\Sigma_a}$. Hence
\[
 \mathcal I_{Z_{\BA}/\Sigma_a}
 \simeq\sHom_{\Sigma_a}(\mathcal N,\pi_a^*L).
\]

Applying the same spectral pairing again gives
\[
 (\pi_a)_*\sHom_{\Sigma_a}(\mathcal I_{Z_{\BA}/\Sigma_a},\pi_a^*L)
   \simeq (E^\vee LK^{1-n})^\vee LK^{1-n}\simeq E.
\]
The natural evaluation map from $\mathcal N$ corresponds to the
biduality isomorphism $E\simeq E^{\vee\vee}$, compatibly with the
$\mathcal A_a$-action. This proves the second isomorphism.
Both constructions commute with arbitrary base change by
Lemmas~\ref{lem:dual-modification} and~\ref{lem:frobenius}.
\end{proof}

\begin{remark}\label{rem:ba-smooth-spectral}
Suppose $\Sigma_a\to S$ is smooth with geometrically connected fibers.
On each geometric fiber the rank-one torsion-free sheaf $\mathcal N$
is a line bundle \cite[Remark~3.8]{BNR}; its $S$-flatness and the
fiberwise criterion for local freeness make it a line bundle on
$\Sigma_a$. The first isomorphism of Proposition~\ref{prop:ba-smooth}
identifies $\mathcal I_{Z_{\BA}/\Sigma_a}$ with the image of
$\mathcal N^\vee\otimes\pi_a^*L\xrightarrow{\,\sigma^\vee\otimes 1\,}\OO_{\Sigma_a}$,
the vanishing ideal of $\sigma:\pi_a^*L\to\mathcal N$.
Since the restriction of $\sigma$ to each geometric fiber is injective
and $Z_{\BA}$ is
$S$-flat by Proposition~\ref{thm:ba}, it is the relative zero divisor
of $\sigma$. Thus $\mathcal I_{Z_{\BA}/\Sigma_a}=\OO_{\Sigma_a}(-Z_{\BA})$ and
\[
 \OO_{\Sigma_a}(Z_{\BA})\simeq\mathcal N\otimes\pi_a^*L^{-1}.
\]
On the smooth-spectral, saturated locus considered by
Dimakis--Dinh--Xu, this recovers their divisor $\widetilde D_i(\phi)$
\cite[(3.2)--(3.3), Proposition~3.2]{DDX}.
\end{remark}

On a geometric fiber write $i=b\,i^{\sat}$ locally, where $b$ cuts
out the base-point divisor $D_b$. Each column of the cyclic map is
multiplied by $b$, so the spectral ideal for $i$ is $b$ times the
spectral ideal for $i^{\sat}$. Taking inverse images in the cotangent
algebra gives
\begin{equation}\label{prop:ba-basepoints}
 I_{\BA}(i)=(P_a)+b\,I_{\BA}(i^{\sat})\subset R[\xi].
\end{equation}
Globally this is $\mathcal I_{\Sigma_a/T^*C}
+\pi^*\OO_C(-D_b)\,I_{\BA}(i^{\sat})$.
In particular $Z_{\BA}(i^{\sat})\subset Z_{\BA}(i)$. The pushforward
$(\pi_a)_*\mathcal I_{Z_{\BA}(i^{\sat})/\Sigma_a}$ is locally free of
rank $n$ on $C$, so saturation reduces the length by $n\deg D_b$.
On a smooth spectral curve the divisor identity is
$Z_{\BA}(i)=Z_{\BA}(i^{\sat})+\pi_a^*D_b$.

The name \emph{Baker--Akhiezer subscheme} comes from classical
integrable systems. A normalized spectral eigenvector has a pole
divisor whose class moves linearly in the Jacobian under the
isospectral flows; see \cite[\S3, (3.6)--(3.7) and the discussion
following (3.15)]{Kri02} and \cite[\S\S5.2 and~5.4, (5.38)]{BBT2003}.
Here the line inclusion map determines the normalized spectral eigen-covector below. On a
smooth spectral curve let $q:\pi_a^*E\twoheadrightarrow\mathcal N$
be spectral evaluation. Since $\sigma=q\circ\pi_a^*i$, the
meromorphic eigen-covector $\sigma^{-1}q$ satisfies
\[
 (\sigma^{-1}q)\circ\pi_a^*i=\mathrm{id}_{\pi_a^*L},\qquad
 (\sigma^{-1}q)\circ\pi_a^*\phi=\xi(\sigma^{-1}q).
\]
Its pole divisor is exactly $Z_{\BA}$: $\sigma$ vanishes there with
the prescribed multiplicities, and the surjection $q$ prevents
cancellation.

The Hitchin Hamiltonian flows translate the spectral Picard torsor,
or the Prym torsor for fixed determinant
\cite[Lemma~4.3 and Corollary~4.2]{Kri02}; see also \cite[\S2.3.2]{DT}.
On a fixed smooth spectral curve $\Sigma_a$, take a local lift of such
a flow to cyclic triples with $L$ fixed. The divisor formula gives
\[
 \OO_{\Sigma_a}(Z_t-Z_0)\simeq\mathcal N_t\otimes\mathcal N_0^{-1},
\]
where $\mathcal N_t$ and $Z_t$ are the spectral line bundle and BA
divisor. Thus the Abel--Jacobi class of our pole divisor has the same
linear motion as the spectral line bundle. For the rank-two
construction, see \cite[\S\S4.1 and~5.3]{DT}.

\subsection{BA subschemes and the Hilbert scheme of \texorpdfstring{$T^*C$}{T*C}}\label{subsec:ba-families}
We first relate the moduli of generically cyclic Higgs triples to the
relative Hilbert scheme of points on the spectral curves, taking account of the
determinant trivialization for $\SL_n$. We then forget the spectral curve
and characterize the Hilbert-scheme target $\HH_d^{\leq n}\subset
\Hilb^d(T^*C)$ by the lengths of the intersections with cotangent fibers.

An $S$-point of $\Hilb^d(\Sigma_{\mathsf G}/\mathcal B_{\mathsf G})$
consists of a spectral curve $\Sigma_a$ and a closed subscheme
$Z\subset\Sigma_a$ finite flat of degree $d$ over $S$
\cite[Section~44.2]{Stacks}. Inside
$\mathcal B_{\mathsf G}\times\Hilb^d(T^*C)$ this is the closed locus
$P_a|_Z=0$, cut out by restricting the universal spectral polynomial
to the universal finite subscheme. By Proposition~\ref{thm:ba}, a Higgs
triple thus defines a point of the relative Hilbert scheme:
\[
 (h_{\mathsf G},q_{\BA}):\TT_{\mathsf G,d,0}\longrightarrow
 \Hilb^d(\Sigma_{\mathsf G}/\mathcal B_{\mathsf G}),\qquad
 (L\xrightarrow{i}E,\phi)\longmapsto(a,Z_{\BA}),
\]
where $h_{\mathsf G}$ records the characteristic coefficients of $\phi$.
For such a pair $(a,Z)$, write
$\OO_{C_S}(-D_Z)=\Fitt_0((\pi_a)_*\OO_Z)$.

\begin{theorem}\label{thm:higgs-reconstruction}
\leavevmode
\begin{enumerate}
\item For $\GL_n$ in degree $e$, the morphism $(h_{\GL_n},q_{\BA})$ is an isomorphism
\[
 \TT_{\GL_n,d,0}\simeq
 \Hilb^d(\Sigma_{\GL_n}/\mathcal B_{\GL_n}).
\]
\item For $\SL_n$, the morphism
\[
 (h_{\SL_n},q_{\BA}):\TT_{\SL_n,d,0}\longrightarrow
 \Hilb^d(\Sigma_{\SL_n}/\mathcal B_{\SL_n})
\]
has fiber over $(a,Z)$ the groupoid of line bundles $L$ with
$\alpha:L^n\xrightarrow{\sim}K^N(-D_Z)$.
The map $(L,\alpha)\mapsto[L]$ is a $\mu_n$-gerbe; the relative classes
form a finite \'etale $\Pic^0(C)[n]$-torsor.
\end{enumerate}
Both descriptions commute with arbitrary base change.
\end{theorem}

An analogous theorem for twisted Higgs bundles on $\mathbb P^1$ is proved in \cite[Theorem~7.1]{Rayan2026}.

\begin{proof}
For a pair $(a,Z)$ the inverse uses the ideal in the chosen spectral curve. Put
\[
 I_Z=\ker\!\left(\mathcal A_a\to(\pi_a)_*\OO_Z\right)
     =(\pi_a)_*\mathcal I_{Z/\Sigma_a}.
\]
On the universal relative Hilbert scheme this kernel is finitely presented,
and the quotient is flat over the base. The kernel is therefore flat over
the base as well; on each curve fiber it is a torsion-free sheaf of
rank $n$. Lemma~\ref{lem:fiberwise-flatness} makes $I_Z$ a vector
bundle on the relative curve. As in Proposition~\ref{prop:defect-flat},
the determinant of $I_Z\hookrightarrow\mathcal A_a$ cuts out the
relative effective Cartier divisor $D_Z$, finite flat of degree $d$.

For $\GL_n$, set $L=L_{\mathrm{fix},S}$; for $\SL_n$, take $L$
from the pair $(L,\alpha)$. Guided by Proposition~\ref{prop:ba-smooth}, dualize
the ideal inclusion and apply Lemmas~\ref{lem:dual-modification}
and~\ref{lem:frobenius} to obtain
\[
 u_i:\mathcal A_aL\hookrightarrow E=I_Z^\vee LK^{1-n},\qquad
 i=u_i|_L.
\]
The spectral action on $E$ is the transpose of multiplication on $I_Z$:
in a frame $\mathrm dz$ of $K$, writing $\xi$ for the fiber coordinate,
$(\phi(e))(u)=e(\xi u)\,\mathrm dz$. Thus $u_i$ is the $\mathcal A_a$-linear
extension of $i$, and hence its cyclic map. It is an isomorphism off
$D_Z$, where the characteristic polynomial of $\phi$ is $P_a$.
This equality extends over $D_Z$: if $t$ is a local equation in a
ring $R$, then $R[\xi]\hookrightarrow R[t^{-1}][\xi]$ since $t$ is a
nonzerodivisor.

It remains to check the degree and determinant. The ideal inclusion gives
\[
 \det I_Z=K^{-N}(-D_Z),\qquad \det E=L^nK^{-N}(D_Z).
\]
Thus $\deg E=n\ell-N(2g-2)+d=e$ by Section~\ref{conv:base}.
For $\SL_n$, the chosen
$\alpha$ trivializes $\det E$, and $a_1=0$ makes $\phi$ traceless.
Dualizing the inclusion twice recovers the original inclusion, its
spectral action, and its restriction to $L$; the determinant formula
recovers the specified root isomorphism. These identifications are
natural, and flatness of $(\pi_a)_*\OO_Z$ preserves the ideal sequence
under arbitrary pullback. The universal construction therefore gives the
inverse on families.

For $\SL_n$, the classes $[L]^n=[K^N(-D_Z)]$ form the pullback
of the $n$th-power map
$\Pic^\ell(C)\to\Pic^{n\ell}(C)$ along $(a,Z)\mapsto[K^N(-D_Z)]$.
This map is a finite \'etale $\Pic^0(C)[n]$-torsor
\cite[Tags~0BFG and~0BFH]{Stacks}. The classification above
identifies the stack over this cover with the gerbe of specified power
isomorphisms, banded by $\mu_n$ as in the proof of
Proposition~\ref{prop:triple-inertia}.
\end{proof}

We now retain only the finite subscheme $Z\subset T^*C_S$. On a
degree-$n$ spectral curve the monic equation $P_a(\xi)=0$ expresses
$\xi^n$ in terms of lower powers. The resulting generation condition
on $Z$ makes sense without choosing a containing curve.
For $m\geq1$, let $\HH_d^{\leq m}\subset\Hilb^d(T^*C)$ be the locus
where the map
\[
 \bigoplus_{b=0}^{m-1}K^{-b}\longrightarrow\pi_*\OO_Z,\qquad
 (f_b)\longmapsto\sum_b f_b\xi^b
\]
is surjective. This locus is open: the support of the universal cokernel
is finite over the Hilbert scheme, so its image is closed.

\begin{corollary}\label{cor:ba-map}
The open $\HH_d^{\leq n}$ represents the families of closed subschemes
$Z\subset T^*C_S$, finite flat of degree $d$ over $S$, satisfying
\[
 \operatorname{length}\bigl(Z_s\cap T_p^*C_s\bigr)\leq n
 \qquad\text{for every geometric fiber $s$ and every closed point $p\in C_s$.}
\]
The morphism $q_{\BA}$ sends each rank-$n$ Higgs triple to its
subscheme $Z_{\BA}$ in this open. For saturated triples it takes values
in $\HH_d^{\leq n-1}$.
\end{corollary}
\begin{proof}
In a frame of $K$ at $p$, the coordinate ring of $Z_s\cap T_p^*C_s$
is a finite quotient of $\kappa(p)[\xi]$. If its length is $r$, the
first $r$ powers $1,\xi,\ldots,\xi^{r-1}$ form a basis (the quotient
is zero when $r=0$). By Nakayama's lemma the map defining $\HH_d^{\leq n}$
is therefore surjective precisely when all these lengths are at most $n$.
For $Z_{\BA}\subset\Sigma_a$, the quotient
$\mathcal A_a=\bigoplus_{b=0}^{n-1}K^{-b}\twoheadrightarrow\pi_*\OO_{Z_{\BA}}$
gives this bound.

If $i$ is saturated, $i^\vee:E^\vee\to L^{-1}$
is surjective. By Lemma~\ref{lem:frobenius}, the highest-coefficient
projection $\mathcal A_a\to K^{1-n}$ restricts on
$(\pi_a)_*\mathcal I_{Z_{\BA}/\Sigma_a}\simeq E^\vee LK^{1-n}$ to $i^\vee\otimes1_{LK^{1-n}}$:
it evaluates the corresponding functional at $1$. This restriction is
surjective, so
\[
 \mathcal A_a=(\pi_a)_*\mathcal I_{Z_{\BA}/\Sigma_a}+\bigoplus_{b=0}^{n-2}K^{-b}.
\]
The quotient $\pi_*\OO_{Z_{\BA}}$ is therefore generated in degrees at most $n-2$.
\end{proof}

The open $\HH_d^{\leq n}$ parametrizes the ambient subschemes with the
stated length bound. Lifting $Z$ to the relative Hilbert scheme requires
a global $a\in\mathcal B_{\mathsf G}$ with $P_a|_Z=0$; such an $a$
need not exist or be unique. For $\SL_n$, reconstruction also uses
$(L,\alpha)$ from Theorem~\ref{thm:higgs-reconstruction}\textup{(ii)}. It is the
open $\HH_d^{\leq n}$ that Theorem~\ref{sec6:zero-fiber} identifies
with the Higgs fiber of the distilled-parameter space.

\subsection{Local equations and examples}\label{subsec:ba-examples}
We give local equations for the BA subscheme and compare rank-three
examples with the same colored divisor but different infinitesimal structures.

\begin{proposition}\label{prop:adjugate}
In local frames, write $\phi=\Phi\,\mathrm dz$ and $i(1)=s$. The ideal
of $Z_{\BA}$ in the cotangent surface is
\[
 I_{\BA}=\bigl(P_a(\xi),\ (\adj(\xi I-\Phi)s)_1,\ldots,
 (\adj(\xi I-\Phi)s)_n\bigr).
\]
\end{proposition}
\begin{proof}
We first compute the image of the dual cyclic map in the spectral
algebra, as in Definition~\ref{def:ba}. Work over the local coefficient ring $R$ and write
$A=R[\xi]/(P_a)$. Let $\tau:A\to R$ extract the coefficient of
$\xi^{n-1}$, and put $H(\xi)=\adj(\xi I-\Phi)$.
The identity $(\xi I-\Phi)H=P_aI$ gives $\xi H=\Phi H$ in $\operatorname{Mat}_n(A)$,
while $\tau(H)=I$. Consequently
\[
 \tau\bigl(\xi^jH(\xi)\bigr)=\Phi^j,\qquad 0\leq j<n.
\]
For a row $e^\vee\in E^\vee$, the polynomial $e^\vee H(\xi)s$
therefore represents, under the pairing of Lemma~\ref{lem:frobenius},
the functional $f\mapsto e^\vee f(\Phi)s$. This is the dual cyclic map.
Its image is generated over $R$ by the entries of $H(\xi)s$, and is
an $A$-ideal by $A$-linearity. Its inverse image under
$R[\xi]\twoheadrightarrow A$ is the displayed ambient ideal.
\end{proof}

\begin{remark}\label{lem:rank-one}
The BA subscheme is unchanged under $\phi\mapsto\phi+i\psi$ for a
bundle morphism $\psi:E\to LK$. In the frames of
Proposition~\ref{prop:adjugate}, write $\psi$ also for its row and
put $M=\xi I-\Phi$. Multilinearity of determinants and column
operations give
\[
 \det(M-s\psi)=\det M-\psi\adj(M)s,
 \qquad \adj(M-s\psi)s=\adj(M)s.
\]
Thus the adjugate generators are unchanged, while $P_a$ changes
by a linear combination of them.
\end{remark}

We now compute the defect divisors and the BA ideal of a rank-three
Higgs triple in local coordinates. The ideal describes the BA subscheme
even when the spectral curve is singular or nonreduced.
Work over $\CC[[z]]$, trivialize $K$ by $dz$, and let $\xi$ be the
corresponding spectral coordinate.

\begin{example}\label{ex:ba-mixed-sl3}\label{ex:ba-rank-three}
For a saturated rank-three Higgs triple, choose an adapted frame with
$i(1)=e_1$ and write $\phi=\Phi\,dz$, where
\[
 \Phi=\begin{pmatrix}
 \Phi_{11}&\Phi_{12}&\Phi_{13}\\
 z^{r_2}u_2&\Phi_{22}&\Phi_{23}\\
 0&z^{r_1}u_1&\Phi_{33}
 \end{pmatrix},\qquad
 r_j=\operatorname{mult}_0\Delta_j,\quad u_1,u_2\in\CC[[z]]^\times.
\]
The second fundamental maps are represented by
$\beta_1=z^{r_2}u_2\,dz$ and $\beta_2=z^{r_1}u_1\,dz$.
Thus $\Delta_j=r_j[0]$. Since $i$ is saturated, the cyclic determinant is
\[
 \det(e_1,\Phi e_1,\Phi^2e_1)=z^{r_1+2r_2}u_1u_2^2,
 \qquad D_i=\Delta_1+2\Delta_2=(r_1+2r_2)[0].
\]
The matrix $\adj(\xi I-\Phi)$ is
\begingroup
\small
\setlength{\arraycolsep}{3pt}
\[
\begin{pmatrix}
(\xi-\Phi_{22})(\xi-\Phi_{33})-\Phi_{23}\Phi_{32}
&\Phi_{12}(\xi-\Phi_{33})+\Phi_{13}\Phi_{32}
&\Phi_{13}(\xi-\Phi_{22})+\Phi_{12}\Phi_{23}\\
\Phi_{21}(\xi-\Phi_{33})
&(\xi-\Phi_{11})(\xi-\Phi_{33})
&\Phi_{23}(\xi-\Phi_{11})+\Phi_{13}\Phi_{21}\\
\Phi_{21}\Phi_{32}
&\Phi_{32}(\xi-\Phi_{11})
&(\xi-\Phi_{11})(\xi-\Phi_{22})-\Phi_{12}\Phi_{21}
\end{pmatrix}.
\]
\endgroup
Proposition~\ref{prop:adjugate} and the identity
$(\xi I-\Phi)\adj(\xi I-\Phi)e_1=P_a(\xi)e_1$ show that the first
column of this matrix generates $I_{\BA}$. Removing unit factors gives
\begin{equation}\label{eq:rank-three-ba-ideal}
 I_{\BA}=\bigl(z^{r_1+r_2},\ z^{r_2}(\xi-\Phi_{33}),
 (\xi-\Phi_{22})(\xi-\Phi_{33})-z^{r_1}u_1\Phi_{23}\bigr).
\end{equation}
We consider three cases with $r_1=r_2=1$.

\begin{enumerate}
\item \emph{BA divisor on a smooth spectral curve.}
Take
\[
 \Phi=\begin{pmatrix}
 1&-1&-11-6z\\
 z&2&15+7z\\
 0&z&-3
 \end{pmatrix},\qquad
 P_a(\xi)=(\xi-1-z)(\xi-2-2z)(\xi+3+3z).
\]
The spectral curve has three disjoint smooth branches over the formal disc.
Both second fundamental maps are represented by $z\,dz$, so
$\Delta_1=\Delta_2=[0]$, the colored divisor is
$(\omega_1^\vee+\omega_2^\vee)[0]$, and $D_i=3[0]$.
By \eqref{eq:rank-three-ba-ideal},
\[
 I_{\BA}
 =\bigl(z^2,\ z(\xi+3),\ (\xi-2)(\xi+3)-15z\bigr)
 =(z,\xi-2)\cap(z^2,\xi+3+3z).
\]
Thus $Z_{\BA}=p_2+2p_3$, where $p_2=(0,2)$ and $p_3=(0,-3)$.
The second component has coordinate ring
\[
 \OO_{2p_3}\simeq\CC[\varepsilon]/(\varepsilon^2),\qquad
 z\longmapsto\varepsilon,\quad
 \xi\longmapsto-3-3\varepsilon.
\]
Thus $2p_3$ is a double point along the third spectral branch: besides
its support and length, it records the tangent direction $(1,-3)$.
Applying Remark~\ref{rem:ba-smooth-spectral} on each smooth branch,
$Z_{\BA}$ is a Cartier divisor and locally
$\mathcal N\simeq\pi_a^*L(p_2+2p_3)$.

\item \emph{BA divisor at a ramification point.}
Take
\[
 \Phi=\begin{pmatrix}
 -2&0&0\\
 z&1&1\\
 0&z&1
 \end{pmatrix},\qquad
 P_a(\xi)=(\xi+2)((\xi-1)^2-z).
\]
The spectral curve is smooth, and its projection has simple ramification
at $p=(0,1)$. By \eqref{eq:rank-three-ba-ideal},
\[
 I_{\BA}=\bigl(z^2,\ z(\xi-1),\ (\xi-1)^2-z\bigr)
 =\bigl((\xi-1)^2-z,\ (\xi-1)^3\bigr).
\]
With the local parameter $t=\xi-1$ on the spectral curve, we have
\[
 \OO_{Z_{\BA}}\simeq\CC[t]/(t^3),\qquad
 z\longmapsto t^2,\quad \xi\longmapsto1+t.
\]
Hence $Z_{\BA}=3p$ is a Cartier divisor. Its length-three structure
retains the second-order relation $z=t^2$ of the ramified branch;
the ramification index of the projection is two, whereas the divisor
has multiplicity three.

\item \emph{Non-Cartier BA subscheme on a nonreduced spectral curve.}
Take
\[
 \Phi_0=\begin{pmatrix}0&0&0\\z&0&0\\0&z&0\end{pmatrix},
 \qquad P_a(\xi)=\xi^3.
\]
The spectral curve is the nonreduced triple zero section, and
\eqref{eq:rank-three-ba-ideal} gives
\[
 I_{\BA}=(z^2,z\xi,\xi^2)=(z,\xi)^2,\qquad
 \OO_{Z_{\BA}}\simeq\CC[z,\xi]/(z,\xi)^2.
\]
This length-three subscheme is supported at $(0,0)$, with two
independent first-order directions $z$ and $\xi$ and no nonzero
quadratic products. Its Zariski tangent space has dimension two, so
it cannot lie on a smooth curve. In the spectral ring
$\CC[[z]][\xi]/(\xi^3)$, its ideal $J=I_{\BA}/(\xi^3)$ satisfies
\[
 J/(z,\xi)J=\CC\langle z^2,z\xi,\xi^2\rangle.
\]
Thus $J$ requires three generators and is not principal; in
particular, $Z_{\BA}$ is not a Cartier divisor on $\Sigma_a$.
\end{enumerate}

All three cases have the same colored divisor and $D_i=3[0]$, but
their BA subschemes have different infinitesimal structures.
In particular, the length-three subschemes in \textup{(ii)} and
\textup{(iii)} are not isomorphic: their Zariski tangent spaces have
dimensions one and two, respectively.
\end{example}

\begin{figure}[!htb]
  \centering
  \includegraphics[width=0.92\linewidth]{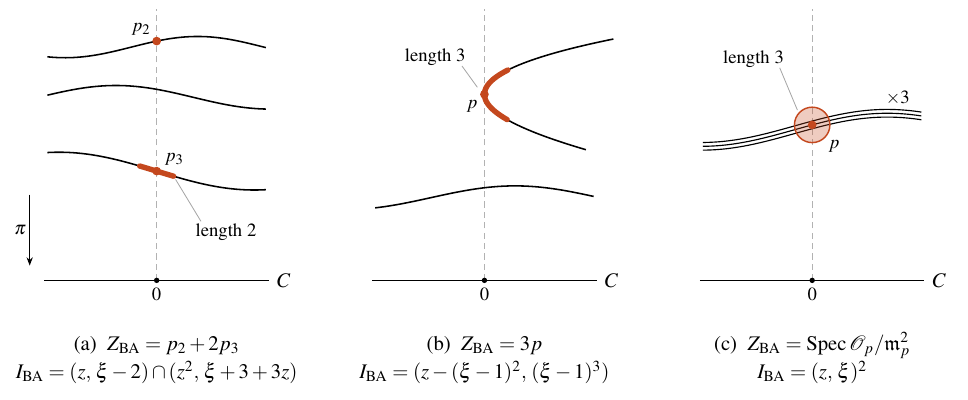}
  \caption{The BA subschemes of Example~\ref{ex:ba-rank-three}\textup{(i)--(iii)},
    all with $D_i=3[0]$.
    (a)~A reduced point and a double point on smooth unramified sheets.
    (b)~The divisor $3p$ at a simple ramification point.
    (c)~A non-Cartier length-three subscheme on the triple zero section.}
  \label{fig:ba-subschemes}
\end{figure}

\section{Distilled parameters for \texorpdfstring{$\lambda$}{lambda}-connections}\label{sec:residues}
In Section~\ref{sec:ba}, the BA subscheme refines the Wronskian divisor
of a Higgs triple by recording the Hecke modification relating the
Higgs bundle to the Hitchin section, beyond the locations of its defects.
Here we introduce distilled parameters as an analogue for generically
cyclic $\lambda$-connection triples. They record the Hecke modification
relating the underlying flat bundle (for $\lambda\ne0$) to a meromorphic oper. We first treat triples whose source line is a
saturated subbundle.

For $\lambda\ne0$, Section~\ref{subsec:solutions} translates a
$\lambda$-connection into a scalar differential equation and defines
the local distilled parameters as coefficients of truncated solutions.
Section~\ref{subsec:jets} gives an intrinsic description of these
parameters using Hecke modifications of jet bundles.
This construction works throughout the Hodge family and is analogous
to the Hecke description of the BA subscheme in
Section~\ref{subsec:ba-spectral}.
In Section~\ref{sec:relative-moduli}, we extend the construction
to nonsaturated line inclusions and construct moduli spaces
of distilled parameters.

\subsection{Scalar differential equations and distilled parameters}\label{subsec:solutions}
For a saturated triple with $\lambda\ne0$, use the normalized
connection $\nabla=\lambda^{-1}\nabla_\lambda$; the results for arbitrary
nonzero $\lambda$ follow by rescaling. Necessarily $\deg E=0$, by the
observation following Definition~\ref{def:hodge}.

Let $(L\xrightarrow{i}E,\nabla)$ be such a connection triple of rank $n$.
We construct an $n$th-order scalar differential equation from its
cyclic flag.
Recall from Definition~\ref{def:colors} that the saturated cyclic flag is
\[
 0=E_0\subset E_1=i(L)\subset E_2\subset\cdots\subset E_n=E,
 \qquad \rk E_k=k.
\]
By definition,
\[
 \nabla(E_k)\subset E_{k+1}K,\qquad 1\le k<n.
\]

Near $p\in C$, choose a coordinate $z$ vanishing at $p$ and a frame
$e_1,\ldots,e_n$ with $E_k=\langle e_1,\ldots,e_k\rangle$.
Write $\nabla=\mathrm d+A\,\mathrm dz$ and
$r_j=\operatorname{mult}_p \Delta_{j}$, and put $\OO=\CC[[z]]$.
For example, in rank three the matrix has the form
\[
 A=\begin{pmatrix}
 A_{11}&A_{12}&A_{13}\\
 z^{r_2}u_2&A_{22}&A_{23}\\
 0&z^{r_1}u_1&A_{33}
 \end{pmatrix},\qquad u_1(0)u_2(0)\ne0.
\]
In general,
\begin{equation}\label{eq:adapted-connection-matrix}
 A_{lk}=0\quad(l>k+1),\qquad
 A_{n-j+1,n-j}=z^{r_j}u_j,\quad u_j\in\OO^\times.
\end{equation}
Indeed, $A_{k+1,k}\,\mathrm dz$ represents the second fundamental map
$\beta_k:E_k/E_{k-1}\to(E_{k+1}/E_k)K$, up to the nonzero
factor $\lambda^{-1}$ used to normalize the connection.
Thus the defect divisor $\Delta_{n-k}$ is exactly its zero divisor.

Let $q:E\to Q=E/E_{n-1}$, with frame $e_Q=q(e_n)$.
Following classical ODE theory \cite[\S3.2]{ABC2020}, we reduce
the system $y'+Ay=0$ to an $n$th-order scalar differential equation.
For a horizontal section $s=\sum_{k=1}^n y_ke_k$, put $f=y_n$, so
$q(s)=fe_Q$. The equations $y'+Ay=0$ can be solved from the last row
over $\CC((z))$:
\begin{equation}\label{eq:scalar-elimination}
 y_n=f,\qquad
 y_k=-\frac{\partial_z y_{k+1}+\sum_{l=k+1}^nA_{k+1,l}y_l}
                    {A_{k+1,k}},\qquad k=n-1,\ldots,1.
\end{equation}
For instance, the first step is
$y_{n-1}=-(f'+A_{nn}f)/A_{n,n-1}$.
Substitute these expressions into
$y_1'+\sum_{l=1}^nA_{1l}y_l=0$.
Its leading coefficient is
$(-1)^{n-1}/\prod_{k=1}^{n-1}A_{k+1,k}$; dividing by it gives
the monic operator
\begin{equation}\label{eq:scalar-operator-definition}
 P_Q=\partial_z^n+b_1\partial_z^{n-1}+\cdots+b_n,
 \qquad b_j\in\CC((z)).
\end{equation}
Every solution of $P_Qf=0$ recovers a horizontal section by
\eqref{eq:scalar-elimination}.

The dual connection provides a global description of the scalar
operator in~\eqref{eq:scalar-operator-definition}; see
\cite[\S4.2, (4.11)]{DDX} for a related construction.
In the chosen coordinate and frame of $Q$, this is expressed by
\begin{equation}\label{eq:scalar-dual-relation}
 (\nabla^\vee_{\partial_z})^n q
 +\sum_{j=1}^n b_j(\nabla^\vee_{\partial_z})^{n-j}q=0.
\end{equation}

The defect divisors of Definition~\ref{def:colors} determine the
leading Laurent coefficients of $P_Q$ in~\eqref{eq:scalar-operator-definition}.
Put
\begin{equation}\label{eq:local-solution-orders}
 R_0=0,\quad R_i=\sum_{j=1}^i r_j,\qquad
 a_i=i+R_i\ (0\le i<n),
\end{equation}
and write $(x)_k=x(x-1)\cdots(x-k+1)$, with $(x)_0=1$.

\begin{proposition}\label{prop:scalar-ode-triple}
The coefficients of \eqref{eq:scalar-operator-definition} satisfy
$z^jb_j\in\OO$ and
\begin{equation}\label{eq:color-indicial-polynomial}
 (x)_n+\sum_{j=1}^n(z^jb_j)(0)(x)_{n-j}
       =\prod_{i=0}^{n-1}(x-a_i).
\end{equation}
In particular, the defect divisors uniquely determine all $(z^jb_j)(0)$.
\end{proposition}
\begin{proof}
For a subbundle $F\subset E$, we write
$\operatorname{Ann}(F)=\ker(E^\vee\to F^\vee)$ for its annihilator.
The annihilators of the cyclic flag define a logarithmic lattice whose residue is cyclic
and has eigenvalues $a_0,\ldots,a_{n-1}$. We identify the scalar
indicial polynomial with the characteristic polynomial of this residue;
the same comparison gives the pole bounds.

\emph{1. The logarithmic lattice and its residue.}
Put $\theta=z\nabla^\vee_{\partial_z}$.
In the completed dual bundle set
\begin{equation}\label{eq:logarithmic-oper-lattice}
 \mathcal L
 =\sum_{m=0}^{n-1}z^{a_m}
                \operatorname{Ann}(E_{n-m-1})
 =\bigoplus_{m=0}^{n-1}\OO\varepsilon_m,
 \qquad \varepsilon_m=z^{a_m}e_{n-m}^\vee .
\end{equation}
The first expression is independent of the adapted frame and
coordinate, since the ideals $(z^{a_m})$ and the subbundles
$\operatorname{Ann}(E_{n-m-1})$ are intrinsic. The second follows from
$\operatorname{Ann}(E_{n-m-1})=\langle e_n^\vee,\ldots,e_{n-m}^\vee\rangle$
and $a_0<\cdots<a_{n-1}$. This is a lattice in $E^\vee$, distinct
from the differential-operator lattice introduced below.
By \eqref{eq:adapted-connection-matrix} and
$a_{m+1}=a_m+r_{m+1}+1$,
\[
 \theta\varepsilon_m
 =a_m\varepsilon_m-u_{m+1}\varepsilon_{m+1}
  -\sum_{m'=0}^{m}
       z^{a_m-a_{m'}+1}A_{n-m,n-m'}\varepsilon_{m'},
\]
where the $\varepsilon_{m+1}$ term is omitted for $m=n-1$.
Every coefficient in the sum lies in $z\OO$, so
$\theta\mathcal L\subset\mathcal L$. Moreover,
$\theta(fv)=z f'v+f\theta v$ and $z f'\in z\OO$ for $f\in\OO$.
Thus $\theta$ induces a $\CC$-linear residue endomorphism
$\bar\theta$ of $\mathcal L/z\mathcal L$.
Writing $\bar\varepsilon_m$ for the image of $\varepsilon_m$ in this
quotient, we have
\begin{equation}\label{eq:logarithmic-residue-action}
 \bar\theta\bar\varepsilon_m
 =a_m\bar\varepsilon_m-u_{m+1}(0)\bar\varepsilon_{m+1},
 \qquad
 \det(x-\bar\theta)=\prod_{m=0}^{n-1}(x-a_m).
\end{equation}

\emph{2. Cyclicity over $\OO$.}
Since $q=\varepsilon_0$, induction using the displayed action gives
\begin{equation}\label{eq:logarithmic-cyclic-basis}
 \theta^kq\in(-1)^k(u_1\cdots u_k)\varepsilon_k
              +\sum_{m<k}\OO\varepsilon_m,
 \qquad 0\le k<n.
\end{equation}
The leading coefficients are units. Hence
$q,\theta q,\ldots,\theta^{n-1}q$ form an $\OO$-basis of
$\mathcal L$.
Modulo $z$, the image $\bar q$ of $q$ is cyclic, so its monic relation
is the characteristic polynomial in \eqref{eq:logarithmic-residue-action}.

\emph{3. Comparison with the scalar operator.}
The Leibniz identity $[\nabla^\vee_{\partial_z},z]=1$ gives
$z^k(\nabla^\vee_{\partial_z})^k=(\theta)_k$ by induction. Multiplying
\eqref{eq:scalar-dual-relation} by $z^n$ therefore yields
\[
 (\theta)_nq+\sum_{j=1}^n(z^jb_j)(\theta)_{n-j}q=0.
\]
All coefficients act on the left. The change between powers and
falling factorials is a constant unitriangular matrix, so
$q,(\theta)_1q,\ldots,(\theta)_{n-1}q$ also form an $\OO$-basis of
$\mathcal L$. Since $(\theta)_nq\in\mathcal L$, the displayed relation
gives $z^jb_j\in\OO$.
Modulo $z$, it is a monic degree-$n$ relation for the cyclic vector
$\bar q$, hence gives the characteristic polynomial of $\bar\theta$.
By \eqref{eq:logarithmic-residue-action}, this proves
\eqref{eq:color-indicial-polynomial}.
\end{proof}

Choose a horizontal frame $H\in\mathrm{GL}_n(\OO)$ for the
nonsingular connection. The cyclic reduction
\eqref{eq:scalar-elimination} identifies scalar solutions with
horizontal sections over $\CC((z))$. Writing such a section as $Hc$
gives $c'=0$, hence $c\in\CC^n$.
Thus we obtain the $n$-dimensional local solution space
\[
 V=\ker(P_Q:\OO\longrightarrow\CC((z))),\qquad \dim_{\CC}V=n.
\]
The horizontal frame $H$ can be chosen holomorphic by
\cite[Theorem~4.7]{TeschlODE}.
Hence every scalar solution of $P_Qf=0$ extends holomorphically
across $p$, and the solutions form a local system of rank $n$.
Recall the following terminology \cite[\S1]{CKLZ2019}.
\begin{definition}\label{def:apparent}
A singular point $p$ of the monic scalar equation $P_Qf=0$ is
\textbf{regular singular} if $z^jb_j$ is holomorphic at $p$ for
$1\le j\le n$. Such a point is \textbf{apparent} if every local solution on
the punctured disc extends to a single-valued holomorphic function
at $p$. For formal coefficients, the corresponding condition is
the existence of $n$ linearly independent solutions in $\CC[[z]]$.
\end{definition}
\begingroup
\makeatletter
\let\th@remark\th@definition
\makeatother
\begin{remark}
The defect divisors of Definition~\ref{def:colors} record the
apparent singularities of $P_Qf=0$.
\end{remark}
\endgroup

By Proposition~\ref{prop:scalar-ode-triple}, every nonzero solution
in $V$ has vanishing order in $\{a_0,\ldots,a_{n-1}\}$.
A solution is therefore uniquely determined by its coefficients
at these orders.
Since $\dim_{\CC}V=n$, for the chosen coordinate $z$ and frame $e_Q$
there is a unique basis $(\widehat f_0,\ldots,\widehat f_{n-1})$
of $V$ satisfying
\[
 \widehat f_i=z^{a_i}(1+O(z)),\qquad
 [z^{a_j}]\widehat f_i=\delta_{ij},
 \qquad 0\le i,j<n.
\]
We retain only terms of degree less than $a_{n-1}$.
The last basis vector truncates to zero, and the others give
\begin{equation}\label{eq:normalized-solution-coefficients}
 \bar f_i:=\widehat f_i\bmod z^{a_{n-1}}
 =z^{a_i}+\sum_{\substack{a_i<k<a_{n-1}\\
 k\notin\{a_0,\ldots,a_{n-2}\}}}c_{i,k}z^k,
 \qquad 0\le i\le n-2.
\end{equation}

\begin{definition}\label{def:local-residue}
\label{prop:normalized-residue}
Given $p\in\operatorname{supp}D_i$, we define the
\textbf{local distilled parameters} at $p$ to be the coefficients
$c_{i,k}$ in~\eqref{eq:normalized-solution-coefficients}.
Equivalently, they specify the truncated solution subspace
\[
 U=\{f\bmod z^{a_{n-1}}:f\in V\}
   =\langle\bar f_0,\ldots,\bar f_{n-2}\rangle
   \subset\OO/(z^{a_{n-1}}).
\]
\end{definition}

Indeed, the coefficients $c_{i,k}$ and the subspace $U$ uniquely
determine each other.

We give a concrete example of local distilled parameters for a
rank-three connection triple.

\begin{example}\label{ex:solution-normalization}
Let $n=3$ and $r_1=r_2=1$ in the connection matrix
\eqref{eq:adapted-connection-matrix}.
The horizontal equation $y'+Ay=0$ gives the third-order scalar
equation $P_Qf=0$ through~\eqref{eq:scalar-elimination}, where
\[
 P_Q=\partial_z^3+b_1\partial_z^2+b_2\partial_z+b_3.
\]
The coefficients have Laurent expansions
\[
 b_1=-\frac{3}{z}+O(1),\qquad
 b_2=\frac{3}{z^2}+O(z^{-1}),\qquad
 b_3=\frac{3A_{33}(0)}{z^2}+O(z^{-1}).
\]
By Proposition~\ref{prop:scalar-ode-triple}, the solution orders
are $(a_0,a_1,a_2)=(0,2,4)$.
The solution space is
\[
 V=\operatorname{span}_{\CC}\{f_0,f_1,f_2\},
\]
where
\[
 \begin{aligned}
 f_0&=1+\alpha_1z+\alpha_2z^2+\alpha_3z^3+O(z^4),\\
 f_1&=z^2+\beta z^3+O(z^4),\\
 f_2&=z^4(1+O(z)).
 \end{aligned}
\]
After normalization and truncation modulo $z^4$, we obtain
\[
 \bar f_0=1+\alpha_1z+(\alpha_3-\alpha_2\beta)z^3,
 \qquad
 \bar f_1=z^2+\beta z^3.
\]
Equivalently,
\[
 U=\operatorname{span}_{\CC}
 \left\{
 1+\alpha_1z+(\alpha_3-\alpha_2\beta)z^3,\;
 z^2+\beta z^3
 \right\}
 \subset\OO/(z^4).
\]
\end{example}

We now give a global description of the local distilled parameters.
In Section~\ref{subsec:jets}, we interpret these data in terms of
Hecke modifications.

Using the dual connection and Definition~\ref{def:rees}, define
$\tau_a:E\to J_1^aQ$ as the dual of
\begin{equation}\label{eq:quotient-action-global}
 \DD_1^{\le a}\otimes Q^\vee
 \xrightarrow{1\otimes q^\vee}
 \DD_1^{\le a}\otimes E^\vee
 \longrightarrow E^\vee,
 \qquad
 G_Q=\im\tau_{n-1}\subset J_1^{n-1}Q.
\end{equation}
Here the last morphism is the action of the dual connection.
In a horizontal frame, the columns of $\tau_{n-1}$ are
$(\widehat f_i,\widehat f_i',\ldots,
\widehat f_i^{(n-1)})^{\mathsf t}$.

\begin{theorem}\label{thm:solution-coefficients}
For a generically cyclic connection triple with saturated source
line and colored divisor $\mathbf D$
(Definition~\ref{def:colors}), the collection of local distilled parameters $U$ at the points of $\operatorname{supp}\mathbf D$
is equivalent to the embedded lattice
$G_Q\subset J_1^{n-1}Q$.
Moreover,
\[
 \left.G_Q\right|_{C\setminus\operatorname{supp}\mathbf D}
 =
 \left.J_1^{n-1}Q\right|_{C\setminus\operatorname{supp}\mathbf D}.
\]
\end{theorem}

More explicitly, fix $p\in\operatorname{supp}\mathbf D$.
Given $U$, we obtain $G_Q$ by
\begin{equation}\label{eq:residue-to-global-map}
 G_Q=z^{R_{n-1}}
 \left\{
 P=\sum_{k=0}^{n-1}p_k\partial_z^k:
 p_k\in z^{k-n+1}\OO,\quad
 P(f)\in z^{R_{n-1}}\OO
 \text{ for every }\bar f\in U
 \right\}^{\vee}.
\end{equation}
Conversely, given $G_Q$, we recover $U$ by
\begin{equation}\label{eq:global-to-residue-map}
 U=\left\{
 \bar f\in\OO/(z^{a_{n-1}}):
 P(f)\in z^{R_{n-1}}\OO
 \text{ for every }P\in z^{R_{n-1}}G_Q^\vee
 \right\}.
\end{equation}
Here $f$ is any lift of $\bar f$, and $\vee$ denotes the lattice
dual with respect to the jet--operator pairing of
Definition~\ref{def:rees}.
These formulas are independent of the lift and compatible with
changes of coordinate and frame of $Q$.

We encode the distilled parameters by differential relations on solutions.
\begin{definition}[Operator lattice]
\label{def:finite-solution-lattice}
Set
\begin{equation}\label{eq:finite-solution-lattice}
 \Lambda=\{P\in\CC((z))[\partial_z]_{\le n-1}:
                    P(f)\in z^{R_{n-1}}\OO\text{ whenever }f\in\OO,\ P_Qf=0\}.
\end{equation}
\end{definition}

To prove Theorem~\ref{thm:solution-coefficients}, we first use the
cyclic flag to construct operators $L_i$ satisfying
$L_i(V)\subset z^{R_i}\OO$.
We show that the operators $z^{R_{n-1}-R_i}L_i$ form an
$\OO$-basis of $\Lambda$ and that these differential conditions
recover $U$.
The jet--operator pairing then gives
$\Lambda=z^{R_{n-1}}G_Q^\vee$, establishing the correspondence.

The lower-order operators $L_i$ recover the components of a
horizontal section from its scalar component $f$.
In the adapted frame of~\eqref{eq:adapted-connection-matrix}, put
\[
 t_i=\prod_{j=1}^i A_{n-j+1,n-j}\in z^{R_i}\OO^\times,
 \qquad 0\le i<n,
\]
where the empty product is $1$.
For a horizontal section $s=\sum y_ke_k$ with $q(s)=fe_Q$,
\eqref{eq:scalar-elimination} defines a monic order-$i$
operator $L_i$, with $L_0=1$, by
\begin{equation}\label{eq:oper-operator-evaluation}
 L_i(f)=(-1)^it_i y_{n-i}.
\end{equation}
Indeed, the coefficient of $f^{(i)}$ in the expression for
$y_{n-i}$ is $(-1)^i/t_i$.
For example, when $n\ge3$,
\[
 \begin{aligned}
 L_1&=\partial_z+A_{nn},\\
 L_2&=\left(\partial_z+A_{n-1,n-1}
           -\frac{A_{n,n-1}'}{A_{n,n-1}}\right)L_1
       -A_{n,n-1}A_{n-1,n}.
 \end{aligned}
\]
Since $y_{n-i}$ is regular and $t_i\in z^{R_i}\OO^\times$,
we have $L_i(V)\subset z^{R_i}\OO$.

To compare these operators with the dual bundle, we use the
evaluation isomorphism in the frame $e_Q$:
\[
 \operatorname{ev}_q:
 \CC((z))[\partial_z]_{\le n-1}
 \xrightarrow{\sim}E^\vee\otimes_{\OO}\CC((z)),
 \qquad
 P\longmapsto P(\nabla^\vee_{\partial_z})q.
\]

\begin{lemma}
\label{lem:truncated-operator-basis}
\begin{enumerate}
\item The operators $L_i$ of \eqref{eq:oper-operator-evaluation} give
\begin{equation}\label{eq:oper-lattice-basis}
 \Lambda=\operatorname{ev}_q^{-1}(z^{R_{n-1}}E^\vee)
        =\bigoplus_{i=0}^{n-1}\OO\,z^{R_{n-1}-R_i}L_i.
\end{equation}
\begin{equation}\label{eq:oper-order-filtration}
 \operatorname{ev}_q\bigl(\CC((z))[\partial_z]_{\le i}\bigr)
 =\operatorname{Ann}(E_{n-i-1})\otimes_{\OO}\CC((z)).
\end{equation}
Thus operators of order at most $i$ correspond to covectors annihilating $E_{n-i-1}$.

\item Every $P=\sum_{k=0}^{n-1}p_k\partial_z^k\in\Lambda$ satisfies
$p_k\in z^{k-n+1}\OO$. The lattice $\Lambda$ and the space $U$ determine each other by
\begin{align}
 \Lambda
 &=\left\{P=\sum_{k=0}^{n-1}p_k\partial_z^k:
 p_k\in z^{k-n+1}\OO,\quad
 P(f)\in z^{R_{n-1}}\OO\text{ for all }\bar f\in U\right\},
       \label{eq:solution-forward-annihilator}\\
 U&=\{\bar f\in\OO/(z^{a_{n-1}}):
       P(f)\in z^{R_{n-1}}\OO\text{ for every }P\in\Lambda\}.
       \label{eq:solution-inverse-annihilator}
\end{align}
In both formulas, $f$ is any lift of $\bar f$.
\end{enumerate}
\end{lemma}

\begin{proof}
We first compute $\Lambda$ in the frame adapted to the cyclic flag. We then
reuse the logarithmic lattice of Proposition~\ref{prop:scalar-ode-triple}
to compute the coefficient bounds and indicial polynomials of $L_i$.
These justify truncation and prove recovery, respectively.

\emph{1. A basis for $\Lambda$.}
For a horizontal section $s$ and its scalar component $f$,
\[
 \operatorname{ev}_q(P)(s)=P(f).
\]
Since a horizontal frame is an $\OO$-basis of $E$, the defining
condition for $\Lambda$ is equivalent to
$\operatorname{ev}_q(P)\in z^{R_{n-1}}E^\vee$.
\eqref{eq:oper-operator-evaluation} also gives
\[
 \operatorname{ev}_q(L_i)=(-1)^it_i e_{n-i}^{\vee}.
\]
Since $z^{-R_i}t_i$ is a unit, these identities prove
\eqref{eq:oper-lattice-basis}. The monic operators
$L_0,\ldots,L_i$ span all operators of order at most $i$ over
$\CC((z))$, proving \eqref{eq:oper-order-filtration}.

\emph{2. Truncation.}
For $0\le i<n$, \eqref{eq:oper-operator-evaluation} and
\eqref{eq:logarithmic-oper-lattice} give
\[
 \operatorname{ev}_q(z^iL_i)=(-1)^i(u_1\cdots u_i)\varepsilon_i.
\]
The triangular basis \eqref{eq:logarithmic-cyclic-basis} and
injectivity of $\operatorname{ev}_q$ in orders less than $n$ give
\[
 z^iL_i-(z\partial_z)^i
 \in\sum_{k<i}\OO(z\partial_z)^k.
\]
The constant unitriangular change from powers to falling factorials,
as in Step~3 of Proposition~\ref{prop:scalar-ode-triple}, identifies
the $\OO$-spans of $(z\partial_z)^k$ and
$z^k\partial_z^k=(z\partial_z)_k$.
Thus the coefficient $\ell_{ik}$ of $\partial_z^k$ in $L_i$
satisfies $z^{i-k}\ell_{ik}\in\OO$ for $k<i$.
All coefficients act on the left. Reducing modulo $z$ and using
\eqref{eq:logarithmic-residue-action}, we obtain
\[
 \left((\bar\theta)_i+
 \sum_{k<i}(z^{i-k}\ell_{ik})(0)(\bar\theta)_k\right)\bar q
 =(-1)^i\prod_{j=1}^i u_j(0)\bar\varepsilon_i
 =\prod_{j=0}^{i-1}(\bar\theta-a_j)\bar q.
\]
Since $\bar q,\ldots,\bar\theta^{n-1}\bar q$ are independent, this
gives
\begin{equation}\label{eq:oper-coefficient-indicial}
 \begin{gathered}
 L_i=\partial_z^i+\sum_{k=0}^{i-1}\ell_{ik}\partial_z^k,
 \qquad z^{i-k}\ell_{ik}\in\OO,\\
 (x)_i+\sum_{k=0}^{i-1}(z^{i-k}\ell_{ik})(0)(x)_k
       =\prod_{j=0}^{i-1}(x-a_j).
 \end{gathered}
\end{equation}

The coefficient of $\partial_z^k$ in
$z^{R_{n-1}-R_i}L_i$, for $k\le i$, lies in
\[
 z^{R_{n-1}-R_i+k-i}\OO
   =z^{R_{n-1}+k-a_i}\OO
   \subset z^{k-n+1}\OO.
\]
The basis \eqref{eq:oper-lattice-basis} gives the asserted bounds
for every $P\in\Lambda$. Consequently
\[
 p_k\partial_z^k(z^{a_{n-1}}\OO)
 \subset z^{k-n+1+a_{n-1}-k}\OO=z^{R_{n-1}}\OO.
\]
Thus $P(f)\bmod z^{R_{n-1}}$ depends only on
$f\bmod z^{a_{n-1}}$, which proves
\eqref{eq:solution-forward-annihilator} in both directions.

\emph{3. Recovery.}
The coefficient bounds and indicial polynomial in
\eqref{eq:oper-coefficient-indicial} imply that, for
$g=cz^m+O(z^{m+1})$,
\begin{equation}\label{eq:oper-leading-action}
 L_i(g)=c\prod_{j<i}(m-a_j)z^{m-i}+O(z^{m-i+1}).
\end{equation}
Now suppose $\bar f$ satisfies the right side of
\eqref{eq:solution-inverse-annihilator}. Choose a lift $f$ and put
\[
 g=f-\sum_{j=0}^{n-2}([z^{a_j}]f)\widehat f_j.
\]
By \eqref{eq:normalized-solution-coefficients},
$[z^{a_j}]g=0$ for $0\le j\le n-2$.
By \eqref{eq:solution-forward-annihilator}, $g$ still satisfies
all operator conditions. If $g\notin z^{a_{n-1}}\OO$, its first
term has degree $m<a_{n-1}$ with
$m\notin\{a_0,\ldots,a_{n-2}\}$. Formula
\eqref{eq:oper-leading-action} then gives
\[
 \operatorname{ord}_z L_{n-1}(g)=m-n+1<R_{n-1},
\]
contradicting $L_{n-1}\in\Lambda$.
Therefore $\bar f\in U$. The reverse inclusion follows from
\eqref{eq:solution-forward-annihilator}, proving
\eqref{eq:solution-inverse-annihilator}.
\end{proof}

\begin{proof}[Proof of Theorem~\ref{thm:solution-coefficients}]
The lemma proves the local inverse statements; it remains to identify
the lattice with the global jet construction and check changes of choices.
Pairing an operator with the jet columns described after
\eqref{eq:quotient-action-global} evaluates it on the corresponding
solutions. Thus
\begin{equation}\label{eq:solution-jet-duality}
 \Lambda=z^{R_{n-1}}G_Q^\vee,\qquad
 G_Q=z^{R_{n-1}}\Lambda^\vee.
\end{equation}
Together with \eqref{eq:solution-forward-annihilator} and
\eqref{eq:solution-inverse-annihilator}, these are precisely
the inverse assignments \eqref{eq:residue-to-global-map}
and \eqref{eq:global-to-residue-map}.

Under the frame change $e_Q\mapsto he_Q$, with $h\in\OO^\times$,
\begin{equation}\label{rem:solution-transformations}
 U\longmapsto h^{-1}U,\qquad
 \Lambda\longmapsto h^{-1}\Lambda h,
\end{equation}
because $(h^{-1}Ph)(h^{-1}f)=h^{-1}P(f)$.
For a coordinate change, let
$\chi:\CC[[z]]\xrightarrow{\sim}\CC[[w]]$ send $f(z)$ to $f(z(w))$.
The chain rule gives
\[
 \begin{gathered}
 U_w=\chi(U_z),\qquad \Lambda_w=\chi\Lambda_z\chi^{-1},
 \qquad(\chi P\chi^{-1})(\chi f)=\chi(Pf),\\
 \chi((z^{a_{n-1}}))=(w^{a_{n-1}}),\qquad
 \chi((z^{R_{n-1}}))=(w^{R_{n-1}}).
 \end{gathered}
\]
These transformations agree with the intrinsic jet--operator pairing
and compose on overlaps. Hence
\eqref{eq:solution-jet-duality} is compatible with the global image
$G_Q$ in \eqref{eq:quotient-action-global}.

Away from the defect divisors all subdiagonal entries in
\eqref{eq:adapted-connection-matrix} are units.
In the reversed basis $e_n,\ldots,e_1$, the rows
$q,\nabla^\vee_{\partial_z}q,\ldots,(\nabla^\vee_{\partial_z})^{n-1}q$
form a triangular matrix with invertible diagonal, so $G_Q=J_1^{n-1}Q$ there.
At the remaining points the completed lattices determine the
global lattice by
\[
 G_Q=\ker\left(J_1^{n-1}Q\longrightarrow
 \bigoplus_{p\in\operatorname{supp}\mathbf D}
       \widehat{J_1^{n-1}Q}_p/G_{Q,p}\right).
\]
Here the hat denotes completion at $p$, and $G_{Q,p}$
is the completed local lattice.
Each quotient has finite length and is a skyscraper sheaf on $C$.
This proves the local--global identification for the fixed connection,
without asserting base change for saturated flags.
\end{proof}

We give an explicit example of distilled parameters expressed as a
differential-operator lattice in rank three. The construction extends
over the entire Hodge family and recovers the BA subscheme of the
corresponding Higgs triple at $\lambda=0$.

\begin{example}
\label{ex:rank-three-operator-deformation}
Take $n=3$ in~\eqref{eq:adapted-connection-matrix}, with
\[
 A_{21}=z^{r_2}u_2,\qquad
 A_{32}=z^{r_1}u_1,\qquad u_1,u_2\in\OO^\times.
\]
Consider the local family
$\nabla_\lambda=\lambda\,\mathrm d+A\,\mathrm dz$
with source line $\OO e_1$.
Using \eqref{eq:scalar-elimination} with
$D_{\lambda,z}=D_{\lambda,\partial_z}$ from
Definition~\ref{def:rees}, we obtain
\begin{equation}\label{eq:rank-three-rees-operators}
 \begin{aligned}
 L_{1,\lambda}
 &=D_{\lambda,z}+A_{33},\\
 L_{2,\lambda}
 &=\left(D_{\lambda,z}+A_{22}
       -\lambda\frac{A_{32}'}{A_{32}}\right)L_{1,\lambda}
       -A_{32}A_{23},\\
 P_{Q,\lambda}
 &=\left(D_{\lambda,z}+A_{11}
       -\lambda\frac{(A_{21}A_{32})'}{A_{21}A_{32}}\right)
       L_{2,\lambda}
       -A_{21}A_{12}L_{1,\lambda}
       +A_{21}A_{32}A_{13}.
 \end{aligned}
\end{equation}
Following~\eqref{eq:oper-lattice-basis}, define
\begin{equation}\label{eq:rank-three-rees-lattice}
 \Lambda_\lambda
 =\OO[\lambda]z^{r_1+r_2}
 \oplus\OO[\lambda]z^{r_2}L_{1,\lambda}
 \oplus\OO[\lambda]L_{2,\lambda}.
\end{equation}

At $\lambda=1$, we have $D_{1,z}=\partial_z$, and
$\Lambda_1$ is the lattice $\Lambda$ of
Definition~\ref{def:finite-solution-lattice}.
By Lemma~\ref{lem:truncated-operator-basis},
$\Lambda_1$ and the local distilled parameters $U$ determine each other.
The jet description of
Theorem~\ref{thm:solution-coefficients} gives
\[
 \Lambda_1=z^{r_1+r_2}G_Q^\vee.
\]

At $\lambda=0$, the Higgs matrix is $\Phi=A$.
The dual Higgs action is $-\Phi^{\mathsf t}$, whereas
the BA construction in Section~\ref{subsec:ba-examples}
uses $\Phi^{\mathsf t}$.
To compare these actions, we compose the canonical specialization
of Definition~\ref{def:rees} with $\xi\mapsto-\xi$, so that
$D_{0,z}\mapsto-\xi$. Then
\[
 \begin{aligned}
 L_{1,0}&\longmapsto-(\xi-\Phi_{33}),\\
 L_{2,0}&\longmapsto
 (\xi-\Phi_{22})(\xi-\Phi_{33})-\Phi_{32}\Phi_{23}.
 \end{aligned}
\]
By~\eqref{eq:rank-three-ba-ideal}, we obtain
\[
 \Lambda_0\simeq I_{\BA}\cap\OO[\xi]_{\leq2},
 \qquad
 \OO[\xi]\Lambda_0=I_{\BA}.
\]
Thus \eqref{eq:rank-three-rees-lattice} defines a family
throughout the Hodge family, recovering the local distilled parameters
at $\lambda=1$ and the BA subscheme at $\lambda=0$.
\end{example}

\subsection{Saturated Hecke modification data}\label{subsec:jets}
Section~\ref{subsec:solutions} describes the distilled parameters by an
embedded lattice $G_Q\subset J^{n-1}_1Q$.
Since the degree of $Q$, defined by saturation, may jump in families,
we introduce the Wronskian line bundle $W$ and give an alternative
description of the distilled parameters by quadruples $(W,D,F,G)$.
These quadruples encode Hecke modification data over the full Hodge family.
We construct them from saturated triples
$(L\xrightarrow{i}E,\nabla_\lambda)$, compatibly with base change,
and compare the two descriptions at $\lambda=1$.
This quadruple description will be used in Section~\ref{sec:relative-moduli} to
construct and study the distilled-parameter moduli spaces.

For $S\to \Aone_\lambda$, write $C_S=C\times S$ and $K=\Omega^1_{C_S/S}$.
We use the jets $J^k_\lambda W$, their projections $\pi_k$, and
their Spencer operators from Definition~\ref{def:rees} and
Lemma~\ref{lem:jets}.

\begin{definition}\label{def:jet-datum}
For $n\geq2$, a \textbf{saturated Hecke modification datum of rank $n$}
on $C_S$ is a quadruple $(W,D,F,G)$, where $W$ is a line bundle on
$C_S$, $D$ is a relative effective Cartier divisor on $C_S$ finite flat
of degree $d$ over $S$, and $F,G$ are relative lattices with inclusions
\[
 F\hookrightarrow J^{n-2}_\lambda W,\qquad
 G\hookrightarrow J^{n-1}_\lambda W
\]
satisfying
\begin{align}
 \Fitt_0(J^{n-2}_\lambda W/F)&=\OO_{C_S}(-(n-2)D),&
 \Fitt_0(J^{n-1}_\lambda W/G)&=\OO_{C_S}(-(n-1)D),
       \label{eq:jet-fitting-divisors}\\
 \pi_{n-1}(G)&=F,&
 \Sp_{\lambda,n-1}(G)&\subset F\otimes K.
       \label{eq:jet-compatibility}
\end{align}
A morphism is an isomorphism of $W$ carrying the two embedded lattices
to their counterparts and preserving $D$.
\end{definition}

By Definition~\ref{def:lattice}, $G$ and $F$ are vector bundles of
ranks $n$ and $n-1$. The equality $\pi_{n-1}(G)=F$ therefore makes
$\ker(G\to F)$ a line subbundle of $G$. This is the saturated line
inclusion encoded by the quadruple.

To relate these quadruples to the distilled parameters of
Section~\ref{subsec:solutions}, let
$(L\xrightarrow{i}E,\nabla_\lambda)$ be a fiberwise generically cyclic
triple of rank $n$.
Let~$c_i:\DD_\lambda^{\leq n-1}\otimes L\to E$ be its cyclic
morphism, $s_i=\det c_i$ its Wronskian section, and
$D_i$ its divisor. The proof of Proposition~\ref{prop:defect-flat}
shows that $D_i$ is relative Cartier with
$\deg D_i=\deg E-n\deg L+\binom n2(2g-2)$.
Define its Wronskian line bundle by
\begin{equation}\label{eq:cofactor-line-global}
 W=\det E\otimes\det(\DD_\lambda^{\leq n-2}\otimes L)^{-1}
   =\det E\otimes L^{1-n}K^{\binom{n-1}{2}}.
\end{equation}
Writing $c_i^{\leq n-2}$ for the restriction of the cyclic morphism,
the first $n-1$ cyclic columns define the alternating morphism
\[
 \det(\DD_\lambda^{\leq n-2}\otimes L)\otimes E
 \xrightarrow{\ (\wedge^{n-1}c_i^{\leq n-2})\wedge1\ }\det E
\]
and hence a morphism $q_0:E\to W$.
Thus $W\simeq LK^{1-n}(D_i)$, while $q_0$ need not be surjective.

For $k\geq0$, define $\iota_k:E\to J^k_\lambda W$ as the dual of
\begin{equation}\label{eq:cofactor-action-global}
 \PP_{\lambda,k}(W)=\DD_\lambda^{\leq k}\otimes W^\vee
 \xrightarrow{1\otimes q_0^\vee}
 \DD_\lambda^{\leq k}\otimes E^\vee\longrightarrow E^\vee,
\end{equation}
where the last morphism is the dual-connection action.
\label{def:cofactor}

Set
\[
 F=\im\iota_{n-2},\qquad G=\im\iota_{n-1}.
\]
To verify the determinant conditions~\eqref{eq:jet-fitting-divisors},
we use the following lemma.

\begin{lemma}
\label{lem:spencer-determinant}
Let $(E,\nabla_\lambda)$ be a rank-$n$ relative $\lambda$-connection
on $C_S$, and let $L,W$ be line bundles on $C_S$.
Let $i:L\to E$ and $\rho:E\to J^{n-1}_\lambda W$ be
$\OO_{C_S}$-linear morphisms. For $0\leq k<n$, write
$\rho_k:E\to J^k_\lambda W$ for the composite of $\rho$ with the
natural projection. Suppose
\[
 \Sp_{\lambda,k}\rho_k=(\rho_{k-1}\otimes1_K)\nabla_\lambda
 \quad(1\leq k<n),\qquad
 \rho i(L)\subset WK^{n-1}.
\]
Let $\kappa:L\to WK^{n-1}$ be the morphism induced by $\rho\circ i$,
and let $c_i:\DD^{\leq n-1}_\lambda\otimes L\to E$ be the cyclic
morphism associated with $i$. Then, as sections of
$(WL^{-1}K^{n-1})^{\otimes n}$,
\begin{equation}\label{eq:dual-cyclic-determinant}
 \det\rho\otimes\det c_i=\kappa^{\otimes n}.
\end{equation}
\end{lemma}
\begin{proof}
Choose a relative coordinate $z$ and local frames of $L,W$.
Write $D=\nabla_{\lambda,\partial_z}$ and let $s$ be the image under
$i$ of the chosen frame of $L$. In order and jet coordinates, the
matrix $M$ of $\rho c_i$ has entries
$M_{kj}=[\rho(D^js)]_k$ for $0\leq k,j<n$, where brackets denote
the indicated jet coordinate. Applying the displayed identity for the Spencer operator to
$D^js$ and taking the $k$th coordinate gives, by
\eqref{eq:spencer-dual-pairing},
\begin{subequations}\label{eq:jet-cyclic-symbols}
\begin{equation}\label{eq:jet-matrix-recurrence}
 M_{k+1,j}+M_{k,j+1}=\lambda\partial_z M_{kj}
 \qquad(0\leq k,j<n-1).
\end{equation}
The first column is $(0,\ldots,0,\kappa)^{\mathsf t}$ since
$\rho i(L)\subseteq WK^{n-1}$. Induction on $j$ therefore gives
\begin{equation}\label{eq:jet-matrix-antidiagonal}
 M_{kj}=0\quad(k+j<n-1),\qquad
 M_{n-1-j,j}=(-1)^j\kappa\quad(0\le j<n).
\end{equation}
\end{subequations}
On the graded lines of the order and jet filtrations, this entry is
$(-1)^j(\kappa\otimes1_{K^{-j}}):LK^{-j}\to WK^{n-1-j}$. Reversing the columns makes $M$
triangular; the reversal sign and product of diagonal signs are both
$(-1)^{\binom n2}$. Thus $\det M=\kappa^n$, giving
\eqref{eq:dual-cyclic-determinant} in $(WL^{-1}K^{n-1})^{\otimes n}$.
\end{proof}

\begin{remark}
Lemma~\ref{lem:spencer-determinant} does not require generic cyclicity.
We will use it in Lemma~\ref{lem:quadruple-partial-connection} to
establish generic cyclicity in the inverse construction.
\end{remark}

We now verify that the quadruple constructed from a saturated triple
is a saturated Hecke modification datum.

\begin{proposition}\label{prop:cofactor-jets}
For a fiberwise generically cyclic triple
$(L\xrightarrow{i}E,\nabla_\lambda)$, the maps
\eqref{eq:cofactor-action-global} have the following properties.
\begin{enumerate}
\item They commute with arbitrary base change and satisfy
\[
 \pi_k\iota_k=\iota_{k-1},\qquad
 \Sp_{\lambda,k}\iota_k=(\iota_{k-1}\otimes1_K)\nabla_\lambda\quad(k\geq1).
\]
\item The map $\iota_{n-1}$ is a relative lattice inclusion with
determinant divisor $(n-1)D_i$. Thus
$G=\im\iota_{n-1}\simeq E$.
\item If $i$ is a line subbundle, $\iota_{n-2}$ induces a relative
lattice inclusion $E/L\hookrightarrow J^{n-2}_\lambda W$ with
determinant divisor $(n-2)D_i$. Thus
$F=\im\iota_{n-2}\simeq E/L$. Consequently
$(W,D_i,F,G)$ is a saturated Hecke
modification datum.
\item On an arbitrary geometric fiber,
$\ker\iota_{n-2}$ is the saturation $E_1$ of $i(L)$, and the induced map
$E/E_1\to J^{n-2}_\lambda W$ has determinant divisor
$(n-2)D_i+D_b$, with $D_b$ as in Definition~\ref{def:colors}.
\end{enumerate}
\end{proposition}
\begin{proof}
In the coordinates of Lemma~\ref{lem:spencer-determinant}, write
$\iota_k(v)=(r_0(v),\ldots,r_k(v))$.
By \eqref{eq:cofactor-action-global}, $r_0=q_0$ and
\begin{equation}\label{eq:cofactor-row-recurrence}
 r_{j+1}(v)=\lambda\partial_z\bigl(r_j(v)\bigr)-r_j(Dv)
 \qquad(0\leq j<k).
\end{equation}
Hence $\pi_k\iota_k=\iota_{k-1}$, and
\eqref{eq:spencer-dual-pairing} gives, for $0\le j<k$,
\[
 \bigl[(\Sp_{\lambda,k}\iota_k(v))(\partial_z)\bigr]_j
 =\lambda\partial_z\bigl(r_j(v)\bigr)-r_{j+1}(v)
 =r_j(Dv)=[\iota_{k-1}(Dv)]_j .
\]
The exterior product defining $q_0$ and the relative derivative in the
recurrence commute with base change, proving~(i).

For $\rho=\iota_{n-1}$, alternation gives the first row of $M$
as $(0,\ldots,0,s_i)$ in these frames.
The recurrence for $M$ in \eqref{eq:jet-matrix-recurrence} is symmetric
in $k,j$. Starting from this row gives the first two identities below.
In \eqref{eq:dual-cyclic-determinant} the sign is then $(-1)^{n(n-1)}=1$;
cancelling $s_i$, which cuts out the relative Cartier divisor $D_i$,
gives the third:
\begin{equation}\label{eq:cofactor-top-determinant}
 \iota_{n-2}i=0,\qquad
 \kappa=\iota_{n-1}i=(-1)^{n-1}s_i,\qquad
 \det\iota_{n-1}=s_i^{\otimes(n-1)} .
\end{equation}
Here $\kappa$ takes values in $WK^{n-1}$.

If $i(L)$ is a subbundle, choose frames beginning with $i(L)$ in $E$
and $WK^{n-1}$ in $J^{n-1}_\lambda W$. For the induced map
$\bar\iota_{n-2}:E/L\to J^{n-2}_\lambda W$, the block matrix gives
\[
 [\iota_{n-1}]=
 \begin{pmatrix}\kappa&*\\0&\bar\iota_{n-2}\end{pmatrix},\qquad
 \Div(\det\bar\iota_{n-2})=(n-1)D_i-D_i=(n-2)D_i .
\]
In each square presentation the determinant ideal is the zeroth Fitting
ideal and annihilates the cokernel, which is therefore finite over $S$.
The map is injective on every geometric curve fiber, so
Lemma~\ref{lem:fiberwise-flatness} gives injectivity and $S$-flatness
of the cokernel. This proves~(ii) and, with~(i), the Hecke conditions
in~(iii).

On a geometric fiber $\iota_{n-2}$ kills the saturation $E_1$ of
$i(L)$ because its target is torsion free. Since $L\to E_1$ has
divisor $D_b$, the first diagonal block for $E_1$ has
divisor $D_i-D_b$. The same subtraction gives
$(n-2)D_i+D_b$ for the determinant on $E/E_1$.
The induced map on $E/E_1$ is therefore injective, giving~(iv).
\end{proof}

We now identify the quadruple induced by a saturated connection triple
$(L\xrightarrow{i}E,\nabla)$ at $\lambda=1$ with the local distilled
parameters defined in Section~\ref{subsec:solutions}.
Recall the quotient $q:E\to Q=E/E_{n-1}$.
Since $q_0|_{E_{n-1}}=0$, we have $q_0=j\circ q$ for a morphism
$j:Q\hookrightarrow W$.

By \eqref{eq:cofactor-line-global} and
$\det E\simeq\det E_{n-1}\otimes Q$, the determinant of the truncated
cyclic morphism $c_i^{\leq n-2}:\DD^{\leq n-2}_1\otimes L\to E_{n-1}$,
tensored with $Q$, gives $j$. The determinant calculation in the proof
of Proposition~\ref{prop:basepoints} gives
\[
 \Div(j)=\sum_{k=1}^{n-2}(n-1-k)\Div(\beta_k)
        =\sum_{k=1}^{n-1}(k-1)\Delta_k.
\]
Hence
\begin{equation}\label{eq:quotient-cofactor-factorization}
 Q\simeq W\left(-\sum_{k=1}^{n-1}(k-1)\Delta_k\right).
\end{equation}
The induced jet map $J_1^{n-1}(j)$ gives the following comparison.

\begin{corollary}
\label{cor:quotient-cofactor-jets}
For the saturated connection triple above, the local distilled parameters
of Theorem~\ref{thm:solution-coefficients} and the associated quadruple
$(W,D_i,F,G)$ determine each other.
\end{corollary}
\begin{proof}
\emph{(1) From distilled parameters to the quadruple.}
By Theorem~\ref{thm:solution-coefficients}, the local distilled parameters
determine $G_Q\subset J_1^{n-1}Q$. The quotient line bundle and defect
data determine $W$ and $j:Q\hookrightarrow W$ by
\eqref{eq:quotient-cofactor-factorization}, and $D_i$ by
Proposition~\ref{prop:basepoints}. Set
\begin{equation}\label{eq:quotient-cofactor-jet-map}
 G=J_1^{n-1}(j)(G_Q),\qquad F=\pi_{n-1}(G).
\end{equation}
Since $q_0=j\circ q$, the dual differential-operator action gives
$\iota_k=J_1^k(j)\tau_k$. Thus these are precisely the lattices of
the quadruple constructed in Proposition~\ref{prop:cofactor-jets}.

\emph{(2) From the quadruple to distilled parameters.}
The quadruple recovers $j(Q)=\im(G\to W)$. Together with the
identification with $Q$, this recovers $j$.
Since $J_1^{n-1}(j)$ is injective, we recover
$G_Q=\bigl(J_1^{n-1}(j)\bigr)^{-1}(G)$.
By Theorem~\ref{thm:solution-coefficients}, we obtain the inverse construction.
\end{proof}

\section{Moduli of distilled parameters}\label{sec:relative-moduli}
In this section, we construct the moduli spaces of distilled parameters of
$\lambda$-connection triples and study their geometry. We define these spaces
through Hecke modification data $(W,D,F,G)$ and identify them with moduli of
generically cyclic truncated connections. A twisted cotangent presentation of
truncated connections then shows that these spaces are smooth over
$\Aone_\lambda$ and carry relative symplectic forms. Finally, we recover the
defect divisors introduced in Section~\ref{sec:setup} from the Hecke
modification data and use the resulting stratification to prove that the
locus where the Wronskian divisor $D$ is reduced is open dense in every
Hodge fiber.

We work over $\Aone_\lambda$ with the rank and degree
conventions of Section~\ref{conv:base}; all stacks use the fppf
site over $\Aone_\lambda$.

\subsection{The distilled-parameter moduli problem}\label{subsec:intrinsic-moduli}
In Section~\ref{subsec:jets}, we interpreted the distilled parameters of
saturated connection triples in terms of Hecke modification data
(Corollary~\ref{cor:quotient-cofactor-jets}). We now allow generically cyclic
$\lambda$-connection triples whose line inclusion $i:L\to E$ need not be saturated.
In this subsection, we define the corresponding moduli problem for distilled
parameters over the Hodge family.

\begin{definition}[Hecke modification data]
\label{conv:residue-quadruple}\label{def:jet-moduli}
\begin{enumerate}[label=\textup{(\arabic*)}]
\item For $n\geq2$, let $\mathrm J_{n+1,d}$ be the moduli stack over
$\Aone_\lambda$ of quadruples $(W,D,F,G)$. Over $S\to\Aone_\lambda$,
$W$ is a line bundle on $C_S$, $D\subset C_S$ is a relative effective
Cartier divisor finite flat of degree $d$ over $S$, and
\[
 F\hookrightarrow J^{n-1}_\lambda W,\qquad G\hookrightarrow J^n_\lambda W
\]
are relative lattices satisfying
\begin{equation}\label{eq:jet-moduli-conditions}
 \begin{aligned}
 D_F&:=\Div\!\left(\det(F\hookrightarrow J^{n-1}_\lambda W)\right)=(n-1)D,
 &\qquad \pi_n(G)&=F,\\
 D_G&:=\Div\!\left(\det(G\hookrightarrow J^n_\lambda W)\right)=nD,
 &\qquad \Sp_{\lambda,n}(G)&\subset F\otimes K.
 \end{aligned}
\end{equation}
An isomorphism of quadruples is an isomorphism $W\xrightarrow{\sim}W'$
with $D=D'$ whose induced jet maps carry $F,G$ to $F',G'$.
Pullback is defined componentwise.

\item The projection $G\to F$ is surjective with line kernel.
Define the full substacks by the following conditions on relative
line bundle classes:
\[
 \mathrm{J}_{n+1,d}^{\GL_n}:\quad
 [\ker(G\to F)]=[L_{\mathrm{fix},S}K],\qquad
 \mathrm{J}_{n+1,d}^{\SL_n}:\quad [\det F]=[\OO_{C_S}].
\]
We refer to these equalities of relative line bundle classes as the \textbf{Picard conditions}.
Rigidifying the scalar automorphisms of $W$ gives
\[
 \DP_{\HM,\GL_n}^{d}=\mathrm{J}_{n+1,d}^{\GL_n}\sslash\Gm,
 \qquad
 \widetilde\DP_{\HM,\SL_n}^{d}=\mathrm{J}_{n+1,d}^{\SL_n}\sslash\Gm.
\]
For $T\in\Pic^0(C)[n]$, the action on representatives of
$\widetilde\DP_{\HM,\SL_n}^{d}$ is
$T\cdot(W,D,F,G)=(W\otimes T,\ D,\ F\otimes T,\ G\otimes T)$,
with the lattice inclusions transported via \eqref{eq:torsion-jet-iso}. Define the quotient stack
\begin{equation}\label{eq:sl-jet-quotient}
 \DP_{\HM,\SL_n}^{d}
 =\widetilde\DP_{\HM,\SL_n}^{d}/\Pic^0(C)[n].
\end{equation}
\end{enumerate}
\end{definition}

We first justify the torsion-line action in Definition~\ref{def:jet-moduli}.

\begin{lemma}\label{lem:torsion-line-connection}
For $T\in\Pic^0(C)[n]$, there is a unique $\lambda$-connection
$\nabla_{\lambda,T}$ inducing $\lambda\mathrm d$ on
$T^n\simeq\OO_C$, independent of the chosen isomorphism.
\end{lemma}
\begin{proof}
If a local frame $t$ satisfies $t^n\mapsto h$, the tensor-power rule
forces $\nabla_{\lambda,T}t=(\lambda/n)t\,\mathrm d\log h$.
This formula transforms as a $\lambda$-connection under a change of frame,
so it defines the required connection and proves uniqueness.
Changing $T^n\simeq\OO_C$ multiplies $h$ by a constant and leaves the
formula unchanged.
\end{proof}

Using \'etale local horizontal frames of $T$, we obtain canonical isomorphisms
\begin{equation}\label{eq:torsion-jet-iso}
 J_\lambda^k(W\otimes T)\simeq J_\lambda^kW\otimes T,\qquad k\geq 0,
\end{equation}
preserving the conditions in \eqref{eq:jet-moduli-conditions}.
Tensoring therefore defines the $\Pic^0(C)[n]$-action on
$\widetilde\DP_{\HM,\SL_n}^{d}$ described in Definition~\ref{def:jet-moduli}.

We next describe the conditions on $W$ imposed by
Definition~\ref{def:jet-moduli}.

\begin{lemma}\label{lem:jet-determinants}
For any quadruple $(W,D,F,G)\in\mathrm J_{n+1,d}(S)$, we have
\begin{equation}\label{eq:jet-kernel-sequence}
 0\longrightarrow WK^n(-D)\longrightarrow G
       \xrightarrow{\pi_n}F\longrightarrow0,
\end{equation}
and
\begin{equation}\label{eq:raised-line-constraints}
 \det F=W^nK^{\binom n2}(-(n-1)D),\qquad
 \det G=W^{n+1}K^{\binom{n+1}2}(-nD).
\end{equation}
The same formulas hold for the data of Definition~\ref{def:jet-datum},
with $n+1$ replaced by their rank.
\end{lemma}
\begin{proof}
The kernel of the surjection $G\to F$ is a line bundle contained
in $\ker\pi_n=WK^n$. Multiplicativity of determinants in
the resulting diagram of exact sequences gives its determinant
ideal by dividing the two ideals in \eqref{eq:jet-moduli-conditions}.
Since $D$ is Cartier, this ideal is $\OO(-D)$; hence its embedded
image is $WK^n(-D)$. The determinant formulas follow from
$\det J^k_\lambda W=W^{k+1}K^{k(k+1)/2}$.
\end{proof}

As a consequence, for a quadruple $(W,D,F,G)$ representing an object of
$\DP_{\HM,\GL_n}^{d}$, we have
$[W]=[L_{\mathrm{fix},S}K^{1-n}(D)]$.
For a quadruple representing an object of
$\widetilde\DP_{\HM,\SL_n}^{d}$, we have
\begin{equation}\label{eq:raised-root-constraint}
 [W]^n=[K^{-\binom n2}((n-1)D)].
\end{equation}

We next show that the distilled-parameter stack $\DP_{\HM,\mathsf G}^{d}$,
for $\mathsf G=\GL_n$ or $\SL_n$, is represented by a quasi-projective
scheme over $\Aone_\lambda$.

\begin{proposition}
\label{prop:raised-constraints}\label{prop:jet-inertia}
The inertia of $\mathrm{J}_{n+1,d}^{\GL_n}$ and
$\mathrm{J}_{n+1,d}^{\SL_n}$ is $\Gm$. Specifying
an isomorphism $\ker(G\to F)\simeq L_{\mathrm{fix},S}K$ removes it;
specifying $\det F\simeq\OO_{C_S}$ leaves $\mu_n$.
The action of $\Pic^0(C)[n]$ on
$\widetilde\DP_{\HM,\SL_n}^{d}$ is free.
\end{proposition}
\begin{proof}
Since $C$ is proper and geometrically connected,
$(\pi_S)_*\OO_{C_S}=\OO_S$ universally. Thus an automorphism of $W$
is multiplication by a unit from $S$, and its jet maps multiply by
the same unit. Such a scalar acts on the kernel by $c$ and on
$\det F$ by $c^n$. Finally $[W\otimes T]=[W]$ implies $T=\OO_C$
in $\Pic^0(C)[n]$, proving freeness.
\end{proof}

Thus the quotient stack in \eqref{eq:sl-jet-quotient} agrees with
the fppf sheaf quotient.

We define the support map by
\[
 \DP_{\HM,\mathsf G}^{d}\longrightarrow C^{[d]}\times \Aone_\lambda,\qquad
 (W,D,F,G)\longmapsto(D,\lambda).
\]
This map is well defined on families since the isomorphisms and quotient
actions in Definition~\ref{def:jet-moduli} preserve $D$. For $\SL_n$,
fixing $D$ determines $[W]^n$ by
\eqref{eq:raised-root-constraint}, leaving a choice of $[W]$.
We parameterize these choices as follows.

\begin{definition}[Root torsor for $\SL_n$]\label{def:root-cover}
Let $U_{n,d}$ be the scheme parameterizing pairs $(D,[W])$ satisfying
\[
 D\in C^{[d]},\qquad
 [W]^n=[K^{-\binom n2}((n-1)D)].
\]
The projection $U_{n,d}\to C^{[d]}$ sends $(D,[W])$ to $D$.
\end{definition}

\begin{proposition}\label{prop:root-cover}
If $n\mid d$, then $U_{n,d}\to C^{[d]}$ is a finite \'etale
$\Pic^0(C)[n]$-torsor.
\end{proposition}
\begin{proof}
The line bundle $K^{-\binom n2}((n-1)D)$ has degree
$(n-1)(d-n(g-1))$, which is divisible by $n$.
The $n$th-power map between the corresponding
Picard components is a finite \'etale $\Pic^0(C)[n]$-torsor
\cite[Tags~0BFG and~0BFH]{Stacks}. Pulling it back along
$D\mapsto[K^{-\binom n2}((n-1)D)]$ gives $U_{n,d}\to C^{[d]}$.
\end{proof}

\begin{proposition}
\label{prop:jet-moduli-representability}
The spaces $\DP_{\HM,\GL_n}^{d}$, $\widetilde\DP_{\HM,\SL_n}^{d}$,
and $\DP_{\HM,\SL_n}^{d}$ are quasi-projective schemes over $\Aone_\lambda$.
\end{proposition}
\begin{proof}
For $\GL_n$ work over $C^{[d]}\times \Aone_\lambda$ with $W=LK^{1-n}(\mathcal D)$,
where $\mathcal D$ is the universal divisor; for $\SL_n$ work over
$U_{n,d}\times \Aone_\lambda$ with $W$ pulled back from a normalized Poincar\'e
bundle. These choices impose the Picard conditions by
\eqref{eq:raised-line-constraints}. Changing $W$ by a line from
the base tensors both jet quotients by that line, so the choice
of representative disappears after $\Gm$-rigidification.
Both bases are projective over $\Aone_\lambda$, since $C^{[d]}$ is projective and
$U_{n,d}\to C^{[d]}$ is finite. The product of the relative Quot schemes
of $J^{n-1}_\lambda W$ and $J^n_\lambda W$, of respective quotient
lengths $(n-1)d$ and $nd$, is therefore projective over $\Aone_\lambda$
\cite[\S5.5]{NitsureQuot}.

On the open locus of locally free kernels $F,G$, the determinant
equalities $D_F=(n-1)D$, $D_G=nD$ are closed conditions, since the
symmetric powers of $C$ are separated. Put $Q_F=J^{n-1}_\lambda W/F$.
First require $G\xrightarrow{\pi_n}J^{n-1}_\lambda W\to Q_F$ to vanish;
then $G\xrightarrow{\Sp_{\lambda,n}}J^{n-1}_\lambda W\otimes K\to Q_FK$
is $\OO$-linear by Lemma~\ref{lem:jets}. Vanishing of each map is
closed: $Q_F$ is finite and flat over the base and $G$ is locally free.
Surjectivity of $G\to F$ is open. These locally closed subschemes
represent $\DP_{\HM,\GL_n}^{d}$ and $\widetilde\DP_{\HM,\SL_n}^{d}$.

Finally, $\Pic^0(C)[n]$ acts freely by
Proposition~\ref{prop:jet-inertia}, so its geometric quotient represents
$\DP_{\HM,\SL_n}^{d}$. This quotient is again quasi-projective
\cite[Corollary~3.46(2)]{ViehwegQP}, hence quasi-projective over the
affine base $\Aone_\lambda$.
\end{proof}

\subsection{Truncated connections and distilled parameters}
\label{subsec:partial-moduli}\label{subsec:residue-quadruples}
In this subsection, we identify the distilled-parameter moduli of
Section~\ref{subsec:intrinsic-moduli} with the moduli of generically cyclic
truncated $\lambda$-connections (Theorem~\ref{thm:partial-jet}). Using
prolongation and the construction of Section~\ref{subsec:jets}, we associate
to each generically cyclic truncated $\lambda$-connection a Hecke modification
datum as in Definition~\ref{def:jet-moduli}.

\begin{definition}\label{def:partial}
Let $i:L\to E$ be a morphism from a line bundle to a vector bundle on
$C_S$, nonzero on every geometric curve fiber. A \textbf{truncated $\lambda$-connection} on $i$ is a relative differential operator of order
at most one
\[
 \delta:E\longrightarrow(E/i(L))K,\qquad
 \delta(fs)=f\delta(s)+\lambda\bar p(s)\,\mathrm df,
\]
where $\bar p:E\to E/i(L)$ is the quotient map.
A \textbf{local lift} of $\delta$ is a $\lambda$-connection
$\nabla_\lambda:E\to EK$ on an open subset of $C_S$ satisfying
$(\bar p\otimes1_K)\nabla_\lambda=\delta$. We call $\delta$
\textbf{generically cyclic} if $C_S$ admits an open cover carrying local
lifts for which the cyclic morphism of Definition~\ref{def:triples}
is generically invertible on every geometric curve fiber.
\end{definition}
An isomorphism $(E,L,i,\delta)\to(E',L',i',\delta')$ consists of bundle
isomorphisms $u:E\xrightarrow{\sim}E'$ and $v:L\xrightarrow{\sim}L'$
satisfying $ui=i'v$ and $(\bar u\otimes1_K)\delta=\delta'u$, where
$\bar u:E/i(L)\xrightarrow{\sim}E'/i'(L')$ is induced by $u$.

Recall from Section~\ref{conv:base} that $\deg E=e$ and $\deg L=\ell$,
with $e=0$ for $\mathsf G=\SL_n$. Let
$\mathrm{TC}^{\mathrm{Pic}}_{\mathsf G,d}$ denote the stack of generically
cyclic truncated connections satisfying $[L]=[L_{\mathrm{fix},S}]$ for
$\mathsf G=\GL_n$, or $[\det E]=[\OO_{C_S}]$ for $\mathsf G=\SL_n$.
By Lemma~\ref{lem:torsion-line-connection}, $\Pic^0(C)[n]$ acts naturally
on $\mathrm{TC}^{\mathrm{Pic}}_{\SL_n,d}$ by tensoring with torsion line
bundles equipped with their canonical $\lambda$-connections. Define
\[
 \DP_{\TC,\GL_n}^{d}=\mathrm{TC}^{\mathrm{Pic}}_{\GL_n,d}\sslash\Gm,
 \qquad
 \widetilde\DP_{\TC,\SL_n}^{d}
       =\mathrm{TC}^{\mathrm{Pic}}_{\SL_n,d}\sslash\Gm,
 \qquad
 \DP_{\TC,\SL_n}^{d}
       =\widetilde\DP_{\TC,\SL_n}^{d}/\Pic^0(C)[n].
\]
Here $\Gm$ consists of simultaneous scalar automorphisms of $E$ and $L$.
The Picard-class conditions, rigidifications, and quotient by $\Pic^0(C)[n]$
follow the conventions of Definition~\ref{def:jet-moduli}. The data
$(E,L,i,\delta)$ satisfy fppf descent, and generic cyclicity is local
on the base. This gives $\mathrm{TC}^{\mathrm{Pic}}_{\mathsf G,d}$ its
stack structure. The quotient $E/i(L)$ is allowed to have torsion, since $i$ need
not be saturated.

We define $\mathrm{TC}^{\mathrm{triv}}_{\mathsf G,d}$ by specifying an
identification $L\simeq L_{\mathrm{fix},S}$ for $\mathsf G=\GL_n$, or
$\epsilon:\det E\simeq\OO_{C_S}$ for $\mathsf G=\SL_n$, as in
Definition~\ref{def:triples}. Isomorphisms are required to preserve
the specified identification. Forgetting this identification gives
a morphism $\mathrm{TC}^{\mathrm{triv}}_{\mathsf G,d}\to
\mathrm{TC}^{\mathrm{Pic}}_{\mathsf G,d}$. Composing with $\Gm$-rigidification and, for $\mathsf G=\SL_n$, the quotient by
$\Pic^0(C)[n]$ gives a morphism
$\mathrm{TC}^{\mathrm{triv}}_{\mathsf G,d}\to\DP_{\TC,\mathsf G}^{d}$.

We first record some elementary properties concerning changes of a
local lift of a truncated connection. These properties will ensure
that the finite operator constructed in
Section~\ref{sec6:forward-construction} is independent of the lift.

\begin{lemma}\label{lem:change-of-lift}
Let $E$ be a vector bundle of rank $n$ on an open subset $U\subset C_S$,
let $s\in\Gamma(U,E)$, and let $\psi:E\to K$ be $\OO_U$-linear.
Suppose that two $\lambda$-connections satisfy
$\nabla'_\lambda=\nabla_\lambda+s\psi$. Fix a relative coordinate $z$ on $U$.
\begin{enumerate}
\item For every $k\geq0$, there are regular functions $c_{kj}$ such that
\[
 (\nabla'_{\lambda,\partial_z})^ks
 = (\nabla_{\lambda,\partial_z})^ks
   +\sum_{j<k}c_{kj}(\nabla_{\lambda,\partial_z})^js.
\]
Consequently, the cyclic submodules generated through any given order
are the same, and the determinants of the first $n$ cyclic columns
are equal.
\item For every local covector $\varpi\in\Gamma(U,E^\vee)$, we have
\[
 \nabla_\lambda^{\prime\vee}\varpi
   =\nabla_\lambda^\vee\varpi-\varpi(s)\psi.
\]
For $k\geq0$, if $((\nabla_{\lambda,\partial_z}^\vee)^j\varpi)(s)=0$
for $0\leq j<k$, then
\[
 (\nabla_{\lambda,\partial_z}^{\prime\vee})^j\varpi
   =(\nabla_{\lambda,\partial_z}^\vee)^j\varpi,
 \qquad 0\leq j\leq k.
\]
\end{enumerate}
\end{lemma}
\begin{proof}
Let $\psi_z:E\to\OO_U$ be contraction of $\psi$ with
$\partial_z$. The first formula is immediate for $k=0$. If it holds
for $k$, the Leibniz rule gives
\[
\begin{aligned}
(\nabla'_{\lambda,\partial_z})^{k+1}s
={}&(\nabla_{\lambda,\partial_z})^{k+1}s
 +\psi_z\bigl((\nabla_{\lambda,\partial_z})^ks\bigr)s\\
&+\sum_{j<k}\bigl[
 \lambda(\partial_zc_{kj})(\nabla_{\lambda,\partial_z})^js
 +c_{kj}(\nabla_{\lambda,\partial_z})^{j+1}s\bigr]\\
&+\sum_{j<k}c_{kj}\psi_z\bigl((\nabla_{\lambda,\partial_z})^js\bigr)s.
\end{aligned}
\]
Every additional term has order at most $k$, proving the induction.
The change between the two lists of cyclic columns is triangular
with diagonal entries $1$, which proves (i).

For a section $v$ of $E$, the defining dual connection satisfies
\[
 \langle\nabla_\lambda^{\prime\vee}\varpi,v\rangle
 =\lambda\,\mathrm d\langle\varpi,v\rangle
   -\langle\varpi,\nabla_\lambda v\rangle-\varpi(s)\psi(v).
\]
This gives the dual formula. Under the stated vanishing hypothesis,
contract it with $\partial_z$ and apply it successively to
$\varpi,\nabla_{\lambda,\partial_z}^\vee\varpi,\ldots$ to obtain (ii).
\end{proof}

\begin{lemma}\label{lem:partial-lifts}
Every truncated connection $(E,L,i,\delta)$ admits local $\lambda$-connection lifts,
unique up to adding $i\psi$, with $\psi\in\sHom(E,L)K$.
Generic cyclicity is independent of the lift. In the generically cyclic
case, the Wronskian divisor $D_i$ of Definition~\ref{def:wronskian}
is also independent of the lift.
\end{lemma}
\begin{proof}
For existence, choose a local frame of $E$. The Leibniz rule makes
$\delta-\lambda\bar p\,\mathrm d$ an $\OO_{C_S}$-linear map.
Since $E$ is locally free, it lifts locally through
$EK\twoheadrightarrow(E/i(L))K$ to a map $A:E\to EK$.
Then $\nabla_\lambda=\lambda\mathrm d+A$ is a local lift.

Two lifts have the same symbol and project to $\delta$, so their
difference is an $\OO_{C_S}$-linear map into $i(L)K$.
Thus the lift is unique up to adding $i\psi$.

Finally, Lemma~\ref{lem:change-of-lift}, applied to $s=i(l)$,
shows that this change preserves the cyclic spans and their
Wronskian. Thus the local Wronskian divisors agree on overlaps.
Lemma~\ref{lem:fiberwise-flatness} also makes $E/i(L)$ flat
over $S$, so the quotient and the identity $\bar p\nabla_\lambda=\delta$
are preserved by arbitrary base change.
\end{proof}

\paragraph{The projection from triples.}
The global operator $\bar p\nabla_\lambda$ has the required symbol,
and $\nabla_\lambda$ itself verifies cyclicity. Thus
\[
 \TT_{\mathsf G,d}\xrightarrow{\rho_{\mathsf G}^{\mathrm{triv}}}
 \mathrm{TC}^{\mathrm{triv}}_{\mathsf G,d}\longrightarrow\DP_{\TC,\mathsf G}^{d},\qquad
 (i:L\to E,\nabla_\lambda)\longmapsto(E,L,i,\bar p\nabla_\lambda)
\]
defines a morphism of stacks; denote its composite by $\rho_{\mathsf G}$.
Lemma~\ref{lem:partial-lifts} shows that this map preserves the
Wronskian divisor.

\begin{remark}
The Leibniz rule in Definition~\ref{def:partial} gives a uniform
description over $\Aone_\lambda$. At $\lambda=0$, $\delta$ is an
$\OO_{C_S}$-linear truncated Higgs field. Its local Higgs lifts differ
by $i\psi$, and Remark~\ref{lem:rank-one} shows that these changes
preserve the BA subscheme in $T^*C_S$. This connects the projected operator
with the Baker--Akhiezer construction of Section~\ref{sec:ba};
Theorem~\ref{sec6:higgs-specialization} identifies the resulting
parameter map with the Baker--Akhiezer map.

Unlike full connections, truncated connections can occur in nonzero degree
for every $\lambda$. In rank two, take $L=K^{-1}$, $E=K^{-1}\oplus\OO_C$,
let $i$ include the first summand, and choose $0\ne b\in H^0(C,K^2)$.
Then
\[
 \delta(u,f)=b(u)+\lambda\,\mathrm df
\]
is generically cyclic because $\delta i=b$, while $\deg E=2-2g$.
\end{remark}

\begin{theorem}[Truncated connections and Hecke modifications]
\label{thm:partial-jet}\label{prop:triples-to-jet-moduli}
For $\mathsf G=\GL_n$ or $\SL_n$, the following constructions are over
$\Aone_\lambda$ and commute with arbitrary base change.
\begin{enumerate}
\item There is an equivalence of stacks
\[
 \mathrm{TC}^{\mathrm{Pic}}_{\mathsf G,d}
 \simeq\mathrm J_{n+1,d}^{\mathsf G},
 \qquad F\simeq E,\quad \ker(G\to F)\simeq LK.
\]
The divisor $D$ in the Hecke datum $(W,D,F,G)$ equals the Wronskian
divisor $D_i$ of the corresponding truncated connection. This induces
an equivalence
\begin{equation}\label{eq:partial-jet-equivalence}
 \DP_{\TC,\mathsf G}^{d}\simeq\DP_{\HM,\mathsf G}^{d}
\end{equation}
preserving the Wronskian divisor.
\item We define the following morphism of stacks by composition:
\[
 q_{\HM,\mathsf G}:\quad
 \TT_{\mathsf G,d}
 \xrightarrow{\rho_{\mathsf G}}\DP_{\TC,\mathsf G}^{d}
 \xrightarrow[\textup{(i)}]{\sim}\DP_{\HM,\mathsf G}^{d}.
\]
It assigns to a triple $(i:L\to E,\nabla_\lambda)$ the Hecke datum
$(W,D,F,G)$ associated with the truncated connection
$(E,L,i,\bar p\nabla_\lambda)$.
\end{enumerate}
\end{theorem}

The proof of (i) has three geometric steps. Prolongation allows us
to extend the construction of Section~\ref{subsec:jets} to nonsaturated
line inclusions. Applying the construction of
\eqref{eq:cofactor-line-global}--\eqref{eq:cofactor-action-global}
to local lifts of the prolonged truncated connection gives the Hecke
modification datum $(W,D,F,G)$. Conversely, the jet projection $\pi_n$
of Lemma~\ref{lem:jets} and the Spencer operator $\Sp_{\lambda,n}$
defined in \eqref{eq:spencer-dual-pairing} recover the line inclusion
map and its truncated connection. We verify the two composites before
passing to the Picard conditions and quotients.

The idea is to replace the possibly nonsaturated inclusion by a genuine
line subbundle of a bundle of rank one higher. The original inclusion is
then recovered from the restriction of the new truncated connection to
this subbundle.

\begin{definition}[Prolongation]\label{def:prolongation}
For a truncated connection $(E,L,i,\delta)$, let $\pi:J^1_\lambda E\to E$
be the jet projection and $\kappa:EK\hookrightarrow J^1_\lambda E$
the inclusion of its kernel (Lemma~\ref{lem:jets}). Set
\begin{equation}\label{eq:triple-prolongation}
 \Pi_\delta=\delta\pi-(\bar p\otimes1_K)\Sp_{\lambda,1},\qquad
 E^+=\ker\Pi_\delta,\qquad L^+=LK,
 \qquad \delta^+=\Sp_{\lambda,1}|_{E^+}.
\end{equation}
The composite $\kappa\circ(i\otimes1_K)$ gives the inclusion
$L^+=LK\hookrightarrow E^+$.
For a triple, take $\delta=\bar p\nabla_\lambda$.
\end{definition}

The construction works for all $\lambda$ and does not require a global
connection lift on $E^+$. Prolongation gives an equivalence between
generically cyclic truncated connections $(E,L,i,\delta)$ of rank $n$
and generically cyclic truncated connections $(E^+,L^+,\delta^+)$ of
rank $n+1$, where $L^+\hookrightarrow E^+$ is a line subbundle and
$\delta^+:E^+\to(E^+/L^+)K$. It preserves the Wronskian divisor.

\begin{proposition}\label{prop:prolongation}
We recover the truncated connection $(E,L,i,\delta)$ from the prolonged
data $(E^+,L^+,\delta^+)$ by
\begin{equation}\label{eq:inverse-prolongation}
 E=E^+/L^+,\qquad L=L^+K^{-1},\qquad
 i=-(\delta^+|_{L^+})\otimes1_{K^{-1}},\qquad
 \delta p=(\bar p\otimes1_K)\delta^+,
\end{equation}
where $p:E^+\twoheadrightarrow E$ and $\bar p:E\twoheadrightarrow E/i(L)$
are the quotient maps. These constructions apply in arbitrary degrees
and, together with their inverse identifications, commute with
arbitrary base change.
\end{proposition}

For the moduli stacks of Definition~\ref{def:partial}, the quotient
$E=E^+/L^+$ must have degree $e$ and the source line $L=L^+K^{-1}$
must have degree $\ell$. The additional condition is $[L]=[L_{\mathrm{fix},S}]$
for $\GL_n$ and $[\det E]=[\OO_{C_S}]$ for $\SL_n$.

\begin{proof}
We check the two constructions against the description of the
prolongation as a subsheaf of $J^1_\lambda E$ in \eqref{eq:triple-prolongation}.

\emph{1. Prolongation.}
Choose a local lift $\nabla=\lambda\partial_z+A$ of $\delta$
(Lemma~\ref{lem:partial-lifts}), using $\mathrm dz$ to trivialize $K$.
In jet coordinates \eqref{eq:spencer-dual-pairing} gives
\[
 \Pi_\delta(u,v)=\bar p(Au+v),\qquad
 \ker\Pi_\delta=\{(u,-Au+i\,t):u\in E,\ t\in LK\}.
\]
Thus $\Pi_\delta$ is $\OO_{C_S}$-linear, and $E^+\simeq E\oplus LK$
locally, since $i$ is injective as a sheaf map. In these parameters
$p(u,t)=u$ and $\delta^+(u,t)=\nabla u-i\,t$, so
\begin{equation}\label{eq:prolongation-exact}
 0\longrightarrow LK\longrightarrow E^+\xrightarrow{p}E
 \longrightarrow0,\qquad
 \delta^+|_{LK}=-(i\otimes1_K).
\end{equation}
For the Wronskian, take the local lift
$\nabla^+=\lambda\partial_z+
\left(\begin{smallmatrix}A&-i\\0&0\end{smallmatrix}\right)$.
For a local frame $l$ of $L$, put $s=i(l)$ and $s^+=(0,1)$.
Then $(\nabla^+)^ks^+=(-\nabla^{k-1}s,0)$ for $k\ge1$, so expansion
along the first column gives
\begin{equation}\label{eq:prolonged-cyclic-columns}
 \det(s^+,\nabla^+s^+,\ldots,(\nabla^+)^ns^+)
 =\det(s,\nabla s,\ldots,\nabla^{n-1}s).
\end{equation}
Hence the original and prolonged truncated connections are generically
cyclic simultaneously. If they are generically cyclic, they have the
same Wronskian divisor.

\emph{2. The quotient.}
Starting with $(E^+,L^+,\delta^+)$, put $E=E^+/L^+$ and let $p$
be the quotient. Since $p(L^+)=0$, $\delta^+|_{L^+}$ is linear and
defines $i:L=L^+K^{-1}\to E$ by \eqref{eq:inverse-prolongation}.
If $i$ vanished at the generic point of a geometric curve fiber, a
local lift of $\delta^+$ would preserve $L^+$ there, contrary to
cyclicity. As $\delta^+(L^+)=i(L)K$, the composite
$E^+\xrightarrow{\delta^+}EK\to(E/i(L))K$ kills $L^+$ and descends
to a truncated connection $\delta$ on $E$, with the induced Leibniz rule.

\emph{3. The constructions are inverse.}
Starting with $(E,L,i,\delta)$, quotienting \eqref{eq:prolongation-exact}
by $LK$ returns $E$, and $(LK)K^{-1}=L$. The restriction
$-\delta^+|_{LK}=i\otimes1_K$ returns $i$. The descended operator is
$\delta$, since $(\bar p\otimes1_K)\delta^+=\delta p$ on $\ker\Pi_\delta$
by definition.

Conversely, start with $(E^+,L^+,\delta^+)$. Let $j^1_\lambda$ be the
first jet operator and define
\begin{equation}\label{eq:prolongation-comparison}
 b:E^+\longrightarrow J^1_\lambda E,\qquad
 b(x)=j^1_\lambda(p(x))-\kappa(\delta^+(x)).
\end{equation}
In a local splitting $h:E\to E^+$ with $\delta^+h=\lambda\partial_z+A$,
this reads $b(h(u)+t)=(u,-Au+i\,t)$ for $t\in L^+=LK$.
Thus $b$ is $\OO_{C_S}$-linear and identifies $E^+$ locally with
$\ker\Pi_\delta\subset J^1_\lambda E$ by the parametrization of Step~1.

We check that this identification preserves the truncated connection.
By \eqref{eq:spencer-dual-pairing} and Lemma~\ref{lem:jets},
\[
 \Sp_{\lambda,1}j^1_\lambda=0,\qquad
 \Sp_{\lambda,1}\kappa=-\mathrm{id}_{EK},\qquad \pi b=p.
\]
Consequently,
\[
 \Sp_{\lambda,1}b=\delta^+,\qquad
 \Pi_\delta b=\delta p-(\bar p\otimes1_K)\delta^+=0,
\]
where the last equality is the descent of $\delta^+$ in Step~2.

For a section $t$ of the distinguished line $L^+=LK$, \eqref{eq:inverse-prolongation} gives
$b(t)=-\kappa(\delta^+(t))=\kappa((i\otimes1_K)t)$, the distinguished
inclusion of $LK$ in $\ker\Pi_\delta$. Thus $b$ induces the identity
on $LK$, and also on $E$ since $\pi b=p$. Comparing
$0\to L^+\to E^+\xrightarrow{p}E\to0$ with \eqref{eq:prolongation-exact}
for $\ker\Pi_\delta$ now shows that $b$ is an isomorphism.
As $\Sp_{\lambda,1}b=\delta^+$, this recovers the given truncated
connection; \eqref{eq:prolonged-cyclic-columns} gives cyclicity of
its quotient.

These identifications are natural under pullback. Jets and the Spencer
map commute with pullback (Lemma~\ref{lem:jets}), as does the quotient
by the subbundle $L^+$. Since $\Pi_\delta\kappa=\bar p\otimes1_K$ is
surjective and $(E/i(L))K$ is $S$-flat
(Lemma~\ref{lem:fiberwise-flatness}), formation of $\ker\Pi_\delta$
also commutes with arbitrary base change.
\end{proof}

By Proposition~\ref{prop:prolongation}, $L^+=LK$ is a line subbundle
of $E^+$, so we can apply the construction of
\eqref{eq:cofactor-line-global}--\eqref{eq:cofactor-action-global}
to local lifts of $\delta^+$. We now show that the resulting maps
$q_0$ and $\iota_k$, for $k\le n$, are independent of these lifts,
so that the Hecke modification datum depends only on $(E,L,i,\delta)$.

\begin{proposition}
\label{prop:triples-to-jets}\label{lem:partial-cofactor}
For a generically cyclic rank-$n$ truncated connection, form its
prolongation and put
\begin{equation}\label{eq:prolonged-cofactor-line}
 W=\det E^+\otimes(L^+)^{-n}K^{\binom n2}
   \simeq\det E\otimes L^{1-n}K^{\binom{n-1}{2}}.
\end{equation}
The morphism $q_0$ and the maps
$\iota_k:E^+\to J^k_\lambda W$ of \eqref{eq:cofactor-action-global},
formed using local lifts of $\delta^+$, are independent of those
lifts for $k\leq n$. They give the Hecke modification datum
\[
 D=D_i,\qquad G=\im\iota_n\simeq E^+,
 \qquad F=\im\iota_{n-1}\simeq E,\qquad \ker(G\to F)\simeq LK.
\]
This defines a functor on families, compatible with arbitrary base change.
For a triple, take $\delta=\bar p\nabla_\lambda$; its Hecke datum
therefore depends only on this projected operator.
\end{proposition}
\begin{proof}
By Proposition~\ref{prop:prolongation}, the prolonged line is a subbundle
with Wronskian divisor $D_i$. For each local lift of $\delta^+$,
Proposition~\ref{prop:cofactor-jets} in rank $n+1$ gives, compatibly
with pullback, the Hecke lattices $G\simeq E^+$, $F\simeq E$ with
projection $p:E^+\to E$. Its kernel $LK$ and the determinant formula
\eqref{eq:prolonged-cofactor-line} follow from \eqref{eq:prolongation-exact}.

To compare two lifts, choose the same coordinate and frame of $W$,
and write $D=\nabla^+_{\lambda,\partial_z}$ and $D'=D+s\psi$,
where $s$ generates $L^+$ and $\psi:E^+\to\OO$ is $\OO$-linear.
Let $r_j,r'_j$ denote their jet components. By Lemma~\ref{lem:change-of-lift}(i),
each cyclic column changes by a combination of the preceding ones.
Thus their first $n$ columns have the same wedge and $r'_0=r_0$.
For the fixed lift $D$, \eqref{eq:cofactor-top-determinant} gives
$\iota_{n-1}(s)=0$, so $r_j(s)=0$ for $j<n$.
The component recurrence in the proof of
Proposition~\ref{prop:cofactor-jets} now gives
\[
 r'_j=r_j\quad\Longrightarrow\quad
 r'_{j+1}-r_{j+1}=-r_j(s)\psi=0\qquad(j<n).
\]
The jet maps through order $n$ thus agree on overlaps and define the
claimed functor. At order $n+1$ the difference can be nonzero: in the frame of $W$ induced
by \eqref{eq:prolonged-cofactor-line}, $r_n(s)=(-1)^n\det(s,Ds,\ldots,D^ns)$
by \eqref{eq:cofactor-top-determinant}.
\end{proof}

For the inverse functor we restrict $\Sp_{\lambda,n}$ to $\ker(G\to F)$
to recover $i$. Lemma~\ref{lem:spencer-determinant} will give cyclicity.

\begin{lemma}
\label{lem:quadruple-partial-connection}
Given $(W,D,F,G)$, put
$L^+=\ker(G\to F)=WK^n(-D)$ and
$\delta^+=\Sp_{\lambda,n}|_G$. Define
\begin{equation}\label{eq:quadruple-recovery}
 E=F,\qquad L=L^+K^{-1},\qquad
 i=-\delta^+|_{L^+}\otimes K^{-1},\qquad
 \delta(\pi_n g)=\overline{\delta^+(g)}\in(E/i(L))K.
\end{equation}
Then $i$ is injective on every geometric curve fiber, and $\delta$
is a generically cyclic truncated connection with Wronskian divisor $D$.
These formulas define a functor on families compatible with arbitrary
base change.
\end{lemma}
\begin{proof}
The Hecke condition $\Sp_{\lambda,n}(G)\subset FK$ already gives a
truncated connection on $G$: its quotient is $F=G/L^+$ by
\eqref{eq:jet-kernel-sequence}, and the restricted operator satisfies
\[
 \delta^+=\Sp_{\lambda,n}|_G:G\longrightarrow FK,\qquad
 \delta^+(fg)=f\delta^+(g)+\lambda\pi_n(g)\,\mathrm df .
\]
To apply Proposition~\ref{prop:prolongation} in reverse, it suffices to
show that its Wronskian cuts out $D$.

Let $c:\DD_\lambda^{\le n}\otimes L^+\to G$ be the cyclic map of a
local lift $\nabla^+$. For the inclusion $\rho:G\hookrightarrow J^n_\lambda W$,
$\Sp_{\lambda,n}\rho=(\rho_{n-1}\otimes 1_K)\nabla^+$ because
$\nabla^+$ projects to $\delta^+$. Truncation gives the same equality
at every order $1\le k<n$.
With $\kappa:L^+=WK^n(-D)\hookrightarrow WK^n$ its restriction,
Lemma~\ref{lem:spencer-determinant} gives
\begin{equation}\label{eq:inverse-jet-wronskian}
 \det\rho\otimes\det c=\kappa^{\otimes(n+1)},\qquad
 \Div(\det c)=(n+1)D-nD=D.
\end{equation}
Indeed, if $f$ locally cuts out $D$, then $\kappa$ and $\det\rho$
are $f$ and $f^n$ up to units, since $D_G=nD$. Cancelling the
non-zero-divisor $f^n$ gives $(\det c)=(f)$ on $C_S$. In particular
$c$ is generically invertible on each curve fiber.

Proposition~\ref{prop:prolongation} now gives
\eqref{eq:quadruple-recovery}: reducing $\delta^+$ modulo $i(L)K$
induces a truncated connection on $F$ with the same Wronskian divisor $D$. Since $\Sp_{\lambda,n}|_{WK^n}$ is minus the inclusion
$WK^n\hookrightarrow J^{n-1}_\lambda W\otimes K$, the composite $L\xrightarrow{i}F
\hookrightarrow J^{n-1}_\lambda W$ is
$WK^{n-1}(-D)\hookrightarrow WK^{n-1}\hookrightarrow J^{n-1}_\lambda W$,
fiberwise injective because $D$ is relative Cartier.
Spencer and this quotient construction commute with pullback by
Lemma~\ref{lem:jets} and Proposition~\ref{prop:prolongation}.
\end{proof}

Proposition~\ref{prop:triples-to-jets} constructs a Hecke modification
datum $(W,D,F,G)$ from a generically cyclic truncated connection
$(E,L,i,\delta)$, and Lemma~\ref{lem:quadruple-partial-connection}
gives a construction in the reverse direction. We now complete the
proof of Theorem~\ref{thm:partial-jet}.

\begin{proof}[Proof of Theorem~\ref{thm:partial-jet}]
It remains to identify the two composites naturally with the identity,
including the given inclusions into the jet bundles. We then verify
the degree and Picard conditions and descend through $\Gm$-rigidification and, for $\SL_n$, the quotient by $\Pic^0(C)[n]$.

\emph{1. Recovery of the truncated connection.}
Under $G\simeq E^+$ and $F\simeq E$, the operator
$\Sp_{\lambda,n}|_G$ is $\delta^+$ by Proposition~\ref{prop:cofactor-jets}(i)
applied to a local lift.
Proposition~\ref{prop:prolongation} therefore recovers
$(E,L,i,\delta)$. Its global comparison map
\eqref{eq:prolongation-comparison} is natural, so this is an
identification of functors, including their action on morphisms.

\emph{2. Recovery of the embedded Hecke data.}
Start with $(W,D,F,G)$ and use
Lemma~\ref{lem:quadruple-partial-connection}. The comparison map
\eqref{eq:prolongation-comparison} identifies the prolongation of the
recovered truncated connection with $(G,L^+,\delta^+)$. Applying
\eqref{eq:cofactor-line-global}--\eqref{eq:cofactor-action-global}
to local lifts of $\delta^+$ gives a line bundle $W'$ and maps
$\iota_k:G\to J^k_\lambda W'$ for $0\le k\le n$, independent of the
lifts by Proposition~\ref{prop:triples-to-jets}. We show that these
maps recover the given inclusions into the jet bundles.

Put $m=n+1$ and $I=\OO_{C_S}(-D)$. By
\eqref{eq:jet-kernel-sequence}--\eqref{eq:raised-line-constraints}, the given
kernel and determinant inclusions induce canonical identifications
\[
 L^+\simeq WK^{m-1}\otimes I,\qquad
 \det G\simeq W^mK^{\binom m2}\otimes I^{m-1}.
\]
Thus the line bundle defined by \eqref{eq:cofactor-line-global} satisfies
\[
 W'=\det G\otimes(L^+)^{1-m}K^{\binom{m-1}{2}}
 \simeq W^mK^{\binom m2}I^{m-1}
       \otimes(WK^{m-1}I)^{1-m}K^{\binom{m-1}{2}}
 \simeq W.
\]
Let $\theta:W'\xrightarrow{\sim}W$ be $(-1)^{m-1}$ times this
isomorphism. Write $\rho:G\hookrightarrow J^{m-1}_\lambda W$ for
the given inclusion and $q:G\to W$ for its zeroth projection. Let
$q_0:G\to W'$ be the map defined by \eqref{eq:cofactor-action-global}
with $k=0$. As in the proof of
Lemma~\ref{lem:quadruple-partial-connection}, let
$\kappa:L^+\hookrightarrow WK^{m-1}$ be the restriction of $\rho$,
and let $c:\DD_\lambda^{\le m-1}\otimes L^+\to G$ be the cyclic
morphism of a local lift.

Away from $D$, the first row of \eqref{eq:jet-matrix-antidiagonal}
shows that $q$ vanishes on the first $m-1$ cyclic columns and takes the
last to $(-1)^{m-1}\kappa$ in local frames. By the alternating
construction preceding \eqref{eq:cofactor-action-global}, $q_0$
vanishes on the same columns. Under the displayed isomorphism
$(-1)^{m-1}\theta:W'\to W$, its value on the last column is
$(\det\rho)\kappa^{1-m}\det c=\kappa$ by
\eqref{eq:dual-cyclic-determinant}. These columns form a basis off
$D$ by \eqref{eq:inverse-jet-wronskian}. Thus $\theta q_0=q$ there
and hence everywhere, since $D$ is Cartier and $\sHom(G,W)$ is
locally free.

After identifying the target lines by $\theta$, the two jet maps
have the same zeroth component. For a fixed local lift on $G$, they
satisfy the Spencer identities established in
Lemma~\ref{lem:quadruple-partial-connection} and
Proposition~\ref{prop:cofactor-jets}(i), respectively. In a common
local frame of $W$, the recurrence \eqref{eq:cofactor-row-recurrence}
therefore identifies all their components, recovering $F,G$ with
their specified inclusions.

\emph{3. Moduli conditions and descent.}
The inverse identifications preserve the Picard conditions because
$F=E$ and $L^+=LK$. They also give the required degrees:
for $\GL_n$,
$[\det E]=[L_{\mathrm{fix},S}^nK^{-\binom n2}(D)]$ has degree
$n\ell-\binom n2(2g-2)+d=e$; for $\SL_n$,
\eqref{eq:raised-root-constraint} gives
$\deg L=(\binom n2(2g-2)-d)/n=\ell$.
Thus the functors restrict to the prescribed stacks. Under
$L^+\simeq LK$, tensoring a specified $L\simeq L_{\mathrm{fix},S}$ with $K$
gives $\ker(G\to F)\simeq L_{\mathrm{fix},S}K$; under $F\simeq E$, a specified
$\det E\simeq\OO_{C_S}$ gives $\det F\simeq\OO_{C_S}$.

Simultaneous scalars on $E,L$ act by the same scalars on $W$.
Tensoring with $T\in\Pic^0(C)[n]$, using the connection of
Lemma~\ref{lem:torsion-line-connection} and the isomorphisms \eqref{eq:torsion-jet-iso},
tensors $E^+,L^+$ and $W$ by $T$ and intertwines all jet maps. The equivalence therefore
descends through $\Gm$-rigidification and then through the
quotient by $\Pic^0(C)[n]$. The constructions and inverse identifications
commute with arbitrary base change by the preceding results.
For a triple the forward functor applies to $\delta=\bar p\nabla_\lambda$;
this gives precisely the composite in \textup{(ii)}.
\end{proof}

\subsection{Twisted cotangent description and smoothness}
\label{subsec:residue-basic-geometry}
In this subsection, we prove that the moduli stack
$\mathrm{TC}^{\mathrm{triv}}_{\mathsf G,d}$ of generically cyclic truncated
$\lambda$-connections is smooth over $\Aone_\lambda$ and carries a
relative symplectic form. We identify it with a classical open substack
of a derived twisted cotangent stack and obtain the form by restricting
its canonical $0$-shifted symplectic structure
(Theorem~\ref{prop:pc-truncation}). Through the equivalence of
Theorem~\ref{thm:partial-jet}, this form descends to the distilled-parameter
spaces of Section~\ref{subsec:intrinsic-moduli}, which are smooth and
quasi-projective over $\Aone_\lambda$
(Propositions~\ref{prop:jet-moduli-representability} and~\ref{prop:residue-smoothness}).

Write $\Bun^e_{\mathsf G}(C)$ for the stack of rank-$n$, degree-$e$
bundles on $C$; for $\SL_n$ we take $e=0$ and specify a determinant
trivialization.

\begin{definition}[Stack of line inclusion maps]\label{def:pairs}
Let $Y_{\mathsf G}^{d}$ be the stack whose $S$-points are maps $i:L\to E$
on $C_S$, where $L$ is a line bundle of relative degree $\ell$,
$E$ is a family in $\Bun^e_{\mathsf G}(C)$, and
$i|_{C_{\bar s}}\not\equiv0$ for every geometric point $\bar s\to S$.
For $\GL_n$ the source line is identified with $L_{\mathrm{fix},S}$ as in Definition~\ref{def:triples}.
\end{definition}

An isomorphism consists of $u:E\xrightarrow{\sim}E'$ in
$\Bun^e_{\mathsf G}(C)$ and $v:L\xrightarrow{\sim}L'$ with
$ui=i'v$; for $\GL_n$, $v=1$. Pullback is that of the diagram.
Write $f_{\mathsf G}:Y_{\mathsf G}^{d}\to\Bun^e_{\mathsf G}(C)$ for
the morphism forgetting the line inclusion map.

Differentiating the action $i\mapsto uiv^{-1}$ gives the deformation
complexes for $\GL_n$ and $\SL_n$, respectively, in degrees $0,1$:
\begin{equation}\label{eq:line-map-deformations}
 [\End E\xrightarrow{a\mapsto ai}\sHom(L,E)],\qquad
 [\End_0E\oplus\OO_C\xrightarrow{(a,b)\mapsto ai-ib}\sHom(L,E)].
\end{equation}
Here $b\in\End L=\OO_C$ is the infinitesimal change of frame of the source.

\begin{lemma}\label{lem:pairs-smooth}
The algebraic stack $Y_{\mathsf G}^{d}$ is smooth of dimension $d$.
\end{lemma}
\begin{proof}
For bundles $L,E$ on $C_S$, the relative Hom scheme
$\underline{\Hom}_{C_S/S}(L,E)$ is affine of finite presentation over
$S$ \cite[Theorem~D]{HallBaseChange}. The complement of its zero
section parametrizes the maps in Definition~\ref{def:pairs}.
Varying $E$ in the bundle stack and, for $\SL_n$, $L$ in the Picard
stack, we obtain an algebraic stack $Y_{\mathsf G}^{d}$ locally of finite
presentation.

At the generic point of $C$, $i\ne0$, so $a\mapsto ai$ is surjective.
The same holds for $(a,b)\mapsto (a-bI)i$ since
$\End E=\End_0E\oplus\OO_C I$. Thus the cokernel sheaves in
\eqref{eq:line-map-deformations} are torsion. Since $H^2$ vanishes
for coherent sheaves and $H^1$ for torsion sheaves on $C$, the induced
maps on $H^1$ are surjective:
\[
 H^1(C,\End E)\twoheadrightarrow H^1(C,\sHom(L,E)),\qquad
 H^1(C,\End_0E\oplus\OO_C)\twoheadrightarrow H^1(C,\sHom(L,E)).
\]
For each complex in \eqref{eq:line-map-deformations}, the obstruction
space $\mathbb H^2$ is the cokernel of the corresponding map above.
It vanishes, so $Y_{\mathsf G}^{d}$ is smooth. Its dimension is the negative
Euler characteristic of either complex: by Riemann--Roch and
Section~\ref{conv:base},
\[
 \dim Y_{\mathsf G}^{d}=\chi(\sHom(L,E))-\chi(\End E)
 =e+N(2g-2)-n\ell=d.\qedhere
\]
\end{proof}

To interpret truncated connections on $L\to E$ in terms of twisted
cotangent stacks, we recall the construction and specify the twist on
$Y_{\mathsf G}^{d}$.

\begin{definition}\label{def:twisted-cotangent}
Let $X/\Aone_\lambda$ be a derived Artin stack locally of finite presentation with
perfect cotangent complex, and let $\gamma$ be a closed relative
one-form of degree one. The \textbf{$\gamma$-twisted cotangent stack} \cite[Definition~1.16]{Safronov} is
\[
 T^*_\gamma(X/\Aone_\lambda)=X\times^{\mathrm R}_{T^*[1](X/\Aone_\lambda)}X,
\]
where the maps to the $1$-shifted cotangent stack are the zero
section and the graph of $\gamma$.
\end{definition}

Both sections are $1$-shifted Lagrangian. We use the relative
$0$-shifted symplectic form on their derived intersection given by
the Lagrangian intersection theorem \cite[Theorem~2.9]{PTVV}.

Let $\mathrm{ev}:C\times\Bun^e_{\mathsf G}(C)\to B\mathsf G$
classify the universal bundle, and let $\omega_{B\mathsf G}$ be the
$2$-shifted symplectic form induced by the trace pairing.
For the graded mixed de Rham complex $\mathrm{DR}(C)$,
Serre duality gives a morphism of graded mixed complexes
$\int_C:\mathrm{DR}(C)\to\CC(1)[-1]$. Following
\cite[\S1.5]{Safronov}, we define the closed one-form of degree one
\[
 \alpha_{\mathsf G}=\int_C\mathrm{ev}^*\omega_{B\mathsf G}
 \in\mathcal A^{1,\mathrm{cl}}(\Bun^e_{\mathsf G}(C),1).
\]

\begin{definition}
\label{def:pc-cotangent}
We write
\[
 \mathrm{TC}^{\mathrm{all}}_{\mathsf G,d}
 =T^*_{\lambda f_{\mathsf G}^*\alpha_{\mathsf G}}
       (Y_{\mathsf G}^{d}\times\Aone_\lambda/\Aone_\lambda)
\]
for the \textbf{twisted cotangent stack of line inclusion maps}, equipped with
the relative $0$-shifted symplectic structure
$\omega_{\mathrm{TC},\mathsf G}$ described in
Definition~\ref{def:twisted-cotangent}, where
$f_{\mathsf G}:Y_{\mathsf G}^{d}\to\Bun^e_{\mathsf G}(C)$ is the forgetful map.
\end{definition}

For $\SL_n$, a truncated connection need not admit a trace-free local lift.
Changing a local lift by $i\psi$ changes its trace by $\tr(i\psi)=\psi i$.
Since the map
$\sHom(E,LK)\to K,\ \psi\mapsto\psi i$
need not be surjective for a nonsaturated inclusion, we retain the trace as a separate component.

\begin{lemma}\label{lem:sl-eta}
After fixing a determinant trivialization, a truncated connection is
represented locally by a trace-free $\lambda$-connection
$\nabla^0_\lambda$ and a one-form $\eta\in K$, whose associated lift is
$\nabla^0_\lambda-\eta I/n$. The equivalence relation is
\[
 (\nabla^0_\lambda,\eta)\sim
 (\nabla^0_\lambda+(i\psi)_0,\eta-\psi i),\qquad
 (i\psi)_0=i\psi-\frac{\psi i}{n}I.
\]
A triple for $\SL_n$ has representative $(\nabla_\lambda,0)$.
\end{lemma}
\begin{proof}
For a lift $\nabla_\lambda=\lambda\mathrm d+A$ take
$\eta=-\tr A$ and $\nabla^0_\lambda=\lambda\mathrm d+A^0$, where
$A^0=A-(\tr A)I/n$.
The change $A\mapsto A+i\psi$ has trace change $\psi i$ and gives
exactly the displayed relation. The associated lift changes by $i\psi$,
which is precisely the equivalence in Lemma~\ref{lem:partial-lifts}.
\end{proof}

In the following, we identify $\mathrm{TC}^{\mathrm{triv}}_{\mathsf G,d}$
with a smooth classical open substack of the twisted cotangent stack
$\mathrm{TC}^{\mathrm{all}}_{\mathsf G,d}$ of Definition~\ref{def:pc-cotangent}.
We then descend the induced relative symplectic form
$\omega_{\mathrm{TC},\mathsf G}$ to the distilled-parameter moduli
$\DP_{\HM,\mathsf G}^{d}$ defined in Section~\ref{subsec:intrinsic-moduli}
(Proposition~\ref{prop:residue-smoothness}).

\begin{theorem}[Twisted cotangent presentation]
\label{prop:pc-truncation}\label{lem:pc-classical}
Let $\mathsf G=\GL_n$ or $\SL_n$.
\begin{enumerate}
\item The stack $t_0\mathrm{TC}^{\mathrm{all}}_{\mathsf G,d}$ is naturally
      equivalent to the classical Artin stack of line inclusion maps
      $i:L\to E$ in $Y_{\mathsf G}^{d}$ equipped with a truncated
      $\lambda$-connection $E\to(E/i(L))K$.
\item The generically cyclic locus in \textup{(i)} is open.
      The corresponding derived open $X$ is classical and naturally
      isomorphic to $\mathrm{TC}^{\mathrm{triv}}_{\mathsf G,d}$.
      It is smooth Deligne--Mumford over $\Aone_\lambda$ of relative
      dimension $2d$, with induced relative symplectic form
      $\omega_{\mathrm{TC},\mathsf G}$.
\end{enumerate}
\end{theorem}
\begin{proof}
\emph{(i)} By descent we may take $S\to\Aone_\lambda$ affine and
classical. Fix $i:L\to E$ in $Y_{\mathsf G}^{d}(S)$ and write
$\pi:C_S\to S$, $\bar p:E\to Q=E/i(L)$, and
$\mathcal F=\sHom(E,Q)K$.
For $\GL_n$ the dual differential in
\eqref{eq:line-map-deformations} is $\psi\mapsto i\psi$.
For $\SL_n$ it is $\psi\mapsto((i\psi)_0,-\psi i)$, which becomes
$\psi\mapsto i\psi$ under $(A^0,\eta)\mapsto A^0-\eta I/n$ as in
Lemma~\ref{lem:sl-eta}. Relative Serre duality therefore gives
\[
 \mathbb L_{Y_{\mathsf G}^{d}}|_i\simeq
 \mathrm R\pi_*[\sHom(E,L)K\xrightarrow{\psi\mapsto i\psi}\End(E)K]
 \simeq\mathrm R\pi_*\mathcal F.
\]
The bracketed complex is in degrees $-1,0$. The second isomorphism
uses universal injectivity of $i$ and local freeness of $E$
(Lemma~\ref{lem:fiberwise-flatness}); in particular it retains the
torsion of $Q$.

At $E$, the underlying section of $\alpha_{\GL_n}$ is the
relative Atiyah class along $C_S/S$
\cite[Proposition~1.24 and Example~1.26]{Safronov}.
For $\SL_n$, the determinant trivialization gives
$\tr\operatorname{At}(E)=\operatorname{At}(\det E)=0$.
Thus the trace-free Atiyah class with zero in the source-line component
maps to $\operatorname{At}(E)$.

For both groups, pullback along $f_{\mathsf G}$ is induced by postcomposition
with $\bar p\otimes1_K$. Pushing out the ordinary first-jet sequence along
$\lambda\mathrm{id}_{EK}$ gives the $\lambda$-jet sequence
$0\to EK\to J^1_\lambda E\to E\to0$. Its further pushout along
$\bar p\otimes1_K$ gives
\[
 0\longrightarrow QK\longrightarrow P\xrightarrow{\pi_P}E\longrightarrow0,
\]
whose connecting morphism $\partial:E\to QK[1]$ represents
$(\lambda f_{\mathsf G}^*\alpha_{\mathsf G})|_i$ under the above identification.

By Definitions~\ref{def:twisted-cotangent} and~\ref{def:pc-cotangent}, the
space of objects of $\mathrm{TC}^{\mathrm{all}}_{\mathsf G,d}$ over $i$
is the space of paths from $0$ to $(\lambda f_{\mathsf G}^*\alpha_{\mathsf G})|_i$
in $\operatorname{Map}_{D(S)}(\OO_S,\mathbb L_{Y_{\mathsf G}^{d}}|_i[1])$.
By the above computation of the cotangent complex and adjunction, this is
identified with $\operatorname{Path}(0,\partial)$ in
$\operatorname{Map}_{D(C_S)}(E,QK[1])$.

Applying $\operatorname{Map}_{D(C_S)}(E,-)$ to the extension triangle gives
the homotopy Cartesian square
\[
\begin{tikzcd}[column sep=large,row sep=large]
 \operatorname{Map}(E,P) \arrow[r] \arrow[d,"\pi_P\circ-"] &
 * \arrow[d,"0"] \\
 \operatorname{Map}(E,E) \arrow[r,"\partial\circ-"'] &
 \operatorname{Map}(E,QK[1]).
\end{tikzcd}
\]
Taking the homotopy fibers of the vertical maps over $\mathrm{id}_E$ and
$\partial$, respectively, and using the discreteness of
$\operatorname{Map}(E,P)$ and $\operatorname{Map}(E,E)$, we obtain
\[
 \operatorname{Path}(0,\partial)\simeq
 \{s:E\to P\mid\pi_Ps=\mathrm{id}_E\}.
\]
Thus an object of $t_0\mathrm{TC}^{\mathrm{all}}_{\mathsf G,d}$ over $i$
is precisely a specified $\OO_{C_S}$-linear splitting $s:E\to P$.

Let $\bar j:E\to P$ be the composite of the first-jet operator
$j_\lambda:E\to J^1_\lambda E$ with the pushout map. The assignments
\[
 \delta=\bar j-s,\qquad s=\bar j-\delta
\]
give mutually inverse correspondences between $\OO_{C_S}$-linear splittings
of $P\to E$ and truncated $\lambda$-connections, by the Leibniz rule for
$j_\lambda$. These correspondences are natural in $i:L\to E$ and commute
with arbitrary base change by Lemma~\ref{lem:fiberwise-flatness} and base
change for relative jets. This proves the asserted equivalence of stacks.

\emph{(ii)} For a family in \textup{(i)}, choose local lifts of
$\delta$ as in Lemma~\ref{lem:partial-lifts}. By that lemma the
nonvanishing locus of their Wronskians $\det c_i$
(Definition~\ref{def:wronskian}) is a well-defined open in $C_S$.
Its image under the smooth projection $\pi$ is open in $S$.
Since the geometric curve fibers are integral, this image is
exactly the locus where $\det c_i$ is not identically zero on the
fiber. The condition is preserved by base change, so it defines
an open of $t_0\mathrm{TC}^{\mathrm{all}}_{\mathsf G,d}$.
Let $X$ be the derived open with this underlying open locus.
By \textup{(i)} and Definition~\ref{def:partial},
$t_0X\simeq\mathrm{TC}^{\mathrm{triv}}_{\mathsf G,d}$.

At a geometric point $x\in X(k)$, infinitesimal automorphisms are
computed on the classical truncation \cite[Proposition~1.4.1.6]{HAGII}.
Thus
\[
 H^{-1}(\mathbb T_{X/\Aone_\lambda,x})
 =\operatorname{Lie}\operatorname{Aut}_{t_0X}(x)=0.
\]
Indeed, Theorem~\ref{thm:partial-jet}(i) and
Proposition~\ref{prop:jet-inertia} show that cyclic automorphisms
are simultaneous scalars. For $\GL_n$ the specified identification
of the source line with $L_{\mathrm{fix},k}$ forces the scalar to be $1$.
For $\SL_n$ the specified determinant trivialization forces it
to lie in $\mu_n$, which is finite \'etale.

By Lemma~\ref{lem:pairs-smooth}, $Y_{\mathsf G}^{d}$ is a smooth Artin
$1$-stack of dimension $d$. The twisted-cotangent tangent triangle
\cite[\S2.2]{Calaque}
\[
 \left.\mathbb L_{Y_{\mathsf G}^{d}}\right|_X
 \longrightarrow\mathbb T_{X/\Aone_\lambda}\longrightarrow
 \left.\mathbb T_{Y_{\mathsf G}^{d}}\right|_X\xrightarrow{+1}
\]
gives $\mathbb T_{X/\Aone_\lambda}$ amplitude $[-1,1]$ and virtual rank
$2d$. The relative $0$-shifted symplectic form gives
$H^1(\mathbb T_{X/\Aone_\lambda,x})\simeq
H^{-1}(\mathbb T_{X/\Aone_\lambda,x})^\vee=0$.
Hence $\mathbb L_{X/\Aone_\lambda}$ is a vector bundle in degree zero,
so $X$ is smooth over $\Aone_\lambda$. As $\Aone_\lambda$ is classical,
$t_0X\to X$ is an equivalence
\cite[Corollary~2.2.5.3 and Proposition~2.2.4.4(4)]{HAGII}.
Thus $X$ is classical and isomorphic to
$\mathrm{TC}^{\mathrm{triv}}_{\mathsf G,d}$. Its stabilizers are finite
\'etale in characteristic zero, so it is Deligne--Mumford of relative
dimension $2d$, and its form is an ordinary relative symplectic form.
\end{proof}

To descend the form of Theorem~\ref{prop:pc-truncation}(ii) to the
distilled-parameter spaces of Definition~\ref{def:jet-moduli}, we use
the following descent lemma.

\begin{lemma}\label{lem:finite-normalization-descent}
Let $p:\mathcal X\to\mathcal Y$ be a morphism of algebraic stacks over
$\Aone_\lambda$. If $p$ is a $\mu_r$-gerbe or a torsor under a finite \'etale group,
then $\mathbb L_{\mathcal X/\mathcal Y}=0$. Pullback identifies relative
forms on $\mathcal Y$ with all relative forms on $\mathcal X$ in the gerbe case
and with invariant forms in the torsor case.
\end{lemma}
\begin{proof}
On a smooth atlas of $\mathcal Y$, the gerbe is \'etale locally
$[U/\mu_r]\to U$ with trivial action \cite[Tags 0DN8 and 06QG]{Stacks}.
The section $U\to[U/\mu_r]$ is \'etale, as is the torsor in the second
case. Vanishing for \'etale maps \cite[Tag 08R2]{Stacks} and
transitivity give $\mathbb L_{\mathcal X/\mathcal Y}=0$. For relative
forms, descent requires equality of pullbacks by the action and the
projection \cite[Tag 03OG]{Stacks}. These coincide for the
trivial action on $U$.
\end{proof}

Via \eqref{eq:partial-jet-equivalence} we identify
$\DP_{\HM,\mathsf G}^{d}\simeq\DP_{\TC,\mathsf G}^{d}$, and likewise
$\widetilde\DP_{\HM,\SL_n}^{d}\simeq\widetilde\DP_{\TC,\SL_n}^{d}$ before
the quotient by $\Pic^0(C)[n]$.

\begin{proposition}[Smoothness and the symplectic form]
\label{prop:residue-smoothness}
The spaces $\DP_{\TC,\GL_n}^{d}$,
$\widetilde\DP_{\TC,\SL_n}^{d}$, and $\DP_{\TC,\SL_n}^{d}$ are smooth over
$\Aone_\lambda$ of relative dimension $2d$. Each admits a unique
relative symplectic form whose pullback to
$\mathrm{TC}^{\mathrm{triv}}_{\mathsf G,d}$ is
$\omega_{\mathrm{TC},\mathsf G}$ for the corresponding group
$\mathsf G$.
\end{proposition}
\begin{proof}
For $\GL_n$, specifying $\ker(G\to F)\simeq L_{\mathrm{fix},S}K$ removes scalar
inertia, so $\mathrm{TC}^{\mathrm{triv}}_{\GL_n,d}\simeq\DP_{\TC,\GL_n}^{d}$
by Proposition~\ref{prop:jet-inertia}. For $\SL_n$ the maps
$\mathrm{TC}^{\mathrm{triv}}_{\SL_n,d}\to
\widetilde\DP_{\TC,\SL_n}^{d}\to\DP_{\TC,\SL_n}^{d}$ are a $\mu_n$-gerbe
and a finite \'etale $\Pic^0(C)[n]$-torsor, respectively.
Smoothness of relative dimension $2d$ from
Theorem~\ref{prop:pc-truncation}(ii) descends through both maps, and
$\omega_{\mathrm{TC},\SL_n}$ descends through the gerbe by
Lemma~\ref{lem:finite-normalization-descent}.

For the finite quotient, take $T\in\Pic^0(C)[n]$ and choose
$T^{\otimes n}\simeq\OO_C$. Let $\tau_T:C\to B\mu_n$ classify the
torsor of frames $t$ with $t^{\otimes n}=1$.
On $\mathcal M=\Bun^0_{\SL_n}(C)$, let $a_T$ denote the automorphism
$E\mapsto E\otimes T$. Extension of structure group along central
multiplication $m:\SL_n\times\mu_n\to\SL_n$ gives a canonical
homotopy on $C\times\mathcal M$,
\[
 \mathrm{ev}\circ(\mathrm{id}_C\times a_T)
 \simeq Bm\circ(\mathrm{ev},\tau_T\circ\operatorname{pr}_C).
\]
Since $\operatorname{Lie}(\mu_n)=0$, $\mathrm dm$ is the first
projection. The two pullbacks of the trace pairing therefore agree.
By the description of closed forms on classifying stacks
\cite[\S1.2, \textit{Classifying stacks}]{PTVV}, this gives
$(Bm)^*\omega_{B\SL_n}\simeq\operatorname{pr}_1^*\omega_{B\SL_n}$
as closed two-forms of degree two. Integration along $C$ is natural
in the base as a morphism of graded mixed complexes
\cite[\S1.5]{Safronov}. The evaluation homotopy above therefore gives
\[
 \begin{aligned}
 a_T^*\alpha_{\SL_n}
 &\simeq\int_C(\mathrm{id}_C\times a_T)^*\mathrm{ev}^*\omega_{B\SL_n}\\
 &\simeq\int_C(\mathrm{ev},\tau_T\circ\operatorname{pr}_C)^*(Bm)^*
                  \omega_{B\SL_n}
 \simeq\int_C\mathrm{ev}^*\omega_{B\SL_n}=\alpha_{\SL_n}
 \end{aligned}
\]
in the space of closed one-forms of degree one.
Tensoring $L\to E$ by $T$ on $Y_{\SL_n}^{d}$ covers $a_T$, so its
cotangent lift preserves the zero section and the graph of
$\lambda f_{\SL_n}^*\alpha_{\SL_n}$ with their Lagrangian structures.
It therefore preserves the canonical $0$-shifted symplectic form on
their derived intersection \cite[Theorem~2.9]{PTVV}.
In the frames $t$ above, $\nabla_{\lambda,T}t=0$ by
Lemma~\ref{lem:torsion-line-connection}, so the correspondence in
Theorem~\ref{prop:pc-truncation}(i) identifies the action on the
generically cyclic locus with that of Definition~\ref{def:partial}.
The form on $\widetilde\DP_{\TC,\SL_n}^{d}$ is thus invariant and
descends to $\DP_{\TC,\SL_n}^{d}$ by
Lemma~\ref{lem:finite-normalization-descent}.
The descended forms are closed and nondegenerate \'etale locally,
and uniqueness follows from the same descent lemma.
Write $\overline\omega_{\mathrm{TC},\mathsf G}$ for the form on
$\DP_{\TC,\mathsf G}^{d}$.
\end{proof}

\subsection{The open dense locus of reduced support}\label{subsec:geometry}
In this subsection, we recover the defect divisors of
Definition~\ref{def:colors} from the description of the distilled parameter
of a $\lambda$-connection triple in terms of the quadruple $(W,D,F,G)$.
As an analogue of the BA subscheme on the Higgs side, the distilled
parameter records the Wronskian divisor $D=D_i$
(Definition~\ref{def:wronskian} and Theorem~\ref{thm:partial-jet})
together with the Hecke modification data supported on it. Using the
defect divisors $\Delta_k^+$, we stratify the distilled-parameter moduli
spaces and prove that the locus where $D$ is reduced is open dense in
every Hodge fiber.

\begin{definition}\label{def:jet-colors}
Let $(W,D,F,G)$ be a Hecke modification datum of
Definition~\ref{def:jet-moduli}. The same definition applies to saturated
Hecke modification data of rank $n+1$ in Definition~\ref{def:jet-datum}.
On a geometric
fiber, put $F_k=\im(G\to J^k_\lambda W)$ for $0\leq k\leq n$.
Define $B_k$ by
\[
 F_0=W(-B_0),\qquad
 \ker(F_k\to F_{k-1})=WK^k(-B_k)\quad(1\leq k\leq n).
\]
The \textbf{defect divisors} are $\Delta_k^+=B_k-B_{k-1}$ for
$1\leq k\leq n$. The superscript $+$ follows the notation for
prolongation in \eqref{eq:triple-prolongation}.
\end{definition}

\begin{proposition}\label{prop:jet-colors}
The divisors $\Delta_k^+$ are effective, and
\[
 D=\sum_{k=1}^{n}k\Delta_k^+,\qquad
 B_0=\sum_{k=1}^{n}(k-1)\Delta_k^+,\qquad
 D_{F_k}=kD+\sum_{j=k+2}^{n}(j-k-1)\Delta_j^+.
\]
These are fiberwise identities, with the determinant divisor defined
as in Definition~\ref{def:jet-datum}.
\end{proposition}
\begin{proof}
Projecting $\Sp_{\lambda,n}(G)\subset FK$ to order $k-1$ gives
$\Sp_{\lambda,k}(F_k)\subset F_{k-1}K$ for $1\leq k\leq n$.
On the kernel of $F_k\to F_{k-1}$, the Spencer map sends the
coefficient in $WK^k$ to its negative in $WK^{k-1}\otimes K$.
Hence $\OO(-B_k)\subset\OO(-B_{k-1})$, proving $\Delta_k^+\geq0$.
Lemma~\ref{lem:jet-determinants} gives $B_n=D$, while
$D_F=(n-1)D$ in \eqref{eq:jet-moduli-conditions} gives
$\sum_{k=0}^{n-1}B_k=(n-1)D$.
Since $B_k=B_0+\sum_{j=1}^k\Delta_j^+$, these identities give
\[
 D=B_0+\sum_{j=1}^{n}\Delta_j^+,\qquad
 nB_0+\sum_{j=1}^{n-1}(n-j)\Delta_j^+=(n-1)D.
\]
Subtracting $(n-1)$ times the first identity from the second gives
$B_0=\sum_j(j-1)\Delta_j^+$, and substitution gives
$D=\sum_j j\Delta_j^+$.
Since $\ker(F_k\to F_{k-1})=WK^k(-B_k)$, we have
$D_{F_k}=D_{F_{k-1}}+B_k$ for $k\geq1$. Starting with
$D_{F_0}=B_0$ gives $D_{F_k}=\sum_{j=0}^kB_j$, and substitution
gives the last identity. The formulas also allow defect divisors
with common support.
\end{proof}

\begin{remark}\label{tbd:geometry}
Let $(W,D,F,G)$ be the quadruple associated with a generically cyclic
rank-$n$ triple $(i:L\to E,\nabla_\lambda)$. The defect divisors
$\Delta_k^+$ of this quadruple in Definition~\ref{def:jet-colors}
recover the defect divisors of the triple in Definition~\ref{def:colors},
with the last divisor recording the base points of $i$:
\[
 \Delta_k^+=\Delta_k\quad(1\leq k<n),\qquad
 \Delta_n^+=D_b.
\]
This follows by a straightforward computation using the prolongation
formulas \eqref{eq:prolonged-cyclic-columns}.
By Proposition~\ref{prop:basepoints}, Proposition~\ref{prop:jet-colors},
and Theorem~\ref{thm:partial-jet}, we also have
$D=D_i=\sum_{k=1}^n k\Delta_k^+=|\mathbf D|+nD_b$.

For the symbol maps
$h_k^+:E_{n+1-k}^+/E_{n-k}^+\to WK^k$ for $0\leq k\leq n$ induced by the jet maps
on the prolonged cyclic flag $E_\bullet^+$, Proposition~\ref{prop:cofactor-jets}\textup{(i)} gives
\begin{equation}\label{eq:jet-flag-symbol-recurrence}
 \begin{aligned}
 h_k^+&=-(h_{k-1}^+\otimes1_K)\beta_{n+1-k}^+,\\
 \Delta_k^+=B_k-B_{k-1}&=\Div(\beta_{n+1-k}^+)
 \qquad(1\leq k\leq n).
 \end{aligned}
\end{equation}
The same calculation applies to any saturated Hecke modification datum, after
removing the superscripts $+$ and replacing $n+1$ by its rank.
\end{remark}

Put $m=n+1$. Fix integers $m_k\geq0$ for
$1\leq k<m$, and put
$d=\sum_{k=1}^{m-1}km_k$.
Over $\prod_kC^{[m_k]}\times\Aone_\lambda$, let $\Delta_k^+$ be the
universal divisors and let $W$ be a line bundle on the relative curve
satisfying the corresponding Picard condition. Write
$\left.\DP_{\HM,\mathsf G}^{d}\right|_{W,\Delta_\bullet^+}$ for the moduli
space of quadruples $(W,D,F,G)$ of Definition~\ref{def:jet-moduli}
with prescribed line bundle $W$ and defect divisors $\Delta_\bullet^+$,
with $D$ determined by Proposition~\ref{prop:jet-colors}.
For $\SL_n$, this notation refers to the fixed-$W$ moduli space on
$\widetilde\DP_{\HM,\SL_n}^{d}$ before quotienting by $\Pic^0(C)[n]$.

\begin{lemma}\label{thm:fixed-colors}
The space $\left.\DP_{\HM,\mathsf G}^{d}\right|_{W,\Delta_\bullet^+}$ is
obtained by successive torsors under vector bundles of ranks $km_k$
for $1\leq k<m$. In particular it is smooth of relative dimension $d$.
\end{lemma}
\begin{proof}
Start with $F_0=W(-B_0)$, where $B_0=\sum_k(k-1)\Delta_k^+$.
Given $F_{k-1}$, let $\operatorname{Prol}_k(F_{k-1})$ consist of the
jets $s\in J^k_\lambda W$ with $\pi_ks\in F_{k-1}$ and
$\Sp_{\lambda,k}s\in F_{k-1}K$. Projection gives an exact sequence
\[
 0\longrightarrow WK^k(-B_{k-1})
 \longrightarrow\operatorname{Prol}_k(F_{k-1})
 \longrightarrow F_{k-1}\longrightarrow0.
\]
Indeed, Spencer acts on the top jet coefficient by minus the
inclusion. For $k\geq2$, the Spencer image of a lift of
$t\in F_{k-1}$ projects to
$\Sp_{\lambda,k-1}t\in F_{k-2}K$. Adjusting its top coefficient thus
puts the image in $F_{k-1}K$.
For $k=1$ the jet $j^1_\lambda(t)$ is a local lift with zero Spencer
image.

Put $S_k=WK^k(-B_{k-1})|_{\Delta_k^+}$.
Modulo $WK^k(-B_k)$ the sequence is an extension of $F_{k-1}$ by $S_k$.
Its splittings give exactly the lattices $F_k$, by taking their inverse
images. For the curve projection $\pi$, the sheaf
$\pi_*(F_{k-1}^\vee\otimes S_k)$ is locally free of rank $km_k$ and
$\mathrm R^1\pi_*(F_{k-1}^\vee\otimes S_k)=0$, since $\Delta_k^+$ is
finite flat. Thus splittings exist locally on the base and form a
torsor under this vector bundle, including when the divisors meet.
Iteration recovers $(F,G)=(F_{m-2},F_{m-1})$.
The kernels give $D_{F_k}=\sum_{j=0}^kB_j$, hence the required
determinants in the last two orders.
\end{proof}

\begin{theorem}[Density of reduced support]\label{prop:jet-geometry}
In every fiber of $\DP_{\HM,\GL_n}^{d}$ and $\DP_{\HM,\SL_n}^{d}$ over
$\Aone_\lambda$, the locus where the Wronskian divisor $D$ is reduced
is open dense.
\end{theorem}
\begin{proof}
Openness follows by pulling back the distinct-point locus of $C^{[d]}$
along the support morphism. If $d=0$, the support is empty throughout.
Assume $d>0$ and fix $\lambda$. Put $m_k=\deg\Delta_k^+$, so that
$\sum_k k m_k=d$ by Proposition~\ref{prop:jet-colors}.
For $\GL_n$, $D$ determines $[W]$ by
\eqref{eq:raised-line-constraints}. For $\SL_n$, the choices of $[W]$ form the finite \'etale cover of Proposition~\ref{prop:root-cover}.
After $\Gm$-rigidification, Lemma~\ref{thm:fixed-colors} gives relative
dimension $d$ over $\prod_kC^{[m_k]}$ on the stratum with these
degrees, after pullback to the root cover when required.
These are the locally closed flattening strata on which
$J^k_\lambda W/F_k$ and
$WK^k/\ker(F_k\to F_{k-1})$ have the prescribed lengths and are
flat over the stratum. The finite quotient by $\Pic^0(C)[n]$ for $\SL_n$ preserves
dimension. Thus
\begin{equation}\label{eq:color-stratum-dimension}
 \dim\{\deg\Delta_k^+=m_k\}=d+\sum_k m_k.
\end{equation}
If $m_k>0$ for some $k\geq2$, then $\sum_k m_k\leq d-1$.
Otherwise $\Delta_1^+=D$ and the nonreduced divisors lie in the diagonal
of $C^{[d]}$, of dimension at most $d-1$. By the same lemma its inverse
image has dimension at most $2d-1$. Hence the nonreduced locus has
dimension at most $2d-1$ in either case. Every component of the fiber
has dimension $2d$ by Proposition~\ref{prop:residue-smoothness},
so the locus where $D$ is reduced is open dense.
\end{proof}
\section{Identification with the Calogero--Moser stack}
\label{sec:cm-identification}
The BA construction associates to a generically cyclic Higgs triple a
finite subscheme of $T^*C$, defining a parameter map to
$\HH_d^{\le n}\subset\Hilb^d(T^*C)$
(Proposition~\ref{thm:ba} and Corollary~\ref{cor:ba-map}). We seek a
target for the distilled parameters of Section~\ref{sec:relative-moduli}
that extends this Hilbert-scheme description over the Hodge line.

The main result of this section is Theorem~\ref{sec6:main-equivalence},
which identifies the moduli spaces of distilled parameters with suitable
open subspaces of Calogero--Moser spaces. Recall that the
Hilbert scheme $\operatorname{Hilb}^d(\mathbb{A}^2)$ and the rational
Calogero--Moser space are closely related through the ADHM construction.
Consider the moment-map equation
\[
 [X,Y]+\iota j=\lambda I_d,
\]
where $X,Y\in\mathfrak{gl}_d$, $\iota\in\mathbb{C}^d$, and
$j\in(\mathbb{C}^d)^\vee$. The Hamiltonian reduction of the stable locus
at $\lambda=0$ gives the Hilbert scheme, while at $\lambda=1$ it gives the
rational Calogero--Moser space. For a general smooth curve $C$, Ben-Zvi
and Nevins \cite[Theorem~5.9]{BN} generalized this construction by realizing
Calogero--Moser stacks as twisted cotangent stacks of the perverse
symmetric power $\mathrm{PS}_d(C)$, with local Hamiltonian presentations
of the above form (Section~\ref{sec6:cm-moduli}). While their twisting class
comes from the dual determinant line bundle, our construction involves an
additional twisting class pulled back from the symmetric power $C^{[d]}$,
which we compute in Section~\ref{sec6:prescribed-twist}. The
distilled-parameter target $\DP_{\CM,\mathsf G}^{d}$ is the open substack defined by the generation
bound of Definition~\ref{sec6:cm-stability}, contained in the stable
locus. Using the truncated connection presentation of
Section~\ref{subsec:partial-moduli}, we establish a symplectic
isomorphism over the Hodge line
\[
 \DP_{\TC,\mathsf G}^{d}\simeq\DP_{\CM,\mathsf G}^{d}.
\]
This completes our comparison of the five descriptions of distilled
parameters.

The comparison passes through the extension description of the
Calogero--Moser stack in
Sections~\ref{sec6:cm-moduli}--\ref{sec6:prescribed-twist} and the
finite operator data relating these extensions to truncated connections,
as shown below.

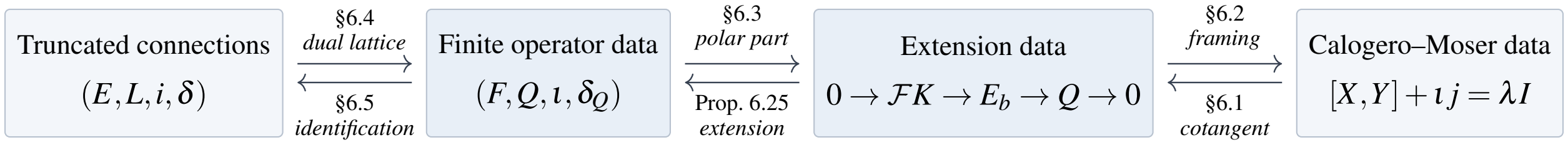
\begin{figure}[H]
 \centering
 \definecolor{chHighlight}{HTML}{E8EFF7}  % fill of the two middle boxes
\definecolor{chFill}{HTML}{F3F6FA}       % fill of the outer boxes
\definecolor{chFrame}{HTML}{B8C2CF}      % one outline for all boxes
\definecolor{chArrow}{HTML}{374151}      % all arrows
\providecommand{\chTitleFont}{\fontsize{8.5}{10}\selectfont}
\providecommand{\chMathFont}{\fontsize{9.5}{11.5}\selectfont}
\providecommand{\chLabFont}{\fontsize{6.9}{8}\selectfont}

\newcommand{\chstage}[2]{{\chTitleFont #1}\\[1.5pt]{\chMathFont #2}}
\newcommand{\chlab}[2]{#1\\[-0.5pt]{\itshape #2}}

\resizebox{\textwidth}{!}{%
\begin{tikzpicture}[
  stage/.style={draw=chFrame, fill=chFill, rounded corners=1.5pt, line width=0.4pt,
                align=center, inner xsep=0.13cm, inner ysep=0pt, minimum height=1.36cm},
  pivot/.style={stage, fill=chHighlight},
  arr/.style={-{Computer Modern Rightarrow}, draw=chArrow, line width=0.45pt},
  lab/.style={font=\chLabFont, align=center, inner sep=0pt},
]
  \node[stage] (pc)
    {\chstage{Truncated connections}{$(E,L,i,\delta)$}};
  \node[pivot, right=1.52cm of pc] (fod)
    {\chstage{Finite operator data}{$(F,Q,\iota,\delta_Q)$}};
  \node[pivot, right=1.52cm of fod] (ext)
    {\chstage{Extension data}{$0\to\mathcal{F}K\to E_b\to Q\to 0$}};
  \node[stage, right=1.52cm of ext] (cm)
    {\chstage{Calogero--Moser data}{$[X,Y]+\iota j=\lambda I$}};

  \newcommand{\chlink}[4]{%
    \draw[arr] ($(#1.east)+(0.15, 0.1)$) -- ($(#2.west)+(-0.15, 0.1)$)
      node[lab, midway, above=4pt] {#3};
    \draw[arr] ($(#2.west)+(-0.15,-0.1)$) -- ($(#1.east)+(0.15,-0.1)$)
      node[lab, midway, below=3.5pt] {#4};}

  \chlink{pc}{fod}{\chlab{\S6.4}{dual lattice}}{\chlab{\S6.5}{identification}}
  \chlink{fod}{ext}{\chlab{\S6.3}{polar part}}{\chlab{Prop.~\ref{sec6:operator-extension}}{extension}}
  \chlink{ext}{cm}{\chlab{\S6.2}{framing}}{\chlab{\S6.1}{cotangent}}
\end{tikzpicture}%
}
 \caption{From truncated connections to Calogero--Moser data.}
 \label{fig:tc-cm-chain}
\end{figure}

The motivation for finite operator data is the following observation.
Given a vector bundle $E$ with a connection $\nabla$ and a subsheaf
$F\subseteq E$ of finite colength, the connection need not preserve $F$.
The dual connection induces an operator on the finite quotient
$F^\vee/E^\vee$ with values in a suitable enlargement of the quotient,
recording this failure of preservation. In Section~\ref{sec6:finite-data},
we formalize this idea and establish its equivalence with extension data
by taking the polar part of the finite operator and using its Leibniz
rule (Proposition~\ref{sec6:operator-extension}). We construct finite
operator data from the dual cyclic lattice associated with a truncated
connection in Section~\ref{sec6:forward-construction}. In
Section~\ref{sec6:inverse}, we compare the symplectic forms and use
smoothness and separatedness to show that the forward morphism is an
open immersion. It therefore suffices to prove surjectivity on
$\mathbb C$-points, which we do by reconstructing truncated connections
from finite operator data.

\subsection{Calogero--Moser stacks}
\label{sec6:cm-moduli}
In this subsection, we introduce Calogero--Moser stacks as twisted
cotangent stacks of the perverse symmetric power, following Ben-Zvi and
Nevins. We then establish a global moduli description in terms of
extensions of framed torsion sheaves and explain how it recovers the
familiar Hamiltonian description over the affine line. Throughout this
subsection, we use the conventions of Section~\ref{conv:base} and allow
arbitrary $d\geq0$.

We define the degree-$d$ perverse symmetric power $\mathrm{PS}_d(C)$
as follows. An object of $\mathrm{PS}_d(C)(S)$ is a finitely presented sheaf
$T$ on $C_S$, finite over $S$ and $S$-flat of fiber length $d$,
together with a morphism $\iota:\OO_{C_S}\to T$. The framing
need not be surjective. Morphisms are isomorphisms of $T$
preserving $\iota$, and change of base is pullback. The resulting
moduli problem defines an fppf stack. On its universal curve
$\pi:C\times\mathrm{PS}_d(C)\to\mathrm{PS}_d(C)$,
write $\mathcal T$ for the universal sheaf and put
$\mathcal D_d=\det(\pi_*\mathcal T)$.
The support morphism $\sigma:\mathrm{PS}_d(C)\to C^{[d]}$
records the relative effective divisor defined by $\Fitt_0(T)$.
Then $\mathrm{PS}_d(C)=[Q_d(C)/\GL_d]$, where $Q_d(C)$ is the
smooth scheme parametrizing these data together with a basis of
$(\pi_S)_*T$; see \cite[Lemmas~5.2--5.3]{BN}.

In the construction of Ben-Zvi and Nevins, the Calogero--Moser stack is
realized as the cotangent stack of $\mathrm{PS}_d(C)$ twisted by the first
Chern class of the dual determinant line bundle $\mathcal D_d^\vee$.
For our application to distilled parameters, we need to allow an additional
twist pulled back along the support morphism
$\sigma:\mathrm{PS}_d(C)\to C^{[d]}$. We therefore consider twisting classes
of the form
\[
 -c_1(\mathcal D_d)+\sigma^*\beta,
 \qquad \beta\in H^1_{\mathrm{\acute et}}(C^{[d]},\Omega^1_{C^{[d]},\mathrm{cl}}).
\]
Here $\Omega^1_{C^{[d]},\mathrm{cl}}$ denotes the sheaf of closed one-forms.
We choose a cocycle $(\beta_{ab})$ representing $\beta$. The closedness of
these one-forms ensures that the corresponding cotangent translations
preserve the symplectic structure.

For later use, we fix our convention for the first Chern class of a line
bundle $\mathcal M$. We take $c_1(\mathcal M)$ to be the class of the
torsor of connections on $\mathcal M$. Given local frames $e_a$ with
$e_b=e_a h_{ab}$, let $\nabla_a^0$ be the local connection satisfying
$\nabla_a^0e_a=0$. Then
\[
 \nabla_b^0-\nabla_a^0=-d\log h_{ab},
 \qquad\text{so that}\qquad
 c_1(\mathcal M)=[-d\log h_{ab}].
\]
Equivalently, for transition functions $g_{ab}$ defined by
$e_b=e_a g_{ab}^{-1}$, we have $c_1(\mathcal M)=[d\log g_{ab}]$.

\begin{definition}
\label{sec6:cm-full}
The \textbf{full Calogero--Moser stack} is
\begin{equation}\label{sec6:cm-full-equation}
 \mathcal{CM}_{d,\beta}(C/\Aone_\lambda)
 =t_0T^*_{\lambda(-c_1(\mathcal D_d)+\sigma^*\beta)}
       (\mathrm{PS}_d(C)\times \Aone_\lambda/\Aone_\lambda),
\end{equation}
where $t_0$ denotes classical truncation of the derived twisted
cotangent stack of Definition~\ref{def:twisted-cotangent}.
\end{definition}

Our definition is slightly more general than that of Ben-Zvi and Nevins~\cite[Theorem~5.9]{BN},
allowing for an additional twisting class pulled back along the support
morphism. Their Calogero--Moser stack is recovered by setting \(\beta=0\)
and \(\lambda=1\).

For later use, we also consider a variant of the perverse symmetric power
in which the framing line bundle is not necessarily trivial. Given a
fixed line bundle $\mathcal F$ on $C$, we define
$\mathrm{PS}_d(C,\mathcal F)$ by replacing the framing in the definition
of $\mathrm{PS}_d(C)$ with a morphism
$\iota_{\mathcal F}:\mathcal F_S\to\mathcal Q$. Morphisms are required
to preserve the framing and act as the identity on $\mathcal F_S$.
As before, we have a quotient stack presentation
$\mathrm{PS}_d(C,\mathcal F)=[Q_d(C,\mathcal F)/\GL_d]$, where
$Q_d(C,\mathcal F)$ parametrizes the same data together with a basis
$q:\OO_S^d\xrightarrow{\sim}\pi_*\mathcal Q$, on which $\GL_d$ acts by
$q\mapsto qg^{-1}$. The scheme $Q_d(C,\mathcal F)$ is smooth, since it
is the total space of the vector bundle
$\pi_*(\mathcal F^\vee\otimes\mathcal Q)$ over the frame scheme of
finite sheaves \cite[Lemma~5.2]{BN}. We retain the notation $\sigma$ for
the support morphism and write
$\mathcal D_{d,\mathcal F}=\det(\pi_*\mathcal Q)$ for the determinant
line bundle.

We first use this quotient presentation to express the twisted cotangent
stack as a Hamiltonian reduction. The determinant twist determines the
central moment-map level.

\begin{proposition}[Hamiltonian presentation]
\label{sec6:hamiltonian-presentation}
The cotangent action on
$T^*_{\lambda\sigma^*\beta}(Q_d(C,\mathcal F)\times \Aone_\lambda/\Aone_\lambda)$
has a moment map $\mu_{\mathcal F,\beta}$, and there is a natural equivalence
\begin{equation}\label{sec6:hamiltonian-equivalence}
 t_0T^*_{\lambda(-c_1(\mathcal D_{d,\mathcal F})+\sigma^*\beta)} (\mathrm{PS}_d(C,\mathcal F)\times \Aone_\lambda/\Aone_\lambda) \simeq [\mu_{\mathcal F,\beta}^{-1}(\lambda\tr)/\GL_d].
\end{equation}
Here the moment-map fiber is taken scheme-theoretically.
The equivalence
preserves the framed finite sheaf and commutes with arbitrary
classical base change.
\end{proposition}
\begin{proof}
Put $Q=Q_d(C,\mathcal F)\times \Aone_\lambda$ and
$\mathcal P=\mathrm{PS}_d(C,\mathcal F)\times \Aone_\lambda$.
Taking the frame bundle of $\pi_*\mathcal Q$ and descending
framed finite sheaves are inverse constructions, giving
$\mathcal P\simeq[Q/\GL_d]$.

The support twist identifies local cotangent coordinates by
\begin{equation}\label{sec6:atlas-cotangent-translation}
 \alpha_b=\alpha_a-\lambda\sigma^*\beta_{ab}.
\end{equation}
Since $\sigma$ is invariant, the forms $\sigma^*\beta_{ab}$
annihilate the infinitesimal action fields, so these translations
preserve the cotangent moment maps. Their closedness also preserves
the symplectic forms $\dB\alpha$, where $\dB$ denotes differentiation
relative to $\Aone_\lambda$ and $\dB\lambda=0$. The resulting moment
map satisfies $\langle\mu_{\mathcal F,\beta}(\alpha),a\rangle
=\alpha(a_Q)$, where $a_Q$ is the infinitesimal action of
$a\in\mathfrak{gl}_d$.
The universal frame trivializes $\mathcal D_{d,\mathcal F}^{-1}$;
its character $\det^{-1}$ gives the infinitesimal action
\begin{equation}\label{sec6:atiyah-frame-complex}
 a\longmapsto(a_Q,-\tr(a)\,t\partial_t)
 \quad\text{on }Q\times\Gm.
\end{equation}
The twist $\lambda c_1(\mathcal D_{d,\mathcal F}^{-1})$
prescribes covector value $\lambda$ on $t\partial_t$, so descent
requires $\alpha(a_Q)-\lambda\tr(a)=0$.
With $\gamma=\lambda(-c_1(\mathcal D_{d,\mathcal F})+\sigma^*\beta)$,
the formula in \cite[\S5.1 and Remark~5.1]{AnelCalaque}, applied relatively over
$\Aone_\lambda$, gives
\begin{equation}\label{sec6:derived-hamiltonian-equivalence}
 T^*_{\gamma}(\mathcal P/\Aone_\lambda)
 \simeq\left[
 \left(T^*_{\lambda\sigma^*\beta}(Q/\Aone_\lambda)
       \mathbin{\times^{\mathbf R}_{\mathfrak{gl}_d^*\times \Aone_\lambda}}\Aone_\lambda\right)/\GL_d
 \right],
\end{equation}
where $\Aone_\lambda\to\mathfrak{gl}_d^*\times \Aone_\lambda$ is the section $\lambda\tr$.

Recall that classical truncation satisfies
$t_0(X\times_Z^{\mathbf R}Y)\simeq
t_0(X)\times_{t_0(Z)}t_0(Y)$ for derived stacks $X,Y,Z$, and
$t_0([X/G])\simeq[t_0(X)/G]$ for a derived stack $X$ with an action
of a smooth classical algebraic group $G$. Applying these identities to
the preceding derived Hamiltonian reduction gives
\[
 t_0T^*_{\gamma}(\mathcal P/\Aone_\lambda)
 \simeq[\mu_{\mathcal F,\beta}^{-1}(\lambda\tr)/\GL_d],
\]
where the moment-map fiber is taken scheme-theoretically. The equivalence
preserves the underlying framed finite sheaves and commutes with arbitrary
classical base change.
\end{proof}

We now describe $\mathcal{CM}_{d,\beta}(C/\Aone_\lambda)$ as a moduli
functor parametrizing extensions of framed torsion sheaves. To do so,
we interpret the moment-map condition of
Proposition~\ref{sec6:hamiltonian-presentation} in sheaf-theoretic terms.
Following Ben-Zvi and Nevins \cite[Lemma~5.8 and Theorem~5.9]{BN},
we first introduce a family of first-jet extensions over the Hodge line.

Let $q_1,q_2:C_S\times_S C_S\to C_S$ be the two projections and
$\Delta$ the diagonal. Put
$\mathcal J=q_1^*K(\Delta)|_{2\Delta}$, equipped with the two function
actions induced by $q_1$ and $q_2$. Its residue sequence is
\begin{equation}\label{sec6:adjoint-extension}
 0\longrightarrow\Delta_*K\longrightarrow\mathcal J
 \longrightarrow\Delta_*\OO\longrightarrow0.
\end{equation}
Let $\mathcal J_\lambda$ be the pushout of this extension along
multiplication by $\lambda$ on its kernel. For a finite sheaf $T$ on
$C_S$, flat over $S$ of relative length $d$, define
\[
 \mathcal J_\lambda(T):=(q_1)_*(\mathcal J_\lambda\otimes q_2^*T).
\]
The pushout sequence is locally split for the second function action,
so tensoring with $q_2^*T$ and pushing forward along $q_1$ gives an
exact sequence
\begin{equation}\label{sec6:canonical-extension}
 0\longrightarrow TK
 \xrightarrow{\kappa_T}\mathcal J_\lambda(T)
 \xrightarrow{p_T}T\longrightarrow0.
\end{equation}
The construction commutes with arbitrary base change, since $2\Delta$
is finite over $C_S$ under both projections. At $\lambda=1$, it recovers
the jet extension of Ben-Zvi and Nevins, while at $\lambda=0$, it is
canonically split.

We incorporate the twist $\beta$ into $\mathcal J_\lambda(T)$
by taking its contracted product with a twisted cotangent bundle of
$C^{[d]}$. To this end, we construct an action of the cotangent bundle on
$\mathcal J_\lambda(T)$ by automorphisms of extensions.

Let $\pi_D:D\to S$ be the projection of the Fitting divisor of $T$
and $\sigma_T:S\to C^{[d]}$ its support morphism. By duality,
\begin{equation}\label{sec6:support-covectors}
 \sigma_T^*\Omega^1_{C^{[d]}}\simeq(\pi_D)_*(K|_D).
\end{equation}
We normalize \eqref{sec6:support-covectors} so that for $d=1$
it is the identity $\Omega_C^1=K$.
Since $\Fitt_0(T)$ annihilates $T$, each section $\omega$ of
$\sigma_T^*\Omega^1_{C^{[d]}}$ defines a multiplication map
$m_T(\omega):T\to TK$. Put
\begin{equation}\label{sec6:support-automorphism}
 \mathcal U_T(\omega)=1+\kappa_Tm_T(\omega)p_T.
\end{equation}
Since $p_T\kappa_T=0$, we have
$\mathcal U_T(\omega)\mathcal U_T(\omega')
=\mathcal U_T(\omega+\omega')$.
Thus $\mathcal U_T(\omega)$ defines an automorphism
of~\eqref{sec6:canonical-extension} fixing both ends.
Let $\Omega$ be the relative cotangent bundle of
$C^{[d]}\times\Aone_\lambda$ over $\Aone_\lambda$, and let
$\mathcal T_{\lambda\beta}$ be the corresponding twisted cotangent
bundle of class $\lambda\beta$. Define
\[
 \mathcal J_\lambda^\beta(T):=
 \sigma_T^*\mathcal T_{\lambda\beta}
 \mathbin{\times^\Omega}\mathcal J_\lambda(T),
\]
using the convention $(t+\omega,x)\sim(t,\mathcal U_T(-\omega)x)$,
with the pullbacks to
$C_S$ understood. Since this action fixes both ends
of~\eqref{sec6:canonical-extension}, we obtain an exact sequence
\begin{equation}\label{sec6:twisted-canonical-extension}
 0\longrightarrow TK\longrightarrow\mathcal J_\lambda^\beta(T)
 \longrightarrow T\longrightarrow0.
\end{equation}
The construction commutes with arbitrary base change, and at
$\lambda=0$ the extension is canonically split.

\begin{definition}[Extension stacks]\label{sec6:extension-data}
Fix a line bundle $\mathcal F$ on $C$ and a support twist $\beta$.
An object of $\mathcal E_\beta(\mathcal F)$ over a $\Aone_\lambda$-scheme $S$
consists of $(\mathcal Q,\iota_{\mathcal F})\in
\mathrm{PS}_d(C,\mathcal F)(S)$, an extension
\begin{equation}\label{sec6:framed-extension}
 0\longrightarrow\mathcal F_SK\longrightarrow E_b
 \longrightarrow\mathcal Q\longrightarrow0,
\end{equation}
and an isomorphism of extensions
\begin{equation}\label{sec6:pushout-identification}
 \eta:E_b^\iota\xrightarrow{\sim}\mathcal J_\lambda^\beta(\mathcal Q).
\end{equation}
Here $\mathcal F_S$ is the pullback of $\mathcal F$ to $C_S$,
$E_b^\iota$ is the pushout by $\iota_{\mathcal F}\otimes\mathrm{id}_K$,
and $\eta$ induces the identity on $\mathcal QK$ and $\mathcal Q$.
Morphisms are isomorphisms of $\mathcal Q$ and $E_b$ preserving
the framing, the extension, and $\eta$, with the identity on
$\mathcal F_SK$; change of base is pullback. The sheaf $E_b$
is not required to be locally free.
\end{definition}

The support map sends the datum to
$(\operatorname{div}\Fitt_0(\mathcal Q),\lambda)$.
In the following example, $\OO_C$-linearity of $\eta$ becomes the
moment-map equation of
Proposition~\ref{sec6:hamiltonian-presentation}.

\begin{example}[Affine line and support charts]
\label{sec6:affine-model}
For $C=\Aone$, $\beta=0$, and $\lambda=1$, the preceding
Hamiltonian quotient is the usual rational Calogero--Moser phase
space \cite[\S1]{BN}. Its matrix presentation also makes the extension
datum concrete.

\emph{(i) The affine line.}
Use the coordinate $z$ and trivialize $K$ by $dz$. Over
$S=\Spec A$, a framed finite sheaf $T$ is a rank-$d$
bundle $V=(\pi_S)_*T$, an endomorphism $X=z|_V$, and
a vector $\iota=\iota(1)\in V$. Locally on $S$, choose a basis
of $V$. The resolution
\[
 0\longrightarrow A[z]\otimes_A V
 \xrightarrow{z-X}A[z]\otimes_A V
 \longrightarrow T\longrightarrow0
\]
identifies extensions of $T$ by $\OO K$ with covectors
$j:V\to A$. The corresponding extension is
\[
 E_b=\bigl(A[z]\,dz\oplus(A[z]\otimes_A V)\bigr)
             /\operatorname{im}(-j\,dz,z-X).
\]
Here $j$ is extended $A[z]$-linearly.
Let $s_E:V\to E_b^\iota$ be the $A$-linear map
$v\mapsto[(0,1\otimes v)]$. The residue lift
$j_{\lambda,z}:V\to\mathcal J_\lambda(T)$ is induced by
$dz_1/(z_1-z_2)$ in \eqref{sec6:adjoint-extension} and is natural
for subsheaves of $T$. Using $s_E$ and $j_{\lambda,z}$, with the kernel
first and the quotient second, every isomorphism fixing both ends
has the form $\eta=\left(\begin{smallmatrix}I&-Y\\0&I\end{smallmatrix}\right)$,
and the actions of $z$ are
\begin{equation}\label{sec6:extension-generation-blocks}
 Z_{E_b^\iota}=\begin{pmatrix}X&\iota j\\0&X\end{pmatrix},\qquad
 Z_{\mathcal J_\lambda(T)}
       =\begin{pmatrix}X&\lambda I\\0&X\end{pmatrix},\qquad
 \eta^{-1}=\begin{pmatrix}I&Y\\0&I\end{pmatrix}.
\end{equation}
Thus $\OO_C$-linearity of $\eta$, namely
$\eta Z_{E_b^\iota}=Z_{\mathcal J_\lambda(T)}\eta$,
is exactly $[X,Y]+\iota j=\lambda I_d$.

These are also cotangent coordinates on $Q_d(C)$: the
pairing and its value on an infinitesimal change of basis are
\begin{equation}\label{sec6:cotangent-pairing}
 \tr(Y\dot X)+j\dot\iota,\qquad
 (\dot X,\dot\iota)=([a,X],a\iota)
 \ \Longrightarrow\ \tr\bigl(([X,Y]+\iota j)a\bigr).
\end{equation}
Consequently the moment map is $[X,Y]+\iota j$, and the full
stack has presentation
\begin{equation}\label{sec6:matrix-presentation}
 \left[\{(X,Y,\iota,j):[X,Y]+\iota j=\lambda I_d\}/\GL_d\right],
\end{equation}
where $g$ acts by $(gXg^{-1},gYg^{-1},g\iota,jg^{-1})$.
The quotient retains arbitrary rank-$d$ bundles $V$ and their
automorphisms, rather than requiring a global basis.

To identify this $Y$ with the cotangent coordinate, we compute the pairing
by Serre duality.
Put $A_{T}=\OO\otimes_A V$ and
$H_{T}=\ker((\iota,\operatorname{ev}_{T}):
\OO\oplus A_{T}\to T)$. Its generators are
$h_0=(1,-\iota)$ and $h_w=(0,(z-X)w)$. A deformation
$(\dot X,\dot\iota)$ sends them to $\dot\iota$ and $\dot Xw$.
Serre duality applied to the displayed resolution represents the
cotangent vector \eqref{sec6:cotangent-pairing} by the extension
cocycle
\[
 w\longmapsto\bigl(h_0j(w)+h_{Yw}\bigr)\,dz:
 \qquad
 \tr(\dot\iota\,j+\dot X Y)=j\dot\iota+\tr(Y\dot X).
\]
Its pushouts to $\OO K$ and $A_{T}K$ have cocycles $j$
and
\[
 (z-X)Y-\iota j=Y(z-X)-\lambda I.
\]
The homotopy $Y$ identifies the latter extension with the cocycle
$-\lambda I$. Taking its Baer inverse gives the canonical
extension with cocycle $\lambda I$ and the identification with
block $-Y$ above. This is the local form of the global comparison
in Proposition~\ref{sec6:extension-cotangent}; it fixes the sign,
not only the moment equation.

The classical particle coordinates are visible on the open where
$X$ has distinct eigenvalues and $\lambda\ne0$. After ordering
them and normalizing the framing, the equation gives
\[
\begin{gathered}
 X=\operatorname{diag}(x_1,\ldots,x_d),\quad
 \iota=(1,\ldots,1)^{\mathsf t},\quad j=(\lambda,\ldots,\lambda),\\
 Y_{aa}=p_a,\qquad
 Y_{ab}=-\frac{\lambda}{x_a-x_b}\quad(a\ne b).
\end{gathered}
\]
The pairing \eqref{sec6:cotangent-pairing} becomes $\sum_a p_a\,dx_a$:
the $x_a$ and $p_a$ are positions and momenta, and $Y$ is the
rational Calogero--Moser Lax matrix in our sign convention.

\emph{(ii) General curves.}\label{sec6:support-charts}
After an \'etale localization on the base, choose an \'etale
coordinate $z$ near the finite support, separating its distinct
geometric points, and trivialize the framing there. If
$D=\operatorname{div}\Fitt_0(T)$ and
$P(z)=\det(zI-X)$, shrinking the base identifies $D$ with
$V(P)\subset\Aone_S$. Remove the other components of
$z^{-1}(V(P))$; formal \'etaleness then identifies the thickening
defined by $\mathcal I_D^r$ with $V(P^r)$ for every $r\geq1$.
These choices constitute a \emph{support chart}; see
\cite[Proposition~2.5.1 and Lemmas~2.5.2--2.5.3]{FG}.
After also trivializing $\mathcal T_{\lambda\beta}$, the finite sheaves,
principal parts, and first-order extensions have the presentation
in (i). The construction is equivariant under change of basis
and compatible with arbitrary base change. In particular, it
does not require distinct support or a reduced test scheme.
\end{example}

The following proposition gives the moduli description of
$\mathcal{CM}_{d,\beta}(C/\Aone_\lambda)$ used in the subsequent construction
from finite operators: its objects are the extensions and specified
identifications defined above.

\begin{proposition}[Extension presentation of CM]
\label{sec6:extension-cotangent}
There is a natural equivalence
\[
\mathcal{CM}_{d,\beta}(C/\Aone_\lambda)\simeq\mathcal E_\beta(\OO_C)
 =\left\{(T,\iota,E_b,\eta):
 \begin{array}{l}
 0\to K\to E_b\to T\to0,\\
 \eta:E_b^\iota\xrightarrow{\sim}\mathcal J_\lambda^\beta(T)
 \end{array}\right\}.
\]
The right-hand side denotes the stack of
Definition~\ref{sec6:extension-data}, with $T$ finite and flat of
length $d$ over the base and $\iota:\OO\to T$.
The equivalence preserves $(T,\iota)$ and commutes with arbitrary
base change.
\end{proposition}

\begin{proof}
We construct the comparison for $\beta=0$ from a homotopy
cartesian square of extension groupoids. We then use
Example~\ref{sec6:affine-model} to compare the two support actions,
and apply the contracted product with the prescribed support torsor.

\emph{1. The comparison for $\beta=0$.}
Fix $(T,\iota)\in\mathrm{PS}_d(C)(S)$ and put
\[
 V=(\pi_S)_*T,\qquad A_T=\pi_S^*V,\qquad
 f_T=(\iota,\operatorname{ev}_T):\OO_{C_S}\oplus A_T\longrightarrow T,
 \qquad H_T=\ker f_T.
\]
The evaluation map is surjective. On $Q_d(C)$, the universal kernel $H_T$ is finitely presented
and flat over the atlas, with vector-bundle fibers on $C$.
Lemma~\ref{lem:fiberwise-flatness} makes it a vector bundle.
For every family its pullback is the displayed kernel, since
$T$ is flat over the base. In particular,
\begin{equation}\label{sec6:extension-kernel-sequence}
 0\longrightarrow H_TK\longrightarrow(\OO_{C_S}\oplus A_T)K
 \xrightarrow{f_T\otimes1_K}TK\longrightarrow0.
\end{equation}
For a sheaf $M$ on $C_S$, let $\mathcal E_T(M)$ be the groupoid
of extensions of $T$ by $M$, with morphisms inducing the identity
on both ends. Let $p_{\OO}$ and $p_A$ be the two projections
from $H_TK$. Applying $\operatorname{Map}_{D(C_S)}(T,-[1])$
to \eqref{sec6:extension-kernel-sequence} gives the homotopy
cartesian square
\begin{equation}\label{sec6:extension-square}
 \begin{array}{ccc}
 \mathcal E_T(H_TK)&\xrightarrow{\ (p_{\OO})_*\ }&\mathcal E_T(K)\\[4pt]
 {\scriptstyle(p_A)_*}\big\downarrow&&
 \big\downarrow{\scriptstyle(\iota\otimes1_K)_*}\\[4pt]
 \mathcal E_T(A_TK)&\xrightarrow{\ -(\operatorname{ev}_T\otimes1_K)_*\ }&
 \mathcal E_T(TK).
 \end{array}
\end{equation}
The minus sign means Baer inverse. It is forced by
$(\iota\otimes1_K)p_{\OO}+(\operatorname{ev}_T\otimes1_K)p_A=0$.
The specified isomorphism between pushouts is part of the square.

The extension fixed by the moment condition is canonical. Tensor
the full diagonal residue sequence
$0\to q_1^*K\to q_1^*K(\Delta)\to\Delta_*\OO\to0$
with $q_2^*T$ and push forward by $q_1$. It gives
$0\to A_TK\to\mathcal V_T\to T\to0$, representing the
relative Serre-duality unit $u_T:T[-1]\to A_TK$.
Restriction to $2\Delta$ identifies its pushout along
$\operatorname{ev}_T\otimes1_K$ with $\mathcal J_1(T)$. Thus, for the pushout
$\mathcal V_{T,-\lambda}$ by $-\lambda$,
\[
 -(\operatorname{ev}_T\otimes1_K)_*\mathcal V_{T,-\lambda}
 \simeq\mathcal J_\lambda(T).
\]
The residue normalization identifies $u_T$ with the trace
functional, as in \cite[Lemma~5.8]{BN}.

The cotangent description \cite[Lemmas~5.3 and~5.5]{BN}
represents a cotangent vector on $Q_d(C)$ by an extension
$0\to H_TK\to\mathcal R\to T\to0$.
If $r_A$ is the class of its $A_TK$-pushout, the frame action
$q\mapsto qg^{-1}$ gives
\begin{equation}\label{sec6:extension-moment-map}
 \mu(\mathcal R)(a)
 =-\langle r_A,\operatorname{ev}_T\circ\pi_S^*a\rangle,
 \qquad a\in\End(V).
\end{equation}
Relative Serre duality identifies
\[
 R(\pi_S)_*R\sHom(T,A_TK)[1]
 \simeq\bigl(R(\pi_S)_*R\sHom(A_T,T)\bigr)^\vee
 \simeq\End(V)^\vee[0].
\]
Consequently $\mu(\mathcal R)=\lambda\tr$ is precisely
$r_A=-\lambda u_T$. The same identity makes
$\mathcal E_T(A_TK)$ discrete, so the isomorphism
$(p_A)_*\mathcal R\simeq\mathcal V_{T,-\lambda}$ is unique
whenever it exists. Proposition~\ref{sec6:hamiltonian-presentation}
and \eqref{sec6:extension-square} therefore give, over the fixed
framed family,
\begin{equation}\label{sec6:extension-moment-fiber}
 \begin{aligned}
 \mathcal{CM}_{d,0}(C/\Aone_\lambda)_{(T,\iota)}
 &\simeq\mathcal E_T(H_TK)
       \mathbin{\times^h_{\mathcal E_T(A_TK)}}
          \{\mathcal V_{T,-\lambda}\}\\
 &\simeq\mathcal E_T(K)
       \mathbin{\times^h_{\mathcal E_T(TK)}}
          \{\mathcal J_\lambda(T)\}.
 \end{aligned}
\end{equation}
The last groupoid is exactly the fiber of $\mathcal E_0(\OO_C)$.
The construction respects isomorphisms of the framed sheaf and
hence descends from $Q_d(C)$.

The functor from cotangent data to extension data sends
$\mathcal R$ to $(p_{\OO})_*\mathcal R$, with the specified
isomorphism supplied by \eqref{sec6:extension-square}.
Taking the homotopy fiber provides its inverse and the natural
inverse identifications. Thus we obtain a canonical equivalence
\begin{equation}\label{sec6:extension-comparison-zero}
 \Xi_0:\mathcal E_0(\OO_C)\xrightarrow{\sim}
 \mathcal{CM}_{d,0}(C/\Aone_\lambda).
\end{equation}
By the Serre-duality calculation in
Example~\ref{sec6:affine-model}\textup{(i)}, the matrix $Y$ in $\eta$ is the
cotangent coordinate pairing with the deformation of $X$. We use this established identification to
check equivariance.

\emph{2. Equivariance under translations.}
For $\omega\in\Gamma(S,\sigma_T^*\Omega^1_{C^{[d]}})$, the actions are
\begin{equation}\label{sec6:extension-support-actions}
 a^{\mathcal E}_\omega(E_b,\eta)
 =(E_b,\mathcal U_T(-\omega)\eta),\qquad
 a^{\CM}_\omega(\chi)=\chi+\sigma^*\omega.
\end{equation}
Here $\chi$ lies in the moment-map fiber.
The second action preserves the moment level since $\sigma$
is invariant under the frame action. We claim that
\begin{equation}\label{sec6:extension-equivariance}
 \Xi_0\circ a^{\mathcal E}_\omega
 \simeq a^{\CM}_\omega\circ\Xi_0.
\end{equation}
Take an \'etale support chart over $S=\Spec A$ as in
Example~\ref{sec6:affine-model}\textup{(ii)}, with coordinate
$z$, and use $dz$ to trivialize $K$. Write
$V=(\pi_S)_*T$, $X=z|_V$, and $P(z)=\det(zI-X)$.
By \eqref{sec6:support-covectors}, write
$\omega=h(z)\,dz\bmod P$, where $h\in A[z]$ has degree
less than $d$. Then $m_T(\omega)=h(X)\,dz$.
With the kernel first and quotient second,
Example~\ref{sec6:affine-model}\textup{(i)} gives
\[
 \eta=\begin{pmatrix}I&-Y\\0&I\end{pmatrix},\qquad
 \mathcal U_T(\omega)=\begin{pmatrix}I&h(X)\\0&I\end{pmatrix},\qquad
 \mathcal U_T(-\omega)\eta
 =\begin{pmatrix}I&-Y-h(X)\\0&I\end{pmatrix}.
\]
Consequently the extension action is
$(X,Y,\iota,j)\mapsto(X,Y+h(X),\iota,j)$.
It preserves $[X,Y]+\iota j=\lambda I$, because $h(X)$
commutes with $X$.

We identify the same transformation on the cotangent side.
The cotangent pairing in
Example~\ref{sec6:affine-model}\textup{(i)} is
$\tr(Y\dot X)+j\dot\iota$.
For a first-order variation $\dot X$, let $\dot P$ be the
induced variation of the monic polynomial $P$.
Jacobi's formula in $A[z,P^{-1}]$ gives
\[
 \frac{\dot P(z)}{P(z)}
 =-\tr\bigl((zI-X)^{-1}\dot X\bigr).
\]
The finite-duality pairing therefore gives
\begin{equation}\label{sec6:support-pairing}
 \begin{aligned}
 \langle\omega,d\sigma(\dot X)\rangle
 &=-\operatorname{Res}_D
       \left(h(z)\frac{\dot P(z)}{P(z)}\,dz\right)\\
 &=\operatorname{Res}_D
       \bigl(h(z)\tr((zI-X)^{-1}\dot X)\,dz\bigr)
   =\tr\bigl(h(X)\dot X\bigr).
 \end{aligned}
\end{equation}
Here $\operatorname{Res}_D$ is the residue of a principal part
along $D$; on the affine line it is minus the residue at
infinity. The last equality follows by expanding
$(zI-X)^{-1}=\sum_{r\geq0}X^rz^{-r-1}$ at infinity and
taking the coefficient of $z^{-1}$. These identities hold
over the algebra $A$. $\sigma^*\omega$ vanishes on variations of the framing with $T$ fixed. Thus adding
$\sigma^*\omega$ to the cotangent vector also sends $Y$
to $Y+h(X)$ and leaves $X,\iota,j$ fixed. This proves
\eqref{sec6:extension-equivariance} on the support charts;
equivalently,
\begin{equation}\label{sec6:support-covector-action}
 \eta\longmapsto\mathcal U_T(\omega)\eta
 \quad\Longleftrightarrow\quad
 \chi\longmapsto\chi-\sigma^*\omega.
\end{equation}
Since the ideal of the relative Cartier divisor $D$
annihilates $T$ and acts injectively on $K$, we have
$\Hom(T,K)=0$. Thus a morphism of extension data over a
fixed isomorphism of framed sheaves is unique when it exists;
the same holds on the cotangent side by $\Xi_0$.
The local isomorphisms in \eqref{sec6:extension-equivariance}
therefore glue uniquely. By uniqueness, these isomorphisms
are compatible with the group law and satisfy all coherence
conditions.

\emph{3. The general support twist.}
The definitions of the twisted jet extension and of cotangent
translation give
\begin{equation}\label{sec6:extension-twisted-products}
 \begin{aligned}
 \mathcal E_\beta(\OO_C)
 &\simeq\mathcal T_{\lambda\beta}
       \mathbin{\times^\Omega}\mathcal E_0(\OO_C),\\
 \mathcal{CM}_{d,\beta}(C/\Aone_\lambda)
 &\simeq\mathcal T_{\lambda\beta}
       \mathbin{\times^\Omega}\mathcal{CM}_{d,0}(C/\Aone_\lambda).
 \end{aligned}
\end{equation}
For the first identification, a local section $t$ of the support torsor gives
$j_t:\mathcal J_\lambda(T)\xrightarrow{\sim}
\mathcal J_\lambda^\beta(T)$.
Writing $\eta_t=j_t^{-1}\eta$, we have
\[
 j_{t+\omega}=j_t\mathcal U_T(-\omega),\qquad
 \eta_{t+\omega}=\mathcal U_T(\omega)\eta_t.
\]
These formulas give the contracted-product relation for
$a^{\mathcal E}_\omega$. On the CM side, the relation for
$a^{\CM}_\omega$ reproduces the cotangent transitions
\eqref{sec6:atlas-cotangent-translation}.
Applying the contracted product to the equivariant equivalence
\eqref{sec6:extension-comparison-zero} yields
\begin{equation}\label{sec6:extension-comparison-twisted}
 \Xi_\beta=\mathrm{id}_{\mathcal T_{\lambda\beta}}
       \mathbin{\times^\Omega}\Xi_0:
 \mathcal E_\beta(\OO_C)\xrightarrow{\sim}
 \mathcal{CM}_{d,\beta}(C/\Aone_\lambda).
\end{equation}
In local trivializations of $\mathcal T_{\lambda\beta}$, the two transition rules are
\begin{equation}\label{sec6:cotangent-translation}
 \eta_b=\mathcal U_T(\lambda\beta_{ab})\eta_a,\qquad
 \chi_b=\chi_a-\lambda\sigma^*\beta_{ab}.
\end{equation}
Functoriality of the contracted product preserves the natural
inverse identifications. The construction uses the prescribed
torsor $\mathcal T_{\lambda\beta}$ and hence its chosen closed
cocycle. All constructions are natural in the framed sheaf and
the test scheme, so this is an equivalence of the stated stacks
over $\Aone_\lambda$, compatible with arbitrary base change.
\end{proof}

The preceding equivalence uses trivial framing. To relate it to the
fixed-framing cotangent presentation, we compute the change in the
determinant twist. Tensoring gives
\[
 \tau_{\mathcal F}:\mathrm{PS}_d(C)
       \xrightarrow{\sim}\mathrm{PS}_d(C,\mathcal F),\qquad
 (T,\iota)\longmapsto
 (T\otimes\mathcal F,\iota\otimes\mathrm{id}_{\mathcal F}),
\]
with inverse tensoring by $\mathcal F^{-1}$.
For the universal divisor $p:\mathcal Z_d\to C^{[d]}$, let
\[
 \mathcal N_d(\mathcal M)
 =\det p_*(\mathcal M|_{\mathcal Z_d})
       \otimes(\det p_*\OO_{\mathcal Z_d})^{-1}
\]
be the norm of a line bundle $\mathcal M$ on $C$.
The same notation applies to a line bundle on $\mathcal Z_d$.
The norm is multiplicative and commutes with arbitrary base change.

\begin{lemma}
\label{sec6:bn-comparison}
For any fixed line bundle $\mathcal F$ on $C$, the equivalence
$\tau_{\mathcal F}$ induces an equivalence
\[
 t_0T^*_{\lambda(-c_1(\mathcal D_{d,\mathcal F})+\sigma^*\beta)} (\mathrm{PS}_d(C,\mathcal F)\times \Aone_\lambda/\Aone_\lambda) \simeq\mathcal{CM}_{d,\,\beta-c_1(\mathcal N_d(\mathcal F))}(C/\Aone_\lambda).
\]
\end{lemma}
\begin{proof}
Let $T$ be an $S$-flat family of length-$d$ sheaves on $C_S$, with
Fitting divisor $D$ and support morphism $\sigma_T:S\to C^{[d]}$.
Write $\pi:C_S\to S$ and let $\mathcal F_S$ be the pullback of
$\mathcal F$. Locally, $T$ admits a resolution by two vector bundles
of equal rank whose determinant cuts out $D$.
By Deligne \cite[\S7.1, pp.~146--147]{Deligne}, the norm functor
associated to $T$ is canonically identified with that of $D$.
Expanding their determinant descriptions gives
\[
 \det\pi_*(T\otimes\mathcal F_S)\otimes(\det\pi_*T)^{-1}
 \simeq\det\pi_*(\OO_D\otimes\mathcal F_S)\otimes(\det\pi_*\OO_D)^{-1}
 \simeq\sigma_T^*\mathcal N_d(\mathcal F).
\]
The last isomorphism follows from the definition of $\mathcal N_d$
and base change for the universal divisor. Tensoring by
$\det\pi_*T$ yields
\begin{equation}\label{sec6:determinant-framing}
 \det\pi_*(T\otimes\mathcal F_S)
 \simeq\det\pi_*T\otimes\sigma_T^*\mathcal N_d(\mathcal F).
\end{equation}
This isomorphism is natural under isomorphisms of $T$, including
automorphisms, and compatible with arbitrary base change. It therefore
gives an isomorphism of line bundles on the stack,
\[
 \tau_{\mathcal F}^*\mathcal D_{d,\mathcal F}
 \simeq\mathcal D_d\otimes\sigma^*\mathcal N_d(\mathcal F).
\]
Choose compatible local frames for the determinant and norm line bundles.
For the chosen frames of $\mathcal N_d(\mathcal F)$, define
$g_{\mathcal N,ab}$ by $e_{\mathcal N,b}=e_{\mathcal N,a}g_{\mathcal N,ab}^{-1}$.
The induced support cocycle is
$\beta_{ab}-d\log g_{\mathcal N,ab}$. The cotangent lift of
$\tau_{\mathcal F}$ gives the asserted equivalence over
$\Aone_\lambda$ with twist $\beta-c_1(\mathcal N_d(\mathcal F))$,
with the stated closed representatives.
\end{proof}

\begin{remark}
\label{sec6:bn-remark}
At $\lambda=1$ and $\beta=0$, the left side of
\eqref{sec6:hamiltonian-equivalence} is the cotangent stack twisted
by the dual of the determinant line in \cite[Theorem~5.9]{BN}.
By \cite[Theorem~1.4\textup{(2)}]{BN}, it parametrizes
$\mathcal F$-framed $\DD_1$-bundles of rank one and second
Chern class $d$. Lemma~\ref{sec6:bn-comparison} identifies this
specialization in the normalized framing as
\begin{equation}\label{sec6:bn-specialization}
 \left.\mathcal{CM}_{d,-c_1(\mathcal N_d(\mathcal F))}(C/\Aone_\lambda)\right|_{\lambda=1}
 \simeq t_0T^*_{-c_1(\mathcal D_{d,\mathcal F})}
                   \mathrm{PS}_d(C,\mathcal F).
\end{equation}
In particular, trivial framing gives $\beta=0$. The moment-map
sign in this paper is fixed by \eqref{sec6:atiyah-frame-complex}.
\end{remark}

In the matrix description of Calogero--Moser spaces given in Example~\ref{sec6:affine-model}, the usual stability condition requires that $V$ be generated by the framing vector under the actions of $X$ and $Y$ \cite[\S1]{BN}. The extension description of Proposition~\ref{sec6:extension-cotangent} allows us to characterize this condition intrinsically and, more generally, to impose a bound on the number of iterations of $Y$ needed to generate $V$ over $\CC[X]$.

Let $(\mathcal Q,\iota_{\mathcal F},E_b,\eta)\in\mathcal E_0(\mathcal F)(S)$. Write $a:\mathcal F K\hookrightarrow E_b$ for the inclusion in the extension defining $E_b$. Recall that the pushout along $\iota_{\mathcal F}\otimes 1_K$ is given by
\[E_b^\iota=\frac{E_b\oplus\mathcal QK}{\im(a,-\iota_{\mathcal F}\otimes 1_K)}.\]
For a subsheaf $u:I\hookrightarrow\mathcal Q$ containing $\im\iota_{\mathcal F}$, we define
\begin{equation}\label{sec6:extension-quotient-map}
r_I:E_b^\iota\longrightarrow(\mathcal Q/I)K,\qquad [e,v]\longmapsto v\bmod IK.
\end{equation}
This is well defined since $\im\iota_{\mathcal F}\subseteq I$. Since $\eta$ induces the identity on $\mathcal QK$, the composition $r_I\eta^{-1}\mathcal J_\lambda(u)$ vanishes on $IK$ and hence induces a morphism $\xi_I:I\to(\mathcal Q/I)K$, characterized by
\begin{equation}\label{sec6:extension-generation-map}
\xi_I p_I=r_I\eta^{-1}\mathcal J_\lambda(u),
\end{equation}
where $p_I:\mathcal J_\lambda(I)\twoheadrightarrow I$ is the natural projection.

\begin{definition}\label{sec6:extension-generation}
The \textbf{generation filtration} of $(\mathcal Q,\iota_{\mathcal F},E_b,\eta)$ is the increasing filtration $I_0\subseteq I_1\subseteq\cdots\subseteq\mathcal Q$ defined recursively by $I_0=\im\iota_{\mathcal F}$ and
\begin{equation}\label{sec6:extension-generation-filtration}
I_{r+1}/I_r=\im\left(\xi_{I_r}\otimes K^{-1}:I_rK^{-1}\longrightarrow\mathcal Q/I_r\right).
\end{equation}
\end{definition}

We now give an interpretation of the vanishing of $\xi_I$ in terms of the extension data. Let $E_I=E_b\times_{\mathcal Q}I$ and let $E_I^{\iota:I}$ be its pushout along $\mathcal F K\to IK$. The natural morphism $E_I^{\iota:I}\to E_b^\iota$ identifies
\begin{equation}\label{sec6:restricted-extension-image}
E_I^{\iota:I}=p^{-1}(I)\cap\ker r_I,
\end{equation}
where $p:E_b^\iota\to\mathcal Q$ is the natural projection. Indeed, both sides consist of classes $[e,v]$ with $e\in E_I$ and $v\in IK$, modulo the same relations.

The jet sequence
\[0\longrightarrow IK\longrightarrow\mathcal J_\lambda(I)\longrightarrow I\longrightarrow 0\]
is exact, and $\mathcal J_\lambda(u)$ is injective. Since $\eta$ is an isomorphism of extensions, $\eta^{-1}(\mathcal J_\lambda(I))\subseteq p^{-1}(I)$. It follows from \eqref{sec6:extension-generation-map} and \eqref{sec6:restricted-extension-image} that $\xi_I=0$ if and only if $\eta$ restricts to an isomorphism of extensions
\[\eta_I:E_I^{\iota:I}\xrightarrow{\sim}\mathcal J_\lambda(I).\]

\begin{example}[Generation filtration in CM coordinates]\label{sec6:extension-generation-matrix}
Take a support chart over $S=\Spec A$ as in Example~\ref{sec6:affine-model}\textup{(ii)}, with trivial framing $\mathcal F=\OO_C$, and trivialize $\mathcal T_{\lambda\beta}$. Put $V=(\pi_S)_*\mathcal Q$, $V_I=(\pi_S)_*I$, and $X=z|_V$, and write $\iota:A\to V$ for the framing on constants. We identify $(\pi_S)_*((\mathcal Q/I)K)$ with $V/V_I$ using $dz$.

By \eqref{sec6:extension-generation-blocks}, for $v\in V_I$, we have
\[\eta^{-1}(j_{\lambda,z}(v))=s_E(v)+Yv\,dz.\]
Since $r_I(s_E(v))=0$, the morphism $\xi_I$ corresponds to
\[V_I\longrightarrow V/V_I,\qquad v\longmapsto Yv\bmod V_I.\]

Put $V_r=(\pi_S)_*I_r$. By \eqref{sec6:extension-generation-filtration}, we have $V_0=A[X]\iota(1)$ and $V_{r+1}=V_r+A[X]YV_r$. Since $V_r$ is $X$-invariant and contains $\iota(1)$, the moment-map equation $[Y,X]=\iota j-\lambda I_V$ implies
\begin{equation}\label{sec6:commutator-powers}
[Y,f(X)]V_r\subseteq V_r,\qquad f\in A[z].
\end{equation}
It follows by induction on $r$ that
\begin{equation}\label{sec6:intrinsic-generation-matrix}
(\pi_S)_*I_r=\sum_{k=0}^r A[X]Y^k\iota(1).
\end{equation}
\end{example}

The generation filtration is preserved by isomorphisms of extension data by construction. To define the generation filtration for arbitrary $\beta$, we show that it is independent of the choice of local trivialization of $\mathcal T_{\lambda\beta}$.

\begin{lemma}\label{sec6:extension-generation-invariance}
For a section $\zeta$ of the pullback of $\Omega^1_{C^{[d]}}$ to $S$, replacing $\eta$ by $\mathcal U_{\mathcal Q}(-\zeta)\eta$ preserves the generation filtration.
\end{lemma}

\begin{proof}
For $u:I\hookrightarrow\mathcal Q$, we have
\[\mathcal U_{\mathcal Q}(\zeta)\mathcal J_\lambda(u)=\mathcal J_\lambda(u)\mathcal U_I(\zeta).\]
Since $\mathcal U_I(\zeta)$ induces the identity on $I$, it follows from \eqref{sec6:extension-generation-map} that $\xi_I$ is unchanged. Hence the filtration defined by \eqref{sec6:extension-generation-filtration} is unchanged.
\end{proof}

For an object of $\mathcal E_\beta(\OO_C)$, locally trivialize $\mathcal T_{\lambda\beta}$ and form the generation filtration on the resulting untwisted extension datum. By Lemma~\ref{sec6:extension-generation-invariance}, these filtrations agree on overlaps and hence define a filtration of $\mathcal Q$.

We next check compatibility with arbitrary base change by
working with the successive quotients; the intermediate
subsheaves need not be flat.

\begin{lemma}\label{sec6:extension-generation-base-change}
The formation of the quotients $\mathcal Q/I_r$ commutes with arbitrary base change.
\end{lemma}

\begin{proof}
Let $f:S'\to S$, write $\mathcal Q'=f^*\mathcal Q$, and denote the generation filtration of the pulled-back datum by $I'_r$. The assertion for $r=0$ follows from $\mathcal Q/I_0=\coker\iota_{\mathcal F}$.

Suppose that the natural map $f^*(\mathcal Q/I_r)\to\mathcal Q'/I'_r$ is an isomorphism. Then $I'_r=\im(f^*I_r\to\mathcal Q')$. By naturality of \eqref{sec6:extension-generation-map}, under the identification of the targets, $f^*\xi_{I_r}$ is the composite of the surjection $f^*I_r\twoheadrightarrow I'_r$ with $\xi_{I'_r}$. Hence, by \eqref{sec6:extension-generation-filtration} and right exactness of pullback,
\[
 f^*(\mathcal Q/I_{r+1})\simeq\coker(\xi_{I'_r}\otimes K^{-1})=\mathcal Q'/I'_{r+1}.
\]
This completes the induction.
\end{proof}

\begin{proposition}\label{sec6:bounded-generation-open}
For every integer $r\geq0$, the condition $I_r=\mathcal Q$
defines an open substack of $\mathcal E_0(\mathcal F)$,
compatible with arbitrary base change and preserved by support
translations. For $\mathcal F=\OO_C$, it descends to an open
substack of $\mathcal{CM}_{d,\beta}(C/\Aone_\lambda)$ for every
support twist $\beta$.
\end{proposition}
\begin{proof}
Since $\mathcal Q/I_r$ is of finite type and supported on the divisor $D$, which is finite over $S$, the subset
\[U=S\setminus\pi_S(\operatorname{Supp}(\mathcal Q/I_r))\]
is open. By Lemma~\ref{sec6:extension-generation-base-change} and Nakayama's lemma, a morphism $f:S'\to S$ factors through $U$ if and only if $\mathcal Q'/I'_r=0$.

The condition is preserved by isomorphisms of extension data and, by Lemma~\ref{sec6:extension-generation-invariance}, is independent of the local trivialization of $\mathcal T_{\lambda\beta}$. Hence for $\mathcal F=\OO_C$, these opens descend to open substacks of $\mathcal{CM}_{d,\beta}(C/\Aone_\lambda)$ via Proposition~\ref{sec6:extension-cotangent}.
\end{proof}

We use the generation filtration to define stability and the stronger
generation bounds needed for distilled parameters. By
Proposition~\ref{sec6:extension-cotangent}, the filtration is
defined intrinsically on the full CM stack.

\begin{definition}\label{sec6:cm-stability}
For $d>0$, an object of
$\mathcal{CM}_{d,\beta}(C/\Aone_\lambda)$ is \textbf{stable} if
$I_{d-1}=T$ on every geometric fiber; for $d=0$, every object is
stable. Write $\mathrm{CM}_{d,\beta}(C/\Aone_\lambda)$ for this
open substack. For an integer $n\geq1$, write
$\CM_{d,\beta}^{\le n}$ for the open condition $I_{n-1}=T$.
\end{definition}

These conditions are independent of the support coordinate, frame, and local trivialization of the torsor by Proposition~\ref{sec6:bounded-generation-open}.
In the support charts of Example~\ref{sec6:affine-model}\textup{(ii)}
(see Example~\ref{sec6:extension-generation-matrix}), the bound is
equivalent, over $S=\Spec A$, to
\begin{equation}\label{sec6:cm-bound}
 V=\sum_{k=0}^{n-1}A[X]Y^k\iota(1).
\end{equation}
This condition implies stability, as the proof below shows.

\begin{proposition}\label{sec6:cm-geometry}
Where $\lambda$ is invertible, every point of $\mathcal{CM}_{d,\beta}(C/\Aone_\lambda)$ is stable. The stable locus is a separated algebraic space, smooth over $\Aone_\lambda$ of relative dimension $2d$.
\end{proposition}

\begin{proof}
We first prove that every point with $\lambda\neq 0$ is stable. Working \'{e}tale locally as in Example~\ref{sec6:affine-model}\textup{(ii)}, let $V_{\mathrm{gen}}$ be the smallest $X,Y$-invariant subspace containing $\iota(1)$ on a geometric fiber. By Example~\ref{sec6:extension-generation-matrix},
\[V_{\mathrm{gen}}=\bigcup_{r\geq 0}V_r.\]
Since the filtration stabilizes whenever $V_r=V_{r+1}$, and $V_0\neq 0$ whenever $V_{\mathrm{gen}}=V\neq 0$, the condition $V_{d-1}=V$ for $d>0$ is equivalent to $V_{\mathrm{gen}}=V$. In particular, \eqref{sec6:cm-bound} implies stability. Taking the trace of the moment-map equation on $V/V_{\mathrm{gen}}$, we obtain $0=\lambda\dim(V/V_{\mathrm{gen}})$. Hence every point with $\lambda\neq 0$ is stable.

We next prove that the stable locus is a smooth algebraic space of relative dimension $2d$. The differential of the moment map is given by
\[d\mu=[\dot X,Y]+[X,\dot Y]+\dot\iota j+\iota\dot j.\]
Let $a\in\End(V)$ satisfy $\tr(a\,d\mu)=0$ for all $(\dot X,\dot Y,\dot\iota,\dot j)$. Since
\[\tr(a\,d\mu)=\tr([Y,a]\dot X+[a,X]\dot Y)+ja\dot\iota+\dot j a\iota,\]
we obtain $[a,X]=[a,Y]=0$ and $a\iota=ja=0$. By stability, $V$ is generated by $\iota(1)$ under $X$ and $Y$, so $a=0$. Thus $d\mu$ is surjective by the nondegeneracy of the trace pairing. Similarly, any automorphism commuting with $X,Y$ and fixing $\iota(1)$ is the identity, over any test algebra, since the vectors obtained by applying words in $X,Y$ to $\iota(1)$ generate $V$ locally. Hence the $\GL_d$-action on the stable locus is free, and its quotient is a smooth algebraic space over $\Aone_\lambda$ of relative dimension $(2d^2+2d)-d^2-d^2=2d$.

Finally, we prove separatedness by the valuative criterion. Let $R$ be a valuation ring and consider two stable families over $R$ whose generic fibers are isomorphic. Since the support divisors agree on the generic fiber and $C^{[d]}$ is separated, they agree over $R$. We may therefore work \'{e}tale locally using the same presentation \eqref{sec6:matrix-presentation}. By stability, we can choose words in $X,Y$ whose values on $\iota(1)$ form a basis of the first family over $R$. The generic isomorphism sends these vectors to the corresponding vectors in the second family and hence extends to a morphism over $R$. Applying the same argument to its inverse gives an isomorphism over $R$. The extension is unique and therefore descends, proving separatedness.
\end{proof}

We use the conventions of Section~\ref{conv:base}.
Let $\beta_{\mathsf G}$ be the twisting class defined below in
\eqref{sec6:gl-support-twist} for $\GL_n$ and
\eqref{sec6:sl-support-twist} for $\SL_n$. Put
$\DP_{\CM,\mathsf G}^{d}:=\CM_{d,\beta_{\mathsf G}}^{\le n}$
for the open substack of Definition~\ref{sec6:cm-stability}, using the
comparison choices fixed after \eqref{sec6:framing-normalization}.

By Proposition~\ref{prop:residue-smoothness}, $\DP_{\TC,\mathsf G}^{d}$ carries a relative symplectic form over $\Aone_\lambda$. The space $\DP_{\CM,\mathsf G}^{d}$, being an open substack of the classical truncation of the twisted cotangent stack of $\mathrm{PS}_d(C)$, carries a relative symplectic form by the smooth Hamiltonian reduction of Propositions~\ref{sec6:hamiltonian-presentation} and~\ref{sec6:cm-geometry}.

\begin{theorem}\label{sec6:main-equivalence}
The forward construction of Section~\ref{sec6:forward-construction}
induces a symplectic isomorphism over $\Aone_\lambda$,
\[
 \Phi_{\mathsf G}:\DP_{\TC,\mathsf G}^{d}
       \xrightarrow{\sim}\DP_{\CM,\mathsf G}^{d},
\]
preserving the support divisor and commuting with arbitrary base change.
\end{theorem}

For data arising from a triple, the support divisor is $D_i$.
For $\SL_n$, before taking the quotient by $\Pic^0(C)[n]$,
the isomorphism lifts to a
$\Pic^0(C)[n]$-equivariant isomorphism
\[
 \widetilde\DP_{\TC,\SL_n}^{d}
 \simeq U_{n,d}\times_{C^{[d]}}\DP_{\CM,\SL_n}^{d},
\]
where torsion lines translate the class $[W]$ of
Definition~\ref{def:root-cover} and act trivially on the CM factor.

\subsection{Framing and twisting classes}\label{sec6:prescribed-twist}
We compute the twisting classes in Theorem~\ref{sec6:main-equivalence}
by comparing $\mathcal E_0(\mathcal F)$ with $\mathcal E_0(\OO_C)$,
where $\mathcal F=\vartheta W^\vee(D)$ is the residue framing and
$\vartheta$ is a fixed theta characteristic. Since the line bundle
$W$ varies in the $\SL_n$ case, we first extend
Definition~\ref{sec6:extension-data} to allow families of framing lines.
The twisting classes then arise from the support translations
relating local normalizations of the framing.

\begin{definition}[Extension stacks with varying framing]
\label{sec6:extension-families}
Let $u:U\to C^{[d]}\times\Aone_\lambda$, write $\pi_U:C_U\to U$
for the projection, and let $\mathcal Z_U\subset C_U$ be the
pullback of the universal divisor. Given a line bundle $\mathcal F$
on $C_U$, define $\mathcal E_0(\mathcal F)$ as the stack over $U$
parametrizing the extension data of Definition~\ref{sec6:extension-data}
with framing line $\mathcal F_S$ and support divisor $\mathcal Z_S$
over each $S\to U$.
\end{definition}

When $\mathcal F$ is pulled back from a fixed line bundle on $C$,
this recovers the base change of the corresponding fixed-framing
stack to $U$.

To compare $\mathcal E_0(\mathcal F)$ with $\mathcal E_0(\OO_C)$,
we first trivialize the framing by tensoring the extension data over
$S\to U$ by $\mathcal F_S^{-1}$. It remains to identify the jet extensions
\[
 \mathcal J_\lambda(\mathcal Q)\otimes\mathcal F_S^{-1}
 \simeq\mathcal J_\lambda(\mathcal Q\otimes\mathcal F_S^{-1}).
\]
To construct such an identification, we introduce the notion of
a connection value along the support divisor.

\begin{definition}[$\lambda$-connections along the support divisor]
\label{sec6:connection-values}
Let $\mathcal C_{\mathcal F,\lambda}$ be the sheaf on the big fppf
site of $U$ whose sections over $S\to U$ are relative
$\OO_S$-linear maps satisfying
\[
 c:\mathcal F_S\longrightarrow(\mathcal F_SK)|_{\mathcal Z_S},
 \qquad c(fs)=f|_{\mathcal Z_S}c(s)
       +\lambda s|_{\mathcal Z_S}\,d_Cf|_{\mathcal Z_S}.
\]
\end{definition}

The restricted first-jet sequence splits Zariski locally over $U$,
and any two connection values differ by a section of
$(\pi_U|_{\mathcal Z_U})_*(K|_{\mathcal Z_U})$. Thus, via
\eqref{sec6:support-covectors}, $\mathcal C_{\mathcal F,\lambda}$
is a torsor under $u^*\Omega$, where $\Omega$ is the relative
cotangent bundle of $C^{[d]}\times\Aone_\lambda$ over $\Aone_\lambda$.

The comparison between the two extension stacks is governed by the
torsor of connection values. Write $-\mathcal C_{\mathcal F,\lambda}$
for the opposite torsor, with action $c\star\zeta=c-\zeta$, and
adopt the contracted-product convention of Section~\ref{sec6:cm-moduli},
with pullbacks to $U$ understood.

\begin{proposition}
\label{sec6:framing-jet-normalization}\label{sec6:extension-comparison}
\label{sec6:jet-tensor-comparison}
For every line bundle $\mathcal F$ as in Definition~\ref{sec6:extension-families},
there is a natural equivalence of full extension stacks over $U$
\begin{equation}\label{sec6:normalization-torsor}
 \mathcal E_0(\mathcal F)\simeq
 (-\mathcal C_{\mathcal F,\lambda})\mathbin{\times^\Omega}\mathcal E_0(\OO_C).
\end{equation}
It preserves support and commutes with arbitrary base change.
\end{proposition}

\begin{proof}
For $e=(\mathcal Q,\iota_{\mathcal F},E_b,\eta)$ over $S\to U$,
write $\mathcal F$ for $\mathcal F_S$ and $D=\mathcal Z_S$.
Tensoring by $\mathcal F^{-1}$ transforms the framing and extension
into $\iota:\OO_{C_S}\to T$ and
$0\to K\to E_b\mathcal F^{-1}\to T\to0$, where
$T=\mathcal Q\mathcal F^{-1}$. To normalize $\eta$,
we construct, for each connection value $c$ on $\mathcal F$ along $D$,
an isomorphism of extensions
\begin{equation}\label{sec6:canonical-target-normalization}
 \phi_c:\mathcal J_\lambda(\mathcal Q)\mathcal F^{-1}
 \xrightarrow{\sim}\mathcal J_\lambda(T),\qquad
 \phi_{c+\zeta}=\mathcal U_T(-\zeta)\phi_c.
\end{equation}

Put $M=\mathcal J_\lambda\otimes q_2^*T$ on $2\Delta$.
By the definition of the jet functor and the projection formula,
$\mathcal J_\lambda(\mathcal Q)=(q_1)_*(M\otimes q_2^*\mathcal F)$
and $\mathcal J_\lambda(T)\mathcal F\simeq
(q_1)_*(M\otimes q_1^*\mathcal F)$. Thus it suffices to construct
an isomorphism of extensions
\[
 B_c:M\otimes q_2^*\mathcal F\xrightarrow{\sim}
 M\otimes q_1^*\mathcal F.
\]
Let $\mathcal I_\Delta$ be the ideal of the diagonal.
Since $\mathcal I_\Delta^2\mathcal J=0$, multiplication by
$\mathcal I_\Delta$ on $\mathcal J$ factors through
$(\mathcal I_\Delta/\mathcal I_\Delta^2)\otimes\mathcal J|_\Delta
\to\mathcal I_\Delta\mathcal J$.
Writing $N_\Delta$ for the normal bundle of the diagonal,
this is the evaluation pairing
$N_\Delta^\vee\otimes(K\otimes N_\Delta)\to K$.
Under the conormal and residue identifications, it is the usual
multiplication $K\otimes\OO_{C_S}\to K$.
Hence the conormal ideal acts on $\mathcal J$ by the composite
$\Delta_*K\otimes\mathcal J\xrightarrow{1\otimes p}
\Delta_*K\otimes\Delta_*\OO_{C_S}\xrightarrow{\mathrm{mult}}
\Delta_*K\xrightarrow{\kappa}\mathcal J$,
where $\kappa$ and $p$ are the maps of its residue sequence.
After pushing out the kernel by $\lambda$ and tensoring with
$q_2^*T$, write $\kappa,p$ also for the induced maps in
$0\to\Delta_*(TK)\xrightarrow{\kappa}M
\xrightarrow{p}\Delta_*T\to0$.
This sequence is exact by local splitting for the second function
action. Since $q_1^*a-q_2^*a$ corresponds to $d_Ca$, we obtain
\begin{equation}\label{eq:jet-conormal-multiplication}
 (q_1^*a-q_2^*a)m=\lambda\kappa(p(m)\,d_Ca).
\end{equation}

As $q_1$ and $q_2$ agree on the underlying topological space of $2\Delta$,
both tensor products are quotients of $M\otimes_{\mathbb Z}q_2^{-1}\mathcal F$.
The assignment $m\otimes s\mapsto m\otimes q_1^*s$ sends the generating
relation $m\otimes as-(q_2^*a)m\otimes s$ to
\[
 (q_1^*a-q_2^*a)m\otimes q_1^*s
 =\lambda(\kappa\otimes1)(p(m)\otimes s\,d_Ca),
\]
by \eqref{eq:jet-conormal-multiplication}.
Since $c(as)-ac(s)=\lambda s\,d_Ca|_D$, this term is canceled by defining
\[
 B_c(m\otimes q_2^*s)=m\otimes q_1^*s
 -(\kappa\otimes1)(p(m)\otimes c(s)).
\]
The correction term is well defined since the ideal of $D$ annihilates $T$.
The resulting map is linear over $\OO_{2\Delta}$ in the first factor and
annihilates the generating relations, hence descends to $M\otimes q_2^*\mathcal F$. Its correction term takes values
in the kernel and vanishes on the kernel, so $B_c$ induces the
canonical identifications on both ends and is an isomorphism.

Replacing $c$ by $c+\zeta$ changes the correction term by
$-(\kappa\otimes1)(p(m)\otimes\zeta s)$, giving the second
identity in \eqref{sec6:canonical-target-normalization}.
The construction is natural in $T$ among quasi-coherent sheaves
annihilated by the ideal of $D$.

We thus obtain an equivalence $N_c$ over $S$, given by
\begin{equation}\label{sec6:normalization-functor}
 N_c(e)=(T,\iota,E_b\mathcal F^{-1},
 \phi_c(\eta\otimes\mathcal F^{-1}))
 \quad\text{in }u^*\mathcal E_0(\OO_C).
\end{equation}
Its inverse is obtained by tensoring with $\mathcal F$ and using
$\phi_c^{-1}$. The support actions
\eqref{sec6:extension-support-actions} and
\eqref{sec6:support-covector-action} give
\begin{equation}\label{sec6:normalization-translation}
 N_{c+\zeta}=a^{\mathcal E}_\zeta N_c,
 \qquad\chi_{c+\zeta}=\chi_c+\sigma^*\zeta.
\end{equation}
With the opposite torsor action $c\star\zeta=c-\zeta$, the
assignment $e\mapsto[c,N_c(e)]$ is therefore independent of $c$.
The local equivalences and their inverses descend to the asserted
equivalence. All constructions commute with arbitrary base change,
and tensoring by a line bundle preserves the Fitting divisor.
\end{proof}

\begin{remark}
\label{sec6:tensor-product-compatibility}
Let $\mathcal F_1,\mathcal F_2$ be line bundles with connection
values $c_1,c_2$ along $D$, and let $c_{12}$ be their
tensor-product connection value. Writing
$\phi_{c,\mathcal Q}:\mathcal J_\lambda(\mathcal Q)\mathcal F^{-1}
\xrightarrow{\sim}\mathcal J_\lambda(\mathcal Q\mathcal F^{-1})$, we have
\[
 \phi_{c_{12},\mathcal Q}=\phi_{c_1,\mathcal Q\mathcal F_2^{-1}}
 \circ(\phi_{c_2,\mathcal Q}\otimes\mathcal F_1^{-1})
\]
under the canonical tensor-product identifications.
Indeed, successive applications of $B_c$ give the correction
terms corresponding to $p(m)\otimes c_1(s_1)\otimes s_2$ and
$p(m)\otimes s_1\otimes c_2(s_2)$. Since $p\kappa=0$, these
terms add, and their sum is the correction for
$c_{12}(s_1\otimes s_2)=c_1(s_1)\otimes s_2+s_1\otimes c_2(s_2)$.
The same identity for three line bundles gives compatibility
with the associativity identifications.
\end{remark}

\paragraph{Computing $\mathcal C_{\mathcal F,\lambda}$.}
We now compute the torsor $\mathcal C_{\mathcal F,\lambda}$ appearing in
\eqref{sec6:normalization-torsor} for the framing lines arising from the
Picard conditions.

For the universal divisor $p\colon\mathcal Z_d\to C^{[d]}$, put
\[
 \mathcal J_d=\det p_*\OO_{\mathcal Z_d},\qquad
 \mathcal K_d=\mathcal N_d(K),
\]
where $\mathcal N_d$ is the norm functor introduced in
Section~\ref{sec6:cm-moduli}.

Let $V\to C^{[d]}$ be \'etale and take $U=V\times\Aone_\lambda$ in
Definition~\ref{sec6:extension-families}. Suppose that the framing line
$\mathcal F$ is pulled back from a line bundle on $C\times V$ satisfying
\begin{equation}\label{sec6:framing-power}
 \mathcal F^r\simeq\operatorname{pr}_C^*\mathcal M
 \otimes\OO(k\mathcal Z_V)\otimes\pi_V^*\mathcal A_V,
 \qquad r\geq1,\quad k\in\mathbb Z,
\end{equation}
where $\mathcal M$ and $\mathcal A_V$ are line bundles on $C$ and $V$,
respectively.

For a line bundle $\mathcal A$ on $C^{[d]}$, denote by
$\operatorname{Conn}_\lambda(\mathcal A)$ its torsor of
$\lambda$-connections. Sums and scalar multiples of torsors are
understood as Baer sums and pushouts, respectively. With the inverse
transition-function convention $e_b=e_a g_{ab}^{-1}$ of
Section~\ref{sec6:cm-moduli}, the transition
one-forms $\lambda\,d\log g_{ab}$ are relatively closed, so
$\operatorname{Conn}_\lambda(\mathcal A)$ is naturally a twisted
cotangent bundle over the Hodge line.

\begin{lemma}\label{sec6:connection-value-torsor}
Under \eqref{sec6:framing-power}, there is a natural isomorphism of
torsors, with the right side pulled back to $V\times \Aone_\lambda$,
\begin{equation}\label{sec6:connection-value-torsor-isomorphism}
 \mathcal C_{\mathcal F,\lambda}\simeq
 \frac1r\operatorname{Conn}_\lambda(\mathcal N_d(\mathcal M))
 -\frac{k}{r}\operatorname{Conn}_\lambda(\mathcal J_d)
 -\frac{k}{2r}\operatorname{Conn}_\lambda(\mathcal K_d).
\end{equation}
It commutes with arbitrary pullback. Tensoring $\mathcal F$ by a line bundle
pulled back from $V$, or changing the chosen isomorphism in
\eqref{sec6:framing-power}, leaves this comparison unchanged. It is
equivariant under tensoring by $N\in\Pic^0(C)[r]$ with its canonical
connection, acting trivially on the right side.
\end{lemma}
\begin{proof}
\emph{1. Fixed line bundles on $C$.}
We first identify how a connection value along $C$ induces a connection
on $\mathcal N_d(\mathcal M)$ over $C^{[d]}$.
A local frame $m$ of $\mathcal M$ near the support induces the frame
$\operatorname{Nm}(m)$ of $\mathcal N_d(\mathcal M)$. The isomorphism \eqref{sec6:support-covectors} sends a connection value
$c(m)=ma$ to the connection with coefficient the corresponding
one-form on $C^{[d]}$ in this frame. The maps agree under
$m'=mh$ because
\begin{equation}\label{sec6:norm-transition}
 d_C\log h|_{\mathcal Z_d}
 \longleftrightarrow d\log\operatorname{Nm}_{\mathcal Z_d/C^{[d]}}(h)
 \quad\text{under \eqref{sec6:support-covectors}}.
\end{equation}
Indeed, on the ordered cover of the reduced-divisor locus, both sides
correspond to $\sum_i d\log h(x_i)$. Under \eqref{sec6:support-covectors},
both sides are regular one-forms on the relevant open subset of $C^{[d]}$,
so their equality extends to divisors with multiplicities. Thus
$\mathcal C_{\mathcal M,\lambda}\simeq
\operatorname{Conn}_\lambda(\mathcal N_d(\mathcal M))$ as torsors,
not just at the level of classes. Pulling back this universal
construction gives compatibility with arbitrary base change. The same argument
works with an additional parameter held fixed.

\emph{2. The moving divisor.}
Here the divisor defining the line moves with the support at which
we evaluate the connection. We separate these two roles on
$C^{[d]}\times C^{[d]}$ and then restrict to the diagonal; their symmetry
will give the factor $1/2$.
Let $D_1,D_2$ be the two universal divisors on $C\times C^{[d]}\times C^{[d]}$,
let $\Delta:C^{[d]}\to C^{[d]}\times C^{[d]}$ be the diagonal, and write
$\Lambda(H)=\det R\pi_*H$ for
$\pi:C\times C^{[d]}\times C^{[d]}\to C^{[d]}\times C^{[d]}$. The line
\[
 \mathcal B=\Lambda(\OO(D_1+D_2))\otimes\Lambda(\OO(D_1))^{-1}
 \otimes\Lambda(\OO(D_2))^{-1}\otimes\Lambda(\OO)
\]
is symmetric in the support variables. Apply determinant
multiplicativity to
\[
 0\to\OO(D_2)\to\OO(D_1+D_2)\to\OO(D_1+D_2)|_{D_1}\to0,
 \qquad 0\to\OO\to\OO(D_1)\to\OO(D_1)|_{D_1}\to0.
\]
For $p_1:D_1\to C^{[d]}\times C^{[d]}$, this gives
\begin{equation}\label{sec6:divisor-determinant-pairing}
 \mathcal B\simeq
 \frac{\det p_{1*}(\OO(D_1+D_2)|_{D_1})}
      {\det p_{1*}(\OO(D_1)|_{D_1})}
 \simeq\operatorname{Nm}_{D_1/(C^{[d]}\times C^{[d]})}(\OO(D_2)|_{D_1}).
\end{equation}
The last identity follows by trivializing the second line on the
finite flat divisor: changing its frame by $h$ multiplies the
determinant ratio by $\operatorname{Nm}(h)$.
This is the determinant description of the Deligne pairing
\cite{Deligne}\cite[\S2.3, equation~(10)]{FreixasWentworth}.
Its symmetry signs are locally constant and hence act trivially on
connection torsors. The identities commute with base change by
perfect base change and finite flatness.

Let $\operatorname{Conn}_{\lambda,i}(\mathcal B)$ denote
relative $\lambda$-connections along the $i$-th factor of $C^{[d]}\times C^{[d]}$. Step~1 identifies
$\Delta^*\operatorname{Conn}_{\lambda,1}(\mathcal B)$ with
$\mathcal C_{\OO(\mathcal Z_d),\lambda}$; symmetry gives the same
identification for $i=2$. Under these identifications, a connection value $c$ determines a section
$\nabla_i(c)$ of $\Delta^*\operatorname{Conn}_{\lambda,i}(\mathcal B)$,
for $i=1,2$. Adding these restricted connections gives a
$\lambda$-connection on $\Delta^*\mathcal B$, since the differentials
in the two factors add to the differential along the diagonal.
The induced map is
\[
 c\longmapsto\nabla_1(c)+\nabla_2(c).
\]
Changing $c$ by $\zeta$ changes this connection by $2\zeta$.
After pushout by $2$, the linear part is the identity, giving
\begin{equation}\label{sec6:moving-divisor-half}
 2\mathcal C_{\OO(\mathcal Z_d),\lambda}
 \simeq\operatorname{Conn}_\lambda
       \bigl(\mathcal N_d(\OO(\mathcal Z_d))\bigr).
\end{equation}
This proves the factor $1/2$ as an isomorphism of torsors. Finite duality gives
$p_*\omega_{\mathcal Z_d/C^{[d]}}\simeq(p_*\OO_{\mathcal Z_d})^\vee$,
so $\mathcal N_d(\omega_{\mathcal Z_d/C^{[d]}})\simeq\mathcal J_d^{-2}$.
By adjunction, $\omega_{\mathcal Z_d/C^{[d]}}\simeq K(\mathcal Z_d)|_{\mathcal Z_d}$.
Hence
\begin{equation}\label{sec6:divisor-norm}
 \mathcal N_d(\OO(\mathcal Z_d))
 \simeq\mathcal J_d^{-2}\otimes\mathcal K_d^{-1}.
\end{equation}
Combining this with \eqref{sec6:moving-divisor-half} gives
\[
 \mathcal C_{\OO(\mathcal Z_d),\lambda}
 \simeq-\operatorname{Conn}_\lambda(\mathcal J_d)
 -\frac12\operatorname{Conn}_\lambda(\mathcal K_d).
\]

We next compare local trivializations on the reduced-support locus.
On an ordered reduced-support chart, use disjoint coordinate discs and
frames $(z_i-x_i)^{-1}$ of $\OO(D)$. In the product of two such charts,
the induced local frame of $\mathcal B$ is $\prod_i(x_i-y_i)^{-1}$,
using the canonical trivializations for points in different discs.
This is a frame of the pairing line also along the diagonal.
Interchanging the factors multiplies this frame by the constant $(-1)^d$.
The two partial connections annihilating it therefore correspond under
symmetry, and their sum annihilates the restricted frame on the diagonal.
Thus \eqref{sec6:moving-divisor-half} sends the connection values annihilating
the chosen disc frames to connections with zero connection one-forms in
the induced frame. Local frames of $\mathcal M$ and tensor products give
the corresponding choices in \eqref{sec6:framing-power}.

\emph{3. Tensor powers and descent.}
We now combine the two contributions and remove the choices of
representatives in \eqref{sec6:framing-power}.
The line $\pi_V^*\mathcal A_V$ has its canonical relative
$\lambda$-connection in the curve direction. Tensoring with it does not change $\mathcal C_{\mathcal F,\lambda}$. The tensor-product
rule and \eqref{sec6:framing-power} thus give
\[
 r\mathcal C_{\mathcal F,\lambda}
 \simeq\mathcal C_{\mathcal M,\lambda}
       +k\mathcal C_{\OO(\mathcal Z_V),\lambda}.
\]
Pushout by $r$ is an equivalence, so Steps~1--2 give
\eqref{sec6:connection-value-torsor-isomorphism}.
Use the same inverse transition-function convention for $g_{\mathcal M,ab}$,
$g_{J,ab}$, and $g_{K,ab}$ of $\mathcal N_d(\mathcal M)$,
$\mathcal J_d$, and $\mathcal K_d$, respectively. The torsor is represented
by the following cocycle of closed one-forms:
\begin{equation}\label{sec6:connection-value-cocycle}
 \frac{\lambda}{r}d\log g_{\mathcal M,ab}
 -\frac{k\lambda}{r}d\log g_{J,ab}
 -\frac{k\lambda}{2r}d\log g_{K,ab}.
\end{equation}
In particular, its class is
\begin{equation}\label{sec6:connection-value-class}
 [\mathcal C_{\mathcal F,\lambda}]
 =\lambda\left(\frac1r c_1(\mathcal N_d(\mathcal M))
 -\frac{k}{r}c_1(\mathcal J_d)-\frac{k}{2r}c_1(\mathcal K_d)\right)\Big|_V.
\end{equation}

The power isomorphism may be chosen locally. Representatives of the
same relative Picard class differ by a line pulled back from the base. Since
$(\pi_V)_*\OO_{C\times V}=\OO_V$, changes of the chosen power
isomorphism, after identifying the line bundles pulled back from $V$, are units from $V$.
Their curve differentials vanish. The torsor maps are therefore
independent of these choices and descend to relative Picard classes.

For $N\in\Pic^0(C)[r]$, use the canonical connection
$\nabla_N$ of Lemma~\ref{lem:torsion-line-connection} with $n=r$ and
$\lambda=1$; by uniqueness, it induces the
trivial connection on $N^r$ and respects tensor products.
Tensoring by $(N,\lambda\nabla_N)$
has trivial $r$-th tensor power on connection values. Since pushout
by $r$ is fully faithful, the comparison is equivariant with trivial action on the right-hand side of
\eqref{sec6:connection-value-torsor-isomorphism}. All constructions
commute with arbitrary pullback and use no division by $\lambda$.
\end{proof}

We next show that, for a fixed framing line bundle $\mathcal F$ on $C$,
the normalization of Proposition~\ref{sec6:framing-jet-normalization}
is compatible with the change of framing in Lemma~\ref{sec6:bn-comparison}.

\begin{lemma}
\label{sec6:fixed-framing-extension}
For a fixed line bundle $\mathcal F$ on $C$, the construction of
Proposition~\ref{sec6:extension-cotangent} induces an equivalence
\[
 \Xi_{\mathcal F}\colon\mathcal E_0(\mathcal F)\xrightarrow{\sim}
 t_0T^*_{-\lambda c_1(\mathcal D_{d,\mathcal F})}
 (\mathrm{PS}_d(C,\mathcal F)\times\Aone_\lambda/\Aone_\lambda).
\]
Under the identification
\[
 -\mathcal C_{\mathcal F,\lambda}\simeq
 \mathcal T_{-\lambda c_1(\mathcal N_d(\mathcal F))},
\]
the change of framing in Lemma~\ref{sec6:bn-comparison} corresponds
to the normalization in Proposition~\ref{sec6:framing-jet-normalization}
via $\Xi_{\mathcal F}$ and the contracted product of $\Xi_0$.
\end{lemma}

\begin{proof}
The proof of Proposition~\ref{sec6:extension-cotangent} applies to a
fixed framing line $\mathcal F$ upon replacing the evaluation map by
\[
 (\iota_{\mathcal F},\operatorname{ev}_Q)\colon
 \mathcal F_S\oplus A_Q\longrightarrow Q,
\]
where $A_Q=\pi_S^*(\pi_S)_*Q$.
The resulting analogue of \eqref{sec6:extension-square}, together
with the moment-map condition of
Proposition~\ref{sec6:hamiltonian-presentation}, gives the equivalence
$\Xi_{\mathcal F}$.

Locally, choose a frame of $\mathcal F$ near the support and the
connection value annihilating it. In the chosen trivialization of $\mathcal F$, the isomorphism
$\phi_c$ in \eqref{sec6:canonical-target-normalization} is the identity. The evaluation
sequences and the corresponding squares \eqref{sec6:extension-square}
for $\Xi_{\mathcal F}$ and $\Xi_0$ agree near the support.
Thus the two comparisons coincide locally.
By \eqref{sec6:norm-transition}, their transition maps agree with
those of Lemma~\ref{sec6:bn-comparison}, so the local identifications descend.
\end{proof}

\paragraph{Application to the distilled parameters.}
As we will see in Section~\ref{sec6:forward-construction}, the dual of
the last graded piece of the cyclic filtration of a truncated connection
provides a framing of the finite quotient of its dual cyclic lattice
by the line bundle
\[
 F=L^{-1}K^{n-1}\simeq W^\vee(D).
\]
The factor $\vartheta$ enters through the isomorphism in
\eqref{sec6:half-form-jet}, which identifies first-jet extensions with
the extensions $\mathcal J_\lambda(T)$ used in
Definition~\ref{sec6:extension-data}.
This motivates the choice of the residue framing
\[
 \mathcal F=\vartheta F\simeq\vartheta W^\vee(D).
\]
We now apply Lemma~\ref{sec6:connection-value-torsor} to this framing
line, using the Picard conditions
\eqref{eq:raised-line-constraints}--\eqref{eq:raised-root-constraint}.

For $\GL_n$, \eqref{eq:raised-line-constraints} gives
$[W]=[L_{\mathrm{fix},S}K^{1-n}(D)]$. Hence the framing line has
fixed Picard class $[\mathcal F]=[\mathcal F_{\mathrm{fix}}]$,
where we put
\[
 \mathcal F_{\mathrm{fix}}=\vartheta L_{\mathrm{fix}}^{-1}K^{n-1},
 \qquad\mathcal E_{\GL_n}=\mathcal E_0(\mathcal F_{\mathrm{fix}}).
\]

For $\SL_n$, the Picard condition \eqref{eq:raised-root-constraint} gives
\[
 [\mathcal F]^n=[\vartheta^{n^2}(D)].
\]
Define $\mathcal E_{\SL_n}$ as the stack parametrizing triples
$(D,W,e)$, where $D$ is a relative effective divisor of degree $d$,
$W$ is a line bundle satisfying \eqref{eq:raised-root-constraint},
and $e$ is an object of $\mathcal E_0(\mathcal F)$ with support
divisor $D$. Morphisms consist of isomorphisms of $W$ and compatible
isomorphisms of the extension data. We thus have a morphism
\[
 \mathcal E_{\SL_n}\longrightarrow U_{n,d}\times\Aone_\lambda,
 \qquad(D,W,e)\longmapsto(D,[W],\lambda),
\]
where $U_{n,d}$ is the root cover of Definition~\ref{def:root-cover}.
The simultaneous scalars act on $W$ by $t$ and on
$\mathcal F,\mathcal Q,E_b$ by $t^{-1}$. They form a central subgroup
$\Gm$ of the inertia of $\mathcal E_{\SL_n}$. We write
$\mathcal E_{\SL_n}\sslash\Gm$ for its rigidification.

The two Picard conditions correspond to the following choices in
\eqref{sec6:framing-power}:
\[
 (r,k,\mathcal M)=(1,0,\mathcal F_{\mathrm{fix}})
 \quad(\mathsf G=\GL_n),\qquad
 (r,k,\mathcal M)=(n,1,\vartheta^{n^2})
 \quad(\mathsf G=\SL_n).
\]
The support twist comes from $-\mathcal C_{\mathcal F,\lambda}$,
by Proposition~\ref{sec6:framing-jet-normalization} and
Lemma~\ref{sec6:fixed-framing-extension}.
Lemma~\ref{sec6:connection-value-torsor}, the identity
$\vartheta^2\simeq K$, and multiplicativity of the norm therefore give
\begin{equation}\label{sec6:gl-support-twist}
 \beta_{\GL_n}=c_1(\mathcal N_d(L_{\mathrm{fix}}))
 -\frac{2n-1}{2}c_1(\mathcal K_d),
\end{equation}
\begin{equation}\label{sec6:sl-support-twist}
 \beta_{\SL_n}=\frac1n c_1(\mathcal J_d)
 -\frac{n^2-1}{2n}c_1(\mathcal K_d).
\end{equation}
For $\GL_n$, the degree $e$ enters this comparison only through $d$.
As in Section~\ref{sec6:cm-moduli}, we regard $\beta_{\mathsf G}$ as
a class in $H^1_{\mathrm{\acute et}}(C^{[d]},\Omega^1_{C^{[d]},\mathrm{cl}})$
and use representatives given by the corresponding linear combinations
of logarithmic differentials of transition functions.
For $\SL_n$, the torsor calculation is performed on an \'etale chart
and descended in the proof below.

Propositions~\ref{sec6:framing-jet-normalization}
and~\ref{sec6:extension-cotangent} give the following CM descriptions.

\begin{proposition}
\label{sec6:full-framing-normalization}
There are equivalences
\[
 \mathcal E_{\GL_n}\simeq\mathcal{CM}_{d,\beta_{\GL_n}}(C/\Aone_\lambda),\qquad
 \mathcal E_{\SL_n}\sslash\Gm\simeq
 (U_{n,d}\times \Aone_\lambda)\times_{C^{[d]}\times \Aone_\lambda}
       \mathcal{CM}_{d,\beta_{\SL_n}}(C/\Aone_\lambda).
\]
The comparisons preserve support and commute with arbitrary base
change. The comparison for $\SL_n$ is $\Pic^0(C)[n]$-equivariant:
a torsion line $N$ sends $[W]$ to $[W\otimes N]$ in $U_{n,d}$
and acts trivially on the CM factor.
\end{proposition}
\begin{proof}
For $\GL_n$, apply the torsor calculation with the indicated
inputs and compose \eqref{sec6:normalization-torsor} with
Proposition~\ref{sec6:extension-cotangent}. The two constructions agree by Lemma~\ref{sec6:fixed-framing-extension}.

For $\SL_n$, choose an \'etale cover $V\to U_{n,d}$ carrying a
representative $W_V$. Proposition~\ref{prop:root-cover} makes
$V\to C^{[d]}$ \'etale, so Lemma~\ref{sec6:connection-value-torsor}
applies to $\mathcal F_V=\vartheta W_V^\vee(D_V)$, with
\[
 \mathcal F_V^n\simeq\vartheta^{n^2}(D_V)\otimes\pi_V^*M_V
\]
for a line $M_V$ on $V$. These are choices of representatives;
the isomorphism is not part of the moduli problem.
Over $S\to V\times \Aone_\lambda$, any actual representative is
$W\simeq W_V|_{C_S}\otimes\pi_S^*M_S$. Hence
\[
 \mathcal F\simeq\mathcal F_V|_{C_S}\otimes\pi_S^*M_S^{-1},
 \qquad
 \mathcal C_{\mathcal F,\lambda}
 \simeq\mathcal C_{\mathcal F_V,\lambda}|_S.
\]
The second isomorphism uses the canonical relative connection on
$\pi_S^*M_S^{-1}$. By Lemma~\ref{sec6:connection-value-torsor}, it is
independent of the chosen first isomorphism, and these maps agree
on overlaps and respect tensor products.
For the support map $s:S\to C^{[d]}\times \Aone_\lambda$, the resulting
isomorphism $-\mathcal C_{\mathcal F,\lambda}
\simeq s^*\mathcal T_{\lambda\beta_{\SL_n}}$ preserves the chosen closed
relative two-forms.
In both cases its class is, with pullbacks understood,
\begin{equation}\label{sec6:framing-twist}
 -[\mathcal C_{\mathcal F,\lambda}]=\lambda\beta_{\mathsf G}.
\end{equation}

Tensoring $\mathcal F,\mathcal Q,E_b$ by $\pi_S^*M_S$ identifies
the local datum with one in $\mathcal E_0(\mathcal F_V)$ and
leaves its normalization unchanged. Thus the same overlap
identifications descend the normalized extension, while the
simultaneous scalars act trivially on it. Rigidification gives
$\mathcal E_0(\mathcal F_V)$ on this chart. Composing its
normalization with Proposition~\ref{sec6:extension-cotangent}
and descending yields the asserted comparison. The inverse is obtained by inverting the torsor isomorphism
constructed above and applying $N_c^{-1}$; the inverse identities
descend by Proposition~\ref{sec6:framing-jet-normalization}.

It remains to match the torsion-line action of
\eqref{eq:sl-jet-quotient}. For $N\in\Pic^0(C)[n]$, let
$d_{N^{-1}}=\lambda\nabla_{N^{-1}}$, where $\nabla_{N^{-1}}$ is the
canonical connection of Lemma~\ref{lem:torsion-line-connection} at $\lambda=1$.
Tensoring $W$ by $N$ induces
\[
 \mathcal Q'=\mathcal QN^{-1},\quad
 \mathcal F'=\mathcal FN^{-1},\quad E_b'=E_bN^{-1},\qquad
 \eta'=(\phi_{d_{N^{-1}}}^{-1}\otimes N^{-1})(\eta\otimes N^{-1}).
\]
Here \eqref{sec6:canonical-target-normalization} defines
$\phi_{d_{N^{-1}}}:\mathcal J_\lambda(\mathcal QN^{-1})N
\xrightarrow{\sim}\mathcal J_\lambda(\mathcal Q)$.
Remark~\ref{sec6:tensor-product-compatibility} gives
\[
 \phi_{c\otimes d_{N^{-1}}}
 =\phi_c\circ(\phi_{d_{N^{-1}}}\otimes\mathcal F^{-1}),\qquad
 \phi_{c\otimes d_{N^{-1}}}(\eta'\otimes(\mathcal FN^{-1})^{-1})
 =\phi_c(\eta\otimes\mathcal F^{-1}).
\]
Thus the normalized sheaf, framing, extension, and identification
are unchanged. The isomorphism of torsors preserves the chosen closed relative two-forms
and is equivariant by Lemma~\ref{sec6:connection-value-torsor}. Associativity of tensor
products gives the cocycle condition after rigidification; the ambiguity
in the local identifications is the simultaneous scalar action already
removed. This proves equivariance, including for the inverse.
The comparison preserves support and commutes with arbitrary base change
because both constituent equivalences do.
\end{proof}

\paragraph{The stable locus and comparison choices.}
Recall from Definition~\ref{sec6:cm-stability} that
$\mathrm{CM}_{d,\beta}(C/\Aone_\lambda)$ denotes the stable open of
$\mathcal{CM}_{d,\beta}(C/\Aone_\lambda)$. Let
$\mathcal E_{\mathsf G}^{\mathrm{st}}$ be its inverse image under
Proposition~\ref{sec6:full-framing-normalization}, using the
rigidification map for $\SL_n$. Restricting the equivalences of Proposition~\ref{sec6:full-framing-normalization} gives
\begin{equation}\label{sec6:framing-normalization}
 \mathcal E_{\GL_n}^{\mathrm{st}}
 \simeq\mathrm{CM}_{d,\beta_{\GL_n}}(C/\Aone_\lambda),\qquad
 \mathcal E_{\SL_n}^{\mathrm{st}}\sslash\Gm
 \simeq U_{n,d}\times_{C^{[d]}}\mathrm{CM}_{d,\beta_{\SL_n}}(C/\Aone_\lambda).
\end{equation}
For $\SL_n$, the further quotient by $\Pic^0(C)[n]$ is
$\mathrm{CM}_{d,\beta_{\SL_n}}(C/\Aone_\lambda)$ by
Proposition~\ref{prop:root-cover}.
Lemma~\ref{sec6:extension-generation-invariance} shows that the stable
loci are independent of the connection values used in
Proposition~\ref{sec6:framing-jet-normalization}.
By Proposition~\ref{sec6:cm-geometry}, the corresponding stable CM spaces
are smooth and separated over $\Aone_\lambda$.

For $\GL_n$, the comparison in \eqref{sec6:framing-normalization}
is the equivalence of Lemma~\ref{sec6:fixed-framing-extension}.
For $\SL_n$, it is obtained from the torsor identification in the
proof of Proposition~\ref{sec6:full-framing-normalization}.
The effect of changing this identification is recorded below.

\begin{lemma}
\label{sec6:closed-support-translations}\label{sec6:normalization-choice}
Translation by $\sigma^*\zeta$, where $\zeta$ is a closed relative
one-form on $C^{[d]}\times\Aone_\lambda$, preserves the generation
filtration and the canonical relative symplectic form.
\end{lemma}
\begin{proof}
Translation fixes the underlying framed sheaf and support, and
preserves the generation filtration by
Lemma~\ref{sec6:extension-generation-invariance}.
Locally, it adds $\sigma^*\zeta$ to the cotangent one-form.
Since $\dB\zeta=0$, its differential, and hence the relative
symplectic form, is unchanged.
\end{proof}

By \eqref{sec6:normalization-translation}, changing the torsor
comparison at $\lambda=1$ by a closed one-form $\omega$, and extending
by multiplication by $\lambda$, changes the CM comparison by
translation by $\lambda\sigma^*\omega$.
Such a change preserves the relative symplectic form and is the
identity on the Higgs fiber.

Section~\ref{sec6:finite-data} expresses the extension data of
Proposition~\ref{sec6:full-framing-normalization} in terms of finite
first-order operators and compares their generation filtrations.
This description will be used in Section~\ref{sec6:forward-construction}
to construct the morphism from truncated connections.

\subsection{Finite operator data}
\label{sec6:finite-data}
In this subsection, we develop a description of Calogero--Moser spaces in terms of differential operators on finite sheaves, motivated by the following construction. Let \((E,L,\nabla)\) be a generically cyclic \(\lambda\)-connection triple, \(B_n\subseteq E\) its cyclic lattice, and \(D\) its Wronskian divisor. Dualizing the inclusion gives a finite quotient \(Q=B_n^\vee/E^\vee\) supported on \(D\). The dual connection \(\nabla^\vee\) preserves \(E^\vee\) but need not preserve \(B_n^\vee\). The failure to preserve \(B_n^\vee\) is encoded by the induced differential operator
\[
 \delta_Q:Q\longrightarrow
 \frac{B_n^\vee(\ast D)}{E^\vee}\otimes K.
\]
See Section~\ref{sec6:forward-construction} for details. The following definition of finite operator data formalizes this construction.

For a sheaf \(H\) and an effective Cartier divisor \(D\), write \(H(\ast D)=\varinjlim_{k\geq0}H(kD)\).

\begin{definition}[Finite operator data]
\label{sec6:finite-operator}
Let \(\mathrm{FOD}_d\) be the fppf stack over \(\Aone_\lambda\) whose objects over \(S\to\Aone_\lambda\) are quadruples \((F,Q,\iota,\delta_Q)\), where \(F\) is a line bundle on \(C_S\), \(Q\) is a finitely presented sheaf on \(C_S\), finite and flat over \(S\) of fiber length \(d\), and \(\iota:F\to Q\) is a framing. Put \(D=\operatorname{div}\Fitt_0(Q)\) and form the pushout
\begin{equation}\label{sec6:finite-pushout}
\mathcal R_\iota=\frac{Q\oplus F(\ast D)}{\{(\iota(t),-t):t\in F\}},\qquad 0\longrightarrow Q\xrightarrow{\kappa}\mathcal R_\iota\xrightarrow{\mathrm{pr}}F(\ast D)/F\longrightarrow0.
\end{equation}
Write \(\rho:F(\ast D)\to\mathcal R_\iota\) for the canonical map. The operator \(\delta_Q:Q\to \mathcal R_\iota K\) is \(\OO_S\)-linear and satisfies
\begin{equation}\label{sec6:finite-symbol}
\delta_Q(fs)=f\delta_Q(s)+\lambda\kappa(s)\,d_Cf.
\end{equation}
Morphisms are isomorphisms of \(F\) and \(Q\) compatible with the framing and the operator.
\end{definition}
Since \(D\) and its thickenings are flat over \(S\), the construction of \(\mathcal R_\iota\) commutes with arbitrary base change. Pullback of \(\delta_Q\) is defined through its linearization on relative first jets.

As in Definition~\ref{sec6:extension-families}, let \(u:U\to C^{[d]}\times\Aone_\lambda\) and let \(F\) be a line bundle on \(C_U\). For \(S\to U\), let \(\mathcal Z_S\subset C_S\) be the pullback of the universal divisor \(\mathcal Z_d\subset C\times C^{[d]}\). We define \(\mathrm{FOD}_d(F)\) as the stack over \(U\) whose objects over \(S\to U\) are finite operator data \((F|_{C_S},Q,\iota,\delta_Q)\) satisfying
\[\operatorname{div}\Fitt_0(Q)=\mathcal Z_S.\]
Morphisms are isomorphisms of \(Q\) preserving the framing and intertwining the operators, with the identity on \(F|_{C_S}\).

We first compare ordinary first jets with the extensions
\eqref{sec6:canonical-extension}. For a quasi-coherent sheaf \(H\), let \(J^1(H)=(q_1)_\ast(\OO_{2\Delta}\otimes q_2^\ast H)\) be the ordinary first-jet sheaf. We identify \(\mathcal I_\Delta/\mathcal I_\Delta^2\) with \(K\) via \(q_2^\ast f-q_1^\ast f\longmapsto d_Cf\). Let \(J^-_\lambda(H)\) be the pushout of its jet sequence by \(-\lambda\) on the kernel. Writing \(\kappa_\lambda\) for the kernel inclusion, the induced jet map satisfies
\begin{equation}\label{sec6:negative-jet}
j^-_\lambda(fh)=f j^-_\lambda(h)-\lambda\kappa_\lambda(h\,d_Cf).
\end{equation}

The canonical trivialization of \((\vartheta\boxtimes\vartheta)(\Delta)|_{2\Delta}\) in \cite[\S2.2.1]{BenZviBiswas}, together with \(\vartheta^{\otimes 2}\simeq K_C\), gives
\[
 \mathcal J=q_1^\ast K_C(\Delta)|_{2\Delta}
 \simeq(q_1^\ast\vartheta\otimes q_2^\ast\vartheta^{-1})|_{2\Delta}.
\]

Tensoring with \(q_2^\ast(\vartheta H)\) and applying the projection formula, we obtain
\[
 (q_1)_\ast(\mathcal J\otimes q_2^\ast(\vartheta H))
 \simeq\vartheta J^1(H).
\]

This isomorphism induces the identity on the quotient and minus the identity on the kernel, since the residue and ordinary jet sequences identify \(d_Cf\) with \(q_1^\ast f-q_2^\ast f\) and \(q_2^\ast f-q_1^\ast f\), respectively, after trivialization. Taking the respective kernel pushouts by \(\lambda\) and \(-\lambda\), we obtain a canonical isomorphism of extensions
\begin{equation}\label{sec6:half-form-jet}
 \vartheta J^-_\lambda(H)\simeq\mathcal J_\lambda(\vartheta H),
\end{equation}
compatible with arbitrary base change.

\begin{proposition}
\label{sec6:operator-extension}
There is an equivalence over \(U\), compatible with arbitrary base change,
\[\mathrm{FOD}_d(F)\simeq\mathcal E_0(\vartheta F).\]
\end{proposition}
\begin{proof}
Tensoring by \(\vartheta^{-1}\) and using \eqref{sec6:half-form-jet}, we may describe an object of \(\mathcal E_0(\vartheta F)\) by a quadruple \((Q,\iota,E,\alpha)\), where \(\iota:F\to Q\) is a framing and
\[0\longrightarrow FK\longrightarrow E\xrightarrow{p_E}Q\longrightarrow0,\qquad \alpha:J^-_\lambda(Q)\xrightarrow{\sim}E^\iota.\]
Here \(E^\iota\) is the pushout along \(\iota\otimes1_K\), and \(\alpha\) is an isomorphism of extensions.

Put \(\mathcal I_D=\OO_{C_S}(-D)\), \(\mathcal P_D=FK(D)/FK\), and let \(\mathcal R_{\iota,D}\) be the pushout in \eqref{sec6:finite-pushout} with \(F(D)\) in place of \(F(\ast D)\). We use the pushout diagram
\begin{equation}\label{sec6:finite-principal-parts-diagram}
\begin{tikzcd}[column sep=large,row sep=small]
0\arrow[r]&FK\arrow[r]\arrow[d,"\iota\otimes1_K"]&FK(D)\arrow[r]\arrow[d,"\rho"]&\mathcal P_D\arrow[r]\arrow[d,equal]&0\\
0\arrow[r]&QK\arrow[r,"\kappa"]&\mathcal R_{\iota,D}K\arrow[r,"\mathrm{pr}"]&\mathcal P_D\arrow[r]&0.
\end{tikzcd}
\end{equation}
\emph{From an operator to an extension.} The polar part \(b_{\mathrm{pp}}=-\mathrm{pr}\,\delta_Q\) is \(\OO_{C_S}\)-linear by \eqref{sec6:finite-symbol}. Since \(\mathcal I_DQ=0\), it takes values in
\begin{equation}\label{sec6:finite-principal-parts}
(FK(\ast D)/FK)[\mathcal I_D]=FK(D)/FK=\mathcal P_D.
\end{equation}
Thus \(\delta_Q\) takes values in \(\mathcal R_{\iota,D}K\). Pulling back the upper row of \eqref{sec6:finite-principal-parts-diagram} along \(b_{\mathrm{pp}}\), we define \(E_{b_{\mathrm{pp}}}\) and obtain the canonical isomorphism
\begin{equation}\label{sec6:finite-extension-fiber-products}
E_{b_{\mathrm{pp}}}:=Q\times_{\mathcal P_D}FK(D),\qquad E_{b_{\mathrm{pp}}}^{\iota}\simeq Q\times_{\mathcal P_D}\mathcal R_{\iota,D}K.
\end{equation}

By \eqref{sec6:finite-symbol} and the universal property of \(J^-_\lambda(Q)\), the operator \(-\delta_Q\) induces a unique morphism
\begin{equation}\label{sec6:finite-jet-morphism}
a_\delta:J^-_\lambda(Q)\longrightarrow \mathcal R_{\iota,D}K,\qquad a_\delta j^-_\lambda=-\delta_Q,\qquad a_\delta\kappa_\lambda=\kappa.
\end{equation}
Writing \(p\) for the jet quotient, we obtain a commutative square
\begin{equation}\label{sec6:finite-jet-cartesian}
\begin{tikzcd}[column sep=large,row sep=small]
J^-_\lambda(Q)\arrow[r,"a_\delta"]\arrow[d,"p"']&\mathcal R_{\iota,D}K\arrow[d,"\mathrm{pr}"]\\
Q\arrow[r,"b_{\mathrm{pp}}"']&\mathcal P_D.
\end{tikzcd}
\end{equation}
The induced map to the fiber product is the identity on kernel and quotient, hence an isomorphism. It supplies the required identification
\begin{equation}\label{sec6:operator-extension-identification}
\alpha_\delta=(p,a_\delta):J^-_\lambda(Q)\xrightarrow{\sim}E_{b_{\mathrm{pp}}}^{\iota},\qquad j^-_\lambda(s)\longmapsto(s,-\delta_Q(s)).
\end{equation}
The construction is functorial by the uniqueness in \eqref{sec6:finite-jet-morphism} and the naturality of pullbacks and pushouts.

\emph{From an extension to an operator.} Since \(\mathcal I_DQ=0\), multiplication in \(E\) defines
\begin{equation}\label{sec6:extension-ideal-multiplication}
\ell_E:E\longrightarrow\sHom(\mathcal I_D,FK)=FK(D),\qquad \ell_E(e)(a)=ae.
\end{equation}
It restricts to the usual inclusion on \(FK\), so its principal part descends to \(b_E:Q\to \mathcal P_D\). The induced map \(\ell_E^\iota:E^\iota\to \mathcal R_{\iota,D}K\) sends \([e,u]\) to \(\rho(\ell_E(e))+\kappa(u)\). Set \(a_E=\ell_E^\iota\alpha\) and \(\delta_E=-a_Ej^-_\lambda\). Since \(a_E\kappa_\lambda=\kappa\), equation~\eqref{sec6:negative-jet} gives \eqref{sec6:finite-symbol}, and \(-\mathrm{pr}\,\delta_E=b_E\). Naturality of ideal multiplication makes this construction functorial.

\emph{The two constructions are inverse.} On \(E_{b_{\mathrm{pp}}}\), ideal multiplication is the second projection: \(a(s,p_0)=(0,ap_0)\) for \(a\in \mathcal I_D\). The same description holds on its pushout, so \(\ell_{E_{b_{\mathrm{pp}}}}^\iota\alpha_\delta=a_\delta\) and the recovered operator is \(-a_\delta j^-_\lambda=\delta_Q\).

Conversely, the map \(h_E=(p_E,\ell_E):E\to Q\times_{\mathcal P_D}FK(D)\) is the identity on both ends and is therefore an isomorphism. Uniqueness in \eqref{sec6:finite-jet-morphism} gives \(a_{\delta_E}=a_E\), hence \(h_E^\iota\alpha=(p,a_E)=\alpha_{\delta_E}\). These are natural inverse identifications.

Finally, invertibility of \(\mathcal I_D\) makes ideal multiplication compatible with pullback. The \(S\)-flat quotients \(\mathcal P_D\) and \(Q\) ensure that the exact sequences, pullbacks of extensions and pushouts above commute with arbitrary base change. The same holds for jets and \eqref{sec6:half-form-jet}. The constructions are natural in the framing line and use no division by \(\lambda\), including when \(\lambda\) is zero or nilpotent.
\end{proof}

The finite operator also gives the generation filtration directly. Start with \(I_0=\im\iota\). For \(I\supset I_0\), quotienting \(\mathcal R_\iota K\) by \(\rho(FK(\ast D))+\kappa(IK)\) gives \((Q/I)K\). On sections of \(I\), the symbol term in \eqref{sec6:finite-symbol} vanishes in this quotient. Thus \(\delta_Q\) induces an \(\OO_{C_S}\)-linear map \(\overline\delta_I:I\to(Q/I)K\). Define \(I_{r+1}\) by
\begin{equation}\label{sec6:generation}
I_{r+1}/I_r=\im\bigl(\overline\delta_{I_r}\otimes K^{-1}:I_rK^{-1}\longrightarrow Q/I_r\bigr).
\end{equation}
The rank-\(n\) generation bound is \(I_{n-1}=Q\).

\begin{lemma}
\label{sec6:operator-generation-comparison}\label{sec6:generation-normalization}
Let \(o=(F,Q,\iota,\delta_Q)\) be a finite operator datum, and let \(e\) be the corresponding extension datum under Proposition~\ref{sec6:operator-extension}. Put \(\mathcal F=\vartheta F\). Then, for every connection value \(c\) on \(\mathcal F\) and every \(r\geq0\),
\[I_r(e)=\vartheta I_r(o),\qquad I_r(N_c(e))=I_r(e)\otimes\mathcal F^{-1}.\]
\end{lemma}
\begin{proof}
Let \(I\subseteq Q\) be a subsheaf containing \(\im\iota\). Under \eqref{sec6:finite-extension-fiber-products}, the map \(r_I\) in \eqref{sec6:extension-quotient-map} corresponds to the quotient
\[
\mathcal R_{\iota,D}K\longrightarrow
\frac{\mathcal R_{\iota,D}K}{\rho(FK(D))+\kappa(IK)}\simeq(Q/I)K.
\]
It follows from \eqref{sec6:operator-extension-identification} that \(r_I\alpha_\delta(j^-_\lambda(s))=-\overline\delta_I(s)\) for every local section \(s\) of \(I\). Using \eqref{sec6:half-form-jet} and the definition of \(\xi_{\vartheta I}\) in \eqref{sec6:extension-generation-map}, we obtain \(\xi_{\vartheta I}=-1_\vartheta\otimes\overline\delta_I\). Since \(I_0(e)=\vartheta I_0(o)\) and multiplication by \(-1\) does not change the image, the first equality follows by induction from \eqref{sec6:extension-generation-filtration} and \eqref{sec6:generation}.

For the second equality, put \(T=(\vartheta Q)\mathcal F^{-1}\) and \(I'=(\vartheta I)\mathcal F^{-1}\). Under \(N_c\), the isomorphism \(\eta\) becomes \(\eta_c=\phi_c\circ(\eta\otimes1_{\mathcal F^{-1}})\). The construction of \(\phi_c\) in \eqref{sec6:canonical-target-normalization} is natural with respect to the inclusion \(\vartheta I\hookrightarrow\vartheta Q\) and induces the identity on the quotient \(I'\) of the corresponding jet extensions. Moreover, the construction of the pushout and the map \eqref{sec6:extension-quotient-map} commute with tensoring by \(\mathcal F^{-1}\), giving \(r_{I'}=r_{\vartheta I}\otimes1_{\mathcal F^{-1}}\). Applying \eqref{sec6:extension-generation-map} to \(\eta_c\) therefore gives \(\xi_{I'}=\xi_{\vartheta I}\otimes1_{\mathcal F^{-1}}\). Since tensoring by a line bundle preserves images and inverse images, the second equality follows by induction.
\end{proof}

Lemma~\ref{sec6:extension-generation-base-change} and Proposition~\ref{sec6:bounded-generation-open} now show that formation of \(Q/I_r\) commutes with arbitrary base change and that \(I_{n-1}=Q\) is open. Lemma~\ref{sec6:operator-generation-comparison} and invariance under the
translations of Lemma~\ref{sec6:closed-support-translations} identify this
open with \(\CM_{d,\beta}^{\le n}\).

It remains to impose the conditions on the relative Picard class of the framing line bundle. Since \(F=W^\vee(D)\), conditions \eqref{eq:raised-line-constraints}--\eqref{eq:raised-root-constraint} become
\begin{equation}\label{sec6:finite-Picard}
[F]=[L_{\mathrm{fix}}^{-1}K^{n-1}]\quad(\mathsf G=\GL_n),\qquad [F]^n=[K^{\binom n2}(D)]\quad(\mathsf G=\SL_n).
\end{equation}
For each \(\mathsf G\), let \(\mathrm{FOD}_{d,\mathsf G}\) be the substack of \(\mathrm{FOD}_d\) satisfying the corresponding condition in \eqref{sec6:finite-Picard}, and let \(\mathrm{FOD}_{d,\mathsf G}^{\leq n}\) be its open substack defined by \(I_{n-1}=Q\). As in Definition~\ref{def:jet-moduli}, the conditions in \eqref{sec6:finite-Picard} concern relative Picard classes and require no choice of isomorphism. These conditions descend and are preserved by arbitrary base change.

The equivalence of Proposition~\ref{sec6:operator-extension} and the normalization of the framing in Proposition~\ref{sec6:framing-jet-normalization} give
\[
\begin{tikzcd}[column sep=large]
\mathrm{FOD}_d(F)\arrow[r,"\sim"',"\text{Prop.~\ref{sec6:operator-extension}}"]&
\mathcal E_0(\mathcal F)\arrow[r,"\sim"',"\text{Prop.~\ref{sec6:framing-jet-normalization}}"]&
(-\mathcal C_{\mathcal F,\lambda})\mathbin{\times^\Omega}\mathcal E_0(\OO_C),
\end{tikzcd}
\]
where \(\mathcal F=\vartheta F\). Combining this with Proposition~\ref{sec6:full-framing-normalization} and Lemma~\ref{sec6:operator-generation-comparison}, we obtain the following.

\begin{proposition}
\label{sec6:k-cm}
There are equivalences preserving support and commuting with arbitrary base change:
\begin{enumerate}
\item For \(\GL_n\),
\[\mathrm{FOD}_{d,\GL_n}^{\leq n}\sslash\Gm\simeq\DP_{\CM,\GL_n}^{d}.\]
\item For \(\SL_n\),
\[\mathrm{FOD}_{d,\SL_n}^{\leq n}\sslash\Gm\simeq U_{n,d}\times_{C^{[d]}}\DP_{\CM,\SL_n}^{d}.\]
The latter equivalence is \(\Pic^0(C)[n]\)-equivariant, with trivial action on the Calogero--Moser factor, and induces an equivalence
\[\bigl(\mathrm{FOD}_{d,\SL_n}^{\leq n}\sslash\Gm\bigr)/\Pic^0(C)[n]\simeq\DP_{\CM,\SL_n}^{d}.\]
\end{enumerate}
\end{proposition}
\begin{proof}
By Proposition~\ref{sec6:operator-extension}, a finite operator datum with framing \(F\) corresponds to an extension datum with framing \(\mathcal F=\vartheta F\).

For \(\GL_n\), condition~\eqref{sec6:finite-Picard} gives \([\mathcal F]=[\mathcal F_{\mathrm{fix}}]\). Since relative jets commute with tensoring by line bundles pulled back from the base, the \(\Gm\)-rigidification of the corresponding extension stack is \(\mathcal E_{\GL_n}\).

For \(\SL_n\), setting \(W=F^{-1}(D)\) transforms \eqref{sec6:finite-Picard} into \([W]^n=[K^{-N}((n-1)D)]\), identifying the corresponding extension stack with \(\mathcal E_{\SL_n}\).

The asserted equivalences and equivariance now follow from Proposition~\ref{sec6:full-framing-normalization}, and Lemma~\ref{sec6:operator-generation-comparison} identifies the open loci defined by the generation bound. Taking the quotient by \(\Pic^0(C)[n]\) gives the last assertion. Compatibility with support and arbitrary base change follows from the constituent equivalences.
\end{proof}

\subsection{Construction of the forward map}
\label{sec6:forward-construction}
As mentioned in Section~\ref{sec6:finite-data}, we can associate a finite operator datum to a generically cyclic truncated connection by dualizing its cyclic lattice. Let \((E,L,i,\delta)\in\mathrm{TC}_{\mathsf G,d}^{\mathrm{Pic}}(S)\), and let \(D\) be its Wronskian divisor defined in Lemma~\ref{lem:partial-lifts}. For a local lift \(\nabla\) of \(\delta\), a relative coordinate \(z\), and a local frame \(l\) of \(L\), put
\[
v_k=\nabla_z^ki(l),\qquad B_r=\sum_{k=0}^{r-1}\OO_{C_S}v_k\quad(0\leq r\leq n).
\]
By Lemma~\ref{lem:change-of-lift}\textup{(i)}, \(B_r\) is independent of the choice of lift. Moreover, changes of coordinate and frame act by triangular matrices on the generators \(v_k\). Thus \(B_r\) is globally defined, with \(B_{r+1}/B_r\simeq LK^{-r}\). We define the framing line bundle and the finite quotient by
\begin{equation}\label{sec6:forward-data}
F=L^{-1}K^{n-1},\qquad Q=B_n^\vee/E^\vee.
\end{equation}
Dualizing \(B_n/B_{n-1}\simeq LK^{1-n}\) gives an inclusion \(F\hookrightarrow B_n^\vee\) with image \(\operatorname{Ann}(B_{n-1})\). To match the sign in Lemma~\ref{lem:jets}, we multiply this inclusion by \((-1)^{n-1}\). The image \(e_0\) of the local frame \(l^\vee(dz)^{n-1}\) then satisfies
\begin{equation}\label{sec6:signed-framing}
e_0(v_k)=0\quad(k<n-1),\qquad e_0(v_{n-1})=(-1)^{n-1}.
\end{equation}
The framing map \(\iota\) is defined by the composition
\[
F\hookrightarrow B_n^\vee\xrightarrow{\mathrm{ev}}Q,
\]
where the first arrow is the inclusion defined above.

Since \(B_n=E\) away from \(D\), the dual \(\lambda\)-connection \(\nabla^\vee\) induces a differential operator
\[
\nabla^\vee:B_n^\vee\longrightarrow E^\vee(\ast D)K.
\]
As \(\nabla^\vee(E^\vee)\subseteq E^\vee K\), we obtain
\[
\delta_Q:Q\longrightarrow\frac{E^\vee(\ast D)}{E^\vee}K,\qquad [\varpi]\longmapsto[\nabla^\vee\varpi].
\]
We define
\begin{equation}\label{sec6:Phi}
\Phi_{\mathsf G}(E,L,i,\delta)=(F,Q,\iota,\delta_Q).
\end{equation}
On isomorphisms, we take inverse duals.

\begin{proposition}
\label{sec6:finite-forward}
Construction~\eqref{sec6:Phi} defines a morphism
\[
\Phi_{\mathsf G}:\mathrm{TC}_{\mathsf G,d}^{\mathrm{Pic}}\longrightarrow\mathrm{FOD}_{d,\mathsf G}
\]
compatible with arbitrary base change. More precisely:
\begin{enumerate}
\item \(Q\) is finite over \(S\) and \(S\)-flat of length \(d\), with \(\Fitt_0(Q)=\OO(-D)\).
\item \(\delta_Q\) is independent of the local lift and satisfies \eqref{sec6:finite-symbol}.
\item \(F\) satisfies \eqref{sec6:finite-Picard}, and its associated Wronskian line is
\begin{equation}\label{sec6:forward-W}
W=\det E\otimes L^{1-n}K^{\binom{n-1}{2}}\simeq LK^{1-n}(D)=F^{-1}(D).
\end{equation}
\end{enumerate}
\end{proposition}
\begin{proof}
The inclusion \(B_n\hookrightarrow E\) is locally represented by the cyclic matrix whose determinant cuts out \(D\). By Lemma~\ref{lem:fiberwise-flatness}, as in Proposition~\ref{prop:defect-flat}, \(E/B_n\) is \(S\)-flat and its formation commutes with arbitrary base change. Moreover,
\[
\det B_n\simeq L^nK^{-\binom n2},\qquad \det E\simeq L^nK^{-\binom n2}(D),
\]
so \(\deg D=e-n\ell+\binom n2(2g-2)=d\). By Lemma~\ref{lem:dual-modification}, the dual quotient \(Q=B_n^\vee/E^\vee\) is finite and \(S\)-flat of relative length \(d\), with \(\Fitt_0(Q)=\OO_{C_S}(-D)\), and its formation commutes with arbitrary base change. For data induced by a triple, \(D=D_i\).

We next show that \(\delta_Q\) takes values in \(\mathcal R_\iota K\). Regard \(F\) as a subsheaf of \(B_n^\vee\) via the inclusion defining \(\iota\). Since \(F\) is locally a direct summand of \(B_n^\vee\), we have \(F(\ast D)\cap B_n^\vee=F\). Thus addition induces an identification
\begin{equation}\label{sec6:pushout-in-dual-bundle}
\mathcal R_\iota\simeq\frac{B_n^\vee+F(\ast D)}{E^\vee}\subseteq\frac{E^\vee(\ast D)}{E^\vee}.
\end{equation}
Since \(\nabla(B_{n-1})\subseteq B_nK\), the restriction of \(\nabla^\vee\varpi\) to \(B_{n-1}\) is regular for every local section \(\varpi\) of \(B_n^\vee\). As \(B_{n-1}\) is locally a direct summand of \(B_n\) and \(F=\operatorname{Ann}(B_{n-1})\), we obtain
\[
\nabla^\vee(B_n^\vee)\subseteq B_n^\vee K+F(\ast D)K.
\]
Together with \eqref{sec6:pushout-in-dual-bundle}, this shows that \(\delta_Q\) takes values in \(\mathcal R_\iota K\).

Since \(\nabla^\vee(E^\vee)\subseteq E^\vee K\), the operator is well defined on \(Q\). Changing the local lift \(\nabla\) to \(\nabla'=\nabla+i\circ\psi\), where \(\psi:E\to LK\), gives
\[
((\nabla')^\vee-\nabla^\vee)(\varpi)=-(\varpi\circ i)\psi\in E^\vee K,
\]
because \(i(L)\subseteq B_n\). Hence \(\delta_Q\) is independent of the choice of local lift. The Leibniz rule for \(\nabla^\vee\) gives \eqref{sec6:finite-symbol}.

The determinant formula above gives \eqref{sec6:forward-W}. The Picard conditions \eqref{sec6:finite-Picard} follow from \([L]=[L_{\mathrm{fix},S}]\) for \(\GL_n\), and from \([\det E]=[\OO_{C_S}]\) for \(\SL_n\).

All the constructions are functorial in truncated connections. Compatibility with arbitrary base change follows from Lemma~\ref{lem:dual-modification} and the compatibility of cyclic lattices and dual \(\lambda\)-connections with pullback.
\end{proof}

To prove the generation bound, we express the operator in the coordinate $z$ of Example~\ref{sec6:affine-model}(ii). The polar part determines the covector \(j\); subtracting its rational representative leaves the endomorphism \(Y\). The recursion \eqref{sec6:adapted-recursion} will produce a basis of \(B_n^\vee\); Section~\ref{sec6:inverse} will use the same construction in the reverse direction.

\begin{lemma}
\label{sec6:principal-parts}
Let \(R=A[z]\), let \(V\) be a finite projective \(A\)-module of rank \(d\), and let \(X\in\operatorname{End}_A(V)\) define the \(R\)-module structure on \(V\). Put \(P=\det(zI-X)\). There is an isomorphism compatible with arbitrary base change,
\begin{equation}\label{sec6:principal-parts-isomorphism}
\Hom_A(V,A)\xrightarrow{\sim}\Hom_R(V,R[P^{-1}]/R),\qquad j\longmapsto\bigl(v\longmapsto[j(zI-X)^{-1}v]\bigr).
\end{equation}
\end{lemma}
\begin{proof}
The identity \((zI-X)^{-1}X=z(zI-X)^{-1}-I\) shows that the map associated with \(j\in\Hom_A(V,A)\) is \(R\)-linear modulo \(R\).

Conversely, let \(\alpha:V\to R[P^{-1}]/R\) be an \(R\)-linear map. By the Cayley--Hamilton theorem, \(PV=0\). Hence, for each \(v\in V\), the class \(\alpha(v)\) has a unique representative \(h_v/P\) with \(\deg h_v<d\). Write its Laurent expansion at infinity as
\[
\frac{h_v(z)}{P(z)}=\sum_{m\geq0}b_m(v)z^{-m-1}.
\]
Since \(\alpha(Xv)=z\alpha(v)\), comparing the coefficients of negative powers of \(z\) gives \(b_m(Xv)=b_{m+1}(v)\). Setting \(j=b_0\in\Hom_A(V,A)\), we obtain
\begin{equation}\label{sec6:Laurent-resolvent}
\frac{h_v(z)}{P(z)}=\sum_{m\geq0}j(X^mv)z^{-m-1}=j(zI-X)^{-1}v.
\end{equation}
Since \(P\) is monic, the Laurent expansion uniquely determines the rational function. Thus the inverse of \eqref{sec6:principal-parts-isomorphism} is given by taking the coefficient of \(z^{-1}\) at infinity. Both the construction and its inverse commute with arbitrary base change.
\end{proof}

Let \((F,Q,\iota,\delta_Q)\) be a finite operator datum over \(S=\Spec A\). Choose a support chart as in Example~\ref{sec6:affine-model}\textup{(ii)} and a local frame \(e_0\) of \(F\). Put \(V=(\pi_S)_\ast Q\) and \(X=z|_V\), and write \(\iota:A\to V\) for the map induced by the framing. The support divisor is defined in this chart by \(P=\det(zI-X)\).

For the comparison with cotangent coordinates, we use the equivalence of Proposition~\ref{sec6:operator-extension} and the normalization of Proposition~\ref{sec6:framing-jet-normalization} with the connection value annihilating the chosen local frame of \(\vartheta F\).

\begin{proposition}
\label{sec6:local-finite-operator}
For fixed \((F,Q,\iota)\), finite operators \(\delta_Q\) are in bijection with pairs \(Y\in\operatorname{End}_A(V)\) and \(j\in V^\vee\) satisfying the moment map equation, by the formulas
\begin{equation}\label{sec6:finite-matrix-form}
\delta_Q(v)=-\bigl[\kappa(Yv)+\rho(j(zI-X)^{-1}v\,e_0)\bigr]dz,\qquad [X,Y]+\iota j=\lambda I_V.
\end{equation}
Moreover, \(Y\) and \(j\) are the cotangent coordinates of \eqref{sec6:cotangent-pairing}.
\end{proposition}
\begin{proof}
By the Leibniz rule \eqref{sec6:finite-symbol}, the polar part \(-\mathrm{pr}\circ\delta_Q\) is \(\OO_{C_S}\)-linear. Lemma~\ref{sec6:principal-parts} therefore gives a unique \(j\in V^\vee\) such that
\[
-\mathrm{pr}(\delta_Q(v))=[j(zI-X)^{-1}v\,e_0\,dz].
\]
Put \(c(v)=j(zI-X)^{-1}v\). Since \(\delta_Q(v)+\rho(c(v)e_0)dz\) lies in the kernel of \(\mathrm{pr}\otimes1_K\), the exact sequence \eqref{sec6:finite-pushout} gives a unique \(Y\in\operatorname{End}_A(V)\) satisfying the first formula of \eqref{sec6:finite-matrix-form}.

The resolvent identity gives \(c(Xv)=zc(v)-j(v)\). Substituting this into \eqref{sec6:finite-matrix-form} and using \(\rho(j(v)e_0)=\kappa(\iota j(v))\), we obtain
\[
\delta_Q(Xv)-z\delta_Q(v)=\kappa\bigl(([X,Y]+\iota j)v\bigr)dz.
\]
Thus the Leibniz rule for \(z\) is equivalent to the moment map equation in \eqref{sec6:finite-matrix-form}.

Conversely, the moment map equation implies \eqref{sec6:finite-symbol} for every polynomial in \(z\). Since \(P(zI-X)^{-1}=\operatorname{adj}(zI-X)\), the operator defined by \eqref{sec6:finite-matrix-form} takes values in \(\mathcal R_{\iota,D}K\). Moreover, \(\mathcal I_DQ=0\) and \(\mathcal I_D^2\mathcal R_{\iota,D}=0\), so both sides of \eqref{sec6:finite-symbol} depend only on \(f\) modulo \(\mathcal I_D^2\). The identification \(\OO_{C_S}/\mathcal I_D^2\simeq A[z]/(P^2)\) on the support chart therefore gives \eqref{sec6:finite-symbol} for arbitrary local functions.

To compare with the cotangent coordinates, take the \(A\)-linear lift \(s_E(v)=(v,\rho(c(v)e_0)dz)\) in \eqref{sec6:finite-extension-fiber-products}. By \eqref{sec6:operator-extension-identification},
\[
\alpha_\delta(j^-_\lambda(v))=s_E(v)+\kappa(Yv)dz.
\]
Applying \eqref{sec6:half-form-jet} and normalizing with the chosen connection value gives the matrix of \(\eta^{-1}\) in \eqref{sec6:extension-generation-blocks}. Thus \(Y\) and \(j\) are precisely the coordinates appearing in the cotangent pairing \(\tr(Y\dot X)+j\dot\iota\) of \eqref{sec6:cotangent-pairing}.
\end{proof}

By Lemma~\ref{sec6:operator-generation-comparison} and Example~\ref{sec6:extension-generation-matrix}, the generation filtration in these coordinates is given by
\begin{equation}\label{sec6:finite-generation-matrix}
(\pi_S)_\ast I_r=\sum_{k=0}^r A[X]Y^k\iota(1).
\end{equation}

To show that \(\Phi_{\mathsf G}\) factors through \(\mathrm{FOD}_{d,\mathsf G}^{\leq n}\), it remains to verify the generation condition \(I_{n-1}=Q\). By \eqref{sec6:finite-generation-matrix}, it suffices to construct a local basis \(e_0,\ldots,e_{n-1}\) of \(B_n^\vee\) satisfying \(\operatorname{ev}(e_k)=Y^k\iota(1)\).

\begin{lemma}
\label{sec6:adapted-covectors}
Starting with the local section \(e_0\) in \eqref{sec6:signed-framing}, define recursively
\begin{equation}\label{sec6:adapted-recursion}
e_{k+1}=-\nabla_z^\vee e_k-c_ke_0,\qquad c_k=j(zI-X)^{-1}\operatorname{ev}(e_k)\qquad(0\leq k<n-1).
\end{equation}
Then \(e_0,\ldots,e_{n-1}\) form a local basis of \(B_n^\vee\), independent of the choice of lift \(\nabla\), and satisfy
\begin{equation}\label{sec6:adapted-evaluation}
\operatorname{ev}(e_k)=Y^k\iota(1),\qquad e_k(i(l))=(-1)^{n-1}\delta_{k,n-1}.
\end{equation}
In particular, \(I_{n-1}=Q\).
\end{lemma}
\begin{proof}
We first show by induction that \(e_k\in B_n^\vee\) and \(\operatorname{ev}(e_k)=Y^k\iota(1)\). The assertion holds for \(k=0\) by the definition of the framing map. Suppose that \(e_k\in B_n^\vee\). By the definition of \(\delta_Q\) in \eqref{sec6:Phi} and its local expression \eqref{sec6:finite-matrix-form}, we have
\[
[-\nabla_z^\vee e_k]=\kappa(Y\operatorname{ev}(e_k))+\rho(c_ke_0)
\]
in \(\mathcal R_\iota\). Hence
\[
[-\nabla_z^\vee e_k-c_ke_0]=\kappa(Y\operatorname{ev}(e_k)).
\]
Under the identification \eqref{sec6:pushout-in-dual-bundle},
\[
\mathcal R_\iota\simeq(B_n^\vee+F(\ast D))/E^\vee,
\]
the inverse image of \(\kappa(Q)\) under the quotient map is precisely \(B_n^\vee\). It follows that \(e_{k+1}\in B_n^\vee\) and
\[
\operatorname{ev}(e_{k+1})=Y\operatorname{ev}(e_k).
\]
This proves the first identity in \eqref{sec6:adapted-evaluation}.

We next show that the \(e_k\) form a basis of \(B_n^\vee\). For \(r<n-1\), we have \(e_0(v_r)=0\) and \(\nabla_zv_r=v_{r+1}\). Evaluating \eqref{sec6:adapted-recursion} on \(v_r\) and using the Leibniz rule for the dual connection gives
\[
e_{k+1}(v_r)=e_k(v_{r+1})-\lambda\partial_z(e_k(v_r)).
\]
Starting from \eqref{sec6:signed-framing}, induction on \(k\) gives
\[
e_k(v_r)=0\quad(r<n-1-k),
\]
\[
e_k(v_{n-1-k})=(-1)^{n-1}.
\]
Thus the pairing matrix \((e_k(v_{n-1-r}))_{k,r=0}^{n-1}\) is lower triangular with diagonal entries \((-1)^{n-1}\). Since \(v_0,\ldots,v_{n-1}\) form a basis of \(B_n\), the sections \(e_0,\ldots,e_{n-1}\) form a basis of \(B_n^\vee\). Taking \(v_0=i(l)\) also gives the second identity in \eqref{sec6:adapted-evaluation}.

To prove independence of the lift, let \(\nabla'=\nabla+i\circ\psi\) be another local lift, and write \(\psi=l\psi_z\,dz\). By the second identity in \eqref{sec6:adapted-evaluation},
\[
((\nabla'_z)^\vee-\nabla_z^\vee)e_k=-e_k(i(l))\psi_z=0
\]
for \(k<n-1\). Since \(e_0\) and the finite operator datum are independent of the lift, so are the recursively defined sections \(e_k\).

Finally, since the images of the basis elements \(e_k\) generate \(Q\), the first identity in \eqref{sec6:adapted-evaluation} gives
\[
(\pi_S)_\ast Q=\sum_{k=0}^{n-1}A[X]Y^k\iota(1).
\]
By \eqref{sec6:finite-generation-matrix}, the right-hand side is \((\pi_S)_\ast I_{n-1}\). Hence \(I_{n-1}=Q\).
\end{proof}

By Proposition~\ref{sec6:finite-forward} and Lemma~\ref{sec6:adapted-covectors}, \(\Phi_{\mathsf G}\) factors through the open substack
\[
\Phi_{\mathsf G}:\mathrm{TC}_{\mathsf G,d}^{\mathrm{Pic}}\longrightarrow\mathrm{FOD}_{d,\mathsf G}^{\leq n}.
\]
This construction uses the full quotient \(E/i(L)\), including its torsion. After \(\Gm\)-rigidification and, in the \(\SL_n\) case, taking the quotient by \(\Pic^0(C)[n]\), Proposition~\ref{sec6:k-cm} gives the induced morphism
\begin{equation}\label{sec6:PhiG-PsiG}
\Phi_{\mathsf G}:\DP_{\TC,\mathsf G}^{d}\longrightarrow\DP_{\CM,\mathsf G}^{d}.
\end{equation}
We use the same notation \(\Phi_{\mathsf G}\) for the induced morphism.
To check descent, simultaneous scalars are inverted by dualization, so the central scalar subgroups are identified. If \(T_{\mathrm{tor}}\in\Pic^0(C)[n]\), tensoring \((E,L)\) by \(T_{\mathrm{tor}}\) tensors \(Q\) and \(F\) by \(T_{\mathrm{tor}}^{-1}\), and
\[\delta'_Q(q\otimes t)=\delta_Q(q)\otimes t+\kappa(q)\otimes\nabla_{\lambda,T_{\mathrm{tor}}^{-1}}t,\]
using the canonical connection of Lemma~\ref{lem:torsion-line-connection}. Proposition~\ref{sec6:full-framing-normalization} makes the normalized datum invariant. Before the quotient by $\Pic^0(C)[n]$, the map retains the class \([W]\) and is equivariant over \(U_{n,d}\times_{C^{[d]}}\DP_{\CM,\SL_n}^{d}\); the quotient removes that class. For \(\GL_n\), use Lemma~\ref{sec6:fixed-framing-extension} with the closed cocycles of Section~\ref{sec6:prescribed-twist}. Thus \eqref{sec6:PhiG-PsiG} is defined on arbitrary families, preserves \(D\) and commutes with arbitrary base change.

We now compute the restriction of \(\Phi_{\mathsf G}\) to the reduced-support locus. Let \(U\subset C^{[d]}\simeq\Hilb^d(C)\) be the open locus of reduced divisors. With \(\DP_{\HM,\mathsf G}^{d}\) as in Definition~\ref{def:jet-moduli}, put
\[
\mathcal P_{\mathsf G}^{d}:=\DP_{\HM,\mathsf G}^{d}\times_{C^{[d]}}U.
\]
The equivalence of Theorem~\ref{thm:partial-jet} preserves the divisor \(D\), so restriction defines an open immersion \(j_{\mathrm{TC}}:\mathcal P_{\mathsf G}^{d}\hookrightarrow\DP_{\TC,\mathsf G}^{d}\) onto the reduced-support locus. By Proposition~\ref{prop:residue-smoothness}, \(\mathcal P_{\mathsf G}^{d}\) is smooth over \(\Aone_\lambda\) of relative dimension \(2d\).

By Proposition~\ref{prop:jet-colors} and Lemma~\ref{thm:fixed-colors}, for fixed \(W\) and \(D\in U\), the Hecke data are equivalent to a splitting of the first jet sequence
\begin{equation}\label{sec6:first-jet-splitting}
0\longrightarrow (WK)|_D\longrightarrow J_\lambda^1W|_D\longrightarrow W|_D\longrightarrow0.
\end{equation}
These splittings form a torsor under the rank-\(d\) bundle with fibers \(H^0(D,K|_D)\simeq T_D^*U\). For \(\SL_n\), this description descends from \(U_{n,d}|_U\) by Propositions~\ref{prop:jet-inertia} and~\ref{prop:root-cover}, using the canonical connections of Lemma~\ref{lem:torsion-line-connection}.

We identify this torsor with a twisted cotangent bundle using Lemma~\ref{sec6:connection-value-torsor}. Let \(s:W|_D\to J_\lambda^1W|_D\) be a splitting of \eqref{sec6:first-jet-splitting} and \(j_\lambda:W\to J_\lambda^1W\) the universal first-jet map. The assignment
\begin{equation}\label{eq:splitting-connection-value}
c_W(w)=j_\lambda(w)|_D-s(w|_D)
\end{equation}
identifies the torsor of splittings with the torsor \(\mathcal C_{W,\lambda}\) of connection values along \(D\). We let \(\alpha\in H^0(D,K|_D)\) act on splittings by \(s(w|_D)\mapsto s(w|_D)-w|_D\otimes\alpha\), so that the corresponding action on connection values is addition of \(\alpha\).

Put \(\mathcal F=\vartheta W^\vee(D)\), as in Section~\ref{sec6:prescribed-twist}. Since \(W\otimes\mathcal F\simeq\vartheta(D)\), the tensor-product rule for connection values, together with \eqref{sec6:moving-divisor-half}--\eqref{sec6:divisor-norm} and \(\vartheta^{\otimes2}\simeq K\), gives an isomorphism of torsors
\begin{equation}\label{eq:reduced-support-torsor-sum}
\mathcal C_{W,\lambda}+\mathcal C_{\mathcal F,\lambda}
\simeq\mathcal C_{\vartheta(D),\lambda}
\simeq-\operatorname{Conn}_\lambda(\mathcal J_d).
\end{equation}
Combining this with the chosen identification \(-\mathcal C_{\mathcal F,\lambda}\simeq\mathcal T_{\lambda\beta_{\mathsf G}}\) in the proof of Proposition~\ref{sec6:full-framing-normalization}, we obtain
\begin{equation}\label{eq:reduced-support-twisted-cotangent}
\mathcal P_{\mathsf G}^{d}\simeq T^*_{\lambda(\beta_{\mathsf G}-c_1(\mathcal J_d))}(U\times\Aone_\lambda/\Aone_\lambda).
\end{equation}
For \(\SL_n\), this identification descends through the rigidification and the \(\Pic^0(C)[n]\)-quotient by Lemma~\ref{sec6:connection-value-torsor}. Since \(\mathcal D_d|_U\simeq\mathcal J_d\) and \(I_0=T\) over \(U\subset\mathrm{PS}_d(C)\), Definition~\ref{sec6:cm-full} induces an open immersion
\[
j_{\CM}:\mathcal P_{\mathsf G}^{d}\hookrightarrow\DP_{\CM,\mathsf G}^{d}.
\]

To describe the local coordinates on \(\mathcal P_{\mathsf G}^{d}\), choose an \'etale chart \(\widetilde U\to U\) ordering \(D=\sum_a x_a\), a separating coordinate \(z\), and local frames \(w_a\) of \(W\) as in Lemma~\ref{sec6:connection-value-torsor}. For \(\SL_n\), we also lift the chart to \(U_{n,d}|_U\). For \(\GL_n\), take \(w_a=(z-x_a)^{-1}w^\circ\), where \(w^\circ\) is a local frame of \(L_{\mathrm{fix}}K^{1-n}\) on \(C\). For \(\SL_n\), choose a local isomorphism representing \eqref{eq:raised-root-constraint}, after trivializing the line bundle pulled back from the parameter space, and choose \(w_a\) so that \(w_a^{\otimes n}\) maps to \((dz)^{-N}(z-x_a)^{-(n-1)}\) in \(K^{-N}((n-1)D)\), after further \'etale localization if necessary. Near \(x_a\), we write a section of \(J_\lambda^1W\) as \(s_0j_\lambda(w_a)+s_1w_a\otimes dz\). In these coordinates, the splitting \(s\) is determined by \(s(w_a|_{x_a})=(1,-p_a)\). The inverse image \(F_1\) of \(s(W|_D)\) under the restriction map is therefore given by
\begin{equation}\label{sec6:first-jet-coordinates}
F_1=\{(s_0,s_1):s_1+p_as_0\in(z-x_a)\}
\end{equation}
near \(x_a\). These coordinates identify the pullback of \(\mathcal P_{\mathsf G}^{d}\) to \(\widetilde U\) with \(\widetilde U_p:=\widetilde U\times\mathbb A_p^d\times\Aone_\lambda\).

\begin{theorem}
\label{sec6:common-open-first-jets}
\begin{enumerate}
\item The images of \(j_{\mathrm{TC}}\) and \(j_{\CM}\) are the respective reduced-support loci, and
\[
\Phi_{\mathsf G}\circ j_{\mathrm{TC}}=j_{\CM}.
\]
\item In the local coordinates \((x_a,p_a)\) above and the corresponding symplectic trivialization of the CM torsor, the pullback of \(j_{\CM}\) to \(\widetilde U_p\) is represented by
\begin{equation}\label{eq:ordered-cm-coordinates}
\begin{gathered}
X=\operatorname{diag}(x_a),\qquad \iota=(1,\ldots,1)^t,\qquad j=(\lambda,\ldots,\lambda),\\
Y_{aa}=p_a,\qquad Y_{ab}=-\frac{\lambda}{x_a-x_b}\quad(a\ne b).
\end{gathered}
\end{equation}
\end{enumerate}
All constructions commute with arbitrary base change and are \(\Pic^0(C)[n]\)-equivariant before taking the quotient for \(\SL_n\).
\end{theorem}

\begin{proof}
The assertion for \(j_{\mathrm{TC}}\) follows from its definition. At a geometric point of the stable reduced-support CM locus, choose an eigenbasis of \(X\) so that \(X=\operatorname{diag}(x_a)\). If \(\iota_a=0\), the moment map equation forces \(Y_{ab}=0\) for \(b\ne a\), so the sum of the remaining eigenspaces is a proper \(X,Y\)-invariant subspace containing the framing, contrary to stability. Thus the framing is surjective, also in families by Nakayama's lemma, and the image of \(j_{\CM}\) is the entire reduced-support locus. Using the framing sections as bases of the eigenline bundles on the ordered chart, we obtain \(\iota=(1,\ldots,1)^t\). The moment map equation then gives \(j_a=\lambda\) and \(Y_{ab}=-\lambda/(x_a-x_b)\) for \(a\ne b\).

Since \(s(w_a|_{x_a})=(1,-p_a)\), we have \(c_W(w_a)=p_aw_a\,dz\), corresponding under \eqref{sec6:support-covectors} to \(\sum_a p_a\,dx_a\). In the corresponding symplectic trivialization of the CM torsor under \eqref{eq:reduced-support-twisted-cotangent}, the cotangent pairing \eqref{sec6:cotangent-pairing} restricts to \(\sum_aY_{aa}\,dx_a\). Hence \(Y_{aa}=p_a\), proving \eqref{eq:ordered-cm-coordinates} for \(j_{\CM}\).

It remains to compare \(j_{\CM}\) with \(\Phi_{\mathsf G}\circ j_{\mathrm{TC}}\). The chosen frame \(w_a\) of \(W\) induces the frame \(w_{0,a}=(z-x_a)^{-1}w_a^\vee\) of \(W^\vee(D)\). Choose a local frame \(\vartheta_a\) of \(\vartheta\) with \(\vartheta_a^{\otimes2}=dz\), after further \'etale localization if necessary, and normalize using the connection value on \(\mathcal F\) annihilating \(\vartheta_aw_{0,a}\).

Near \(x_a\), put \(t=z-x_a\), \(p=p_a\), and \(w=w_a\). By \eqref{sec6:first-jet-coordinates}, \(F_1\) has local basis \((1,-p),(0,t)\). Dualizing with respect to the pairing of Definition~\ref{def:rees} gives
\[
F_1^\vee=\OO w^\vee+\OO t^{-1}(D_{\lambda,z}+p)w^\vee\subseteq E^\vee,\qquad E=F_{n-1}.
\]
The inclusion is dual to the projection \(E\twoheadrightarrow F_1\), and \(D_{\lambda,z}\) acts by \(\nabla_z^\vee\) by \eqref{eq:cofactor-action-global}--\eqref{eq:cofactor-row-recurrence}. In particular, \(t^{-1}(\nabla_z^\vee+p)w^\vee\in E^\vee\). Applying the Leibniz rule to \(w_0=t^{-1}w^\vee\) gives
\begin{equation}\label{sec6:reduced-dual-operator}
\nabla_z^\vee w_0=t^{-1}\nabla_z^\vee w^\vee-\lambda t^{-2}w^\vee\equiv-(p+\lambda t^{-1})w_0\pmod{E^\vee}.
\end{equation}
Thus, for \(q_a=\iota(w_{0,a})\), we have near \(x_a\)
\[
\delta_Q(q_a)=-[p_a\kappa(q_a)+\rho(\lambda(z-x_a)^{-1}w_{0,a})]\,dz.
\]
By Proposition~\ref{sec6:local-finite-operator}, the matrix coordinates of the forward map satisfy \(j_a=\lambda\) and \(Y_{aa}=p_a\), and the moment map equation determines the off-diagonal entries as in \eqref{eq:ordered-cm-coordinates}.

The connection values annihilating \(w_a\) and \(\vartheta_aw_{0,a}\) have tensor product annihilating the frame \(\vartheta_a(z-x_a)^{-1}\) of \(\vartheta(D)\). By the local frame comparison in Lemma~\ref{sec6:connection-value-torsor}, their sum corresponds under \eqref{eq:reduced-support-torsor-sum} to the negative of the flat \(\lambda\)-connection on \(\mathcal J_d\) determined by the determinant of the ordered idempotent basis of \(\OO_D\). This connection descends to \(U\), since permutations change the determinant frame only by a constant sign. Thus the two matrix descriptions use compatible symplectic trivializations under \eqref{eq:reduced-support-twisted-cotangent}, with the same comparison of Section~\ref{sec6:prescribed-twist}. This proves \(\Phi_{\mathsf G}\circ j_{\mathrm{TC}}=j_{\CM}\). The constructions commute with arbitrary base change and are equivariant under the \(\Pic^0(C)[n]\)-action through the canonical connections of Lemma~\ref{lem:torsion-line-connection}, so they descend for \(\SL_n\).
\end{proof}

\subsection{Proof of the symplectic isomorphism}
\label{sec6:inverse}\label{subsec:endpoint-forms}\label{subsec:relative-symplectic}\label{subsec:simple-symplectic}
We now prove Theorem~\ref{sec6:main-equivalence}. First, we compare the symplectic forms on the common reduced-support open of Theorem~\ref{sec6:common-open-first-jets} and extend the equality by density. Nondegeneracy then makes \(\Phi_{\mathsf G}\) étale; separatedness and the same dense open make it an open immersion. To prove surjectivity, it remains to reconstruct preimages of complex points, which we do from the relations among the generators of a finite operator datum.

Write \(\overline\omega_{\mathrm{TC},\mathsf G}\) for the form descended in Proposition~\ref{prop:residue-smoothness} and \(\omega_{\CM,\mathsf G}\) for the restriction of the canonical relative form to \(\DP_{\CM,\mathsf G}^{d}\). Under \eqref{sec6:derived-hamiltonian-equivalence}, the latter is the Hamiltonian-reduction form. In the matrix presentation \eqref{sec6:matrix-presentation}, its primitive is
\begin{equation}\label{eq:cm-liouville}
\theta_{\CM}=\tr(Y\dB X)+j\dB\iota,\qquad \omega_{\CM}=\dB\theta_{\CM}.
\end{equation}
The translations \eqref{sec6:cotangent-translation} change this primitive by the closed relative form \(-\lambda\sigma^\ast\beta_{ab}\), so its differential is global.

\begin{theorem}[Compatibility of symplectic forms]
\label{thm:symplectic-comparison}\label{tbd:symplectic}
The morphism~\eqref{sec6:PhiG-PsiG} is symplectic over \(\Aone_\lambda\):
\[\Phi_{\mathsf G}^\ast\omega_{\CM,\mathsf G}=\overline\omega_{\mathrm{TC},\mathsf G}.\]
For \(\SL_n\), this holds for every comparison in
\eqref{sec6:framing-normalization} preserving the closed relative two-forms
fixed in Section~\ref{sec6:prescribed-twist}.
\end{theorem}
\begin{proof}
Throughout the local computation, we use the local coordinates and frames chosen before Theorem~\ref{sec6:common-open-first-jets}. In the corresponding symplectic trivialization of the CM torsor, the matrix formula of Theorem~\ref{sec6:common-open-first-jets} gives \(j_{\CM}^*\theta_{\CM}=\sum_a p_a\,\dB x_a\), and hence
\begin{equation}\label{eq:common-open-cm-form}
 j_{\CM}^*\omega_{\CM,\mathsf G}=\sum_a \dB p_a\wedge\dB x_a.
\end{equation}

\smallskip
\noindent\textbf{Step 1. Tangent complexes and the \v{C}ech cover.}
\label{conv:complexes}\label{def:comparison-complex}
Choose local lifts \(\nabla_\lambda\) of the truncated connection. Put \(\mathcal U=\sHom(L,E)\), \(\mathcal V=\sHom(E,L)K\), and \(\mathcal E=\End(E)\) for \(\GL_n\) or \(\End_0(E)\) for \(\SL_n\). Infinitesimal changes of frames of \(E\) (and of \(L\) for \(\SL_n\)) are parametrized by \(\alpha\in\mathcal E\) (and \(c\in\OO_C\)), and changes of local lifts by \(\psi\in\mathcal V\), since two lifts differ by \(i\psi\).

Using the twisted cotangent presentation of Theorem~\ref{prop:pc-truncation} and the deformation complex \eqref{eq:line-map-deformations}, we express the tangent complex as \(\RG(C,C_\nabla)[1]\), where \(C_\nabla\) is given locally by the following complexes in degrees zero and one:
\begin{gather*}
C_\nabla=[\mathcal E\oplus\mathcal V\longrightarrow\mathcal EK\oplus\mathcal U]\qquad(\GL_n),\\
C_\nabla=[\mathcal E\oplus\OO_C\oplus\mathcal V\longrightarrow\mathcal EK\oplus\mathcal U\oplus K]\qquad(\SL_n).
\end{gather*}
The degree-one terms record the variations of the connection and inclusion, with the additional \(K\)-summand for \(\SL_n\) arising from the cotangent direction of the source line. Put \(D_\nabla\alpha=[\nabla_\lambda,\alpha]\). We record the inclusion variation with the opposite sign: the coordinate changes induced by frames \(1+\varepsilon\alpha\) and \(1+\varepsilon c\) change the connection by \(\varepsilon D_\nabla\alpha\) and the inclusion by \(\varepsilon(-\alpha i+ic)\). The differentials are
\begin{gather*}
(\alpha,\psi)\longmapsto(D_\nabla\alpha+i\psi,\alpha i)\qquad(\GL_n),\\
(\alpha,c,\psi)\longmapsto(D_\nabla\alpha+(i\psi)_0,\alpha i-ic,-\psi i)\qquad(\SL_n),
\end{gather*}
where \((i\psi)_0=i\psi-(\psi i)I/n\); the last term for \(\SL_n\) comes from Lemma~\ref{lem:sl-eta}. These complexes glue under changes of frames and lifts, with the first-order differentials interpreted on \v{C}ech--de Rham resolutions. Tangent vectors are classes in \(\mathbb H^1(C,C_\nabla)\).

The pairing between degree-zero and degree-one cochains is
\begin{equation}\label{eq:partial-connection-pairing}
\tr(\alpha\Theta)-\psi(\chi)\quad(\GL_n),\qquad
\tr(\alpha\Theta)+c\eta-\psi(\chi)\quad(\SL_n).
\end{equation}
Here \(\Theta\) and \(\chi\) are the connection and inclusion components in degree one, respectively, and \(\eta\) is the additional one-form for \(\SL_n\). The form of Definition~\ref{def:pc-cotangent} is the induced cup product followed by the Serre trace. For $\SL_n$, write $a=(\alpha,c,\psi)$ and $a'=(\alpha',c',\psi')$.
Using $\tr(\alpha(i\psi')_0)=\psi'\alpha i$ and $c\psi'i=\psi'ic$, we obtain
\[
 \langle a,da'\rangle+\langle a',da\rangle
 =\lambda d_C\tr(\alpha\alpha').
\]
The same identity holds for $\GL_n$, with the source-line terms and the
trace-free projections omitted. The right-hand side has zero residue.

To reduce the symplectic pairing to local calculations near the support points, we first show that infinitesimal deformations of the truncated connections are trivial away from the reference divisor. Fix a closed point \(y\in\widetilde U_p\), let \(S\) be its first infinitesimal neighborhood in the fiber over \(\lambda(y)\), and put \(C^\circ=C\setminus\operatorname{Supp}(D_y)\), where \(D_y\) is the divisor at \(y\). The divisor \(D\) over \(S\) misses \(C^\circ\times S\), so \(F_m=J_\lambda^mW\) there for \(m=n-1,n\). By \eqref{eq:raised-line-constraints} and \eqref{eq:raised-root-constraint}, the deformation of \(W\) is trivial there, hence so is that of the truncated connection by Theorem~\ref{thm:partial-jet}.

Choose affine neighborhoods \(V_a\) of \(x_a(y)\), containing no other support point, such that \(z-x_a(y)\) vanishes only at \(x_a(y)\), \(dz\) is nonvanishing, and \(W,E,L\) are trivial over \(V_a\times S\). As in the local coordinates preceding Theorem~\ref{sec6:common-open-first-jets}, we also write \(x_a\) for its coordinate value under \(z\). Use the \v{C}ech cover \(\{C^\circ,V_a\}_a\). For nonempty \(D_y\), the complement \(C^\circ\) is affine, so a lift of the reference truncated connection exists there and can be pulled back to \(C^\circ\times S\). Thus the local deformation component on \(C^\circ\) is zero. It suffices to compute the local components on \(V_a\) and gluing components on \(C^\circ\cap V_a\); the other gluing components are determined by the cocycle condition since \(V_a\cap V_b\subset C^\circ\) for \(a\ne b\). The Serre trace is the sum of residues at \(x_a(y)\). All derivatives below fix \(\lambda\) and are evaluated at \(y\).

\smallskip
\noindent\textbf{Step 2. Residue formulas for the symplectic forms.}
We derive the residue formulas using local frames of \(E\) and \(L\) on \(V_a\times S\) and fixed exterior frames on \((V_a\cap C^\circ)\times S\). We require that the inclusion \(i\) be represented by \(e_n\) in both frames and, for \(\SL_n\), that the determinant transition of \(E\) be independent of the coordinates \((x_a,p_a)\). The explicit local frames and the verification of these conditions are given in Step 3.

For both groups, a relative tangent vector \(v\) is represented by a cocycle in \(\operatorname{Tot}^1=\check C^0(C_\nabla^1)\oplus\check C^1(C_\nabla^0)\). Its local deformation component is zero on \(C^\circ\), and its inclusion component is zero in the chosen frames on each \(V_a\). Dots denote derivatives along the indicated tangent vector. Since \(\lambda\) is fixed, the differential-operator term \(\lambda\partial_z\) does not vary, and the variation of a lift is \(\mathcal O_C\)-linear. The overlap component \(\psi_v\in\Gamma(V_a\cap C^\circ,\mathcal V)\) records the infinitesimal change of local lifts; its explicit expression is not needed. We use the \v{C}ech differential \((\check\delta\xi)_{\mathrm{ext},a}=\xi_a-\xi_{\mathrm{ext}}\) in a common frame and total differential \(\check\delta+(-1)^q d_{C_\nabla}\) in \v{C}ech degree \(q\).

\smallskip
\noindent\textit{The case of \(\GL_n\).}
By \eqref{eq:raised-line-constraints}, \(E\simeq J_\lambda^{n-1}(L_{\mathrm{fix}}K^{1-n})\) on \((V_a\cap C^\circ)\times S\). The frame \(w^\circ\) of \(L_{\mathrm{fix}}K^{1-n}\) and coordinate \(z\) chosen before Theorem~\ref{sec6:common-open-first-jets} induce the fixed exterior jet frame. Let \(H\) take local vector coordinates to exterior coordinates; the inclusion condition gives \(He_n=e_n\).

Write the local and exterior lifts as \(\lambda\partial_z+A\) and \(\lambda\partial_z+A_{\mathrm{ext}}\). The local component of the cocycle on \(V_a\) and its gluing component on \(V_a\cap C^\circ\) are, respectively,
\[
 (\dot A_v\,dz,0)\in\Gamma(V_a,\mathcal EK\oplus\mathcal U),\qquad
 (H^{-1}\dot H_v,\psi_v)\in\Gamma(V_a\cap C^\circ,\mathcal E\oplus\mathcal V).
\]

Differentiating \(Hi=i\) gives \(H^{-1}\dot H_v i=0\). Thus adding \(i\psi\) to the connection variation does not affect \eqref{eq:partial-connection-pairing}, since \(\tr(H^{-1}\dot H_v i\psi)=\psi(H^{-1}\dot H_v i)=0\).

The inclusion is fixed, so the evaluation terms in \eqref{eq:partial-connection-pairing} vanish; the unshifted cup product on \(C^\circ\cap V_a\) is
\[
 \tr(H^{-1}\dot H_v\dot A_w-H^{-1}\dot A_{\mathrm{ext},v}\dot H_w)\,dz.
\]
The second term is zero. Passing to the shifted tangent complex contributes a minus sign, with the convention \(\omega=\dB\theta\) of Definition~\ref{def:twisted-cotangent} \cite[\S\S1.4, 2.4, before Proposition~2.21]{Safronov}. Taking the Serre trace gives
\begin{equation}\label{eq:cech-pairing}
 \omega_y(v,w)=-\sum_a\operatorname{Res}_{z=x_a}\tr(H^{-1}\dot H_v\dot A_w)\,dz.
\end{equation}
\smallskip
\noindent\textit{The case of \(\SL_n\).}
We work on the \(\mu_n\)-gerbe \(\mathrm{TC}_{\SL_n,d}^{\mathrm{triv}}\). The frame \((z-x_a(y))w_a|_y\) of \(W|_y\) and coordinate \(z\) induce the fixed exterior jet frame; the reference identification \(L=WK^{n-1}(-D)\) gives the fixed source frame. Write \(\widehat H\) and \(h\) for the transitions of \(E\) and \(L\) from the local to exterior frames. Since \(\widehat H i=ih\) and the determinant transition is fixed,
\[
 \widehat H^{-1}\dot{\widehat H}_v i=i\frac{\dot h_v}{h},\qquad
 \tr(\widehat H^{-1}\dot{\widehat H}_v)=0.
\]
Using Lemma~\ref{lem:sl-eta}, write the local lift as \(\lambda\partial_z+A_0-\eta I/n\), where \(A_0\) is traceless and \(\eta\) is the coefficient of the additional one-form in \(dz\). The local component on \(V_a\) is
\[
 (\dot A_{0,v}\,dz,0,\dot\eta_v\,dz)\in\Gamma(V_a,\mathcal EK\oplus\mathcal U\oplus K)
\]
and the gluing component on \(V_a\cap C^\circ\) is
\[
 \left(\widehat H^{-1}\dot{\widehat H}_v,\frac{\dot h_v}{h},\psi_v\right)\in
 \Gamma(V_a\cap C^\circ,\mathcal E\oplus\mathcal O_C\oplus\mathcal V).
\]
Changing the connection variation by \(((i\psi)_0,-\psi i)\) does not affect the pairing, since the trace-free condition gives
\[
 \tr(\widehat H^{-1}\dot{\widehat H}_v(i\psi)_0)-\frac{\dot h_v}{h}\psi i
 =\psi\left(\widehat H^{-1}\dot{\widehat H}_v i-i\frac{\dot h_v}{h}\right)=0.
\]
As for \(\GL_n\), the inclusion and exterior variations vanish, so only the pairing of the overlap component of \(v\) with the local component of \(w\) contributes. With the same sign convention, the Serre trace gives
\begin{equation}\label{eq:cech-sl}
 \omega_y(v,w)=-\sum_a\operatorname{Res}_{z=x_a}\left[\tr(\widehat H^{-1}\dot{\widehat H}_v\dot A_{0,w})+\frac{\dot h_v}{h}\dot\eta_w\right]dz.
\end{equation}

\smallskip
\noindent\textbf{Step 3. Construction of local frames and evaluation of residues.}
We construct a local frame of \(E=F_{n-1}\) satisfying Step 2 by giving an explicit description of \(F_m\subseteq J_\lambda^mW\). Near one support point put \(x=x_a\), \(p=p_a\), \(t=z-x\), and \(w=w_a\), and trivialize \(K\) by \(dz\). On reduced support, Lemma~\ref{thm:fixed-colors} determines \(F_m\) from \(F_1\) by successive prolongations. We claim that its sections in the frame \(w\) are precisely the jets given by
\begin{equation}\label{eq:recurrence}
 s_0=\varphi_0,\qquad s_{k+1}=-ps_k+k\lambda\varphi_k+t\varphi_{k+1}\quad(0\leq k<m),
\end{equation}
where \(\varphi_0,\ldots,\varphi_m\) are regular functions. Let \(F'_m\subseteq J_\lambda^mW\) be the subsheaf defined by this recursion. We show that \(F'_m=F_m\) by induction on \(m\). For \(m=1\), the relation \(s_1+p s_0=t\varphi_1\) gives the description of \(F_1\) preceding Theorem~\ref{sec6:common-open-first-jets}. For \(m\geq2\), assume \(F'_{m-1}=F_{m-1}\).

In jet coordinates, the Spencer operator has components \(s'_k=\lambda\partial_zs_k-s_{k+1}\) for \(0\leq k<m\). To check that its image lies in \(F'_{m-1}K\), set
\[
 \varphi'_0=\lambda\partial_z\varphi_0+p\varphi_0-t\varphi_1,\qquad
 \varphi'_k=\lambda\partial_z\varphi_k-\varphi_{k+1}\quad(1\leq k<m).
\]
Substitution in \eqref{eq:recurrence}, using \(\partial_z t=1\) and \(\partial_z p=0\), gives \(s'_0=\varphi'_0\) and
\[
 s'_{k+1}=-ps'_k+k\lambda\varphi'_k+t\varphi'_{k+1}\qquad(0\leq k<m-1).
\]
Hence \(F'_m\subseteq\operatorname{Prol}_m(F'_{m-1})=F_m\) by Lemma~\ref{thm:fixed-colors}. The projection forgets \(\varphi_m\), so its image is \(F_{m-1}\) and its kernel is \(WK^m(-D)\), as for \(F_m\) by Proposition~\ref{prop:jet-colors} and Lemma~\ref{thm:fixed-colors}. Thus \(F'_m=F_m\). Since \(t\) is a non-zero-divisor, the recursion determines the \(\varphi_k\) uniquely, giving a local frame of \(F_m\) for \(1\leq m\leq n\).

Having constructed a local frame of \(E=F_{n-1}\), we now compute the inclusion, the local connection matrix, and the transition matrices required in the residue formulas \eqref{eq:cech-pairing} and \eqref{eq:cech-sl}. Denote the frame corresponding to \(\varphi_0,\ldots,\varphi_{n-1}\) by \(e_1,\ldots,e_n\). The generator of the kernel of \(F_n\to F_{n-1}\) has jet coordinates \((0,\ldots,0,t)\) and Spencer image \(-e_n\,dz\). By Lemma~\ref{lem:quadruple-partial-connection} the inclusion is represented by \(i=e_n\), and the truncated connection is induced by the Spencer operator. The formulas for \(\varphi'_k\) therefore give a local lift by taking the last row of the connection matrix to be zero:
\begin{equation}\label{eq:higgs-partial-lift}
 \nabla_\lambda=\lambda\partial_z+A_p,\qquad
 A_p=pE_{11}-tE_{12}-\sum_{k=2}^{n-1}E_{k,k+1},\qquad \partial_p A_p=E_{11}.
\end{equation}
Here \(E_{ij}\) denotes the matrix unit.

Let \(\gamma\) take the \(\varphi\)-coordinates to the \(s\)-coordinates in \eqref{eq:recurrence}. It is lower triangular with diagonal \((1,t,\ldots,t)\) and last column \(te_n\). Write \(J(f)\) for the jet matrix of multiplication by a scalar function \(f\). By the Leibniz rule, it is lower triangular with entries
\[
 J(f)_{k\ell}=\binom{k-1}{\ell-1}\lambda^{k-\ell}\partial_z^{k-\ell}f\qquad(1\leq\ell\leq k\leq n).
\]
In particular, its diagonal entries are all \(f\), and functoriality gives \(J(fg)=J(f)J(g)\). On \(C^\circ\times S\), we have \(F_{n-1}=J_\lambda^{n-1}W\).

For \(\GL_n\), the frames chosen before Theorem~\ref{sec6:common-open-first-jets} satisfy \(w=t^{-1}w^\circ\), where \(w^\circ\) is independent of the deformation parameters. Hence the transition matrix to the exterior jet frame is
\begin{equation}\label{eq:H}
 H=J(t^{-1})\gamma,\qquad \operatorname{diag}(H)=(t^{-1},1,\ldots,1),\qquad He_n=e_n.
\end{equation}
The last identity follows from \(\gamma e_n=te_n\) and \(J(t^{-1})e_n=t^{-1}e_n\), verifying the frame condition of Step 2.

For \(\SL_n\), let \(u=z-x_a(y)\) and \(\varepsilon=x-x_a(y)\), so \(t=u-\varepsilon\) and \(\varepsilon^2=0\). The relation \(L=WK^{n-1}(-D)\) and the chosen power isomorphism for \(W\) give the source-line transition
\begin{equation}\label{eq:root}
 h=(t/u)^{1/n}=1-\frac{\varepsilon}{nu},
\end{equation}
with the root equal to \(1\) at \(y\). Relative to the exterior frame \(u w|_y\), the moving frame \(w\) has factor \(h/t\) (its \(n\)-th power is \(t^{-(n-1)}/u\) and its value at \(y\) is \(u^{-1}\)). Thus \(\widehat H=J(h)H\), with \(H\) given by \eqref{eq:H}. The local lift \eqref{eq:higgs-partial-lift} applies to both groups; \(h\) enters only in the exterior transition. We obtain
\[
 \widehat H e_n=he_n,\qquad \operatorname{diag}(\widehat H)=(h/t,h,\ldots,h),\qquad \det\widehat H=u^{-1}.
\]
The determinant transition is fixed, as required. At \(y\),
\[
 \operatorname{diag}(\widehat H^{-1}\partial_x\widehat H)=\frac{1}{t}\left(1-\frac1n,-\frac1n,\ldots,-\frac1n\right),\qquad \frac{\partial_xh}{h}=-\frac{1}{nt}.
\]
The determinant of the local frame is compatible with the determinant trivialization, since \(\det\gamma=t^{n-1}\) cancels the factor \(t^{-(n-1)}\) in the chosen frame of \(W^{\otimes n}K^{\binom n2}\). By Lemma~\ref{lem:sl-eta} take \(A_0=A_p-\tr(A_p)I/n\) and \(\eta=-\tr(A_p)\). Equation \eqref{eq:higgs-partial-lift} gives \(\partial_p A_0=E_{11}-I/n\) and \(\partial_p\eta=-1\).

We can now evaluate the two residue formulas. On each \(V_a\), the matrices above depend only on \((x_a,p_a)\), and on \(C^\circ\) the data are independent of all the deformation parameters. Thus the residue formulas have no mixed terms between distinct support points. By alternation, it remains to evaluate \(\omega_y(\partial_{p_a},\partial_{x_a})\) at each support point.

For \(\GL_n\), use \eqref{eq:cech-pairing}, \eqref{eq:higgs-partial-lift}, and \eqref{eq:H}. Since \(H\) is lower triangular, the first diagonal entry of \(H^{-1}\partial_xH\) is \(t\partial_x(t^{-1})=t^{-1}\). Hence
\begin{equation}\label{eq:local-form}
 \omega_y(\partial_p,\partial_x)=\operatorname{Res}_{z=x}\tr(E_{11}H^{-1}\partial_x H)\,dz=\operatorname{Res}_{z=x}\frac{dz}{z-x}=1.
\end{equation}
For \(\SL_n\), \eqref{eq:cech-sl} gives
\begin{equation}\label{eq:sl-form}
 \omega_y(\partial_p,\partial_x)=\operatorname{Res}_{z=x}\left[\tr\bigl((E_{11}-I/n)\widehat H^{-1}\partial_x\widehat H\bigr)+(\partial_p\eta)\frac{\partial_xh}{h}\right]dz.
\end{equation}
The first term in brackets is \(\tr((E_{11}-I/n)^2)/t=(1-1/n)/t\), while the second is \(1/(nt)\). Their sum is \(1/t\), so the residue is again \(1\).

At every closed point of the smooth chart, the two relative forms consequently agree:
\begin{equation}\label{eq:common-open-form-comparison}
 j_{\mathrm{TC}}^*\overline\omega_{\mathrm{TC},\mathsf G}=\sum_a\dB p_a\wedge\dB x_a=j_{\CM}^*\omega_{\CM,\mathsf G}.
\end{equation}

\smallskip
\noindent\textbf{Step 4. Descent and extension by density.}
By Lemma~\ref{lem:finite-normalization-descent}, \eqref{eq:common-open-form-comparison} descends, and \(\Phi_{\mathsf G}\circ j_{\mathrm{TC}}=j_{\CM}\) (Theorem~\ref{sec6:common-open-first-jets}) gives \(\Phi_{\mathsf G}^*\omega_{\CM,\mathsf G}=\overline\omega_{\mathrm{TC},\mathsf G}\) on reduced support. By Theorem~\ref{prop:jet-geometry} this locus is dense in every Hodge fiber, and by Proposition~\ref{prop:residue-smoothness} the source is smooth over \(\mathbb A^1_\lambda\), hence reduced with a locally free sheaf of relative two-forms. The equality therefore holds everywhere.

For \(\SL_n\), changing the comparison in \eqref{sec6:framing-normalization} postcomposes \(\Phi_{\mathsf G}\) with translation by \(\lambda\sigma^*\omega\), where \(\omega\) is a closed one-form on the chart in \(C^{[d]}\) (Lemma~\ref{sec6:closed-support-translations} and the following paragraph). This translation preserves the CM form. Since on smooth classical spaces degree-zero closed relative two-forms are ordinary closed forms \cite[\S1.2, ``Smooth schemes'']{PTVV}, the equality also holds as closed relative two-forms.
\end{proof}

We next construct preimages of complex points under \(\Phi_{\mathsf G}\) by reconstructing the operator lattices underlying the jet description of Section~\ref{sec:residues} and recovering a truncated connection via Theorem~\ref{thm:partial-jet}.

Fix \(\lambda\in\CC\) and a finite operator datum \((F,Q,\iota,\delta_Q)\) satisfying \eqref{sec6:finite-Picard} and \(I_{n-1}=Q\), with Fitting divisor \(D\). Put \(W=F^\vee(D)\). Below we write the framing line as \(W^\vee(D)\), reserving \(F\) for the subsheaf of \(J_\lambda^{n-1}W\).

For each \(p\in\operatorname{Supp}D\), choose an affine neighborhood \(U_p\) containing no other support point, an étale coordinate \(z\) as in Example~\ref{sec6:affine-model}(ii), and a frame \(w\) of \(W\). Let \((X,Y,\iota,j)\) be the matrix data of Proposition~\ref{sec6:local-finite-operator} and put \(P=\det(zI-X)\). Then \(e_0=P^{-1}w^\vee\) is a frame of \(W^\vee(D)\) on \(U_p\).

Under the jet description of Theorem~\ref{thm:partial-jet}, we seek to reconstruct \(E\) as a subsheaf of \(J_\lambda^{n-1}W\), or equivalently, \(E^\vee\) as an operator lattice in \(\mathcal P_{\lambda,n-1}(W)(\ast D)\), where \(\mathcal P_{\lambda,r}(W)=(J_\lambda^rW)^\vee\) is defined in Definition~\ref{def:rees}. Recall from Lemma~\ref{sec6:adapted-covectors} that \(B_n^\vee\) admits a basis \(e_0,\ldots,e_{n-1}\) whose images under evaluation are \(q_k=Y^k\iota(1)\). We seek meromorphic operators \(T_k\) representing these basis elements, so that the kernel of evaluation recovers \(E^\vee\).

For the reconstructed dual connection to induce \(\delta_Q\), left multiplication by \(D_{\lambda,z}\) should realize the identity of Proposition~\ref{sec6:local-finite-operator}
\[
\delta_{Q,z}(q_k)=-\kappa(q_{k+1})-\rho(c_ke_0),\qquad c_k=j(zI-X)^{-1}q_k,
\]
where we set \(q_k=Y^k\iota(1)\) for \(0\leq k\leq n\). Starting with the operator corresponding to the framing generator \(e_0=P^{-1}w^\vee\), we thus define sections \(T_k\in\Gamma(U_p,\mathcal P_{\lambda,k}(W)(\ast D))\), suppressing \(w^\vee\) in the operator formulas,
\begin{equation}\label{sec6:kernel-local-operators}
T_0=P^{-1},\qquad T_{k+1}=-D_{\lambda,z}T_k-c_kT_0\quad(0\leq k<n).
\end{equation}
Each \(T_k\) has order \(k\) and leading coefficient \((-1)^kP^{-1}\), so the \(T_k\) are linearly independent over \(\OO_{U_p}\). For \(0\leq r\leq n\), define
\begin{equation}\label{sec6:kernel-construction}
\widehat M_r=\bigoplus_{k=0}^r\OO_{U_p}T_k\subseteq\mathcal P_{\lambda,r}(W)(\ast D),\qquad M_r=\ker(\operatorname{ev}_r:\widehat M_r\to Q),
\end{equation}
where \(\operatorname{ev}_r(T_k)=q_k\). Thus \(M_r\) consists of the operators corresponding to the relations among \(q_0,\ldots,q_r\). We show that \(M_{n-1}^\vee\) and \(M_n^\vee\) give the subsheaves required in Definition~\ref{def:jet-moduli}.

\begin{proposition}
\label{sec6:kernel-jet-datum}
The dual lattices \(M_{n-1}^\vee\subset J^{n-1}_\lambda W|_{U_p}\) and \(M_n^\vee\subset J^n_\lambda W|_{U_p}\) are vector bundles satisfying the Hecke conditions of Definition~\ref{def:jet-moduli} for \(D|_{U_p}\).
\end{proposition}
\begin{proof}
We first establish the compatibility of the operator lattices \(M_r\) with left multiplication by \(D_{\lambda,z}\), from which we will deduce the jet inclusions and Spencer compatibility.

Let \(m=\sum_{k=0}^rf_kT_k\in M_r\), with \(r<n\), and put \(h=\sum_kf_kc_k\). Applying the finite operator to the relation \(\sum_kf_kq_k=0\), the Leibniz rule and Proposition~\ref{sec6:local-finite-operator} give
\[
0=\kappa\left(\lambda\sum_k(\partial_zf_k)q_k-\sum_kf_kq_{k+1}\right)-\rho(he_0).
\]
Projection to \(W^\vee(\ast D)/W^\vee(D)\) shows that \(h\) is regular. Since \(\rho(he_0)=\kappa(hq_0)\) and \(\kappa\) is injective, we obtain
\[
\lambda\sum_k(\partial_zf_k)q_k-\sum_kf_kq_{k+1}-hq_0=0.
\]
By the defining recursion of \(T_k\),
\[
D_{\lambda,z}m=\lambda\sum_k(\partial_zf_k)T_k-\sum_kf_kT_{k+1}-hT_0.
\]
The preceding relation shows that \(\operatorname{ev}_{r+1}(D_{\lambda,z}m)=0\). Hence \(\DD_\lambda^{\leq 1}M_r\subseteq M_{r+1}\). Moreover, \(w^\vee=PT_0\in M_0\) since \(P\) annihilates \(Q\). Applying operators of order at most \(r\) gives \(\mathcal P_{\lambda,r}(W)\subseteq M_r\) for \(r\leq n\).

We now verify the determinant conditions. For \(r=n-1,n\), the generation condition \(I_{n-1}=Q\) makes \(\operatorname{ev}_r\) surjective by \eqref{sec6:finite-generation-matrix}. Its kernel \(M_r\) is coherent and torsion-free on the smooth curve, hence locally free of rank \(r+1\) \cite[Tag~0AUW]{Stacks}. Writing \(m_p\) for the multiplicity of \(D\) at \(p\), the leading coefficients of \(T_k\) give
\[
\operatorname{length}_p(\widehat M_r/\mathcal P_{\lambda,r}(W))=(r+1)m_p.
\]
Since \(\widehat M_r/M_r\simeq Q\) has length \(m_p\), it follows that \(\operatorname{length}_p(M_r/\mathcal P_{\lambda,r}(W))=rm_p\). By Lemma~\ref{lem:dual-modification}, dualizing the inclusion \(\mathcal P_{\lambda,r}(W)\subseteq M_r\) gives \(M_r^\vee\subseteq J_\lambda^rW\) with determinant divisor \(rD\).

To verify the projection condition, write \(q_n=\sum_{k<n}g_kq_k\) with regular \(g_k\), using the surjectivity of \(\operatorname{ev}_{n-1}\). Then \(T_n-\sum_{k<n}g_kT_k\) belongs to \(M_n\), and its principal symbol generates \(W^\vee K^{-n}(D)\) on \(U_p\). Since the kernel of the principal symbol on \(M_n\) is \(M_{n-1}\), we obtain
\begin{equation}\label{sec6:kernel-symbol}
0\longrightarrow M_{n-1}\longrightarrow M_n\longrightarrow W^\vee K^{-n}(D)\longrightarrow0.
\end{equation}
Dualizing gives the surjective jet projection \(M_n^\vee\to M_{n-1}^\vee\) with kernel \(WK^n(-D)\).

Finally, for \(a\in M_{n-1}\) and \(y\in M_n^\vee\), the Spencer pairing \eqref{eq:spencer-dual-pairing} gives
\[
\langle\Sp_{\lambda,n}(y),a\rangle=\bigl(\lambda\partial_z\langle\pi_n(y),a\rangle-\langle y,D_{\lambda,z}a\rangle\bigr)dz.
\]
Both terms are regular since \(\pi_n(y)\in M_{n-1}^\vee\) and \(D_{\lambda,z}a\in M_n\). Thus \(\Sp_{\lambda,n}(M_n^\vee)\subseteq M_{n-1}^\vee K\), completing the Hecke conditions.
\end{proof}

Away from \(D\), the \(T_k\) are regular operators with invertible leading coefficients and \(Q=0\), so \(M_r=\mathcal P_{\lambda,r}(W)\). Thus the locally constructed lattices glue with \(\mathcal P_{\lambda,r}(W)\) on \(C\setminus\operatorname{Supp}D\), giving global subsheaves \(F=M_{n-1}^\vee\) and \(G=M_n^\vee\) of the respective jet bundles.

By Proposition~\ref{sec6:kernel-jet-datum}, Theorem~\ref{thm:partial-jet}, and Lemma~\ref{lem:quadruple-partial-connection}, \((W,D,F,G)\) determines a generically cyclic truncated connection with Wronskian divisor \(D\), satisfying
\begin{equation}\label{sec6:Psi-partial}
E=F,\qquad L=WK^{n-1}(-D),\qquad \det E=W^nK^{\binom n2}(-(n-1)D).
\end{equation}
Condition \eqref{sec6:finite-Picard} ensures the required Picard and degree conditions.

\begin{lemma}\label{sec6:finite-operator-comparison}
The image of the reconstructed truncated connection under \(\Phi_{\mathsf G}\) is isomorphic to the original finite operator datum \((W^\vee(D),Q,\iota,\delta_Q)\).
\end{lemma}
\begin{proof}
We first choose a local lift of the reconstructed truncated connection and identify its cyclic lattice with \(\widehat M_{n-1}^\vee\). We then recover the finite quotient, the framing, and the finite operator.

If \(D\) is empty, the assertion follows from \(Q=0\) and the source-line formula above. Otherwise, work on \(U_p\) and choose regular functions \(g_k\) such that \(q_n=\sum_{k<n}g_kq_k\). Setting \(\tau=T_n-\sum_{k<n}g_kT_k\), we obtain a splitting
\[
M_n=M_{n-1}\oplus\OO_{U_p}\tau.
\]
Let \(s:E\to G\) be the dual splitting of the jet projection and take the local lift \(\nabla=\Sp_{\lambda,n}\circ s\). By the Spencer pairing \eqref{eq:spencer-dual-pairing}, its dual is given meromorphically by \(\nabla_z^\vee=s^\vee D_{\lambda,z}\). Since \(s^\vee\) fixes operators of order at most \(n-1\) and sends \(T_n\) to \(\sum_{k<n}g_kT_k\), the defining recursion of \(T_k\) gives
\begin{equation}\label{sec6:inverse-connection}
\nabla_z^\vee T_k=-T_{k+1}-c_kT_0\quad(0\leq k<n-1),\qquad \nabla_z^\vee T_{n-1}=-\sum_{k<n}g_kT_k-c_{n-1}T_0.
\end{equation}
To compute the cyclic lattice, let \(T_k^\vee\) be the dual basis of \(\widehat M_{n-1}^\vee\) and take the local frame \(l=Pw(dz)^{n-1}\) of \(L\). The formula \(i=-\Sp_{\lambda,n}|_{\ker\pi_n}\otimes 1_{K^{-1}}\) and the leading coefficient of \(T_{n-1}\) give the first identity below; taking the negative transpose of the preceding equation gives the second:
\begin{equation}\label{sec6:reconstructed-source}
i(l)=(-1)^{n-1}T_{n-1}^\vee,\qquad \nabla_zT_j^\vee=T_{j-1}^\vee+g_jT_{n-1}^\vee\quad(1\leq j<n).
\end{equation}
The terms involving \(c_k\) contribute only to \(\nabla_zT_0^\vee\) and hence do not enter the computation of the first \(n\) cyclic columns. For \(v_k=\nabla_z^ki(l)\), induction gives
\[
v_k-(-1)^{n-1}T_{n-1-k}^\vee\in\sum_{j=n-k}^{n-1}\OO_{U_p}T_j^\vee\qquad(0\leq k<n).
\]
Thus the cyclic columns form a basis of \(\widehat M_{n-1}^\vee\), so \(B_n=\widehat M_{n-1}^\vee\). The evaluation map therefore identifies
\begin{equation}\label{sec6:finite-comparison}
Q\simeq\widehat M_{n-1}/M_{n-1}=B_n^\vee/E^\vee.
\end{equation}
Moreover, the triangular expression for \(v_k\) gives \(\langle T_0,v_k\rangle=(-1)^{n-1}\delta_{k,n-1}\). Hence \(T_0\) is precisely the signed framing generator of \eqref{sec6:signed-framing}. Since \(\operatorname{ev}(T_0)=\iota(1)\), the recovered framing agrees with \(\iota\).

It remains to compare the finite operators. Since \(\widehat M_{n-1}\cap W^\vee(\ast D)=\OO_{U_p}T_0=W^\vee(D)|_{U_p}\), the quotient \((\widehat M_{n-1}+W^\vee(\ast D))/M_{n-1}\) identifies with \(\mathcal R_\iota\) on \(U_p\). The formula for the dual connection gives the reconstructed finite operator
\[
\delta'_{Q,z}(q_k)=-\kappa(q_{k+1})-\rho(c_ke_0)\qquad(0\leq k<n),
\]
where the last value uses \(q_n=\sum_{k<n}g_kq_k\). This agrees with \eqref{sec6:finite-matrix-form}. Since both operators satisfy the same Leibniz rule, their difference is \(\OO_C\)-linear and vanishes on the generators \(q_0,\ldots,q_{n-1}\). Thus \(\delta'_Q=\delta_Q\). The local identifications glue since the finite sheaves vanish away from \(D\) and the framing line is globally identified with \(W^\vee(D)\).
\end{proof}

\begin{proof}[Proof of Theorem~\ref{sec6:main-equivalence}]
By Propositions~\ref{prop:residue-smoothness} and \ref{sec6:cm-geometry}, both spaces are smooth over \(\Aone_\lambda\) of relative dimension \(2d\). Theorem~\ref{thm:symplectic-comparison} and nondegeneracy of the forms imply that \(d\Phi_{\mathsf G}\) is an isomorphism, so \(\Phi_{\mathsf G}\) is étale \cite[Tag~0G7Z]{Stacks}. It is separated by Proposition~\ref{prop:jet-moduli-representability} and Theorem~\ref{thm:partial-jet}.

Since \(\Phi_{\mathsf G}\) preserves support and is an isomorphism over the reduced-support locus (Theorem~\ref{sec6:common-open-first-jets}), its diagonal contains the inverse image of this locus under the first projection. This inverse image is dense by Theorem~\ref{prop:jet-geometry} and the étaleness of the projection. The diagonal, being an open and closed immersion, is therefore an isomorphism. Hence \(\Phi_{\mathsf G}\) is an open immersion \cite[Tag~05W5]{Stacks}.

By Proposition~\ref{sec6:k-cm} and, for \(\SL_n\), Proposition~\ref{prop:root-cover}, every complex point of \(\DP_{\CM,\mathsf G}^{d}\) lifts to a finite operator datum. The reconstruction above and Lemma~\ref{sec6:finite-operator-comparison} give its preimage under \(\Phi_{\mathsf G}\). Since the complement of the open immersion would contain a complex point if nonempty, \(\Phi_{\mathsf G}\) is surjective and hence an isomorphism. Symplecticity follows from Theorem~\ref{thm:symplectic-comparison}, and compatibility with support and base change follows from Section~\ref{sec6:forward-construction}.

The lifted assertion for \(\SL_n\) follows from the equivariance of the lifted map between the \(\Pic^0(C)[n]\)-torsors over \(\Phi_{\SL_n}\).
\end{proof}
At \(\lambda=1\), Remark~\ref{sec6:bn-remark} and Lemma~\ref{sec6:fixed-framing-extension} identify \(\DP_{\CM,\GL_n}^{d}|_{\lambda=1}\) with an open subspace of the Ben-Zvi--Nevins moduli space for framing \(\mathcal F=L_{\mathrm{fix}}^{-1}K^{n-1}\vartheta\).

\subsection{Higgs specialization}
\label{sec6:higgs-fiber}
Our main purpose in this section is to show that the construction of \(\Phi_{\mathsf G}\) at \(\lambda=0\) recovers the Baker--Akhiezer construction of Section~\ref{sec:ba}. To this end, we first identify the Higgs specialization of \(\DP_{\CM,\mathsf G}^{d}\) with the open subscheme \(\HH_d^{\leq n}\subseteq\Hilb^d(T^\ast C)\).

\begin{theorem}
\label{sec6:zero-fiber}
For every twisting class \(\beta\) of Section~\ref{sec6:cm-moduli}, the stable fiber of \(\CM_{d,\beta}\) at \(\lambda=0\) is \(\Hilb^d(T^\ast C)\). Under this identification, the generation bound~\eqref{sec6:cm-bound} identifies \((\DP_{\CM,\mathsf G}^{d})_0\) with the open \(\HH_d^{\leq n}\) defined before Corollary~\ref{cor:ba-map}. Both identifications commute with arbitrary base change.
\end{theorem}
\begin{proof}
In a support chart as in Example~\ref{sec6:affine-model}(ii), a stable datum over \(S=\Spec A\), for a commutative complex algebra \(A\), satisfies \([X,Y]=-\iota j\). We show that \(jw\iota=0\) for every word \(w\) in \(X,Y\) by induction on word length. Taking the trace gives \(j\iota=0\). By the induction hypothesis,
\[
ju(YX-XY)v\iota=(ju\iota)(jv\iota)=0
\]
whenever \(u(YX)v\) has the word length under consideration. Thus, for a word with \(a\) copies of \(X\) and \(b\) copies of \(Y\), it suffices to consider \(X^aY^b\). Using cyclicity of the trace and the same reordering identity, we obtain
\[
0=\tr[X,X^aY^{b+1}]=-\sum_{k=0}^b jY^{b-k}X^aY^k\iota=-(b+1)jX^aY^b\iota.
\]
This completes the induction. Stability then implies \(j=0\), and hence \([X,Y]=0\).

Under the extension description of Proposition~\ref{sec6:extension-cotangent}, the vanishing of \(j\) on the support charts implies that the extension \eqref{sec6:framed-extension} splits globally, with a unique splitting since \(\Hom(T,K)=0\). At \(\lambda=0\), the twisted jet extension is also canonically split. Thus the identification \(\eta:E_b^\iota\xrightarrow{\sim}\mathcal J_0^\beta(T)\) determines a morphism \(\varphi:T\to TK\) by \(\eta(a,b)=(a-\varphi(b),b)\), locally represented by \(Y\,dz\) in the coordinate \(z\). This endows \(T\) with a \(\Sym K^{-1}\)-module structure, and stability makes the induced evaluation map
\begin{equation}\label{sec6:zero-evaluation}
\Sym K^{-1}\longrightarrow T,\qquad f\longmapsto f\cdot\iota(1)
\end{equation}
surjective. Its kernel is an ideal defining a finite flat subscheme \(Z\subseteq T^\ast C_S\) of relative length \(d\). Conversely, such a subscheme recovers the framed sheaf \(T=\pi_*\OO_Z\) and its spectral action, hence the extension datum. These constructions are mutually inverse; see also \cite[Theorem~1.4(1)]{BN}.

Under this identification, the generation bound \eqref{sec6:cm-bound} becomes the surjectivity of
\[
\bigoplus_{k=0}^{n-1}K^{-k}\longrightarrow\pi_*\OO_Z,\qquad (f_k)\longmapsto\sum_{k=0}^{n-1}f_k\xi^k.
\]
This is precisely the defining condition of \(\HH_d^{\leq n}\). All constructions commute with arbitrary base change, since the splittings are canonical and the evaluation maps have quotients flat over the base.
\end{proof}

We now show that the identification of Theorem~\ref{sec6:zero-fiber} recovers the Baker--Akhiezer map of Section~\ref{sec:ba}.

\begin{theorem}
\label{sec6:higgs-specialization}
Under Theorem~\ref{sec6:zero-fiber}, \(\Phi_{\mathsf G}\) satisfies
\[(\Phi_{\mathsf G}\circ\rho_{\mathsf G})|_{\lambda=0}=q_{\mathrm{BA}}:\TT_{\mathsf G,d,0}\longrightarrow \HH_d^{\leq n},\qquad \mathsf G=\GL_n,\SL_n.\]
This is an equality of morphisms on families over arbitrary complex schemes.
\end{theorem}
\begin{proof}
Let \((L\xrightarrow{i}E,\phi)\) be a Higgs triple over \(S\), with spectral algebra \(\mathcal A_a\). The cyclic map \(u_i:\mathcal A_a\otimes L\hookrightarrow E\) of Definition~\ref{def:ba} identifies \(\mathcal A_a\otimes L\) with \(B_n\). Using the zero connection value in the comparison of Section~\ref{sec6:prescribed-twist}, the normalized finite quotient associated with \(\Phi_{\mathsf G}\circ\rho_{\mathsf G}\) is \(T=QF^{-1}\), where \(Q=B_n^\vee/E^\vee\) and \(F=L^\vee K^{n-1}\). Thus
\begin{equation}\label{sec6:higgs-finite-quotient}
0\longrightarrow E^\vee LK^{1-n}\longrightarrow B_n^\vee LK^{1-n}\longrightarrow T\longrightarrow0.
\end{equation}
Under the spectral pairing of Lemma~\ref{lem:frobenius}, the middle term identifies with \(\mathcal A_a\), and the image of the first term is \((\pi_a)_*\mathcal I_{Z_{\mathrm{BA}}/\Sigma_a}\) by Definition~\ref{def:ba}. Hence \(T\simeq(\pi_a)_*\OO_{Z_{\mathrm{BA}}}\).

Under the spectral pairing, the signed framing \eqref{sec6:signed-framing} corresponds to \((-1)^{n-1}\in\mathcal A_a\). Multiplying the identification by \((-1)^{n-1}\) matches the framing with the class of \(1\) without changing the image ideal.

It remains to compare the \(\Sym K^{-1}\)-module structures. By Cayley--Hamilton, \(\phi(B_n)\subseteq B_nK\), so the dual Higgs field preserves \(B_n^\vee\) and induces
\[
\delta_{Q,z}([\varpi])=[-\varpi\circ\phi_z].
\]
By Proposition~\ref{sec6:local-finite-operator}, \(Y=-\delta_{Q,z}\). Thus the spectral action of Theorem~\ref{sec6:zero-fiber} agrees with the action on the dual spectral module of Definition~\ref{def:ba}. Since the spectral pairing is \(\mathcal A_a\)-linear, the above identification preserves both the framing and the \(\Sym K^{-1}\)-module structure. The two constructions therefore give the same quotient of \(\Sym K^{-1}\), and hence the same subscheme \(Z_{\mathrm{BA}}\subseteq T^\ast C_S\).

The constructions commute with arbitrary base change by Proposition~\ref{prop:defect-flat}, Lemmas~\ref{lem:dual-modification} and \ref{lem:frobenius}, and Proposition~\ref{thm:ba}. The normalization is independent of the prescribed comparison at \(\lambda=0\) by Lemma~\ref{sec6:closed-support-translations} and the following paragraph. Moreover, the defining ideal is invariant under scalar isomorphisms and simultaneous tensoring by \(n\)-torsion line bundles in the \(\SL_n\) case. The equality therefore descends through the quotients defining \(\Phi_{\mathsf G}\).
\end{proof}

\begin{remark}[Comparison with DDX]\label{sec6:surjective-framing-chart}
The twisted cotangent bundle description of Theorem~\ref{sec6:common-open-first-jets} extends to the surjective-framing locus over all of \(C^{[d]}\), since a surjective framing identifies \(T\) with \(\OO_D\). Restricting Definition~\ref{sec6:cm-full} and applying Theorem~\ref{sec6:main-equivalence} gives an open immersion
\begin{equation}\label{eq:common-cotangent-open}
T^\ast _{\lambda(\beta_{\mathsf G}-c_1(\mathcal J_d))}(C^{[d]}\times\Aone_\lambda/\Aone_\lambda)\hookrightarrow\DP_{\TC,\mathsf G}^{d}.
\end{equation}
Over the ordered cover of \(U\), the norm lines are external tensor products of the corresponding line bundles on \(C\), and the ordered idempotents trivialize \(\mathcal J_d\) up to a constant sign. By \eqref{sec6:gl-support-twist}--\eqref{sec6:sl-support-twist}, the twisting cocycle is therefore the descent of \(\lambda\sum_a\operatorname{pr}_a^*\eta_{\mathsf G}\), where
\begin{equation}\label{sec6:one-point-support-twist}
\eta_{\GL_n}=c_1(L_{\mathrm{fix}})-\frac{2n-1}{2}c_1(K),\qquad \eta_{\SL_n}=-\frac{n^2-1}{2n}c_1(K).
\end{equation}
At \(\lambda=1\), let \(\mathcal A_{\mathsf G}\to C\) be the \(T^\ast C\)-torsor defined by the corresponding closed cocycle. Theorem~\ref{sec6:common-open-first-jets} then gives
\[
\DP_{\TC,\mathsf G}^{d}|_{U\times\{1\}}\simeq\Hilb^d(\mathcal A_{\mathsf G})\times_{C^{[d]}}U.
\]
In degree zero, this recovers the position-and-parameter description of Dimakis--Dinh--Xu \cite[Definition~4.15, Proposition~4.16 and Definition~4.22]{DDX}, with the torsor fixed by our framing normalization. Theorem~\ref{thm:symplectic-comparison} gives compatibility of the symplectic forms.
\end{remark}

\section{The relative Lagrangian correspondence}\label{sec:correspondence}
In this section, we bring together the constructions developed in the preceding sections to establish the relative Lagrangian correspondence realizing separation of variables over the Hodge line.

The key ingredient is the description of both the derived Hodge moduli stack and the moduli stack of truncated connections as twisted cotangent stacks. As established in Theorem~\ref{prop:pc-truncation}, the latter arises from the pullback of the twisting class defining the derived Hodge moduli stack along the forgetful morphism $f_{\mathsf G}:Y_{\mathsf G}^d\to\Bun_{\mathsf G}^e(C)$. This allows us to realize the derived moduli stack of triples, upon restriction to the generically cyclic locus, as the twisted conormal to the graph of $f_{\mathsf G}$, thereby endowing it with a relative $0$-shifted Lagrangian structure. In Section~\ref{subsec:correspondence-object}, we construct this correspondence and use the symplectic isomorphism of Theorem~\ref{sec6:main-equivalence} to obtain the corresponding Lagrangian correspondence with the Calogero--Moser description of distilled parameters.

In Section~\ref{subsec:classical-hodge}, we show that, in degree zero, the derived Hodge moduli stack and the derived moduli stack of generically cyclic triples are classical, after the appropriate rigidification in the $\GL_n$ case. This yields a relative Lagrangian correspondence of classical Artin stacks without imposing stability or simplicity conditions. The analogous statement holds on the Higgs fiber in arbitrary degree for $\GL_n$. Finally, by restricting to the simple locus and rigidifying by the center of $\mathsf G$, we obtain a relative Lagrangian correspondence between smooth symplectic moduli spaces and establish further geometric properties of the correspondence.

Throughout, retain the degree conventions of Section~\ref{conv:base}:
$e$ is arbitrary for $\GL_n$, $e=0$ for $\SL_n$, and
$d=e+N(2g-2)-n\ell\ge0$. A global $\lambda$-connection on a bundle of degree $e$ satisfies
$\lambda e=0$, as explained after Definition~\ref{def:hodge}; the derived constructions
and the truncated connection--CM comparison remain defined degreewise
over the whole Hodge line.

\subsection{The derived correspondence with truncated connections}
\label{subsec:correspondence-object}\label{subsec:isotropy}

In this subsection, we construct the derived moduli stack of triples using the twisting classes $\lambda\alpha_{\mathsf G}$ and $\lambda f_{\mathsf G}^*\alpha_{\mathsf G}$ of Section~\ref{subsec:residue-basic-geometry} and identify its classical truncation with $\TT_{\mathsf G,d}$. We establish its relative Lagrangian structure using the twisted conormal to the graph of $f_{\mathsf G}$ and then transport the correspondence to the Calogero--Moser moduli space via Theorem~\ref{sec6:main-equivalence}.

We begin by recalling the relative form of the definition of a shifted Lagrangian structure \cite[Definitions~2.7 and~2.8]{PTVV}.
\begin{definition}\label{def:lagrangian}
For relative $0$-shifted symplectic stacks $X,Y$, a
\textbf{Lagrangian structure} on $(p,q):Z\to X\times_{\Aone_\lambda}Y$ is a nullhomotopy
of $p^*\omega_X-q^*\omega_Y$ in the space of closed relative
two-forms for which the induced morphism
\[
 \operatorname{Cone}\!\left(\mathbb T_{Z/\Aone_\lambda}\to
 p^*\mathbb T_{X/\Aone_\lambda}\oplus q^*\mathbb T_{Y/\Aone_\lambda}\right)
 \longrightarrow\mathbb L_{Z/\Aone_\lambda}
\]
is a quasi-isomorphism.
\end{definition}

\begin{definition}[Derived Hodge and triple stacks]\label{tbd:derived-endpoints}
Put
\[
 \MM_{\Hod,\mathsf G}^{\mathrm{der}}
 =T^*_{\lambda\alpha_{\mathsf G}}
       (\Bun^e_{\mathsf G}(C)\times\Aone_\lambda/\Aone_\lambda).
\]
Pullback of nullhomotopies along $f_{\mathsf G}$ gives the morphism
\[
 (Y_{\mathsf G}^{d}\times\Aone_\lambda)
 \times^{\mathrm R}_{\Bun^e_{\mathsf G}(C)\times\Aone_\lambda}
 \MM_{\Hod,\mathsf G}^{\mathrm{der}}\longrightarrow\mathrm{TC}^{\mathrm{all}}_{\mathsf G,d}.
\]
Let $\TT_{\mathsf G,d}^{\mathrm{der}}$ be the inverse image of the generically cyclic locus
$\mathrm{TC}^{\mathrm{triv}}_{\mathsf G,d}$ identified in
Theorem~\ref{prop:pc-truncation}\textup{(ii)}, and let
$p_{\mathsf G}:\TT_{\mathsf G,d}^{\mathrm{der}}\to\MM_{\Hod,\mathsf G}^{\mathrm{der}}$ be the projection.
\end{definition}

\begin{proposition}\label{prop:derived-truncations}
The classical truncations of $\MM_{\Hod,\mathsf G}^{\mathrm{der}}$ and
$\TT_{\mathsf G,d}^{\mathrm{der}}$ are $\MM_{\Hod,\mathsf G}$ and
$\TT_{\mathsf G,d}$, respectively. Projection induces the
forgetful map, and cotangent pullback induces
$\rho_{\mathsf G}^{\mathrm{triv}}$ of Section~\ref{subsec:partial-moduli}.
\end{proposition}
\begin{proof}
For $\GL_n$, applying the argument in the proof of Theorem~\ref{prop:pc-truncation}\textup{(i)} to the $\lambda$-jet sequence of $E$ identifies nullhomotopies of $\lambda\alpha_{\GL_n}|_E$ with $\lambda$-connections on $E$. For $\SL_n$, the trace decomposition and the determinant trivialization identify nullhomotopies of $\lambda\alpha_{\SL_n}|_E$ with $\lambda$-connections inducing $\lambda\mathrm d$ on $\det E$, by taking the constant path in the trace component. Thus $t_0\MM_{\Hod,\mathsf G}^{\mathrm{der}}\simeq\MM_{\Hod,\mathsf G}$.

For $i:L\to E$ and $\bar p:E\to E/i(L)$,
Theorem~\ref{prop:pc-truncation}\textup{(i)} identifies cotangent
pullback with $\delta=\bar p\nabla_\lambda$, hence with
$\rho_{\mathsf G}^{\mathrm{triv}}$.
Truncation preserves fiber products
\cite[Definition~8.5.3 and Notation~8.5.4]{Khan}, so
Definition~\ref{tbd:derived-endpoints} gives
\begin{equation}\label{eq:triples-pair-fiber-product}
 t_0\TT_{\mathsf G,d}^{\mathrm{der}}\simeq
 \bigl((Y_{\mathsf G}^{d}\times\Aone_\lambda)
 \times_{\Bun^e_{\mathsf G}(C)\times\Aone_\lambda}
       \MM_{\Hod,\mathsf G}\bigr)^{\mathrm{cyc}}
 =\TT_{\mathsf G,d}.
\end{equation}
Here Lemma~\ref{lem:partial-lifts} identifies the cyclic condition,
and projection is the forgetful map. These constructions are natural
in bundle isomorphisms and commute with arbitrary classical base
change, using Lemma~\ref{lem:fiberwise-flatness} for the quotient.
\end{proof}

The Lagrangian structure comes from the twisted conormal to the
graph of $f_{\mathsf G}$. We recall the general construction in the
form needed here.

\begin{proposition}\label{thm:cotangent-correspondence}
Let $f:Y\to X$ be a morphism of derived Artin stacks over $\Aone_\lambda$,
locally of finite presentation with perfect cotangent complexes,
and let $\gamma$ be a closed relative one-form of degree one on $X$.
The correspondence
\[
 T^*_\gamma(X/\Aone_\lambda)\ \longleftarrow\
 Y\times_X^{\mathrm R}T^*_\gamma(X/\Aone_\lambda)
 \ \longrightarrow\ T^*_{f^*\gamma}(Y/\Aone_\lambda)
\]
has a canonical relative $0$-shifted Lagrangian structure for the
difference of the canonical symplectic forms.
\end{proposition}
\begin{proof}
The pullback of $\operatorname{pr}_X^*\gamma-
\operatorname{pr}_Y^*f^*\gamma$ to the graph
$(f,\mathrm{id}_Y):Y\to X\times_{\Aone_\lambda}Y$ is canonically zero.
Its twisted conormal is therefore Lagrangian by
\cite[\S1.4, construction preceding Definition~1.22]{Safronov},
using the shifted conormal theorem \cite[Theorem~2.13]{Calaque}.
The product decomposition of the cotangent complex identifies the
target with $T^*_\gamma(X/\Aone_\lambda)\times_{\Aone_\lambda}T^*_{-f^*\gamma}(Y/\Aone_\lambda)$.
Negation in the second factor gives the difference of the stated
forms. The conormal condition identifies the second covector with
the pullback of the first, so its source and maps are the displayed
derived fiber product, projection, and pullback. This construction
is relative over $\Aone_\lambda$ and commutes with derived base change
\cite[\S1.1]{Safronov}.
\end{proof}

\begin{theorem}\label{cor:partial-lagrangian}
The correspondence
\[
 \MM_{\Hod,\mathsf G}^{\mathrm{der}}\xleftarrow{\ p_{\mathsf G}\ }\TT_{\mathsf G,d}^{\mathrm{der}}
 \xrightarrow{\ \rho_{\mathsf G}^{\mathrm{triv}}\ }
 \mathrm{TC}^{\mathrm{triv}}_{\mathsf G,d}
\]
is relative $0$-shifted Lagrangian over $\Aone_\lambda$.
Here $\rho_{\mathsf G}^{\mathrm{triv}}$ is the cotangent pullback
of Definition~\ref{tbd:derived-endpoints}, whose classical truncation
is the projection of Section~\ref{subsec:partial-moduli} by
Proposition~\ref{prop:derived-truncations}.
\end{theorem}
\begin{proof}
Apply Proposition~\ref{thm:cotangent-correspondence} to
$f_{\mathsf G}\times\mathrm{id}_{\Aone_\lambda}$ and
$\gamma=\lambda\alpha_{\mathsf G}$, then restrict to the inverse
image of the generically cyclic locus. Proposition~\ref{prop:derived-truncations}
identifies the classical objects and maps.
\end{proof}

To obtain a Lagrangian correspondence with $\DP_{\CM,\mathsf G}^{d}$
from Theorem~\ref{cor:partial-lagrangian}, we use the symplectic
isomorphism $\Phi_{\mathsf G}$ of
Theorem~\ref{sec6:main-equivalence}. Theorem~\ref{thm:symplectic-comparison} identifies $\Phi_{\mathsf
G}^*\omega_{\CM,\mathsf G}$ with $\overline\omega_{\mathrm{TC},\mathsf G}$
as closed relative two-forms, allowing us to transport the Lagrangian
structure.

Using the morphism $\mathrm{TC}^{\mathrm{triv}}_{\mathsf G,d}\to\DP_{\TC,\mathsf G}^{d}$
following Definition~\ref{def:partial} and $\Phi_{\mathsf G}$, define $q_{\mathsf G}$ by
\begin{equation}\label{eq:derived-right-projection}
 q_{\mathsf G}:\TT_{\mathsf G,d}^{\mathrm{der}}
 \longrightarrow\mathrm{TC}^{\mathrm{triv}}_{\mathsf G,d}
 \longrightarrow\DP_{\TC,\mathsf G}^{d}
 \xrightarrow{\Phi_{\mathsf G}}\DP_{\CM,\mathsf G}^{d}.
\end{equation}
By Proposition~\ref{prop:derived-truncations}, its classical truncation is
\begin{equation}\label{eq:global-right-projection}
 t_0q_{\mathsf G}=\Phi_{\mathsf G}\rho_{\mathsf G}:
 \TT_{\mathsf G,d}\longrightarrow\DP_{\CM,\mathsf G}^{d},
\end{equation}
where $\rho_{\mathsf G}$ is the distilled-parameter morphism of
Section~\ref{subsec:partial-moduli}.

\begin{corollary}
\label{thm:relative-cm-lagrangian}\label{tbd:lagrangian-main}
The correspondence
\[
 \MM_{\Hod,\mathsf G}^{\mathrm{der}}\xleftarrow{\ p_{\mathsf G}\ }\TT_{\mathsf G,d}^{\mathrm{der}}
 \xrightarrow{\ q_{\mathsf G}\ }\DP_{\CM,\mathsf G}^{d}
\]
is relative $0$-shifted Lagrangian for the specified Hodge and
Calogero--Moser forms.
\end{corollary}
\begin{proof}
Proposition~\ref{prop:residue-smoothness} and
Theorem~\ref{thm:symplectic-comparison} identify the truncated connection
form with the pullback of the CM form along the last two morphisms
in \eqref{eq:derived-right-projection}.
The isotropic structure of Theorem~\ref{cor:partial-lagrangian}
therefore transports to this correspondence. Those morphisms preserve
relative cotangent complexes: their composite is an equivalence for
$\GL_n$; for $\SL_n$, it factors through a
$\mu_n$-gerbe and a finite \'etale quotient, to which
Lemma~\ref{lem:finite-normalization-descent} applies.
Nondegeneracy therefore follows from
Theorem~\ref{cor:partial-lagrangian}.
\end{proof}

\subsection{The classical correspondence and its specializations}
\label{subsec:classical-hodge}\label{subsec:lagrangian-proof}\label{subsec:classical-correspondence}

In this subsection, we establish the classicality of the derived Hodge and triple stacks. For $\GL_n$, we first descend the twisting class $\lambda\alpha_{\GL_n}$ through $\Gm$-rigidification in degree zero. We then prove the required dimension bounds on the Higgs fiber using Beilinson--Drinfeld's dimension theorem \cite[Proposition~2.1.2]{BDHitchin} and Theorem~\ref{thm:higgs-reconstruction}, and extend the argument over the Hodge line in degree zero by Rees degeneration. Finally, we study the restriction of the correspondence to the simple locus and its geometric properties on the Higgs and de Rham fibers.

Retain the standing conventions of Section~\ref{conv:base} and
Definition~\ref{def:triples}, and put
\[
 m_{\SL_n}=(n^2-1)(g-1),\qquad m_{\GL_n}=n^2(g-1)+1.
\]
We use $f_{\mathsf G}:Y_{\mathsf G}^{d}\to\Bun^e_{\mathsf G}(C)$ from
Definition~\ref{def:pairs}, the derived stacks and projection
$p_{\mathsf G}$ of Definition~\ref{tbd:derived-endpoints}, and the
right morphism $q_{\mathsf G}$ of \eqref{eq:derived-right-projection}.
The Hodge and CM forms are those fixed in
Section~\ref{subsec:correspondence-object} and
Theorem~\ref{thm:symplectic-comparison}.

\subsubsection{\texorpdfstring{$\Gm$}{Gm}-rigidification}

For $\GL_n$, we first ask when the closed one-form $\alpha_{\GL_n}$
descends through $\Gm$-rigidification. Let $r:X\to Y$ be a banded
$\Gm$-gerbe between smooth classical Artin stacks. The banding identifies
$\mathbb L_{X/Y}\simeq\OO_X[-1]$, so the cotangent triangle gives
\begin{equation}\label{eq:scalar-gerbe-cotangent}
 r^*\mathbb L_Y[1]\longrightarrow\mathbb L_X[1]
       \xrightarrow{\mathrm{sc}}\OO_X.
\end{equation}
For a closed degree-one one-form $\gamma$ on $X$, write
$\mathrm{sc}(\gamma)$ for the image of its underlying section.

\begin{lemma}\label{lem:gerbe-closed-descent}
A closed degree-one one-form $\gamma$ on $X$ satisfies
\begin{equation}\label{eq:scalar-closed-descent}
 \gamma\simeq r^*\overline\gamma\quad\text{for a closed form }\overline\gamma
 \text{ on }Y\quad\Longleftrightarrow\quad\mathrm{sc}(\gamma)=0.
\end{equation}
The descended form together with its pullback identification is unique
up to unique compatible isomorphism.
\end{lemma}
\begin{proof}
The banding makes $r$ a $B\Gm$-torsor. Its \v{C}ech nerve has
$X_q=X^{\times_Y(q+1)}\simeq X\times(B\Gm)^q$.
Write $\mathcal A^{1,\mathrm{cl}}_0(X_q,1)$ for the space of closed
degree-one one-forms whose underlying section has zero image in
$\mathbb L_{X_q/Y}[1]$.

The filtered de Rham algebra of $B\Gm$ is generated by the universal
first Chern class, of total degree $2$ and Hodge weight $1$
\cite[\S1.2, \textit{Classifying stacks}]{PTVV}.
Since the de Rham complex of a smooth classical stack has no negative
cohomology, only constant and linear terms in these generators contribute
in total degree $2$. Thus
\begin{equation}\label{eq:scalar-gerbe-dr}
 \mathcal A^{1,\mathrm{cl}}(X_q,1)
 \simeq\mathcal A^{1,\mathrm{cl}}(X,1)
       \times H^0_{\mathrm{dR}}(X)^q,
\end{equation}
where the second factor is discrete and records their coefficients.
Under this product decomposition,
\[
 \mathbb L_{X_q/Y}[1]
 \simeq\operatorname{pr}_1^*\mathbb L_{X/Y}[1]
       \oplus\OO_{X_q}^{\oplus q}.
\]
The relative component consists of the scalar component of the first
factor in \eqref{eq:scalar-gerbe-dr} and the $q$ Chern-class
coefficients. Requiring it to vanish kills the second factor.
Restriction along the diagonal $\Delta_q:X\to X_q$ therefore gives
an equivalence
\[
 \Delta_q^*:\mathcal A^{1,\mathrm{cl}}_0(X_q,1)
       \xrightarrow{\sim}\mathcal A^{1,\mathrm{cl}}_0(X,1).
\]

All structure maps of the nerve are over $Y$, and the diagonal
restrictions identify these spaces with the constant cosimplicial
space $\mathcal A^{1,\mathrm{cl}}_0(X,1)$.
By descent for closed forms \cite[Definition~1.12]{PTVV}, every
compatible family on the nerve comes from $Y$, hence has zero
relative component. Consequently
\[
 \mathcal A^{1,\mathrm{cl}}(Y,1)
 \simeq\lim_{[q]\in\Delta}\mathcal A^{1,\mathrm{cl}}_0(X_q,1)
 \simeq\mathcal A^{1,\mathrm{cl}}_0(X,1).
\]
The last space is the zero fiber of $\mathrm{sc}$, proving both
the criterion and contractibility of compatible descent data.
\end{proof}

On a degree-$e$ component, apply the lemma to $\Gm$-rigidification
\[
 r:\Bun^e_{\GL_n}(C)\longrightarrow
 \overline{\Bun}^{\,e}_{\GL_n}(C)
 :=\Bun^e_{\GL_n}(C)\sslash\Gm.
\]
The underlying section of $\alpha_{\GL_n}$ is the relative Atiyah
class, and $\mathrm{sc}$ pairs it with $1_E$. For a family $E$ on
$C_S$, with projection $\pi_S:C_S\to S$, Serre duality gives
\begin{equation}\label{eq:scalar-atiyah-degree}
 \mathrm{sc}(\alpha_{\GL_n})|_S
 =\operatorname{Tr}_{\pi_S}\!\left(\tr\operatorname{At}_{C_S/S}(E)\right)
 =\deg(E)\,1_S=e\,1_S,
\end{equation}
because $\tr\operatorname{At}_{C_S/S}(E)=c_1^{\mathrm{rel}}(\det E)$
has Serre trace equal to the fiberwise degree.
Thus $\mathrm{sc}(\lambda\alpha_{\GL_n})=\lambda e$.
The twist descends over the whole Hodge line when $e=0$;
at $\lambda=0$ it is zero in every degree.
In degree zero, Lemma~\ref{lem:gerbe-closed-descent} supplies a
closed degree-one one-form $\overline\alpha_{\GL_n}$ on
$\overline{\Bun}^{\,0}_{\GL_n}(C)$ with the specified identification
$r^*\overline\alpha_{\GL_n}\simeq\alpha_{\GL_n}$. Set
\[
 \overline{\MM}_{\Hod,\GL_n}^{\mathrm{der}}
 :=T^*_{\lambda\overline\alpha_{\GL_n}}
       (\overline{\Bun}^{\,0}_{\GL_n}(C)\times \Aone_\lambda/\Aone_\lambda).
\]
Pulling back to $Y_{\GL_n}^{d}$ and restricting to the open derived substack defined by generic cyclicity gives
\begin{equation}\label{eq:rigidified-triple-source}
 \overline{\TT}_{\GL_n,d}^{\mathrm{der}}
 :=\left((Y_{\GL_n}^{d}\times \Aone_\lambda)
    \times^{\mathrm R}_{\overline{\Bun}^{\,0}_{\GL_n}(C)\times \Aone_\lambda}
       \overline{\MM}_{\Hod,\GL_n}^{\mathrm{der}}\right)^{\mathrm{cyc}}.
\end{equation}
The superscript selects the same open as in
Definition~\ref{tbd:derived-endpoints}.
At $\lambda=0$, the twist vanishes in every degree. Write
\[
 \overline{\MM}^{\mathrm{der},e}:=T^*\overline{\Bun}^{\,e}_{\GL_n}(C),\qquad
 \overline{\TT}_d^{\mathrm{der},e}
 :=\left(Y_{\GL_n}^{d}
     \times^{\mathrm R}_{\overline{\Bun}^{\,e}_{\GL_n}(C)}
       \overline{\MM}^{\mathrm{der},e}\right)^{\mathrm{cyc}}
\]
for the derived Higgs stack and its cyclic triple stack in degree $e$.
Here $Y_{\GL_n}^{d}$ is taken in degree $e$ and maps to
$\overline{\Bun}^{\,e}_{\GL_n}(C)$ by $r f_{\GL_n}$.
We write $\overline{\MM}^e$ and $\overline{\TT}_d^e$ for their classical
truncations, and append $e$ to the superscript of a classical moduli
stack to specify its degree component.

\begin{proposition}\label{prop:rigidified-hodge-interpretation}
\begin{enumerate}
\item In degree zero,
\[
 t_0\overline{\MM}_{\Hod,\GL_n}^{\mathrm{der}}
 \simeq\MM_{\Hod,\GL_n}\sslash\Gm,
 \qquad
 t_0\overline{\TT}_{\GL_n,d}^{\mathrm{der}}\simeq\TT_{\GL_n,d},
\]
and the square
\[
 \begin{array}{ccc}
 \MM_{\Hod,\GL_n}
     &\longrightarrow& t_0\overline{\MM}_{\Hod,\GL_n}^{\mathrm{der}}\\
 \downarrow&&\downarrow\\
 \Bun^0_{\GL_n}(C)\times \Aone_\lambda
     &\xrightarrow{r\times1}&\overline{\Bun}^{\,0}_{\GL_n}(C)\times \Aone_\lambda
 \end{array}
\]
is $2$-cartesian.
\item In every degree $e$,
\[
 t_0\overline{\MM}^{\mathrm{der},e}
 \simeq\bigl(\MM_{\Hod,\GL_n}^{e}|_{\lambda=0}\bigr)\sslash\Gm,
 \qquad
 t_0\overline{\TT}_d^{\mathrm{der},e}\simeq\TT_{\GL_n,d,0}^{e}.
\]
\end{enumerate}
\end{proposition}
\begin{proof}
\emph{(i)} Fix an actual bundle $E$ on $C_S$ and identify its
rigidified class with the underlying bundle of a rigidified
connection. Locally lift this identification to an isomorphism
$\phi$ and transport the connection to $E$. Replacing $\phi$ by
$u\phi$, with $u\in\OO_S^\times$, changes the transported operator by
\[
 \lambda\,\mathrm d_{C_S/S}\log(u)\,I=0.
\]
The connection therefore descends uniquely to $E$.
Together with Proposition~\ref{prop:derived-truncations}, this
proves the $2$-cartesian square and the first identification.
Pulling the square back along $f_{\GL_n}\times1$ adds the supplied
line inclusion map on $E$; restriction to the generically cyclic
locus gives the second identification.

\emph{(ii)} The same transport applies to Higgs fields in every
degree: conjugation is unchanged by scalar changes of $\phi$.
It identifies $t_0\overline{\MM}^{\mathrm{der},e}$ with Higgs bundles modulo
scalar automorphisms. Pullback along $r f_{\GL_n}$ then gives the
original Higgs triples, with their actual bundle and line inclusion map.
These constructions preserve isomorphisms and commute with arbitrary
classical base change. In degree zero, specializing the definitions to
$\lambda=0$ identifies $\overline{\MM}^{\mathrm{der},0}$ and $\overline{\TT}_d^{\mathrm{der},0}$
with the Higgs fibers of the Hodge stacks above.
\end{proof}

For $\GL_n$ in degree zero, apply
Proposition~\ref{thm:cotangent-correspondence} to $r f_{\GL_n}\times1$.
Since $(r f_{\GL_n})^*\overline\alpha_{\GL_n}
\simeq f_{\GL_n}^*\alpha_{\GL_n}$, Definition~\ref{def:pc-cotangent}
and Theorem~\ref{lem:pc-classical} give the relative Lagrangian
correspondence
\[
 \overline{\MM}_{\Hod,\GL_n}^{\mathrm{der}}
 \longleftarrow\overline{\TT}_{\GL_n,d}^{\mathrm{der}}
 \longrightarrow\mathrm{TC}^{\mathrm{triv}}_{\GL_n,d}.
\]
Compose the right-hand map with the last two morphisms in \eqref{eq:derived-right-projection}.
By Theorems~\ref{sec6:main-equivalence} and~\ref{thm:symplectic-comparison},
the argument of Corollary~\ref{thm:relative-cm-lagrangian} gives the
Lagrangian structure on this composite. For $\SL_n$, that corollary already
gives the correspondence. We retain the notation
$p_{\mathsf G},q_{\mathsf G}$ for the resulting maps; the classical
map $q_{\mathsf G}$ is given by \eqref{eq:global-right-projection}.

\begin{theorem}[Classical Lagrangian correspondence]
\label{thm:full-classical-correspondence}
For $e=0$, the Hodge stacks $\MM_{\Hod,\SL_n}^{\mathrm{der}}$ and
$\overline{\MM}_{\Hod,\GL_n}^{\mathrm{der}}$ and the cyclic triple stacks
$\TT_{\SL_n,d}^{\mathrm{der}}$ and $\overline{\TT}_{\GL_n,d}^{\mathrm{der}}$ are classical.
The correspondences
\[
\begin{gathered}
 \MM_{\Hod,\SL_n}
       \xleftarrow{\ p_{\SL_n}\ }\TT_{\SL_n,d}
       \xrightarrow{\ q_{\SL_n}\ }\DP_{\CM,\SL_n}^{d},\\[3pt]
 \bigl(\MM_{\Hod,\GL_n}\sslash\Gm\bigr)
       \xleftarrow{\ p_{\GL_n}\ }\TT_{\GL_n,d}
       \xrightarrow{\ q_{\GL_n}\ }\DP_{\CM,\GL_n}^{d},
\end{gathered}
\]
are relative $0$-shifted Lagrangian correspondences of classical
Artin stacks over $\Aone_\lambda$, without stability or simplicity
assumptions.
\end{theorem}

The derived correspondence reduces
Theorem~\ref{thm:full-classical-correspondence} to classicality of the
Hodge and cyclic triple stacks, proved in
Corollary~\ref{lem:hodge-endpoint-classical} and
Lemma~\ref{lem:cyclic-higgs-classical}, respectively.
Together with the moduli identifications of
Proposition~\ref{prop:rigidified-hodge-interpretation}, these results
give the displayed correspondences of classical Artin stacks.
On the Higgs fiber,
Proposition~\ref{prop:degreewise-higgs-correspondence} gives the
correspondence in every degree for $\GL_n$.

\subsubsection{Classicality of the derived constructions}

The local calculation needed below applies to both the Hodge stacks
and the cyclic triple stacks. Let $f:Y\to X$ be a morphism between
smooth, equidimensional Artin stacks locally of finite type, let
$\gamma$ be a closed degree-one one-form on $X$, and put
\[
 \mathcal P_f=(Y\times \Aone_\lambda)\times^{\mathrm R}_{X\times \Aone_\lambda}
                 T^*_{\lambda\gamma}(X\times \Aone_\lambda/\Aone_\lambda).
\]

\begin{lemma}\label{lem:cotangent-classical-open}
For an open substack $\mathcal Z\subset\mathcal P_f$, let
$\mathcal Z^\circ$ be the locus where the classical geometric fiber
over $\Aone_\lambda$ has pure dimension $\dim X+\dim Y$ in a
neighborhood of the point.
Then $\mathcal Z^\circ$ is open, classical, and flat over $\Aone_\lambda$.
\end{lemma}
\begin{proof}
We first give the local equations and explain why their expected
codimension removes the higher structure sheaves. Choose a smooth
affine chart $V\to X$ and a smooth affine chart $U\to Y\times_XV$,
with projections $u:U\to Y$ and $h:U\to V$. The cotangent triangle gives
\[
 (fu)^*\mathbb L_X\simeq
 [h^*\Omega_V\longrightarrow h^*\Omega_{V/X}]
 =:[P^0\xrightarrow{\partial}P^1]
 \quad\text{in degrees }0,1.
\]
Both terms are vector bundles: $V$ and the morphism $V\to X$
are smooth.

On the affine scheme $U$, the underlying degree-one form $f^*\gamma$
is represented by a section $b$ of $P^1$. A nullhomotopy of
$\lambda b$ is a lift $p$ in $P^0$ with $\partial p=\lambda b$.
Thus the pullback of $\mathcal P_f$ is the derived zero locus
\[
 \partial p-\lambda b=0
 \quad\text{on }\Tot(P^0)\times \Aone_\lambda,
 \quad\text{with values in }P^1.
\]
If $r=\rk P^1$, the smooth ambient fiber has dimension
$\dim U+\rk P^0$, and the expected dimension of this zero locus is
\[
 \dim U+\rk P^0-r=\dim U+\dim X.
\]
Subtracting the relative dimension $\dim U-\dim Y$ of the chart
gives $\dim X+\dim Y$. Every component of a classical fiber has
at least this dimension. The locus where equality holds is therefore
open by upper semicontinuity of local fiber dimension
\cite[Tag~02FZ]{Stacks}.

At a point of this locus, the $r$ equations have codimension $r$
in the smooth geometric fiber, hence form a regular sequence
\cite[Tag~02JN]{Stacks}. At a point over $\lambda=a\in\CC$, write
$s_1,\ldots,s_r$ for the equations in the ambient regular local ring.
Then
\[
 \lambda-a,s_1,\ldots,s_r
\]
is a regular sequence. Permuting it shows that $s_1,\ldots,s_r$
is regular and that $\lambda-a$ is a nonzerodivisor on its quotient.
The Koszul complex consequently has no negative cohomology
\cite[Tag~062D]{Stacks}, and its degree-zero quotient is flat over
the local ring of $\Aone_\lambda$ at $a$. Over the generic point of $\Aone_\lambda$,
flatness is automatic and the same regular-sequence argument applies.
These conclusions descend through the smooth charts and prove the lemma.
\end{proof}

\begin{corollary}\label{lem:hodge-endpoint-classical}
\begin{enumerate}
\item For $\GL_n$ in every degree $e$,
$\overline{\MM}^{\mathrm{der},e}$ is classical of pure dimension
$2m_{\GL_n}$.
\item In degree zero, $\MM_{\Hod,\SL_n}^{\mathrm{der}}$ and
$\overline{\MM}_{\Hod,\GL_n}^{\mathrm{der}}$ are classical and flat over
$\Aone_\lambda$, of pure relative dimension $2m_{\mathsf G}$.
\end{enumerate}
\end{corollary}

Recall that a smooth, equidimensional Artin stack $X$ is
\emph{good} if $\dim t_0T^*X=2\dim X$
\cite[\S1.1.1]{BDHitchin}.

\begin{proof}
By Beilinson--Drinfeld \cite[Proposition~2.1.2]{BDHitchin},
$\Bun_{\SL_n}(C)$ and every component of
$\Bun_{\mathrm{PGL}_n}(C)$ are good. To transfer this property to
$\GL_n$, first consider
the morphism on $\Bun^e_{\GL_n}(C)$ sending
$E$ to $(\mathbb P(E),[\det E])$.
Projectivization kills scalar automorphisms, as does the map $E\mapsto[\det
E]$ to the Picard scheme $\Pic^e(C)$.
The universal property of rigidification
\cite[Theorem~5.1\textup{(i)}]{Romagny2005} therefore gives a morphism
\[
 q:\overline{\Bun}^{\,e}_{\GL_n}(C)
 \longrightarrow\Bun_{\mathrm{PGL}_n}^{\,e\bmod n}(C)\times\Pic^e(C).
\]
This defines $q$ by descent, including on families with no global
bundle representative. Before rigidification its kernel on
automorphisms is exactly the scalar $\Gm$; hence $q$ has trivial
relative inertia and is representable by algebraic spaces.

We check \'etaleness on the tangent complexes. The tangent triangle
dual to \eqref{eq:scalar-gerbe-cotangent} removes
$H^0(C,\OO_C)[1]$ from the bundle deformation complex.
The trace splitting consequently gives
\[
 \mathbb T_{\overline{\Bun}^{\,e}_{\GL_n}(C)}|_{[E]}
 \simeq R\Gamma(C,\End_0E)[1]\oplus H^1(C,\OO_C).
\]
The target has the same decomposition, and $dq$ is the identity on
the first summand and multiplication by $n$ on the second, since the
differential of determinant is trace. Thus the relative cotangent
complex vanishes. As $q$ is locally of finite presentation, it is
\'etale \cite[Tag~0G7Z]{Stacks}.
Goodness is preserved by products with smooth schemes and \'etale
pullback, by cotangent base change. Hence
$\overline{\Bun}^{\,e}_{\GL_n}(C)$ is good of dimension $m_{\GL_n}$
for every $e$. The case $\gamma=0$ of
Lemma~\ref{lem:cotangent-classical-open}, applied to the constant
family with $X=Y=\overline{\Bun}^{\,e}_{\GL_n}(C)$ and
$f=\operatorname{id}_X$, proves \textup{(i)}.

For \textup{(ii)}, apply the same lemma with $f=\operatorname{id}_X$ and
\[
 (X,\gamma)=(\Bun_{\SL_n}(C),\alpha_{\SL_n}),\qquad
 (X,\gamma)=(\overline{\Bun}^{\,0}_{\GL_n}(C),\overline\alpha_{\GL_n}).
\]
Goodness puts the whole Higgs fiber in the classical, flat open
$\mathcal P_f^\circ$ of that lemma. This open is preserved by Hodge
scaling, which identifies the nonzero fibers.
By Propositions~\ref{prop:derived-truncations}
and~\ref{prop:rigidified-hodge-interpretation}, every geometric point
represented by $(E,\nabla_\lambda)$ has the orbit family
\[
 t\longmapsto(E,t\nabla_\lambda,t\lambda),\qquad t\in\mathbb A^1,
\]
whose value at zero is the zero Higgs field on $E$.
If the closed complement of $\mathcal P_f^\circ$ contained a point,
scaling invariance would put its whole nonzero orbit there, and
closedness would put the zero Higgs limit there as well.
This contradicts the inclusion of the Higgs fiber in
$\mathcal P_f^\circ$. The complement is therefore empty, proving
\textup{(ii)}.
\end{proof}

We next prove classicality of the stack of triples, using
Lemma~\ref{lem:cotangent-classical-open} on the open derived substack defined by generic cyclicity.
The scaling used in Corollary~\ref{lem:hodge-endpoint-classical}
has the zero Higgs field as its limit, which is not generically cyclic.
We instead use a Rees degeneration whose Higgs limit remains
generically cyclic.

\begin{lemma}\label{lem:cyclic-rees}
Every degree-zero generically cyclic triple on $C$ occurs at $t=1$
in an $\mathbb A^1$-family of
generically cyclic triples whose fiber at $0$ is Higgs and whose
fibers at $t\ne0$ are Hodge scalings of the original triple.
\end{lemma}
\begin{proof}
Let $0=E_0\subset E_1\subset\cdots\subset E_n=E$ be the saturated
cyclic flag constructed before Definition~\ref{def:colors}. Its construction
gives $\nabla_\lambda E_j\subset E_{j+1}K$ and injections
$\beta_j:E_j/E_{j-1}\hookrightarrow(E_{j+1}/E_j)K$ for $j<n$.
Choose
\[
 (w_j,\nu)=
 \begin{cases}
 (j-1,1),&\mathsf G=\GL_n,\\
 (2j-n-1,2),&\mathsf G=\SL_n,
 \end{cases}
 \qquad w_{j+1}-w_j=\nu,
\]
and define globally on $C\times\mathbb A^1_t$
\[
 E_t=\sum_{j=1}^n t^{w_j}E_j[t]\subset E[t,t^{-1}],
 \qquad L_t=t^{w_1}L[t],\qquad \nabla_t=t^\nu\nabla_\lambda.
\]
The map $i_t:L_t\to E_t$ is induced by $i$.
Since the flag consists of subbundles, it locally splits, showing
that $E_t$ is locally free. The definition itself uses no splitting.

For $j<n$, the filtration property gives
\[
 t^\nu\nabla_\lambda(t^{w_j}E_j)
 \subset t^{w_{j+1}}E_{j+1}K\subset E_tK;
\]
the assertion for $j=n$ is immediate. Thus $\nabla_t$ is a relative
$t^\nu\lambda$-connection. In a local frame adapted to the flag,
the component from $E_j/E_{j-1}$ to $E_a/E_{a-1}$ is multiplied by
$t^{\nu+w_j-w_a}$. Since $a\le j+1$, only the components $\beta_j$
survive at $t=0$. Thus the special fiber is
\[
 E_{t=0}\simeq\bigoplus_{j=1}^n E_j/E_{j-1},\qquad
 \phi|_{E_j/E_{j-1}}=\beta_j\ (j<n),\qquad
 \phi|_{E/E_{n-1}}=0.
\]
At $t=0$, the source map is $L\to E_1$, followed by the first summand.
Its iterates involve the nonzero products $\beta_j\cdots\beta_1$,
so it is generically cyclic. Moreover $E_t/t^{w_1}E_1[t]$ is locally
free, and the base-point divisor of $i_t$ is $D_b\times\mathbb A^1$,
where $D_b$ is the base-point divisor of $i$ (Definition~\ref{def:colors}).

Multiplication by $t^{w_1}$ identifies $L_t$ with $L[t]$; for
$\GL_n$, $w_1=0$ preserves the supplied identification with
$L_{\mathrm{fix}}[t]$. Similarly,
$\det E_t=t^{\sum_jw_j}(\det E)[t]$ identifies the determinant
line with the pullback of $\det E$.
For $\SL_n$, $\sum_jw_j=0$, so
$\det E_t=(\det E)[t]$ inside $(\det E)[t,t^{-1}]$.
The supplied determinant trivialization extends and identifies
the determinant operator with $t^2\lambda\,\mathrm d_C$.
This identity holds off $t=0$ and hence everywhere because both
operators are regular. No root isomorphism is chosen.
After inverting $t$, the defining inclusions identify the family
with Hodge scaling by $t^\nu$; at $t=1$ they recover the original triple.
\end{proof}

Theorem~\ref{thm:higgs-reconstruction} describes the moduli of Higgs
triples over relative Hilbert schemes. We use this description to
compute the dimension of the Higgs fiber, then apply
Lemma~\ref{lem:cotangent-classical-open} and the Rees degeneration
of Lemma~\ref{lem:cyclic-rees} to prove classicality of the triple stacks.

\begin{lemma}\label{lem:cyclic-higgs-classical}
\begin{enumerate}
\item For $\GL_n$ in every degree $e$,
$\overline{\TT}_d^{\mathrm{der},e}$ is classical of pure dimension
$m_{\GL_n}+d$.
\item In degree zero, $\TT_{\SL_n,d}^{\mathrm{der}}$ and $\overline{\TT}_{\GL_n,d}^{\mathrm{der}}$
are classical and flat over $\Aone_\lambda$, of pure relative
dimension $m_{\mathsf G}+d$.
\end{enumerate}
\end{lemma}
\begin{proof}
We first compute the dimension of the moduli of Higgs triples in
each degree and apply the case $\gamma=0$ of
Lemma~\ref{lem:cotangent-classical-open}.

Every spectral curve $\Sigma_a\subset T^*C$ is a Cartier divisor in
a smooth surface, hence is locally planar. Luan's dimension theorem
\cite[Theorem~1.1]{Luan2026} gives pure dimension $d$ for
$\Hilb^d(\Sigma_a)$, including nonreduced $\Sigma_a$; for $d=0$
the assertion is immediate. To apply its plane-curve statement, choose a plane model near the
finite support of a length-$d$ subscheme. A general finite plane
projection can be chosen to separate each support point from all other
points and to be injective on its Zariski tangent space. The induced
map to its scheme-theoretic image is then a local isomorphism at those
points, retaining the nonreduced structure. Hilbert schemes of points
localize along these neighborhoods, or more generally \'etale locally
\cite[Theorem~3.11 and \S4]{Rydh2011}, so the dimension conclusion
applies to $\Sigma_a$.

The relative Hilbert scheme
$\Hilb^d(\Sigma_{\mathsf G}/\mathcal B_{\mathsf G})$ is the zero locus
of a section of a rank-$d$ tautological bundle on the smooth space
$\mathcal B_{\mathsf G}\times\Hilb^d(T^*C)$
\cite[Theorem~2.4]{Fogarty1968}. Since $\dim\mathcal B_{\mathsf G}
=m_{\mathsf G}$, every component has dimension at least
$m_{\mathsf G}+d$. The fiberwise dimension bound gives the reverse
inequality. Thus the relative Hilbert scheme has pure dimension
$m_{\mathsf G}+d$.

By Theorem~\ref{thm:higgs-reconstruction}\textup{(i)},
$t_0\overline{\TT}_d^{\mathrm{der},e}=\TT_{\GL_n,d,0}^{e}$
is this relative Hilbert scheme in every degree $e$.
For $\SL_n$, Theorem~\ref{thm:higgs-reconstruction}\textup{(ii)} identifies
$\TT_{\SL_n,d,0}$ with a $\mu_n$-gerbe over the finite \'etale
cover parametrizing the classes $[L]$ with $[L]^n=[K^N(-D_Z)]$, of the same
dimension.
Use
\[
 (X,Y,f)=
 \begin{cases}
 (\overline{\Bun}^{\,e}_{\GL_n}(C),Y_{\GL_n}^{d},r f_{\GL_n}),
       &\mathsf G=\GL_n,\\
 (\Bun_{\SL_n}(C),Y_{\SL_n}^{d},f_{\SL_n}),&\mathsf G=\SL_n.
 \end{cases}
\]
Here $\dim X=m_{\mathsf G}$ and $\dim Y=d$ by
Lemma~\ref{lem:pairs-smooth}. The preceding dimension is exactly
$\dim X+\dim Y$. The case $\gamma=0$ of
Lemma~\ref{lem:cotangent-classical-open}, applied to the constant
family, therefore makes the derived stack of cyclic Higgs triples classical.
This proves \textup{(i)}.

For \textup{(ii)}, take $e=0$ and apply
Lemma~\ref{lem:cotangent-classical-open} with the closed one-forms
$\alpha_{\SL_n}$ and $\overline\alpha_{\GL_n}$.
The same Higgs dimension calculation puts the entire Higgs fiber
of either triple stack $\mathcal Z$ in the classical, flat open
$\mathcal Z^\circ$ of Lemma~\ref{lem:cotangent-classical-open}.
Nonzero Hodge scaling preserves $\mathcal Z^\circ$.
For a complex point $z\in\mathcal Z$, Lemma~\ref{lem:cyclic-rees}
gives a family $\rho:\mathbb A^1\to\mathcal Z$ with $\rho(0)$
in the Higgs fiber and $\rho(t)$ a Hodge scaling of $z$ for $t\ne0$.
The open $\rho^{-1}(\mathcal Z^\circ)$ contains $0$ and hence a nonzero
parameter. Scaling invariance gives $z\in\mathcal Z^\circ$.
Since $\mathcal Z$ is locally of finite type over $\CC$, this gives
$\mathcal Z^\circ=\mathcal Z$, proving \textup{(ii)}.
\end{proof}

\begin{proof}[Proof of Theorem~\ref{thm:full-classical-correspondence}]
Corollary~\ref{lem:hodge-endpoint-classical}\textup{(ii)} and
Lemma~\ref{lem:cyclic-higgs-classical}\textup{(ii)} prove that the Hodge stacks
and cyclic triple stacks are classical.
Propositions~\ref{prop:derived-truncations}
and~\ref{prop:rigidified-hodge-interpretation} identify them with
the classical moduli stacks in the statement. The
Lagrangian structures constructed above give the stated
correspondences of classical Artin stacks.
\end{proof}

\subsubsection{The smooth simple locus}

The symplectic structure gives smoothness of the Hodge moduli on
the simple locus. For triples, we first prove that the joint
differential is injective; the Lagrangian triangle then forces
smoothness of the source.

For the degree-zero Hodge family, a $\lambda$-connection is \emph{simple} if
$\operatorname{End}(E,\nabla_\lambda)=\CC\,1_E$; equivalently, its trace-free
horizontal endomorphisms vanish. Simplicity is open by upper
semicontinuity of the space of trace-free horizontal endomorphisms. Write
$\mathrm{M}_{\Hod}(\mathsf G)^{\mathrm{sim}}$ for this locus after
$\Gm$-rigidification for $\GL_n$ and $\mu_n$-rigidification for
$\SL_n$. Let $\overline{\TT}_{\mathsf G,d}^{\mathrm{sim}}$ be the
corresponding cyclic triple locus, with its $\mu_n$-rigidification
for $\SL_n$. These are algebraic spaces: the first
has no remaining inertia by simplicity, and the second by
Proposition~\ref{prop:triple-inertia}. 

The injectivity argument uses the following lemma to show that an
infinitesimal isomorphism preserving the truncated connection also
preserves the full connection.

\Needspace{9\baselineskip}
\begin{lemma}\label{lem:classical-cyclic-endomorphisms}
Let $(L\xrightarrow{i}E,\nabla_\lambda)$ be a generically cyclic
triple on $C$. If
\[
 b\in H^0(C,\End E),\qquad
 \psi\in H^0(C,\sHom(E,L)K),\qquad
 [\nabla_\lambda,b]=i\psi,
\]
then $\psi=0$ and $b$ commutes with $\nabla_\lambda$.
\end{lemma}
\begin{proof}
The characteristic coefficients of $b$ are global functions on the
projective connected curve $C$, hence are constant. We first separate
the generalized eigenspaces and then prove the required assertion for
a nilpotent endomorphism by induction. Choose a rational
generator of $L$ and a nonzero rational vector field $\partial$. Let $e$ be
the image of that generator under $i$. After contraction with
$\partial$ and the identification $L_{\CC(C)}=\CC(C)$, the given
equation becomes
$[\nabla_{\lambda,\partial},b]=e\psi$ on $E_{\CC(C)}$.
Generic cyclicity says that
$e,\nabla_{\lambda,\partial}e,\ldots,
\nabla_{\lambda,\partial}^{n-1}e$ span $E_{\CC(C)}$.

\emph{1. Generalized eigenspaces.} Decompose $E_{\CC(C)}=\bigoplus_\beta E_\beta$ into
its generalized eigenspaces. On $E_\beta$ write
$b=\beta I+\nu_\beta$, with $\nu_\beta$ nilpotent. Write $e_\beta$
and $\psi_\beta$ for the corresponding column and row components,
and let $\operatorname{pr}_\beta$ be the projection to $E_\beta$.
Define the diagonal and off-diagonal parts by
\[
 \nabla_\beta=\operatorname{pr}_\beta
       \nabla_{\lambda,\partial}|_{E_\beta},\qquad
 A_{\beta\gamma}=\operatorname{pr}_\beta
       \nabla_{\lambda,\partial}|_{E_\gamma}\quad(\beta\ne\gamma).
\]
The latter maps are $\CC(C)$-linear.
For $\beta\ne\gamma$ the given equation reads
\[
 (\gamma-\beta)A_{\beta\gamma}
 +A_{\beta\gamma}\nu_\gamma-\nu_\beta A_{\beta\gamma}
 =e_\beta\psi_\gamma.
\]
The operator $A\mapsto A\nu_\gamma-\nu_\beta A$ is nilpotent, being
the difference of two commuting nilpotent operators. Since
$\gamma-\beta\ne0$, the inverse of the operator on the left-hand side
is a finite polynomial in left multiplication by $\nu_\beta$ and right
multiplication by $\nu_\gamma$. Applying this inverse to
$e_\beta\psi_\gamma$ gives
\[
 \operatorname{im}A_{\beta\gamma}
 \subset\operatorname{span}_{\CC(C)}\{\nu_\beta^je_\beta:j\ge0\}.
\]

Let $U_\beta$ be the smallest $\nabla_\beta$-stable subspace
containing these vectors. The preceding inclusion makes
$\bigoplus_\beta U_\beta$ stable under $\nabla_{\lambda,\partial}$; it contains $e$,
so generic cyclicity forces $U_\beta=E_\beta$ for every $\beta$.

\emph{2. The nilpotent case.} We prove by induction on dimension that
if $\nu$ is nilpotent, $[\nabla_{\lambda,\partial},\nu]=e\psi$, and the smallest
$\nabla_{\lambda,\partial}$-stable $\CC(C)$-subspace containing all $\nu^je$ is the whole
space, then $\psi=0$. The assertion is immediate in dimension zero.
Otherwise $e\ne0$. Let $m$ be the nilpotency index and let $a$ be
maximal with $\nu^ae\ne0$. The vectors $e,\nu e,\ldots,\nu^ae$ are
linearly independent. Applying $[\nabla_{\lambda,\partial},-]$ to $\nu^m=0$ gives
\[
 0=\sum_{j=0}^{a}\nu^je\,\psi \nu^{m-1-j},
 \qquad \psi \nu^{m-1-j}=0\quad(0\le j\le a).
\]
The second conclusion follows from the linear independence of the
columns $\nu^je$. If $a=m-1$, taking $j=m-1$ gives $\psi=0$.
If $a<m-1$, the same commutator identity at exponent $m-1$ reduces to
\[
 [\nabla_{\lambda,\partial},\nu^{m-1}]=\nu^ae\,\psi \nu^{m-2-a}.
\]

If $\nu^ae\notin\operatorname{im}\nu^{m-1}$, then, for
$s\in\ker \nu^{m-1}$, the equality
\[
 \nu^{m-1}\nabla_{\lambda,\partial} s=-\nu^ae\,\psi \nu^{m-2-a}s
\]
forces both sides to vanish: the left side lies in
$\operatorname{im}\nu^{m-1}$ and the right side in the line
$\CC(C)\nu^ae$, which meets that image only in zero.
Thus $\ker \nu^{m-1}$ is a proper
$\nabla_{\lambda,\partial}$-stable subspace containing every $\nu^je$
(since $a\le m-2$), contrary to the generation hypothesis.
Hence $\nu^ae\in\operatorname{im}\nu^{m-1}$, and the displayed
commutator makes $\operatorname{im}\nu^{m-1}$ stable under $\nabla_{\lambda,\partial}$.
Moreover
\[
 \nu(\operatorname{im}\nu^{m-1})=0,\qquad
 \psi(\operatorname{im}\nu^{m-1})=0.
\]
This image is nonzero and proper. The operators and the equation
therefore descend to the quotient by $\operatorname{im}\nu^{m-1}$, which retains
the generation hypothesis. Induction makes the descended row zero;
since $\psi$ vanishes on the image as well, $\psi=0$.

\emph{3. Conclusion.} By Step~1, $e_\beta\ne0$ on each nonzero summand. Since each
eigenvalue $\beta$ is constant, the diagonal equation is
$[\nabla_\beta,\nu_\beta]=e_\beta\psi_\beta$.
The generation assertion in Step~1 permits the application of
Step~2 to each summand, giving $\psi_\beta=0$ for every $\beta$.
Thus $\psi$ vanishes generically and hence globally, because
$\sHom(E,L)K$ is a vector bundle. The original equation now gives
$[\nabla_\lambda,b]=0$. No division by $\lambda$ was used.
\end{proof}

\begin{theorem}[Correspondence on the simple locus]
\label{thm:classical-hodge-correspondence}
For $e=0$, the algebraic spaces $\mathrm{M}_{\Hod}(\mathsf G)^{\mathrm{sim}}$ and
$\overline{\TT}_{\mathsf G,d}^{\mathrm{sim}}$ are smooth over $\Aone_\lambda$,
of relative dimensions $2m_{\mathsf G}$ and $m_{\mathsf G}+d$,
respectively. The joint map
\[
 (p_{\mathsf G},q_{\mathsf G}):
 \overline{\TT}_{\mathsf G,d}^{\mathrm{sim}}
 \longrightarrow \mathrm{M}_{\Hod}(\mathsf G)^{\mathrm{sim}}
                   \times_{\Aone_\lambda}\DP_{\CM,\mathsf G}^{d}
\]
is unramified, with Lagrangian tangent image for the difference
of the specified Hodge and Calogero--Moser forms.
\end{theorem}
\begin{proof}
By Corollary~\ref{lem:hodge-endpoint-classical}, the Hodge stacks
are classical and flat over $\Aone_\lambda$. Their simple loci,
after rigidification by the center of $\mathsf G$, are algebraic spaces with relative
$0$-shifted symplectic structures. Their geometric fibers are
therefore smooth \cite[\S1]{BravBussiJoyce}, and flatness gives
smoothness over $\Aone_\lambda$ \cite[Tag~01V8]{Stacks}.

We next prove that the joint differential is injective. It suffices
to check complex points, since the spaces are locally of finite type
over $\CC$. Fix $z=(L\xrightarrow{i}E,\nabla_\lambda)$ and a deformation
over $S=\operatorname{Spec}\CC[\epsilon]/(\epsilon^2)$ whose images under
$p_{\mathsf G}$ and $q_{\mathsf G}$ are trivial. Trivialize the induced deformation of $(E,\nabla_\lambda)$, so that only $L_\epsilon\xrightarrow{i_\epsilon}E_S$ varies.
The trivialization lifts through rigidification by the center of $\mathsf G$: the
isomorphisms form a $\Gm$-torsor for $\GL_n$, which is trivial on
$S$, or a finite \'etale torsor for $\SL_n$.
By Theorem~\ref{sec6:main-equivalence} and the morphism
$\mathrm{TC}^{\mathrm{triv}}_{\mathsf G,d}\to\DP_{\TC,\mathsf G}^{d}$
described in the proof of Proposition~\ref{prop:residue-smoothness}, triviality under $q_{\mathsf G}$
gives a truncated connection isomorphism
$(g,v)$ to the constant object, with $v:L_\epsilon\simeq L_S$,
reducing to the identity.
For $\SL_n$, we lift through the $\mu_n$-gerbe and finite \'etale
$\Pic^0(C)[n]$-torsor by choosing the identity on the closed fiber.
Write $g=1_E+\epsilon b$, with $b\in H^0(C,\End E)$, and let
$\bar p:E\to E/i(L)$. Compatibility with the projected operator gives
\[
 \bar p[\nabla_\lambda,b]=0,
 \qquad [\nabla_\lambda,b]=i\psi,
 \qquad \psi\in H^0(C,\sHom(E,L)K).
\]
The factorization uses $\ker\bar p=i(L)$, even when $i$ is not saturated.
Lemma~\ref{lem:classical-cyclic-endomorphisms} gives $\psi=0$.
Thus $(g,v)$ preserves the full connection and trivializes the
triple deformation, proving injectivity.

We now deduce smoothness of the triple space. At $z$, write
$\mathbb L_z$ for the derived fiber of its relative cotangent complex and
$\mathbb T_z=\mathbb L_z^\vee$ for its tangent complex.
Classicality from Lemma~\ref{lem:cyclic-higgs-classical} gives
$\mathbb L_z\in D^{\le0}$ and $\mathbb T_z\in D^{\ge0}$.
Since both targets are smooth, the Lagrangian triangle of
Theorem~\ref{thm:full-classical-correspondence} yields
\[
 H^{-1}(\mathbb L_z)\simeq\ker d(p_{\mathsf G},q_{\mathsf G})_z=0,
 \qquad
 H^j(\mathbb L_z)\simeq H^{j+1}(\mathbb T_z)=0\quad(j<-1).
\]
This holds at every closed point. Since the relative cotangent
complex is perfect, it is a vector bundle in degree zero.
Thus the source is smooth over $\Aone_\lambda$
\cite[Tag~0D12]{Stacks}, applied \'etale locally.
The relative dimensions are those computed in
Corollary~\ref{lem:hodge-endpoint-classical}\textup{(ii)} and
Lemma~\ref{lem:cyclic-higgs-classical}\textup{(ii)}.

On these smooth spaces, the Lagrangian triangle of
Theorem~\ref{thm:full-classical-correspondence} becomes
\begin{equation}\label{eq:classical-deformation-sequence}
 0\longrightarrow
 \mathbb T_{\overline{\TT}_{\mathsf G,d}^{\mathrm{sim}}/\Aone_\lambda}
 \xrightarrow{\ d(p_{\mathsf G},q_{\mathsf G})\ }
 p_{\mathsf G}^*\mathbb T_{\mathrm{M}_{\Hod}(\mathsf G)^{\mathrm{sim}}/\Aone_\lambda}
 \oplus q_{\mathsf G}^*\mathbb T_{\DP_{\CM,\mathsf G}^{d}/\Aone_\lambda}
 \longrightarrow
 \Omega^1_{\overline{\TT}_{\mathsf G,d}^{\mathrm{sim}}/\Aone_\lambda}
 \longrightarrow0.
\end{equation}
The last morphism is adjoint to the first for the difference of
the specified forms, so the joint differential has Lagrangian image.
Its injectivity and local finite presentation make the joint map
unramified.
\end{proof}

\subsubsection{Higgs and de Rham specializations}

The untwisted construction above now gives the Higgs correspondence
for $\GL_n$ in every degree $e$, with
$d=e+N(2g-2)-n\ell\ge0$.

\begin{proposition}
\label{prop:degreewise-higgs-correspondence}
For $\GL_n$ in degree $e$, the correspondence
\[
 \overline{\MM}^e
 \xleftarrow{\ p_H\ }\overline{\TT}_d^e
 \xrightarrow{\ q_{\BA}\ }\HH_d^{\leq n}
\]
is $0$-shifted Lagrangian between classical Artin stacks.
On the simple Higgs locus, $\overline{\MM}^e$ and $\overline{\TT}_d^e$
are smooth algebraic spaces; the joint map is unramified with
Lagrangian tangent image.
\end{proposition}
\begin{proof}
Corollary~\ref{lem:hodge-endpoint-classical}\textup{(i)} and
Lemma~\ref{lem:cyclic-higgs-classical}\textup{(i)} make
$\overline{\MM}^{\mathrm{der},e}$ and $\overline{\TT}_d^{\mathrm{der},e}$ classical, with the
Higgs moduli interpretations established above.
Apply Proposition~\ref{thm:cotangent-correspondence} with zero twist
to the constant family of $r f_{\GL_n}$ over $\Aone_\lambda$ and
take its fiber at $\lambda=0$.
Theorem~\ref{lem:pc-classical} identifies the generically cyclic locus in
$T^*Y_{\GL_n}^{d}$ with the stack of generically cyclic truncated Higgs fields.
The morphism $\mathrm{TC}^{\mathrm{triv}}_{\GL_n,d}\to\DP_{\TC,\GL_n}^{d}$
used in the proof of Corollary~\ref{thm:relative-cm-lagrangian}, together
with Theorem~\ref{thm:symplectic-comparison}, identifies this stack with $\DP_{\CM,\GL_n}^{d}|_{\lambda=0}$, preserving its form.
Theorems~\ref{sec6:zero-fiber} and~\ref{sec6:higgs-specialization}
identify it with $\HH_d^{\le n}$ and its projection with $q_{\BA}$.

The simple-locus assertions follow by the proof of
Theorem~\ref{thm:classical-hodge-correspondence} at $\lambda=0$:
classicality was established above, and the rest of the argument
is independent of degree.
\end{proof}

Stable objects are simple, so
Theorem~\ref{thm:classical-hodge-correspondence} and
Proposition~\ref{prop:degreewise-higgs-correspondence} apply to cyclic
triples with stable underlying Higgs bundle. We now give conditions
under which the forgetful map is proper and the joint map is finite
or an embedding.
Write $\mathrm{M}_H(\mathsf G)^{\mathrm s}$ for the stable Higgs space and
$\overline{\TT}_{\mathsf G,d,0}^{\mathrm s}$ for the space of cyclic
triples whose Higgs bundle is stable, with rigidification by the center of $\mathsf G$
for $\SL_n$. For $\GL_n$, $\mathrm{M}_H(\GL_n)^{\mathrm s}$ is
the stable open in $\overline{\MM}^e$, and
$\overline{\TT}_{\GL_n,d,0}^{\mathrm s}\subset\overline{\TT}_d^e$
consists of the triples whose Higgs bundle lies in this open.

Write $p_H$ for the forgetful map. By
Theorems~\ref{sec6:zero-fiber} and~\ref{sec6:higgs-specialization},
the distilled-parameter map at $\lambda=0$ is
$q_{\BA}:\overline{\TT}_{\mathsf G,d,0}^{\mathrm s}\to\Hilb^d(T^*C)$.

To obtain properness and closed embeddings, we impose conditions
on the spectral curve. Let $\mathcal B_{\mathsf G}^{\mathrm{int}}$ and
$\mathcal B_{\mathsf G}^{\sm}$ denote the loci of integral and of
smooth connected spectral curves; use the same superscripts for
the corresponding Higgs and triple spaces, and write $q_H$ for
$q_{\BA}$ on the smooth locus.
\label{def:smooth-incidence}

\begin{corollary}[Stable Higgs locus]
\label{thm:stable-higgs}\label{cor:integral-higgs}
\label{cor:proper-higgs}\label{thm:classical-lagrangian}
\label{prop:smooth-dimensions}
For $\GL_n$ in any degree $e$ and for $\SL_n$, the correspondence
on cyclic triples with stable underlying Higgs bundle has the
following properties.
\begin{enumerate}[label=\textup{(\roman*)}]
\item\label{item:higgs-locally-closed}
For $\GL_n$, the joint map $(p_H,q_{\BA})$ on this locus is a
locally closed Lagrangian embedding.
\item\label{item:higgs-integral}
Over $\mathcal B_{\mathsf G}^{\mathrm{int}}$, the forgetful map $p_H$
is proper and the joint map is finite and unramified, with closed
Lagrangian image. For $\GL_n$, the joint map is a closed embedding.
\item\label{item:higgs-smooth}
Over $\mathcal B_{\mathsf G}^{\sm}$, the joint map is a closed
Lagrangian embedding also for $\SL_n$.
\end{enumerate}
\end{corollary}
\begin{proof}
Smoothness, dimension, and the Lagrangian tangent image follow from
Theorem~\ref{thm:classical-hodge-correspondence} for $\SL_n$ and from
Proposition~\ref{prop:degreewise-higgs-correspondence} for $\GL_n$.

\emph{(i)} Let
$U\subset\Hilb^d(\Sigma_{\GL_n}/\mathcal B_{\GL_n})$
be the open where the reconstructed Higgs bundle is stable.
By Theorem~\ref{thm:higgs-reconstruction}\textup{(i)}, the source
identifies with $U$, and the joint map factors as
\[
 U
 \xrightarrow{\ \Gamma_{p_H}\ }
 \mathrm{M}_H(\GL_n)^{\mathrm s}\times_{\mathcal B_{\GL_n}}U
 \longrightarrow\mathrm{M}_H(\GL_n)^{\mathrm s}\times\Hilb^d(T^*C).
\]
The graph is a base change of the relative diagonal of
$\mathrm{M}_H(\GL_n)^{\mathrm s}$, so it is closed by separatedness.
The second morphism identifies its source with an open subspace of
the closed incidence locus $P_a|_Z=0$ in the target, as described in
Section~\ref{subsec:ba-families}. Thus the composite is a locally
closed embedding.

\emph{(ii)} For an integral spectral curve, the characteristic
polynomial is irreducible over $\CC(C)$, so its generic Higgs module
has no proper nonzero invariant subspace. Every reconstructed Higgs
bundle is therefore stable. For $\GL_n$, the stack $\overline{\TT}_d^e$
is consequently the whole relative Hilbert scheme, projective over
$\mathcal B_{\GL_n}^{\mathrm{int}}$ since the spectral curves form
a projective family. For $\SL_n$, Theorem~\ref{thm:higgs-reconstruction}\textup{(ii)} identifies
the triple stack after $\mu_n$-rigidification with a finite \'{e}tale
cover of its relative Hilbert scheme. It is therefore proper over
its Hitchin base as well.
The targets of $p_H$ and $(p_H,q_{\BA})$ are separated over
that base. Hence $p_H$ and $(p_H,q_{\BA})$ are proper.
The joint map is also unramified, so it is finite; its reduced image
is Lagrangian by isotropy and the dimension statement of the theorem.
For $\GL_n$, the locally closed embedding in (i) is proper and
therefore closed.

\emph{(iii)} By \textup{(ii)}, it remains to prove universal
injectivity for $\SL_n$. By
Theorem~\ref{thm:higgs-reconstruction}\textup{(ii)}, this amounts
to recovering the source-line class $[L]$ from the two projections.
The Higgs bundle determines $a$ and its spectral line bundle
$\mathcal N$, while the BA subscheme determines the divisor
$Z\subset\Sigma_a$. Remark~\ref{rem:ba-smooth-spectral} gives
\[
 \pi_a^*L\simeq\mathcal N(-Z).
\]
Thus the images under $p_H$ and $q_{\BA}$ determine $\pi_a^*L$.

If $L$ and $L'$ give the same images under $p_H$ and $q_{\BA}$, then
$M=L'\otimes L^{-1}$ has degree zero and
$\pi_a^*M\simeq\OO_{\Sigma_a}$. If $M$ were nontrivial, the
projection formula and the spectral algebra would give
\begin{equation}\label{lem:root-pullback}
 H^0(\Sigma_a,\pi_a^*M)
       =\bigoplus_{j=0}^{n-1}H^0(C,MK^{-j})=0.
\end{equation}
The term with $j=0$ vanishes by nontriviality of $M$, and the others
have negative degree since $g\ge2$. This contradicts
$\pi_a^*M\simeq\OO_{\Sigma_a}$, so $L'\simeq L$.
After $\mu_n$-rigidification, Theorem~\ref{thm:higgs-reconstruction}\textup{(ii)}
then identifies the two triples. The argument applies over every
algebraically closed extension of $\CC$, proving universal
injectivity. The finite unramified map in \textup{(ii)} is therefore
a closed immersion.
\end{proof}

The integral and smooth hypotheses have different roles. On a
singular integral spectral curve, $\mathcal N$ may be torsion-free
without being invertible, so the cancellation used in (iii) need
not apply. Without integrality, the joint map for $\GL_n$ can fail
to be closed, as the following example shows.

\begin{example}
\label{ex:higgs-nonclosed}\label{app:higgs-nonclosed}
Choose a line bundle $A$ with
$A^2\simeq K^{-1}$ and put
\[
 E=A\oplus A^{-1},\qquad
 \phi=\begin{pmatrix}0&1\\0&0\end{pmatrix}:E\longrightarrow EK,
 \qquad L=A.
\]
Here $1:A^{-1}\to AK$ is the isomorphism induced by $A^2K\simeq\OO_C$.
The only saturated proper Higgs-invariant subbundle is $A$, whose
degree is $1-g<0$; hence $(E,\phi)$ is stable. For
$0\ne\eta\in H^0(C,K)$, the maps $i_t=(1,t\eta)$ are cyclic when
$t\ne0$ and noncyclic when $t=0$. More explicitly, the cyclic maps
form the proper nonempty open subset
\[
 \{[c:\eta']\in\mathbb P(\CC\oplus H^0(C,K)):\eta'\ne0\}
\]
of the fiber of all nonzero line inclusion maps, since the Higgs automorphisms
are scalar. This open subset is not proper. Its BA subschemes lie
in the projective scheme $\Hilb^d(\Sigma_0)$, where
$\Sigma_0=V(\xi^2)$ and $d=4g-4$. A closed joint embedding would
make this fiber proper, a contradiction.
\end{example}

\begin{remark}
\label{conv:higgs-forms}
Since the Higgs correspondence is isotropic,
$p_H^*\omega_H-q_{\BA}^*\omega_{\Hilb}=0$ on the triple space.
In fact, the canonical primitives also have equal pullbacks.
Let $\theta_H$ be the canonical one-form on the Higgs moduli space, and let $\theta_{\Hilb}$ be the one-form induced by the
Liouville form on $T^*C$. They satisfy
$\mathrm d\theta_H=\omega_H$ and
$\mathrm d\theta_{\Hilb}=\omega_{\Hilb}$; see
\cite[\S2 and Proposition~3.2]{BiswasMukherjee2001}, with the trace
and sign conventions of \eqref{eq:partial-connection-pairing}.

Let $v$ be the infinitesimal generator on the triple space
of $t\cdot(E,\phi,L,i)=(E,t\phi,L,i)$, for $t\in\Gm$.
Both $p_H$ and $q_{\BA}$ are equivariant for this action and the
induced scaling actions on their targets; for $q_{\BA}$, this
follows by scaling the spectral coordinate in
Definition~\ref{def:ba}.
Contraction with the scaling vector field recovers $\theta_H$
from $\omega_H$ \cite[Lemma~2.1]{BiswasGammelgaardLogares}.
The same identity for $\theta_{\Hilb}$ holds on reduced subschemes,
where the form is $\sum_a\xi_a\,\mathrm dz_a$, and hence everywhere
by regularity. Contracting the vanishing two-form supplied by
Theorem~\ref{thm:classical-hodge-correspondence} and
Proposition~\ref{prop:degreewise-higgs-correspondence} gives
\begin{equation}\label{lem:tautological}
 p_H^*\theta_H-q_{\BA}^*\theta_{\Hilb}
 =\iota_v\bigl(p_H^*\omega_H-q_{\BA}^*\omega_{\Hilb}\bigr)=0.
\end{equation}
This holds for all cyclic triples with stable underlying Higgs
bundle, in every degree for $\GL_n$.
\end{remark}

We now turn to the de Rham fiber. In degree zero,
$\mathrm{M}_H(\mathsf G)^{\mathrm s}$ and
$\overline{\TT}_{\mathsf G,d,0}^{\mathrm s}$ are the Higgs fibers of
the stable Hodge spaces $\mathrm{M}_{\Hod}(\mathsf G)^{\mathrm s}$ and
$\overline{\TT}_{\mathsf G,d}^{\mathrm s}$; see
\cite[Proposition~4.1 and the following remark]{SimpsonHodge}.
For $\lambda\ne0$, a $\lambda$-connection and each invariant
subbundle have degree zero. Stability is therefore equivalent to
irreducibility. At $\lambda=1$, write
$\mathrm{M}_{\mathrm{dR}}(\mathsf G)^{\mathrm{irr}}
=\mathrm{M}_{\Hod}(\mathsf G)^{\mathrm s}|_{\lambda=1}$.
The specified forms become the Atiyah--Bott and Calogero--Moser
forms, using the pairing in
\eqref{eq:partial-connection-pairing} for the former.

\begin{corollary}[Irreducible de Rham locus]
\label{cor:classical-derham-correspondence}
For $\lambda\ne0$, restrict the joint map of
Theorem~\ref{thm:classical-hodge-correspondence} to triples with
irreducible underlying $\lambda$-connection. It is finite and
unramified, with closed Lagrangian image. For $\GL_n$, it is a
closed Lagrangian embedding.
\end{corollary}
\begin{proof}
Irreducibility makes every nonzero line inclusion map generically cyclic,
since it generates a nonzero differential submodule at the generic
point. The morphism $p_{\mathsf G}$ is therefore proper: \'{e}tale
locally where a universal bundle exists, it is the projective Quot
scheme of rank-one subsheaves of degree $\ell$. For $\GL_n$ take
the closed locus with source-line class $[L]$, with scalar
automorphisms identifying choices of the source-line isomorphism.
The universal kernel is flat over the base, because the bundle and
universal quotient are flat. Its geometric fibers are line bundles,
so Lemma~\ref{lem:fiberwise-flatness} makes it a line bundle in
families. These Quot schemes include nonsaturated subsheaves and
descend to the specified rigidified spaces.

The parameter target is separated, so the joint map is proper.
It is unramified by Theorem~\ref{thm:classical-hodge-correspondence},
hence finite; that theorem also gives its closed Lagrangian image.
For $\GL_n$, suppose two geometric triples have the same images under
$p_{\mathsf G}$ and $q_{\mathsf G}$. Equality under $p_{\mathsf G}$
identifies their full connections. Equality under $q_{\mathsf G}$, using
the equivalence with $\mathrm{TC}^{\mathrm{triv}}_{\GL_n,d}$, gives
an isomorphism $b$ whose failure to preserve the full connection
has the form $[\nabla_\lambda,b]=i_2\psi$.
Lemma~\ref{lem:classical-cyclic-endomorphisms} gives $\psi=0$, so $b$
identifies the triples. This works over every algebraically closed
field extension. The finite unramified joint map is thus universally
injective and is a closed immersion.
\end{proof}

On the common reduced-support de Rham locus,
\cite[Definition~4.22 and Theorem~4.23]{DDX} defines the correspondence
as the joint image and proves that it is Lagrangian.
Corollary~\ref{cor:classical-derham-correspondence} strengthens this
statement for $\GL_n$: the joint map is a closed immersion, identifying
the moduli of triples scheme-theoretically with its Lagrangian image.
Under the reduced-support presentation of
Theorem~\ref{sec6:common-open-first-jets}, its restriction remains
a closed immersion into the product with that open of the parameter
space. The corollary also allows arbitrary defect multiplicities
and nonsaturated line inclusions. For $\SL_n$, the joint map is
finite and unramified, but the quotient by $\Pic^0(C)[n]$ can identify
distinct branches, so no injectivity is asserted.

\clearpage
\appendix
\section{Local computation of distilled parameters}\label{exlocal:section}

In this appendix, we give an explicit local computation of the distilled
parameters developed in Sections~4--6. Starting from a rank-three triple
with colored divisor \(\mathbf D=(\omega_1^\vee+\omega_2^\vee)[0]\), we
compute its distilled parameter from normalized local solutions for
\(\lambda\ne0\) and identify the same data in terms of lattices of
differential operators, Hecke modifications, truncated connections, and
Calogero--Moser data. The operator, jet, and matrix constructions are
regular in \(\lambda\); we then specialize them to \(\lambda=0\) and recover the Baker--Akhiezer subscheme of the associated
Higgs triple. For simplicity, we restrict to rank three; the same
constructions apply in higher rank.

\subsection{The triple and its scalar equation}\label{exlocal:triple}

We start with a local \(\lambda\)-connection triple
\((L\xrightarrow{i}E,\nabla_\lambda)\) of rank three. In a coordinate
\(z\) centered at \(0\), we trivialize \(L\) and \(E\) and take
\begin{equation}\label{exlocal:matrix}
 \begin{gathered}
 L=\OO,\qquad E=\OO^{\oplus3},\qquad i(1)=e_1,\qquad
 \nabla_\lambda=\lambda\,\mathrm d+A(z)\,\mathrm dz,\\[3pt]
 A(z)=
 \begin{pmatrix}
 -a(z)-b(z)&p(z)&q(z)\\
 z&a(z)&c(z)\\
 0&z&b(z)
 \end{pmatrix},
 \end{gathered}
\end{equation}
where \(a,b,c,p,q\) are holomorphic functions.

By the construction in Section~\ref{subsec:colors}, we have the saturated cyclic flag
\[
 0\subset E_1=\OO e_1
 \subset E_2=\OO e_1\oplus\OO e_2
 \subset E_3=E.
\]
In these frames, both second fundamental maps \(\beta_1\) and
\(\beta_2\) are multiplication by \(z\,\mathrm dz\). Thus
Definition~\ref{def:colors} gives the base-point and defect divisors
\[
 D_b=0,\qquad \Delta_1=\Delta_2=[0].
\]
The Wronskian section of Definition~\ref{def:wronskian} is represented by
\[
 s_i(\nabla_\lambda)
 =\det\bigl(e_1,\nabla_{\lambda,z}e_1,
                \nabla_{\lambda,z}^{\,2}e_1\bigr)
 =z^3.
\]
Consequently, the Wronskian and colored divisors are
\begin{equation}\label{exlocal:defect}
 \begin{aligned}
 D_i&=\Delta_1+2\Delta_2=3[0],\\
 \mathbf D
 &=\omega_1^\vee\Delta_1+\omega_2^\vee\Delta_2
 =(\omega_1^\vee+\omega_2^\vee)[0],
 \end{aligned}
\end{equation}
where the first equality follows from Proposition~\ref{prop:basepoints}.

Following Section~\ref{subsec:solutions},
equations \eqref{eq:scalar-elimination}--\eqref{eq:scalar-operator-definition},
we describe the triple by a scalar equation, retaining the parameter
\(\lambda\) throughout. To solve \(\nabla_\lambda y=0\), write
\(y=(y_1,y_2,y_3)^{\mathsf t}\); in the chosen frame, the equation becomes
\[
 \begin{aligned}
 \lambda y_1'-(a+b)y_1+py_2+qy_3&=0,\\
 \lambda y_2'+zy_1+ay_2+cy_3&=0,\\
 \lambda y_3'+zy_2+by_3&=0.
 \end{aligned}
\]
Put \(f=y_3\), the coefficient of the image of \(y\) in \(Q=E/E_2\).
Solving the last two equations gives
\begin{equation}\label{exlocal:elimination}
 y_2=-z^{-1}L_1f,\qquad y_1=z^{-2}L_2f,
\end{equation}
where
\[
 L_1=\lambda\partial_z+b,\qquad
 L_2=(\lambda\partial_z+a-\lambda z^{-1})(\lambda\partial_z+b)-zc.
\]
Substituting these expressions into the first equation gives the scalar equation of \eqref{eq:rank-three-rees-operators}
\begin{equation}\label{exlocal:scalar}
 P_{Q,\lambda}f=0,\qquad
 P_{Q,\lambda}=(\lambda\partial_z-a-b-2\lambda z^{-1})L_2-zpL_1+z^2q.
\end{equation}

For \(\lambda\ne0\), the operator \(\lambda^{-3}P_{Q,\lambda}\) is monic of order three. Expanding its coefficients at \(z=0\), we obtain
\[
 P_{Q,\lambda}=\lambda^3\partial_z^3-\frac{3\lambda^3}{z}\partial_z^2
       +\left(\frac{3\lambda^3}{z^2}+O(z^{-1})\right)\partial_z+O(z^{-2}).
\]
Thus \(z=0\) is a regular singular point. Since \(A(z)/\lambda\) is
holomorphic, all local horizontal sections extend holomorphically
across \(0\); see \cite[Theorem~4.7]{TeschlODE}. On the punctured disc,
\eqref{exlocal:elimination} identifies every solution of \(P_{Q,\lambda}f=0\)
with the third component of a horizontal section. Hence every scalar
solution extends holomorphically across \(0\), and \(z=0\) is an
\textbf{apparent singularity} in the sense of Definition~\ref{def:apparent}.

To determine the vanishing orders of these holomorphic solutions, we
compute the indicial polynomial after dividing by the leading coefficient \(\lambda^3\)
\[
 I(r)=r(r-1)(r-2)-3r(r-1)+3r=r(r-2)(r-4).
\]
Thus the space of local holomorphic solutions of
\eqref{exlocal:scalar} is
\begin{equation}\label{exlocal:solution-space}
 \begin{aligned}
 \ker P_{Q,\lambda}&=\operatorname{span}_{\mathbb C}\{\psi_0,\psi_1,\psi_2\},\\
 \psi_0&=1+O(z),\qquad
 \psi_1=z^2+O(z^3),\qquad
 \psi_2=z^4+O(z^5).
 \end{aligned}
\end{equation}
The leading exponents are the roots of \(I(r)\); see
\cite[Section~4.4]{TeschlODE}.

\subsection{Distilled parameters from local solutions}\label{exlocal:solutions}

For \(\lambda\ne0\), we recover the distilled parameter of
Definition~\ref{def:local-residue} from local solutions. The normalized solution coefficients below depend on \(\lambda\).

Recalling the third-order differential operator \(P_{Q,\lambda}\) in
\eqref{exlocal:scalar}, we write
\[
 a(z)=a_0+a_1z+\cdots,\quad
 b(z)=b_0+b_1z+b_2z^2+\cdots,\quad
 c(z)=c_0+c_1z+\cdots.
\]

For any local solution \(f\in\ker P_{Q,\lambda}\), write
\[
 f(z)=f_0+f_1z+f_2z^2+f_3z^3+\cdots.
\]
\eqref{exlocal:elimination} gives the conditions
\[
 L_1f\in z\OO,\qquad L_2f\in z^2\OO.
\]
Solving gives
\begin{equation}\label{exlocal:jet-relations}
 \begin{aligned}
 \lambda f_1&=-b_0f_0,\\
 3\lambda^3f_3+\lambda^2(2a_0+b_0)f_2
  &=\bigl(a_0b_0^2+\lambda c_0+\lambda(b_0-a_0)b_1-\lambda^2b_2\bigr)f_0.
 \end{aligned}
\end{equation}
Following Definition~\ref{def:local-residue}, we normalize the solution
basis in \eqref{exlocal:solution-space} to have the expansions
\begin{equation}\label{exlocal:normalized-solutions}
 \psi_0=1+c_{0,1}z+c_{0,3}z^3+O(z^5),\qquad
 \psi_1=z^2+c_{1,3}z^3+O(z^5),\qquad \psi_2=z^4+O(z^5).
\end{equation}
We write
\begin{equation}\label{exlocal:effective}
 c'_\lambda=c_0+(b_0-a_0)b_1-\lambda b_2.
\end{equation}

By Definition~\ref{def:local-residue}, the \textbf{local distilled parameter}
is represented by
\begin{equation}\label{exlocal:U}
 U=\left\langle
  1+c_{0,1}z+c_{0,3}z^3,\quad z^2+c_{1,3}z^3
 \right\rangle\subset\OO/(z^4).
\end{equation}

The conditions \eqref{exlocal:jet-relations} express its coefficients in
terms of the Taylor coefficients of \(A(z)\):
\[
 c_{0,1}=-\frac{b_0}{\lambda},\qquad
 c_{1,3}=-\frac{2a_0+b_0}{3\lambda},\qquad
 c_{0,3}=\frac{a_0b_0^2+\lambda c'_\lambda}{3\lambda^3}.
\]

\subsection{From truncated solutions to Hecke data and truncated connections}\label{exlocal:hecke}

We now compute the operator-lattice and embedded-jet descriptions of our distilled parameter given by Theorem~\ref{thm:solution-coefficients}. We then identify the saturated Hecke datum \((W,D,F,G)\) of Definition~\ref{def:jet-datum}, which provides the formulation used to study the moduli problem in Section~\ref{sec:relative-moduli}. Its Spencer condition recovers the truncated connection of Definition~\ref{def:partial}, the input for the Calogero--Moser construction in Section~\ref{exlocal:cm}.

\paragraph{Finite differential conditions and the operator lattice.}
Recall the operators \(L_1,L_2\) introduced in \eqref{exlocal:elimination}. Following the Rees construction in Section~\ref{subsec:solutions}, \eqref{eq:rank-three-rees-lattice}, we form the \textbf{differential operator lattice}. In the Rees algebra of Definition~\ref{def:rees}, we write \(\lambda\partial_z\) for the degree-one generator associated with \(\partial_z\); at \(\lambda=0\), it specializes to its symbol. With this convention, the lattice is
\begin{equation}\label{exlocal:lambda-lattice}
 \Lambda
  =\OO\langle z^2,\ zL_1,\ L_2\rangle.
\end{equation}
For \(\lambda\ne0\), the coefficient relations \eqref{exlocal:jet-relations} identify this lattice with the distilled parameter \(U\):
\begin{equation}\label{exlocal:operator-conditions}
 f\bmod z^4\in U
 \quad\Longleftrightarrow\quad
 P(f)\in z^2\OO\quad\text{for every }P\in\Lambda,
 \qquad f\in\OO.
\end{equation}

Although the generators in \eqref{exlocal:lambda-lattice} involve the full functions \(a,b,c\), the embedded lattice retains only three coefficients. Regular elementary row operations give
\begin{equation}\label{exlocal:constant-lattice}
 \Lambda
  =\OO\left\langle
   z^2,\ z(\lambda\partial_z+b_0),\
   (\lambda\partial_z+a_0-\lambda z^{-1})(\lambda\partial_z+b_0)-z c'_\lambda
  \right\rangle.
\end{equation}
Indeed, the two row operations are
\[
 \begin{aligned}
 zL_1-\frac{b-b_0}{z}\,z^2
   &=z(\lambda\partial_z+b_0),\\
 L_2-\frac{a-a_0+b-b_0}{z}\,z(\lambda\partial_z+b_0)
   &=(\lambda\partial_z+a_0-\lambda z^{-1})(\lambda\partial_z+b_0)\\
   &\quad+\lambda b'-\lambda\frac{b-b_0}{z}+(a-b_0)(b-b_0)-zc.
 \end{aligned}
\]
Using the Taylor coefficients from Section~\ref{exlocal:solutions} and \eqref{exlocal:effective}, the remaining scalar term is
\[
 \begin{aligned}
 \lambda b'-\lambda\frac{b-b_0}{z}+(a-b_0)(b-b_0)-zc
  &=\bigl(\lambda b_2+(a_0-b_0)b_1-c_0\bigr)z+O(z^2)\\
  &=-zc'_\lambda+O(z^2).
 \end{aligned}
\]
Both subtraction coefficients are holomorphic, and the remaining \(O(z^2)\) is a multiplication operator removed by the generator \(z^2\). This proves \eqref{exlocal:constant-lattice}; hence \(\Lambda\) depends only on \(a_0,b_0,c'_\lambda\). No division by \(\lambda\) is used, so this description also applies to the Higgs fiber.

\paragraph{The embedded jet lattice.}
Recall the operator--jet duality \eqref{eq:solution-jet-duality} in Section~\ref{subsec:solutions}, which recovers the \textbf{embedded jet lattice} from the operator lattice. In the coordinates dual to the Rees basis \(1,\lambda\partial_z,(\lambda\partial_z)^2\), the operator--jet pairing is \(\langle P,s\rangle=\sum_{k=0}^2P_ks_k\) for \(P=\sum_{k=0}^2P_k(\lambda\partial_z)^k\). It gives
\begin{equation}\label{exlocal:duality}
 G_Q=z^2\Lambda^\vee\subset J^2_\lambda Q,
 \qquad \Lambda=z^2G_Q^\vee.
\end{equation}
For \(\lambda\ne0\), apply Theorem~\ref{thm:solution-coefficients} to the ordinary connection \(\lambda^{-1}\nabla_\lambda\) and multiply its first and second jet components by \(\lambda\) and \(\lambda^2\), respectively. This gives
\begin{equation}\label{exlocal:GQ}
 G_Q=\OO j^2_\lambda\psi_0+\OO j^2_\lambda\psi_1+\OO j^2_\lambda\psi_2,
 \qquad j^2_\lambda\psi=(\psi,\lambda\psi',\lambda^2\psi'')^{\mathsf t}.
\end{equation}
Here \(\psi_0,\psi_1,\psi_2\) are the normalized solutions introduced in \eqref{exlocal:normalized-solutions}.
Although the individual solutions have higher Taylor coefficients, this embedded lattice is determined by their finite truncation \(U\) for \(\lambda\ne0\). Over the whole parameter line, we use the dual lattice \eqref{exlocal:duality}; the actual jets \(j^2_\lambda f\) alone do not span a rank-three lattice at \(\lambda=0\).

To describe the embedding explicitly, let \(s=(s_0,s_1,s_2)\) be a local section of \(J^2_\lambda Q\). By \eqref{exlocal:duality}, together with the definition of \(\Lambda\) in \eqref{exlocal:lambda-lattice}, \(s\) lies in \(G_Q\subset J^2_\lambda Q\) if and only if
\[
 \langle z^2,s\rangle,\quad \langle zL_1,s\rangle,\quad
 \langle L_2,s\rangle\in z^2\OO.
\]
Equivalently, there exist \(y_1,y_2,y_3\in\OO\) such that
\begin{equation}\label{exlocal:quotient-embedding}
 \begin{aligned}
 s_0&=y_3,\\
 s_1&=-zy_2-by_3,\\
 s_2&=z^2y_1+\bigl((a+b)z-\lambda\bigr)y_2
                +(b^2+zc-\lambda b')y_3.
 \end{aligned}
\end{equation}
Thus the dual lattice \eqref{exlocal:duality} has the following generators for every \(\lambda\):
\[
 G_Q=
 \OO\begin{pmatrix}0\\0\\z^2\end{pmatrix}
 +\OO\begin{pmatrix}0\\-z\\(a+b)z-\lambda\end{pmatrix}
 +\OO\begin{pmatrix}1\\-b\\b^2+zc-\lambda b'\end{pmatrix}
 \subset J^2_\lambda Q.
\]
The three columns are holomorphic and have determinant \(z^3\). Hence the map \(E\to J^2_\lambda Q\) given by \eqref{exlocal:quotient-embedding} is injective with image \(G_Q\), and therefore identifies \(E\) with \(G_Q\). Recall that the jet projection \(\pi_2:J^2_\lambda Q\to J^1_\lambda Q\) forgets the highest-order component: \(\pi_2(s_0,s_1,s_2)=(s_0,s_1)\). Thus
\[
 \pi_2(G_Q)
  =\OO\begin{pmatrix}0\\-z\end{pmatrix}
   +\OO\begin{pmatrix}1\\-b\end{pmatrix}
  \subset J^1_\lambda Q.
\]

\paragraph{The Wronskian line and local Hecke data.}
We now construct the saturated Hecke modification datum \((W,D,F,G)\) of Definition~\ref{def:jet-datum} for this example.

These Hecke modification data are useful for studying the moduli problem for distilled parameters; see Section~\ref{sec:relative-moduli}.

Recall from \eqref{eq:cofactor-line-global} and \eqref{exlocal:defect} that the Wronskian line \(W\) and the divisor \(D\) are given by
\[
 W=\det E\otimes L^{-2}K,\qquad D=D_i=3[0].
\]
The morphism \(q_0\) constructed in Section~\ref{subsec:jets} is given in the chosen frames by
\begin{equation}\label{exlocal:cofactor}
 q_0:E\longrightarrow W,\qquad
 q_0(y)=\det(e_1,\nabla_{\lambda,z}e_1,y)=zy_3.
\end{equation}
Thus \(q_0\) factors through \(E\twoheadrightarrow Q\simeq W(-[0])\hookrightarrow W\), where the last morphism is multiplication by \(z\). The induced morphism on second jet bundles has the following matrix in the chosen jet frames:
\begin{equation}\label{exlocal:jet-inclusion}
 J^2_\lambda(z):J^2_\lambda Q\longrightarrow J^2_\lambda W,\qquad
 [J^2_\lambda(z)]=
 \begin{pmatrix}z&0&0\\ \lambda&z&0\\0&2\lambda&z\end{pmatrix}.
\end{equation}
Composing this morphism with the embedding \eqref{exlocal:quotient-embedding} gives \(\iota_2:E\to J^2_\lambda W\) of Proposition~\ref{prop:cofactor-jets}. Its image is
\begin{equation}\label{exlocal:MG}
 \begin{gathered}
 G=J^2_\lambda(z)G_Q=M\OO^3\subset J^2_\lambda W,\\
 M=
 \begin{pmatrix}
 0&0&z\\
 0&-z^2&\lambda-bz\\
 z^3&(a+b)z^2-3\lambda z&cz^2+b^2z-\lambda zb'-2\lambda b
 \end{pmatrix},
 \end{gathered}
\end{equation}
In particular, \(\iota_2(y)=My\). The inclusion \(Q\hookrightarrow W\) induces \(J^1_\lambda(z):J^1_\lambda Q\to J^1_\lambda W\). Writing \(\pi_2:J^2_\lambda W\to J^1_\lambda W\) for the corresponding jet projection, we have \(\pi_2\circ J^2_\lambda(z)=J^1_\lambda(z)\circ\pi_2\). We define the projected lattice by
\begin{equation}\label{exlocal:NF}
 \begin{gathered}
 F:=\pi_2(G)=J^1_\lambda(z)\bigl(\pi_2(G_Q)\bigr)=N\OO^2\subset J^1_\lambda W,\\
 N=\begin{pmatrix}0&z\\-z^2&\lambda-bz\end{pmatrix}.
 \end{gathered}
\end{equation}
We have now constructed the quadruple \((W,D,F,G)\). To identify it as a \textbf{Hecke modification datum} of Definition~\ref{def:jet-datum}, we verify the defining conditions.

Since \(\det M=z^6\) and \(\det N=z^3\), the modification divisors are \(2D\) and \(D\), respectively, so the Fitting-ideal conditions \eqref{eq:jet-fitting-divisors} hold. Moreover, the projection condition in \eqref{eq:jet-compatibility} holds by the definition of \(F\). Recall that \(\pi_2|_G:G\to F\) forgets the last jet component. Its kernel is
\[
 \ker(\pi_2|_G)=\OO(0,0,z^3)^{\mathsf t}=\iota_2(i(L)).
\]
Under the identification \(G\simeq E\) induced by \(\iota_2\), this kernel corresponds to \(i(L)\), so \(F\simeq E/i(L)\).

It remains to verify the Spencer condition \(\Sp_{\lambda,2}(G)\subset F\otimes K\) in \eqref{eq:jet-compatibility} and identify the restricted operator with the original truncated connection.

\paragraph{The Spencer operator and the truncated connection.}
To verify the Spencer condition \eqref{eq:jet-compatibility} for the quadruple \((W,D,F,G)\), we recall the canonical Spencer operator on jet bundles, defined in \eqref{eq:spencer-dual-pairing}. In the chosen coordinate and frame, it is
\begin{equation}\label{exlocal:spencer}
 \begin{aligned}
 \Sp_{\lambda,2}:J^2_\lambda W&\longrightarrow J^1_\lambda W\otimes K,\\
 (s_0,s_1,s_2)&\longmapsto(\lambda s_0'-s_1,\lambda s_1'-s_2)\,\mathrm dz.
 \end{aligned}
\end{equation}
For a local holomorphic section \(s\) of \(J^2_\lambda W\), the equation \(\Sp_{\lambda,2}(s)=0\) says that \(s_1=\lambda s_0'\) and \(s_2=\lambda^2s_0''\). Thus its kernel consists of the actual jets \(j^2_\lambda f\) of local sections \(f\) of \(W\). At \(\lambda=0\), the operator is the \(\OO\)-linear map \(s\mapsto(-s_1,-s_2)\,\mathrm dz\). It satisfies the Leibniz rule
\begin{equation}\label{exlocal:spencer-leibniz}
 \Sp_{\lambda,2}(fs)
  =f\Sp_{\lambda,2}(s)+\lambda\pi_2(s)\,\mathrm df,
 \qquad f\in\OO.
\end{equation}
The same definition gives \(\Sp_{\lambda,2}:J^2_\lambda Q\to J^1_\lambda Q\otimes K\).

For \(\lambda\ne0\), the solution basis in \eqref{exlocal:GQ} and the Leibniz rule \eqref{exlocal:spencer-leibniz} give
\[
 \Sp_{\lambda,2}\left(\sum_{i=0}^2u_i j^2_\lambda\psi_i\right)
   =\lambda\sum_{i=0}^2u_i'j^1_\lambda\psi_i\,\mathrm dz\in \pi_2(G_Q)\otimes K,
 \qquad u_i\in\OO.
\]
The jet inclusions induced by \(Q\hookrightarrow W\) satisfy
\[
 \Sp_{\lambda,2}\bigl(J^2_\lambda(z)s\bigr)
   =J^1_\lambda(z)\Sp_{\lambda,2}(s),
 \qquad
 J^1_\lambda(z)=\begin{pmatrix}z&0\\\lambda&z\end{pmatrix}.
\]
Since \(G=J^2_\lambda(z)G_Q\) and \(F=J^1_\lambda(z)\bigl(\pi_2(G_Q)\bigr)\), this proves the Spencer condition \(\Sp_{\lambda,2}(G)\subset F\otimes K\) for \(\lambda\ne0\). The component calculation \eqref{exlocal:quotient-spencer} below verifies the same inclusion at \(\lambda=0\). The restricted operator has symbol \(\lambda\pi_2|_G\) by \eqref{exlocal:spencer-leibniz}.

We now recover the truncated connection associated with the Hecke modification datum \((W,D,F,G)\) from the restricted Spencer operator. Recall that the matrices \(M,N\) in \eqref{exlocal:MG} and \eqref{exlocal:NF} represent the embeddings \(E\hookrightarrow J^2_\lambda W\) and \(E/i(L)\hookrightarrow J^1_\lambda W\), with images \(G\) and \(F\), respectively. The Spencer condition defines the top horizontal operator in the commutative diagram
\[
\begin{tikzcd}[column sep=large,row sep=large]
 E \arrow[r,"\delta"] \arrow[d,hook,"M"'] &
 (E/i(L))\otimes K \arrow[d,hook,"N\otimes1_K"] \\
 J^2_\lambda W \arrow[r,"\Sp_{\lambda,2}"'] & J^1_\lambda W\otimes K.
\end{tikzcd}
\]
The horizontal maps are differential operators of order at most one on local holomorphic sections, and the vertical maps are \(\OO\)-linear embeddings. Explicitly,
\[
 \delta=N^{-1}\circ(\Sp_{\lambda,2}|_G)\circ M,
\]
where \(N^{-1}\) denotes the inverse on \(F\), also acting on \(K\)-valued sections. Since \(\pi_2M=N\bar p\), with \(\bar p:E\to E/i(L)\) the quotient morphism, the Spencer Leibniz rule \eqref{exlocal:spencer-leibniz} gives \(\delta(fy)=f\delta(y)+\lambda\bar p(y)\,\mathrm df\). Thus \(\delta\) is a \textbf{truncated \(\lambda\)-connection} in the sense of Definition~\ref{def:partial}.

To compute \(\delta\), we first substitute the components of the embedding \(E\to J^2_\lambda Q\) in \eqref{exlocal:quotient-embedding} into \eqref{exlocal:spencer}:
\begin{equation}\label{exlocal:quotient-spencer}
 \begin{aligned}
 \lambda s_0'-s_1
  &=\lambda y_3'+zy_2+by_3,\\
 \lambda s_1'-s_2
  &=-z(\lambda y_2'+zy_1+ay_2+cy_3)
    -b(\lambda y_3'+zy_2+by_3).
 \end{aligned}
\end{equation}
Passing to \(W\) through \(J^1_\lambda(z)\) and using the matrix \(N\) from \eqref{exlocal:NF}, we obtain
\begin{equation}\label{exlocal:spencer-recovery}
 \begin{aligned}
 \delta(y)&=N^{-1}\Sp_{\lambda,2}(My)\\
  &=\begin{pmatrix}
      \lambda y_2'+zy_1+ay_2+cy_3\\
      \lambda y_3'+zy_2+by_3
    \end{pmatrix}\mathrm dz
   =\bar p\bigl(\lambda\,\mathrm dy+A(z)y\,\mathrm dz\bigr).
 \end{aligned}
\end{equation}
By \eqref{exlocal:matrix}, this is precisely the original truncated connection \(\bar p\circ\nabla_\lambda\).

\begin{remark}\label{exlocal:gauge-reconstruction}
For \(\lambda\ne0\), the three coefficients specifying \(U\) in \eqref{exlocal:U} suffice to determine the truncated connection up to holomorphic gauge transformation. The gauge formula below is regular in \(\lambda\) and also applies to the Higgs fiber. To see this, set
\[
 t=\frac{b-b_0}{z},\qquad
 h=\frac{a-a_0+b-b_0}{z},\qquad
 u=\frac{c-c'_\lambda+(b-a_0)t-\lambda t'}{z}.
\]
By \eqref{exlocal:effective}, these functions are holomorphic. Under the gauge matrices
\[
 H=\begin{pmatrix}1&h&u\\0&1&t\\0&0&1\end{pmatrix},
 \qquad
 \bar H=\begin{pmatrix}1&t\\0&1\end{pmatrix},
\]
acting on \(E\) and \(E/i(L)\), respectively, the truncated connection becomes
\[
 \bar H\circ\delta\circ H^{-1}
 =\begin{pmatrix}
 z&\lambda\partial_z+a_0&c'_\lambda\\
 0&z&\lambda\partial_z+b_0
 \end{pmatrix}\mathrm dz.
\]
Thus \(a_0,b_0,c'_\lambda\) determine this representative for every \(\lambda\); for \(\lambda\ne0\), they are determined by the coefficient relations in Section~\ref{exlocal:solutions}.
\end{remark}

Conversely, for \(\lambda\ne0\), starting from the truncated connection \(\delta\), we recover the local distilled parameter given by \eqref{exlocal:U} introduced in Section~\ref{exlocal:solutions}. For a local holomorphic section \(y\in\ker\delta\), put \(f=y_3\). The two equations in \eqref{exlocal:spencer-recovery} give
\[
 L_1f=-zy_2,\qquad
 L_2f=-z(\lambda y_2'+ay_2+cf)=z^2y_1.
\]
Thus
\[
 y=\begin{pmatrix}z^{-2}L_2f\\-z^{-1}L_1f\\f\end{pmatrix},
\]
and this section is holomorphic precisely when
\[
 L_1f\in z\OO,\qquad L_2f\in z^2\OO.
\]
Write \(f=f_0+f_1z+f_2z^2+f_3z^3+O(z^4)\). The first condition gives \(\lambda f_1=-b_0f_0\); substituting this relation into \(L_2f\) gives
\[
 L_2f=\lambda^{-1}\bigl[3\lambda^3f_3+\lambda^2(2a_0+b_0)f_2-(a_0b_0^2+\lambda c'_\lambda)f_0\bigr]z+O(z^2).
\]
The second condition therefore recovers the coefficient relations \eqref{exlocal:jet-relations}. In the notation of \eqref{exlocal:U},
\[
 f\bmod z^4
 =f_0\bigl(1+c_{0,1}z+c_{0,3}z^3\bigr)
  +f_2\bigl(z^2+c_{1,3}z^3\bigr)\in U.
\]
Conversely, every holomorphic \(f\) whose truncation lies in \(U\) gives a holomorphic section \(y\in\ker\delta\) through \eqref{exlocal:elimination}. Hence
\begin{equation}\label{exlocal:spencer-kernel}
 U=\{\,y_3\bmod z^4:y\in\ker\delta\,\},\qquad \lambda\ne0.
\end{equation}
This completes the identification with the solution-coefficient description for \(\lambda\ne0\). The operator lattice, the embedded jet lattice, and the truncated connection remain defined at \(\lambda=0\).

\subsection{From truncated connections to Calogero--Moser matrices}\label{exlocal:cm}

Following the finite operator data construction of Section~\ref{sec6:finite-data}, we recover the Calogero--Moser datum \((X,Y,\iota,j)\) from the truncated connection \(\delta\) computed in \eqref{exlocal:spencer-recovery}. On the Higgs side, \(\Hilb^3(T^\ast\Aone)\) has the stable ADHM presentation at moment value zero; varying the moment value through \(\lambda I_3\) gives the Calogero--Moser family of Example~\ref{sec6:affine-model}. We compute this family directly from \(\delta\), using Proposition~\ref{sec6:finite-forward}.

On \(\Aone\), the Weyl relation \([z,-\lambda\partial_z]=\lambda\) expresses the Leibniz rule. For \(\lambda\ne0\), finite matrices cannot satisfy this relation, since a commutator has trace zero. This suggests using \(X\) for multiplication by \(z\) and extracting \(Y\) from the regular part of \(-\nabla_{\lambda,z}^\vee\). The pole calculation below explains how the framing map \(\iota\) and the covector \(j\) correct the finite-dimensional relation.

\paragraph{The torsion sheaf and multiplication by \(z\).}
We first construct the torsion sheaf on which the Calogero--Moser matrices will act. Starting from \(i(L)\), successive applications of a local lift of \(\delta\) generate \(E\) away from the defect. By Lemma~\ref{lem:change-of-lift}\textup{(i)}, their cyclic lattice is independent of the lift. Using the connection \(\nabla_\lambda\) from Section~\ref{exlocal:triple}, we obtain
\begin{equation}\label{exlocal:cyclic-lattice}
 B_3=\OO\langle e_1,\nabla_{\lambda,z} e_1,\nabla_{\lambda,z}^2e_1\rangle=\OO\langle e_1,ze_2,\lambda e_2+z^2e_3\rangle\subset E.
\end{equation}
Indeed,
\[
 \begin{gathered}
 \nabla_{\lambda,z} e_1=-(a+b)e_1+ze_2,\\
 \nabla_{\lambda,z}^2e_1=\bigl((a+b)^2-\lambda a'-\lambda b'+zp\bigr)e_1+(\lambda-bz)e_2+z^2e_3.
 \end{gathered}
\]
These columns generate the same lattice as \(e_1,ze_2,\lambda e_2+z^2e_3\) by regular elementary column operations. Their determinant is \(z^3\), so \(B_3=E\) for \(z\ne0\) and \(E/B_3\) has length three.

Dualizing \(B_3\hookrightarrow E\) gives
\[
 E^\vee\subset B_3^\vee\subset E^\vee(*0).
\]
The dual connection \(\nabla_\lambda^\vee=\lambda\,\mathrm d-A^{\mathsf t}\mathrm dz\) extends to \(E^\vee(*0)\). Since \(B_3^\vee(*0)=E^\vee(*0)\), its restriction gives a meromorphic connection
\[
 \nabla_\lambda^\vee:B_3^\vee\longrightarrow B_3^\vee(*0)\otimes K.
\]
In the chosen local trivialization of the framing line $L^{-1}K^2$,
we identify the normalized \textbf{torsion sheaf} $T$ with the quotient
$B_3^\vee/E^\vee$ constructed in Proposition~\ref{sec6:finite-forward}.
The two lattices have the explicit bases
\[
 \begin{gathered}
 E^\vee=\OO\langle e_1^\vee,e_2^\vee,e_3^\vee\rangle,\\
 B_3^\vee=\OO\langle e_1^\vee,z^{-2}e_3^\vee,
                    z^{-1}e_2^\vee-\lambda z^{-3}e_3^\vee\rangle.
 \end{gathered}
\]
Modulo \(E^\vee\), these give the following \(\CC\)-basis of the length-three quotient:
\begin{equation}\label{exlocal:finite-basis}
 \phi_0=[z^{-2}e_3^\vee],\qquad
 \phi_1=[z^{-1}e_3^\vee],\qquad
 \phi_2=[z^{-1}e_2^\vee-\lambda z^{-3}e_3^\vee].
\end{equation}
Multiplication by \(z\) defines the \textbf{multiplication operator} \(X\) on \(T\). Since
\[
 z\phi_0=\phi_1,\qquad z\phi_1=0,\qquad z\phi_2=-\lambda\phi_0,
\]
its matrix in the basis \eqref{exlocal:finite-basis} is
\begin{equation}\label{exlocal:X-iota}
 X=\begin{pmatrix}0&0&-\lambda\\1&0&0\\0&0&0\end{pmatrix}.
\end{equation}
The matrix \(X\) represents multiplication by the coordinate function \(z\) on the torsion sheaf \(T\). We next use the truncated connection \(\delta\) to construct the operator \(Y\) and the framing maps \(\iota,j\).

\paragraph{The induced finite operator and its polar part.}
On the Higgs side, the dual operator preserves \(B_3^\vee\) and induces a Higgs field on \(T\). For \(\lambda\ne0\), the trace obstruction above prevents an operator \(T\to T\otimes K\) satisfying the Leibniz rule.

To compute the differential operator induced on \(T\), we consider the dual connection \(\nabla_\lambda^\vee\) on \(E^\vee\), which gives the following map:
\[
 \nabla_{\lambda,z}^\vee:T\longrightarrow E^\vee(*0)/E^\vee,
 \qquad [\varpi]\longmapsto[\nabla_{\lambda,z}^\vee\varpi].
\]
Here brackets denote equivalence classes modulo \(E^\vee\). In the polar terms below, \(z^{-k}\phi_0\) denotes the class of \(z^{-k-2}e_3^\vee\) modulo \(E^\vee\), for \(k\geq1\). Direct computation gives
\begin{equation}\label{exlocal:dual-framing-poles}
 \begin{aligned}
 \nabla_{\lambda,z}^\vee\phi_0
  &=-b_0\phi_0-b_1\phi_1-\phi_2-\frac{3\lambda}{z}\phi_0,\\
 \nabla_{\lambda,z}^\vee\phi_1
  &=-\lambda\phi_0-b_0\phi_1,\\
 \nabla_{\lambda,z}^\vee\phi_2
  &=\lambda b_1\phi_0+(\lambda b_2-c_0)\phi_1-a_0\phi_2
    +\left(\frac{3\lambda^2}{z^2}+\frac{\lambda(b_0-a_0)}z\right)\phi_0.
 \end{aligned}
\end{equation}
The polar terms in \eqref{exlocal:dual-framing-poles} are represented by meromorphic multiples of \(z^{-2}e_3^\vee\). We therefore choose the \textbf{framing}:
\[
 \iota:\OO\longrightarrow T,\qquad 1\longmapsto\phi_0.
\]
To give the regular and polar terms a common target, we recall the local pushout \eqref{sec6:finite-pushout}, which gives the sheaf
\[
 \mathcal R_\iota
   =\bigl(B_3^\vee+\OO(*0)z^{-2}e_3^\vee\bigr)/E^\vee.
\]
Write \(\kappa:T\hookrightarrow\mathcal R_\iota\) and
\(\rho:\OO(*0)\to\mathcal R_\iota\) for the canonical maps of
\eqref{sec6:finite-pushout}, in the chosen framing-line trivialization.
We suppress these maps in the matrix computations below, using
meromorphic representatives for the polar terms. The dual connection \(\nabla_\lambda^\vee\) then induces the \textbf{finite operator}
\[
 \delta_T:T\longrightarrow\mathcal R_\iota\otimes K,
 \qquad \delta_T([\varpi])=[\nabla_\lambda^\vee\varpi].
\]
By Proposition~\ref{sec6:finite-forward}, this operator is well-defined and depends only on the truncated connection \(\delta\). It satisfies the Leibniz rule
\begin{equation}\label{exlocal:finite-leibniz}
 \delta_T(fv)=f\delta_T(v)+\lambda\kappa(v)\,\mathrm df,\qquad f\in\OO,\quad v\in T.
\end{equation}

In the ordered basis \((\phi_0,\phi_1,\phi_2)\) of \eqref{exlocal:finite-basis}, \eqref{exlocal:dual-framing-poles} has the matrix form
\begin{equation}\label{exlocal:finite-action}
 \delta_T\begin{pmatrix}v_0\\v_1\\v_2\end{pmatrix}
 =-\begin{pmatrix}b_0&\lambda&-\lambda b_1\\b_1&b_0&c_0-\lambda b_2\\1&0&a_0\end{pmatrix}
 \begin{pmatrix}v_0\\v_1\\v_2\end{pmatrix}\,\mathrm dz
 +\left[\begin{pmatrix}-3\lambda z^{-1}&0&3\lambda^2z^{-2}+\lambda(b_0-a_0)z^{-1}\\0&0&0\\0&0&0\end{pmatrix}
 \begin{pmatrix}v_0\\v_1\\v_2\end{pmatrix}\right]\,\mathrm dz.
\end{equation}
We write the regular part of \eqref{exlocal:finite-action} as \(-Yv\,\mathrm dz\). For the singular matrix, take its only nonzero row; minus its residue gives the row vector \(j\). Thus we obtain the \textbf{cotangent coordinate} \(Y\) and the \textbf{covector} \(j\) of Proposition~\ref{sec6:local-finite-operator}:
\begin{equation}\label{exlocal:Y-j}
 Y=\begin{pmatrix}
 b_0&\lambda&-\lambda b_1\\
 b_1&b_0&c_0-\lambda b_2\\
 1&0&a_0
 \end{pmatrix},\qquad
 \iota=\begin{pmatrix}1\\0\\0\end{pmatrix},\qquad
 j=\begin{pmatrix}3\lambda&0&\lambda(a_0-b_0)\end{pmatrix}.
\end{equation}
We can view \(j\) as a \(\CC\)-linear map \(j:T\to\CC\). For any \(v\in T\), written as a column in the chosen basis, we have
\[
 jv=\begin{pmatrix}3\lambda&0&\lambda(a_0-b_0)\end{pmatrix}
       \begin{pmatrix}v_0\\v_1\\v_2\end{pmatrix}
   =-\operatorname{Res}_{z=0}\left(
       \begin{pmatrix}-3\lambda z^{-1}&0&3\lambda^2z^{-2}+\lambda(b_0-a_0)z^{-1}\end{pmatrix}
       v\,\mathrm dz\right).
\]
In particular, \(jv=3\lambda v_0+\lambda(a_0-b_0)v_2\).

To recover the polar matrix in \eqref{exlocal:finite-action} from \(X,\iota,j\), start with the Leibniz rule \eqref{exlocal:finite-leibniz}. For \(f=z\), it reads \(\delta_T(Xv)-z\delta_T(v)=\lambda\kappa(v)\,\mathrm dz\). The right-hand side takes values in the image of \(T\otimes K\), so the polar parts of \(\delta_T(Xv)\) and \(z\delta_T(v)\) agree.

In \(\delta_T(Xv)\), \(X\) acts on the input column; in \(z\delta_T(v)\), multiplication by \(z\) lowers each pole order by one. Comparing coefficients, the first coefficient \(-j\) of the scalar polar row therefore determines the subsequent ones as \(-jX,-jX^2,\ldots\). In our basis, these are computed directly as
\[
 \begin{aligned}
 -jX
  &=-\begin{pmatrix}3\lambda&0&\lambda(a_0-b_0)\end{pmatrix}
    \begin{pmatrix}0&0&-\lambda\\1&0&0\\0&0&0\end{pmatrix}
    =\begin{pmatrix}0&0&3\lambda^2\end{pmatrix},\\
 -jX^2
  &=\begin{pmatrix}0&0&3\lambda^2\end{pmatrix}
    \begin{pmatrix}0&0&-\lambda\\1&0&0\\0&0&0\end{pmatrix}
    =\begin{pmatrix}0&0&0\end{pmatrix}.
 \end{aligned}
\]
All further pole coefficients vanish. In terms of meromorphic representatives, multiplying the scalar row by the framing column reconstructs the full polar matrix:
\[
 \begin{aligned}
 -\iota\left(\frac jz+\frac{jX}{z^2}\right)
  &=\begin{pmatrix}1\\0\\0\end{pmatrix}
    \begin{pmatrix}-3\lambda z^{-1}&0&3\lambda^2z^{-2}+\lambda(b_0-a_0)z^{-1}\end{pmatrix}\\
  &=\begin{pmatrix}
     -3\lambda z^{-1}&0&3\lambda^2z^{-2}+\lambda(b_0-a_0)z^{-1}\\
     0&0&0\\
     0&0&0
    \end{pmatrix}.
 \end{aligned}
\]
This is exactly the polar matrix in \eqref{exlocal:finite-action}. To put it in the resolvent form of Lemma~\ref{sec6:principal-parts}, note that \(X^3=0\) and
\[
 (zI-X)^{-1}
  =\frac Iz+\frac X{z^2}+\frac{X^2}{z^3}
  =\begin{pmatrix}
    z^{-1}&0&-\lambda z^{-2}\\
    z^{-2}&z^{-1}&-\lambda z^{-3}\\
    0&0&z^{-1}
   \end{pmatrix}.
\]
Since \(jX^2=0\), the polar matrix is \(-\iota j(zI-X)^{-1}\).
Together with the regular part \(-Y\), restoring the canonical maps gives
\begin{equation}\label{exlocal:finite-resolvent}
 \delta_T(v)=-\bigl[\kappa(Yv)+\rho\bigl(j(zI-X)^{-1}v\bigr)\bigr]\,\mathrm dz.
\end{equation}
This gives another form of \eqref{exlocal:finite-action}, realizing the local expression \eqref{sec6:finite-matrix-form} in our coordinates.

\paragraph{The Calogero--Moser relation from the Leibniz rule.}
We have now constructed the quadruple \((X,Y,\iota,j)\) in \eqref{exlocal:X-iota} and \eqref{exlocal:Y-j}. We use the Leibniz rule of the finite operator \(\delta_T\) to verify the moment map condition in the ADHM presentation of the rational Calogero--Moser space \cite[Section~1]{BN}.

Since \(X\) represents multiplication by \(z\) on \(T\), the Leibniz rule \eqref{exlocal:finite-leibniz} with \(f=z\) gives
\[
 \delta_T(Xv)-z\delta_T(v)=\lambda\kappa(v)\,\mathrm dz,\qquad v\in T.
\]
On the other hand, \eqref{exlocal:finite-resolvent} gives
\[
 \begin{aligned}
 \delta_T(Xv)-z\delta_T(v)
  &=\bigl[\kappa((XY-YX)v)+\rho(jv)\bigr]\,\mathrm dz\\
  &=\kappa\bigl(([X,Y]+\iota j)v\bigr)\,\mathrm dz,
 \end{aligned}
\]
where we use the identity \((zI-X)^{-1}X-z(zI-X)^{-1}=-I_3\) and
\(\rho(jv)=\kappa(\iota jv)\). Since \(\kappa\) is injective, comparing
the two expressions for every column \(v\) gives the moment map condition. In particular, direct multiplication of the matrices in \eqref{exlocal:X-iota} and \eqref{exlocal:Y-j} yields
\begin{equation}\label{exlocal:moment}
 [X,Y]+\iota j
  =\begin{pmatrix}-2\lambda&0&\lambda(b_0-a_0)\\0&\lambda&0\\0&0&\lambda\end{pmatrix}
   +\begin{pmatrix}3\lambda&0&\lambda(a_0-b_0)\\0&0&0\\0&0&0\end{pmatrix}
  =\lambda I_3.
\end{equation}
Thus the moment map condition follows from the Leibniz rule for \(\delta_T\), as in Proposition~\ref{sec6:local-finite-operator} and \cite[Section~5]{BN}. The quadruple \((X,Y,\iota,j)\), modulo change of basis, therefore defines a point in the fiber at \(\lambda\) of the Calogero--Moser family.

\begin{remark}\label{exlocal:cm-gauge}
For each \(\lambda\ne0\), the three coefficients of the local distilled parameter \(U\) determine the Calogero--Moser matrices up to change of basis. The same change of basis is regular over the whole parameter line. To see this directly, recall \(a_0,b_0,c'_\lambda\) from Section~\ref{exlocal:solutions} and take
\[
 g=\begin{pmatrix}1&0&0\\0&1&-b_1\\0&0&1\end{pmatrix}.
\]
For the matrices in \eqref{exlocal:X-iota} and \eqref{exlocal:Y-j}, direct multiplication gives
\[
 gXg^{-1}=X,\qquad g\iota=\iota,\qquad jg^{-1}=j,
\]
while
\begin{equation}\label{exlocal:Y-normalized}
 gYg^{-1}=\begin{pmatrix}
 b_0&\lambda&0\\
 0&b_0&c'_\lambda\\
 1&0&a_0
 \end{pmatrix},\qquad c'_\lambda=c_0+(b_0-a_0)b_1-\lambda b_2.
\end{equation}
Thus all four matrices depend only on \(a_0,b_0,c'_\lambda\), the three coefficients describing \(U\) in Section~\ref{exlocal:solutions} for \(\lambda\ne0\). Equivalently, this is the matrix of \(Y\) in the basis \((\phi_0,\phi_1,\phi_2')\), where \(\phi_2'=\phi_2+b_1\phi_1\). Moreover, the columns \(\iota\), \(X\iota\), and \((gYg^{-1}-b_0I_3)\iota\) form the standard basis of \(\CC^3\). Hence the generation condition \eqref{sec6:finite-generation-matrix} holds, with \(I_1=T\).
\end{remark}

\subsection{Reduced defect and particle coordinates}\label{exlocal:reduced}

We now apply the construction of Section~\ref{exlocal:cm} to a triple with three distinct defect points, to recover the usual particle coordinates. Choose \(x_1,x_2,x_3\in\Aone\) with \(x_k\ne x_\ell\) for \(k\ne\ell\), and put \(\chi(z)=\prod_{k=1}^3(z-x_k)\). For a polynomial \(b(z)\), consider the triple
\[
 L=\OO,\qquad E=\OO^{\oplus3},\qquad i(1)=e_1,\qquad
 \nabla_\lambda=\lambda\,\mathrm d+
 \begin{pmatrix}-b(z)&0&0\\1&0&0\\0&\chi(z)&b(z)\end{pmatrix}\mathrm dz.
\]
Its Wronskian section is \(\chi(z)\), so \(D_i=D=[x_1]+[x_2]+[x_3]\). Applying the finite-operator construction of Section~\ref{exlocal:cm} to \(\delta=\bar p\circ\nabla_\lambda\) gives \(T\simeq\OO_D\). In the ordered basis corresponding to these three points, normalized by the framing, the resulting matrices are
\begin{equation}\label{exlocal:reduced-X}
 X=\begin{pmatrix}x_1&0&0\\0&x_2&0\\0&0&x_3\end{pmatrix},\qquad
 \iota=\begin{pmatrix}1\\1\\1\end{pmatrix},
\end{equation}
and
\begin{equation}\label{exlocal:reduced-cm}
 Y=\begin{pmatrix}
 p_1&-\dfrac{\lambda}{x_1-x_2}&-\dfrac{\lambda}{x_1-x_3}\\[5pt]
 -\dfrac{\lambda}{x_2-x_1}&p_2&-\dfrac{\lambda}{x_2-x_3}\\[5pt]
 -\dfrac{\lambda}{x_3-x_1}&-\dfrac{\lambda}{x_3-x_2}&p_3
 \end{pmatrix},\qquad j=\begin{pmatrix}\lambda&\lambda&\lambda\end{pmatrix},
\end{equation}
where
\[
 p_k=b(x_k)+\lambda\sum_{\ell\ne k}\frac{1}{x_k-x_\ell}.
\]
The values \(b(x_k)\), and hence \(p_k\), can be prescribed independently. These matrices satisfy \([X,Y]+\iota j=\lambda I_3\) and give the classical rational Calogero--Moser particle coordinates: \(x_k\) are the distinct positions, \(p_k\) are their cotangent coordinates, and \(Y\) is the Lax matrix. Thus the construction of Section~\ref{exlocal:cm} recovers the usual noncolliding system as well as the example with \(D_i=3[0]\).

\subsection{The Higgs specialization}\label{exlocal:higgs}

The preceding lattice and matrix computations apply for every \(\lambda\). At \(\lambda=0\), they recover the Higgs and Hilbert-scheme descriptions of the distilled parameter.

Returning to the original triple \eqref{exlocal:matrix} gives \((\OO\xrightarrow{1\mapsto e_1}\OO^{\oplus3},\phi)\), where \(\phi=A(z)\,\mathrm dz\). Its truncated operator and the Spencer operator are now \(\OO\)-linear:
\[
 \delta=\bar p\circ\phi
  =\begin{pmatrix}z&a&c\\0&z&b\end{pmatrix}\mathrm dz,
 \qquad \Sp_{0,2}(s_0,s_1,s_2)=(-s_1,-s_2)\,\mathrm dz.
\]
All polar terms of the finite operator vanish, so \(\delta_T=-Y\,\mathrm dz\) is a Higgs field on \(T\). Put \(c'_0=c_0+(b_0-a_0)b_1\). In the basis \((\phi_0,\phi_1,\phi_2')\) from Remark~\ref{exlocal:cm-gauge}, the matrices \eqref{exlocal:X-iota} and \eqref{exlocal:Y-normalized} specialize to
\[
 X=\begin{pmatrix}0&0&0\\1&0&0\\0&0&0\end{pmatrix},\qquad
 Y=\begin{pmatrix}b_0&0&0\\0&b_0&c'_0\\1&0&a_0\end{pmatrix},\qquad
 \iota=\begin{pmatrix}1\\0\\0\end{pmatrix},\qquad j=0.
\]
Thus \([X,Y]=0\), and \(\iota,X\iota,(Y-b_0I_3)\iota\) form a basis. These are the stable ADHM data for the \textbf{Hilbert scheme} \(\Hilb^3(T^\ast\Aone)\) recalled in Section~\ref{exlocal:cm}; see Theorem~\ref{sec6:zero-fiber}.

With \(z\) and \(\xi\) acting by \(X\) and \(Y\), the relations are
\begin{equation}\label{exlocal:higgs-relations}
 X^2=0,\qquad X(Y-b_0I)=0,\qquad
 (Y-a_0I)(Y-b_0I)=c'_0X.
\end{equation}
They give the length-three quotient
\begin{equation}\label{exlocal:BA}
 \OO_{Z_{\BA}}\simeq
 \frac{\CC[[z]][\xi]}{
  \bigl(z^2,\ z(\xi-b_0),\
       (\xi-a_0)(\xi-b_0)-c'_0z\bigr)}.
\end{equation}
Indeed, the relations show that \(1,z,\xi-b_0\) span the quotient, and their images under \(f\mapsto f(X,Y)\iota(1)\) are the basis \(\phi_0,\phi_1,\phi_2'\).

The operator lattice \eqref{exlocal:lambda-lattice} gives the same ideal: at \(\lambda=0\), its degree-one symbol acts as \(-\xi\), so
\begin{equation}\label{exlocal:BA-functions}
 I_{\BA}=
  \bigl(z^2,\ z(\xi-b(z)),\
           (\xi-a(z))(\xi-b(z))-zc(z)\bigr).
\end{equation}
Reduction modulo \(z^2\) and \(z(\xi-b_0)\) gives \eqref{exlocal:BA}. Hence this Hilbert-scheme point is the BA subscheme of the original Higgs triple, in agreement with \eqref{eq:rank-three-ba-ideal} and Theorem~\ref{sec6:higgs-specialization}. The spectral curve of \(\phi\) is
\begin{equation}\label{exlocal:spectral}
 \det(\xi I-A)
  =(\xi+a+b)\bigl((\xi-a)(\xi-b)-zc\bigr)
      -zp(\xi-b)-z^2q=0,
\end{equation}
whose defining polynomial belongs to \(I_{\BA}\). Likewise, the reduced example of Section~\ref{exlocal:reduced} specializes to the three points \((x_k,b(x_k))\).

\clearpage
\bibliographystyle{alpha}
\bibliography{distilled_parameters}

\end{document}